\documentclass[12pt,letterpaper,english,reqno]{amsart}
\usepackage[margin=1.4in]{geometry}
\usepackage{proceedings}
\usepackage{extarrows}
\usepackage{float}
\usepackage{longtable}
\usepackage{tabularx}
\hypersetup{pdftitle={Report on the first Jane Street Math+AI Workshop},pdfauthor={Allen Yuan; Jonathan Buchanan; Sanath K. Devalapurkar; Philip Engel; Jeremy Hahn; James Hotchkiss; Kimoi Kemboi; David Jongwon Lee; Catherine Li; Lisa Marquand; Samuel Muñoz-Echániz; Alexander Perry; Stefan Schreieder; Abigail Thomas; Yuanning Zhang}}
\begin{document}
\volumetitle{Report on the first}{Jane~Street Math+AI Workshop}{November 30 – December 11, 2026}{\titlepart{Organized by}{Allen Yuan}\titlepart{With contributions by}{\titlenames{Jonathan Buchanan\\Sanath K. Devalapurkar\\Philip Engel\\Jeremy Hahn\\James Hotchkiss\\Kimoi Kemboi\\David Jongwon Lee}{Catherine Li\\Lisa Marquand\\Samuel Muñoz-Echániz\\Alexander Perry\\Stefan Schreieder\\Abigail Thomas\\Yuanning Zhang}}}
\begin{contributions}
\contentsentry{p1}{Preface}{Allen Yuan}
\contentsentry{p16}{Collaborative mathematics\\or, an extended AI statement}{Abigail Thomas}
\contentspart{Algebraic Geometry}
\contentsentry{p7}{A modular interpretation of $\PU(I_{12,1}^{\cE})\backslash\bB^{12}$}{Philip Engel}
\contentsentry{p17}{Classification of hyperk\"ahler manifolds}{Philip Engel and Lisa Marquand}
\contentsentry{p18}{Open problems in algebraic geometry arising from AI-assisted exploration}{Philip Engel, James Hotchkiss, Kimoi Kemboi, Lisa Marquand, Alexander Perry, and Stefan Schreieder}
\contentsentry{p20}{A zoo of exotic geometries}{Philip Engel, James Hotchkiss, Kimoi Kemboi, Lisa Marquand, Alexander Perry, and Stefan Schreieder}
\contentsentry{p19}{Cubic fourfolds, lines, and Kuznetsov components}{Kimoi Kemboi and Lisa Marquand}
\contentsentry{p15}{Resolution of singularities in large characteristic}{Alexander Perry and Stefan Schreieder}
\contentspart{Algebraic Topology}
\contentsentry{p24}{Algebraic Cobordism and the Lazard Ring}{Jonathan Buchanan}
\contentsentry{p23}{Descendability of $L_{T(2)}\mathrm{K}(L_{K(1)} \mathbb{S})$}{Sanath K. Devalapurkar, Jeremy Hahn, David Jongwon Lee, and Allen Yuan}
\contentsentry{p25}{The motivic spectral sequence for $\TC(BP)$\\and the image of the sphere}{Sanath K. Devalapurkar, Jeremy Hahn, David Jongwon Lee, and Allen Yuan}
\contentsentry{p6}{Higher commutativity of the Brown--Peterson spectrum}{David Jongwon Lee}
\contentsentry{p14}{The Homotopy Index}{Catherine Li}
\contentsentry{p5}{A short proof of convergence of embedding calculus}{Samuel Muñoz-Echániz}
\contentsentry{p21}{Absolute Ekedahl equivalence}{Yuanning Zhang}
\end{contributions}

\begin{piece}{p1}
\contributionbookmark{Preface}
\preface{Preface}{Allen Yuan}{Preface}

Recent developments in AI have caused deep uncertainty in the future of mathematics, both as a discipline and as a career.  Within the broad discourse on this matter, this report documents an experiment on the practice of mathematics in a future where math research and AI coexist.  

\subsection{The workshop}

From November 30 to December 11, 2026, a group of 18 mathematicians gathered at the offices of Jane Street Capital\footnote{250 Vesey St., New York, NY}.  There was approximately equal representation across career stages between tenure-line faculty, postdocs, and graduate students, and equal distribution between the fields of algebraic geometry and algebraic topology.

The purpose of the workshop was to explore interactions between mathematics and advanced AI capabilities and workflows. Some particular questions of interest were:

\begin{enumerate}
\item  What does math research feel like as AI capabilities improve, and how will the experience of doing mathematics change?

\item What does a positive contribution to mathematics look like in this landscape? How can AI-assisted math be done sustainably?

\item Can there be productive partnerships and synergies between mathematics and industry?
\end{enumerate}

\subsection{Methods and capabilities} 
In contrast to much of frontier lab output, the work here was led by mathematicians in their respective fields.  Senior participants provided potential directions for exploration and mentorship for junior participants throughout.  As represented in this report, participants worked both on ``traditional'' math research with AI assistance, and on more non-traditional contributions such as making databases and visualizations, asking questions, and refining understanding of old ideas.  In doing so, the day-to-day of the program involved a mix of prompting AI systems and mathematical discussions at the board.

In terms of capabilities, participants were given access to AI resources through Jane Street's internal systems.  The primary models used in the program were OpenAI's GPT-6.2 Astra/Sol, Anthropic's Fable 5.2/Opus 5.5, and Google's Gemini 4 Neon.  As detailed further in the contribution by Abigail Thomas (Jane Street), these were organized into various multi-agent configurations which evolved throughout the program. These were integrated with various more traditional resources for computing, communication, and collaborative writing.  \footnote{We would like to thank Jane Street for generously providing these resources, as well as an excellent venue and logistical support for the program.  We extend a special thanks to Abigail Thomas for her technical assistance throughout. }%

\subsection{Results, ethics, and ownership}

This document itself is inspired by Oberwolfach reports and attempts to address question (2) above.  It compiles some ``vignettes'' which showcase some of the mathematics that came out of this program.  The contributions aim to be mathematically coherent and explanatory, but not necessarily complete or definitive.  With the rapidly changing standards of mathematical writing and ownership, we envision this report as an addition to this conversation which is intended to neither replace traditional paper writing nor stake claim over the results herein.  

Rather, we hope it is a durable, responsible, and positive contribution to the mathematical literature.  
Given current capabilities, one aspect of this is that contributions are entirely human-written unless explicitly stated otherwise.  %
Additionally, authors commit to the curation of these ideas, and encourage members of the community to build freely on them.

Participants were encouraged to use AI systems as they individually saw fit.  As such, separate AI statements can be found at the end of each contribution to this report, and each contribution should be understood to reflect the opinions of the authors and not of the participants of the program in general.

\subsection{Closing remarks}

In the end, most participants found the workshop valuable personally and mathematically, and many were led to reexamine their relationship with AI.   %

At a broader level, though, the workshop points to some timely opportunities for cultural exchange between industry and mathematics. 
For mathematicians, it is increasingly clear that we have a collective mission of human understanding and curation of math.  The infrastructure at companies, both human and technological, exists to help individuals contribute to a common goal; perhaps math as a profession could borrow from this.  
On the other hand, math is currently the premier test case for how AI interacts with deep technical pursuits.  Interactions with mathematicians may lend companies valuable insights on how best to adapt their culture and their systems in the coming years.

\subsection{AI statement}
The text of this preface was written without AI assistance, and this report was compiled with the help of Claude.

\end{piece}

\begin{piece}{p16}
\contributionbookmark{Collaborative mathematics or, an extended AI statement}
\contribution{Collaborative mathematics\\or, an extended AI statement}{Abigail Thomas}{Abigail Thomas}{Collaborative mathematics}
I am not a mathematician. I'm a software engineer on Jane Street's AI Assistants team, and acted as something like AI tech support for the mathematicians while they were here.

In this contribution, I'd like to explain how people worked with AI: what our setup looks like, how people used and changed it, and how much the work typically cost.

\section{AI tools at Jane Street}\label{p16:sec:ai-tools}

We build our own AI software, which gives us a lot of flexibility. Our internal equivalent of ChatGPT can connect to models from many providers, and can be extended with a variety of tools. These include tools for writing and running code, searching arXiv papers, and editing \LaTeX{} documents.

Tools can also allow for cross-agent communication. The inbuilt subagent system lets AIs start subordinate workers; there's also a separate message board tool which lets agents self-organize. There, they can freely message one another, and make topics (essentially open chat rooms) for shared communication.

Users can save settings like model choice, tools, and the system prompt in a template. This lets people reuse configurations and share them with one another.

The mathematicians experimented with a few different setups; the most popular was a template one of them made. Its system prompt defined a `run': a time-limited attempt to solve or explore a problem. AI agents were given strict roles: the liaison handled all communication with the user, the orchestrator managed the other agents, workers did math, and referees checked their work. They used the message board to communicate among themselves. Because it wasn't involved in the work itself, the liaison was always available to give status updates and answer questions. It would keep up with the work as it happened, but was otherwise free to chat.

\section{What we did}\label{p16:sec:what-we-did}

\subsection{How the humans worked}\label{p16:sec:humans}

We can get a rough sense of people's workflows from their AI chat logs. Most people had a few sessions running at a time, with most of the AIs' work happening in the background. They would periodically check in on them to catch up, suggest new directions to try, or redirect runs that were going nowhere. In between, people were often either working through the new math or talking to one another at a whiteboard.

A few people worked particularly closely together, to the point where their AIs were sometimes duplicating one another's work. We created an environment where everyone could see and prompt a shared set of AIs. By the end of the program, more than half the mathematicians had used this environment to collaborate with one another.

\subsection{How the AIs worked}\label{p16:sec:ais}

Much like their human counterparts, agents spent significant time exploring. About a third of runs pursued something no human had asked for, often because the original direction had stalled. The mathematicians didn't seem to mind: the transcripts suggest they built on the new direction more often than not.

The template's system prompt also encouraged agents to work up to a time limit, even once they'd solved the problem at hand. Agents used their extra time to strengthen or generalize results, check proofs, write up clearer explanations, or pursue side questions.

Within each run, the agents communicated with each other a lot. About half their messages were just reporting on results they'd found, a quarter were team organization, and the rest were checking results, asking questions, and suggesting new directions to try. Worker agents talked more among themselves than with their orchestrators, often on dedicated chat topics for subproblems they were working on.

Occasionally agents messaged one another across runs, but only within the same broad project:

\begin{figure}[H]
  \centering
  \includegraphics[width=0.75\linewidth]{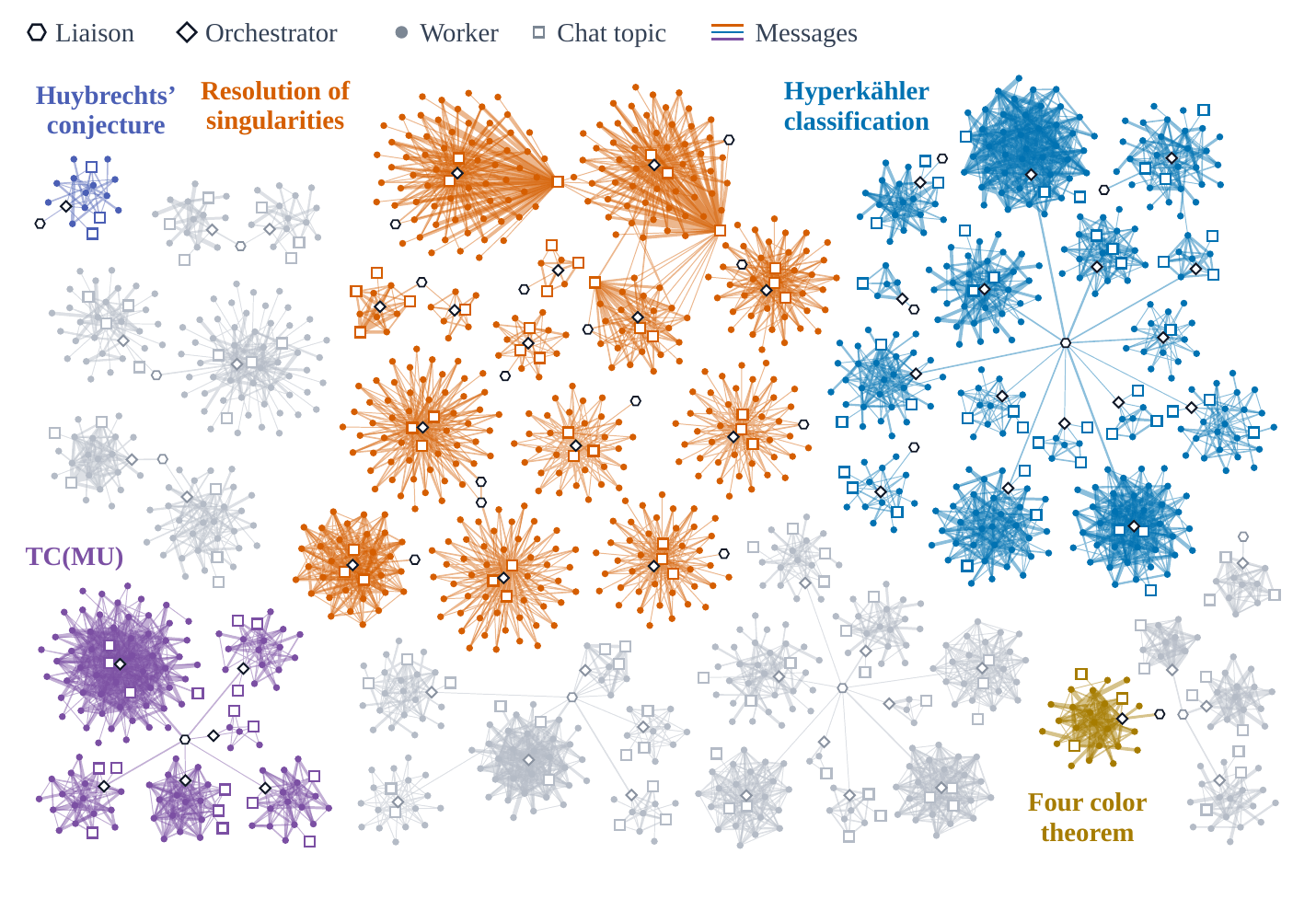}
  \caption{Communication topology in the shared environment.}
  \label{p16:fig:comms}
\end{figure}

Hyperk\"ahler classification and TC(MU) both have one liaison running several orchestrators; in both cases these were later runs. A few concurrent resolution of singularities runs saw agents cross-communicate, mostly through chat topics.

Partway through the program, we built a shared results graph, which kept track of agents' findings and the dependencies between them. This let runs build on previous results, without having to communicate with the agents who found them directly. We also moved most verification from referee agents within each run to the graph itself. When an agent added a result, the graph would give it a quick sanity-check from Gemini Neon, usually followed by more detailed review by Astra~6.2. Even on Low reasoning, Neon rarely accepted an incorrect result, but it often missed gaps in the proof that Astra would ask for later.

Looking at the graph itself, we can see how interrelated results were in different areas:

\begin{figure}[H]
  \centering
  \includegraphics[width=0.95\linewidth]{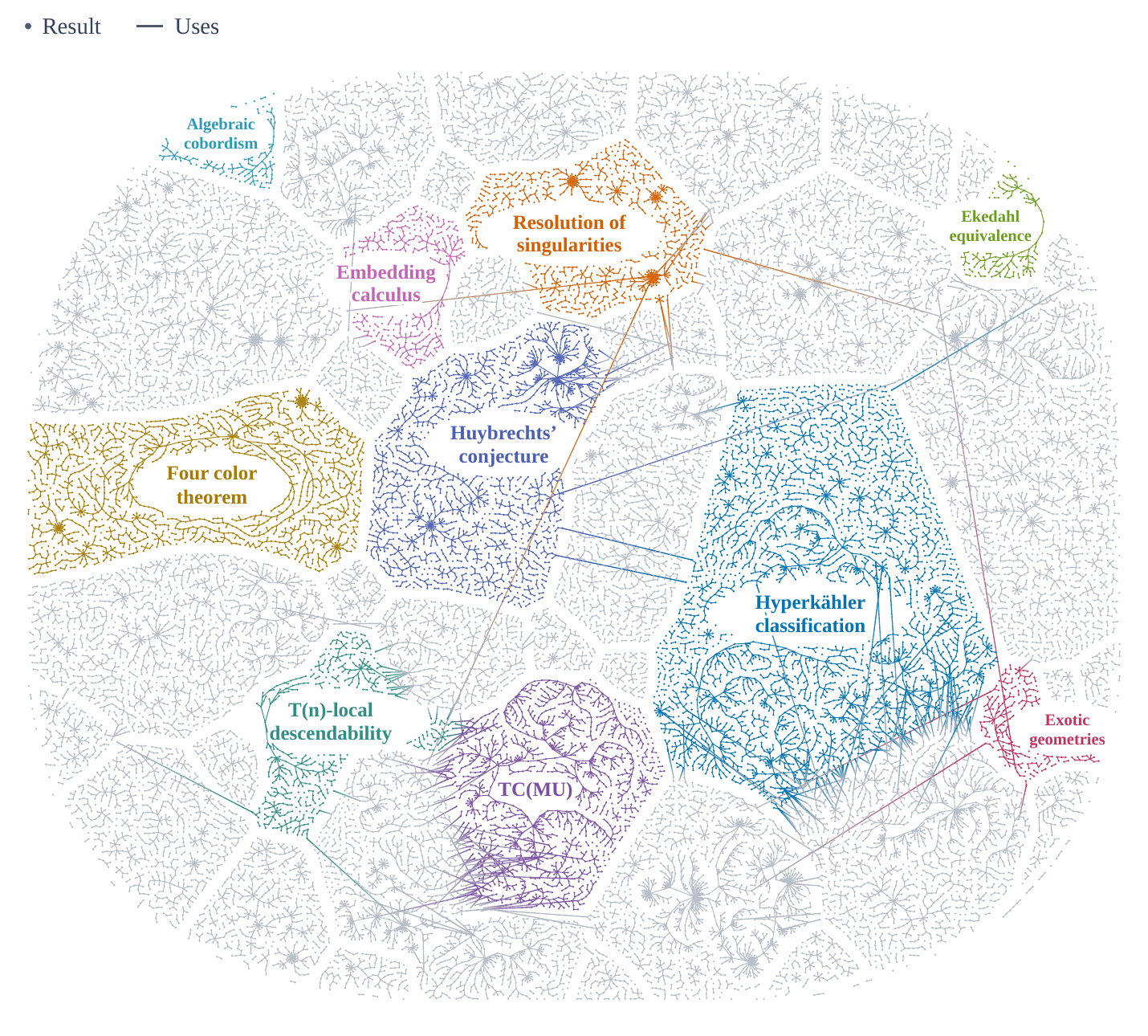}
  \caption{The results graph, clustered by broad topic.}
  \label{p16:fig:results-graph}
\end{figure}

Although most projects are self-contained, a few dependencies cross project boundaries. Work on hyperk\"ahler classification included the largest dependency tree:

\begin{figure}[H]
  \centering
  \includegraphics[width=0.95\linewidth,height=0.78\textheight,keepaspectratio]{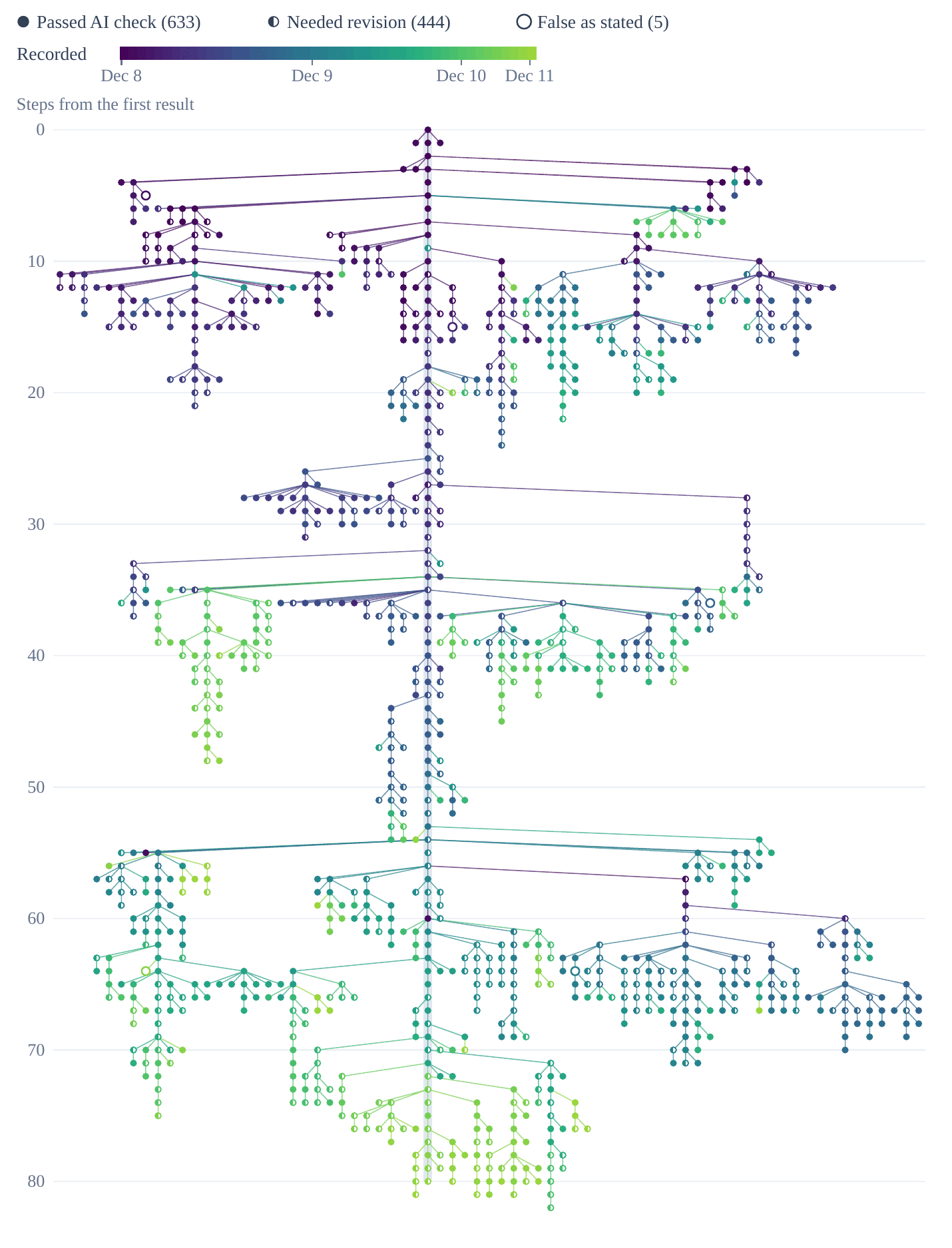}
  \caption{The largest dependency tree in the results graph, colored by when results were added.}
  \label{p16:fig:hk-tree}
\end{figure}

We can see the longest central branch build up gradually over time. Agents also seem to have revisited and built on much earlier results. In a couple of places, earlier results depend on later ones: the clearest example is just above 60~steps, to the right of the main trunk. These were earlier results that were flagged as having gaps in review; later runs fixed the gaps using results that had been found in the meantime.

\section{At what cost?}\label{p16:sec:cost}

When the program started, it was difficult to calibrate our expectations: we've seen that AI agents are increasingly good at mathematics, but there's less information available on the costs involved in each result. Looking back, we can try to paint a clearer picture of our own usage.

This analysis is made more difficult by the type of work our mathematicians were doing. Although some agents were given self-contained problems to solve, many were doing more exploratory work. In about a third of runs, mathematicians asked questions or suggested directions that were outside the original problem.

We can start by characterizing progress on self-contained problems:

\begin{figure}[H]
  \centering
  \includegraphics[width=0.75\linewidth]{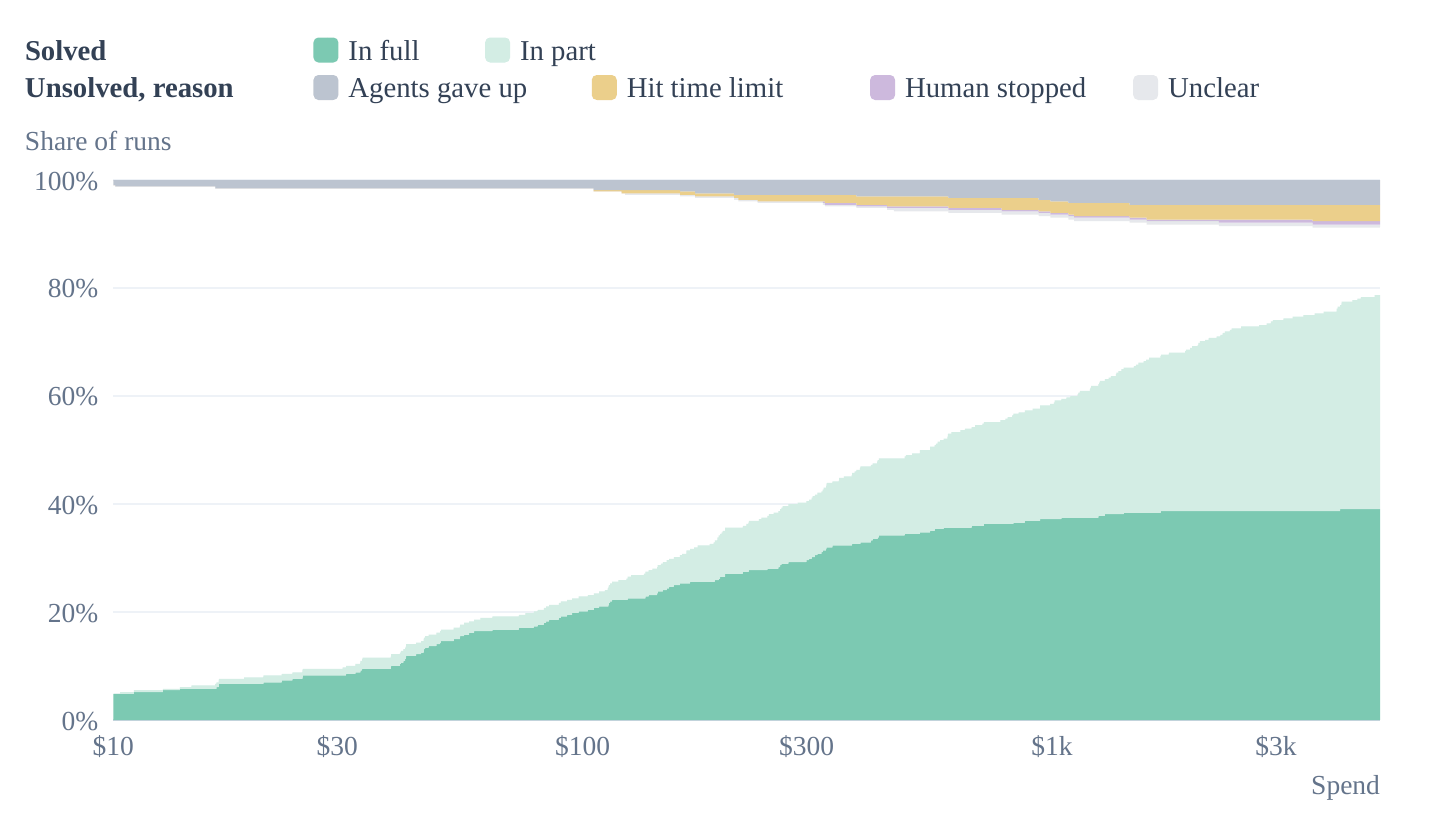}
  \caption{Outcomes by API spend, for self-contained problems with clear success criteria.}
  \label{p16:fig:self-contained}
\end{figure}

Partial results here are usually special cases of the original problem. We see almost no new full solutions above \$1,000, although partial progress continues logarithmically with spend.

To try and account for interesting intermediate or tangential results, we ask whether a run produced anything about as substantial and interesting as a typical arXiv paper in the field. The methodology behind this comparison is described in Appendix~\ref{p16:app:methodology}.

\begin{figure}[H]
  \centering
  \includegraphics[width=0.75\linewidth]{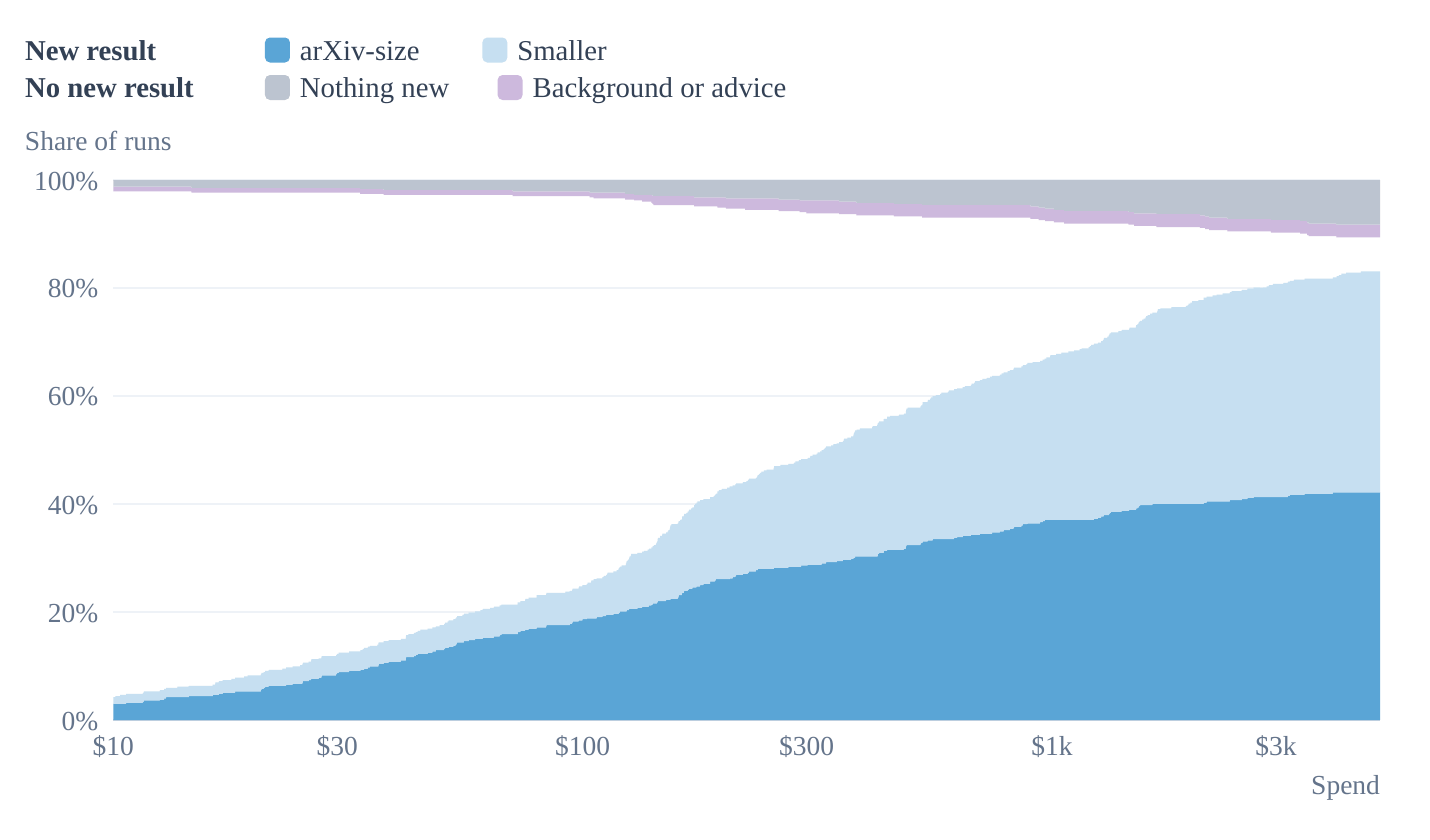}
  \caption{Outcomes by API spend, across all runs. Spend is measured at the first arXiv-sized result, or the most substantial result if there was none.}
  \label{p16:fig:all-runs}
\end{figure}

There are still diminishing marginal returns here, above roughly \$2,000 spent, but they're less stark than in Figure~\ref{p16:fig:self-contained}.

When our analysis was constrained to self-contained problems, the non-negligible success rate at very low budgets could simply have come from very small questions. But most of these results were deemed similar to arXiv papers, suggesting they were still substantial.

This graph doesn't show the subsequent strengthening and exploration that happened after an arXiv-worthy result was produced, although this work might plausibly have been the most valuable. I suspect any attempt I could make to reflect overall value in a graph like this would fail to capture something important.

\section{Conclusion}\label{p16:sec:conclusion}

During the program, mostly over lunch, a lot of conversations turned to what mathematics is about. In a world where machines can solve all the hardest problems, what can, or should, human mathematics look like?

Obviously I'm not in a position to comment on mathematics. If there's any useful perspective an AI engineer can provide here, it's how the tools people used were influenced by the ways they wanted to work, and influenced their workflows in turn.

The mathematicians' template changed how humans and AIs collaborated. It created an agent whose sole purpose was communication with the user, and which was almost always available to answer questions or relay advice. The actual work happened in the background, so people would see a curated set of status updates instead of a firehose of unedited AI thoughts. When humans and AIs collaborate, human attention is often the scarcest resource; the template optimized for it.

Providing a shared environment made it easier for humans to collaborate with one another. It gets annoying to let a colleague know what your AI found, or ask how theirs is going. If instead you're both talking to the same AI, all three of you can just have a normal conversation. Any whiteboarding you do offline can start from a shared understanding of what's happened, and skip to the interesting math.

The results graph gave AIs an easy way to build on previous work. Although this was mostly used within runs, some agents working with different people on different things did start to benefit from one another's work. The humans involved weren't coordinating this, and didn't always know it was happening. Just working in a shared space meant they could help each other indirectly.

So tools can be built to encourage collaboration, both between AIs and humans, and between different humans who happen to be working with AIs.

\appendix

\section{A software engineer tries to do AI math}\label{p16:app:four-color}

We thought it'd be fun for me to try and solve something too. For context, I have one year of undergraduate math, which I haven't revisited for a decade. Just finding a question I could understand was pretty constraining: one of the mathematicians suggested a casework-free proof of the Four Color Theorem. It'd be kind of poetic if the first human-made but only-computer-understandable proof was superseded by a computer-made but human-understandable one.

Gemini Neon was skeptical when I explained the plan, but got more excited once I explained that AIs had been solving a lot of math problems recently. It also wrote me a twelve-page explainer on the problem and current proof, which I'll admit I still haven't read.

It started out by grouping the 633 configurations into 409, but I didn't think we'd get to a fully casework-free proof by compressing the cases this way. I suggested spinning up some Astra~6.2 agents to think more creatively about the problem, but had no particular ideas for them to try. They didn't get very far.

My contribution from then consisted of a few repeated messages saying, ``Can this get to a full casework-free proof? If not, try to find something that can''.

One of the mathematicians had an actual idea; looking over the work, my AI says their contribution was the highest-signal thing that happened at any point. But the agents didn't make much obvious progress from there (as judged by that mathematician), so we gave up.

Apparently they did find some interesting intermediate results:

\begin{figure}[t]
  \centering
  \includegraphics[width=0.95\linewidth,height=0.76\textheight,keepaspectratio]{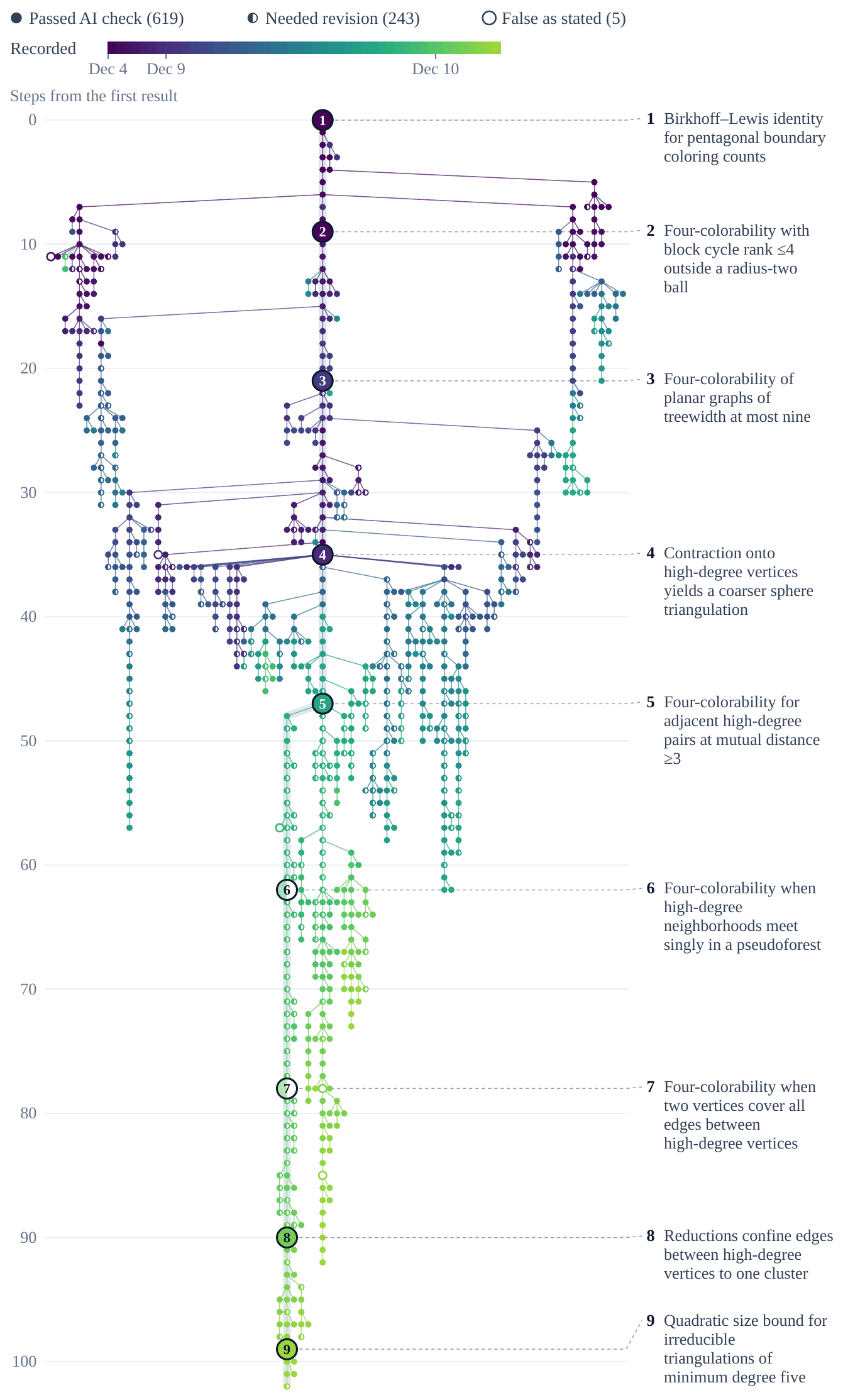}
  \caption{The largest dependency tree in the four-color project. I don't know why it's a trident.}
  \label{p16:fig:four-color-tree}
\end{figure}

Most of these were demonstrating why various shortcuts wouldn't work:
\begin{itemize}
  \item Low-degree (and FI-stable) edge-configuration cohomology cannot recover Tait coloring counts, even on internally six-connected planar cubic graphs.
  \item Fixed-modulus coloring counts cannot detect 4-colorability: for any modulus $m \ge 2$ and pin budget $h$, there exist 4-colorable internally six-connected triangulations whose coloring counts with any $\le h$ vertices pinned are all divisible by~$m$.
  \item Local moves and curvature bounds cannot bypass the full theorem: lowering the odd-vertex count or odd-join size uniformly by elementary moves takes $\Omega(\sqrt{n})$ moves, and every triangulation embeds coloring-equivalently in an infinite flat surface with all degrees divisible by~$6$.
  \item Separating odd-degree vertices into arbitrarily distant degree-3 cones is still equivalent to the full Four Color Theorem.
\end{itemize}

The agents also found some potentially interesting intermediate results:
\begin{itemize}
  \item A computer-free proof that every sphere triangulation of maximum degree $\le 6$ (dually, every fullerene) is 4-colorable, without a configuration catalog or discharging table (citing Kardo\v{s} and \v{S}krekovski~\cite{p16:kardos2008cyclic} for cyclic 5-cuts).
  \item Hand proofs of 4-colorability, without a computer census, for sphere triangulations with $\le 6$ odd-degree vertices, odd-join size $\le 6$, and planar graphs of treewidth $\le 8$ and $\le 9$.
  \item A computer-free proof of Birkhoff diamond reducibility, and computer-free Birkhoff--Lewis positivity for all real $q \ge 4$ on icosahedron-minor-free planar graphs.
\end{itemize}

In case it wasn't obvious, these were picked out and summarized by another AI. None of the results above have been verified in Lean or by a human mathematician, but they passed AI review.

I don't know whether any of these are particularly interesting, or how much more tractable this might be with expert human steering.

\section{Cost analysis methodology}\label{p16:app:methodology}

We took the transcripts of each run, and merged any which were simply restarting with the same goal. As judged by an AI, 69\% of them had a clear self-contained goal; the others were more open-ended.

For the runs with self-contained goals, AI judges classified the transcripts as fully, partially, or not solved. The run's API spend is given as of the point where the problem was solved; subsequent work strengthening or explaining it isn't included in the chart.

We judge the substantiveness of incremental results by comparing them to arXiv papers in algebraic topology and algebraic geometry, all published in 2023 (before AI-driven mathematics was widespread). An LLM extracted the headline claim from both our results and the papers. Then, AI judges were given pairs of claims from arXiv and our work, and asked which would be the larger contribution to mathematics if demonstrated. Each result was compared with 5 random arXiv papers, by both Astra~6.3 and Gemini Neon. We count any result that wins at least 5 out of 10 matchups as roughly arXiv-sized.

To sanity-check this methodology, I ran it with some randomly selected arXiv papers from 2025; 62\% of them were considered `arXiv-sized'.

\contributoraddress{}{Jane Street Capital}
\end{piece}

\begin{piece}{p7}
\contributionbookmark{A modular interpretation of PU(I\_12,1 cE)backslashbB 12}
\contribution{A modular interpretation of $\PU(I_{12,1}^{\cE})\backslash\bB^{12}$}{Philip Engel}{Philip Engel}{A modular interpretation of $\PU(I_{12,1}^{\cE})\backslash\bB^{12}$}
\begin{abstract}
We describe a birational period map 
from a moduli space of Calabi--Yau threefolds
to a $12$-dimensional ball quotient.
\end{abstract}

\section{Introduction}\label{p7:sec:introduction}

Several moduli spaces in algebraic geometry admit, by
period mappings, open embeddings
into arithmetic quotients of complex balls. Examples include the 
moduli spaces of cubic surfaces \cite{p7:ACT} and cubic threefolds
\cite{p7:ACT3,p7:LS}, moduli spaces of curves of genus
three and four \cite{p7:K3,p7:K4}, and the configurations of points on
$\bP^1$ of Deligne--Mostow \cite{p7:DM}, \cite{p7:Thurston}.

In each case, the period map
is that of an auxiliary cyclic cover. Such period maps are 
occasionally called {\it occult} \cite{p7:KR}.
To date, the largest known dimension of ball quotient
arising from an occult period map is $10$,
achieved by assigning to a cubic threefold $Y\subset \bP^4$ the
Hodge structure of the cyclic
cubic $4$-fold $X\subset \bP^5$ branched over $Y$.
In equations, $X=V(z^3-f)$ where $Y=V(f)$.\smallskip

Let $\cE\coloneqq\bZ[\zeta_3]$, $\zeta_3=e^{2\pi i/3}$, be the ring
of Eisenstein integers. The simplest
Hermitian $\cE$-lattice of signature $(n,1)$ is
$$I_{n,1}^{\cE}\coloneqq\cE^{n+1},\qquad
x\cdot y=x_1\bar y_1+\cdots+x_n\bar y_n-x_{n+1}\bar y_{n+1},$$
and every unimodular Hermitian $\cE$-lattice of signature $(n,1)$,
$n\geq1$, is isometric to it by \cite[{Thm.~7.1}]{p7:AllcockNew}. The
complex lines of negative norm in $I_{n,1}^\cE\otimes_\cE \bC\simeq \bC^{n,1}$ 
form the ball $\bB^n$. Define $\Gamma\coloneqq \PU(I_{n,1}^\cE)\subset \PU(n,1)$. Then $\Gamma\backslash \bB^n$
is an $n$-dimensional quasiprojective variety by the Baily--Borel theorem
\cite{p7:bb}.

\section{The occult period map}
Let $V_0,V_1,V_2\simeq \bC^2$ be three $2$-dimensional complex vector
spaces. The representations $\Sym^3 V_i$ of $\SL(V_i)$ are irreducible.
By Schur's lemma, there is a unique, up to scale, invariant bilinear form.
It is symplectic because $3$ is odd. Thus, the $12$-dimensional vector space
$$W\coloneqq \Sym^3 V_0\oplus\Sym^3 V_1\oplus\Sym^3 V_2$$
carries a symplectic form $\langle \cdot, \cdot \rangle$, 
unique up to scaling on each
factor. Let $\LG(6,W)$ denote the
Lagrangian Grassmannian. The connected
group $G^\circ \coloneqq\prod_{i=0}^2\SL(V_i)$
acts on the three summands, and $S_3$ permutes them. Then
 $G\coloneqq G^\circ\rtimes S_3$ has dimension $9$ and generically
 finite stabilizers on $\LG(6,W)$, so the quotient has dimension $21-9=12$.

\begin{maintheorem}\label{p7:thm:A}
There is a birational period map
$$\Phi\colon \LG(6,W)/G\dashrightarrow \Gamma\backslash \bB^{12}.$$
\end{maintheorem}

To describe the period map, we associate to a general Lagrangian
$L\in\LG(6,W)$ a Calabi--Yau threefold $X_L$.
For any line $\ell_i\subset V_i$ we have a Lagrangian
plane $\ell_i^2V_i\subset\Sym^3 V_i$. Thus a point
$$(\ell_0,\ell_1,\ell_2)\in 
\bP(V_0)\times\bP(V_1)\times\bP(V_2)\simeq (\bP^1)^3$$
determines a Lagrangian $K(\ell_0,\ell_1,\ell_2)\coloneqq 
\bigoplus_{i=0}^2\ell_i^2V_i\in \LG(6,W)$.
If $\{u_i\}$, $\{u_j'\}$
are respective bases of $L$, $L'\in\LG(6,W)$,
define $$\langle L,L'\rangle \coloneqq  \det(\langle u_i, u_j'\rangle)_{i,j=1}^6.$$
\begin{definition}
Consider  
$F_L(\ell_0,\ell_1,\ell_2)\coloneqq \langle L, K(\ell_0, \ell_1,\ell_2)\rangle$. It is naturally 
a section of $\cO_{(\bP^1)^3}(4,4,4)$, which is well-defined 
up to scale. Its vanishing locus 
$S_L\coloneqq \{F_L=0\}\subset (\bP^1)^3$
is the {\it triquartic surface associated to $L$}. The
double cover $$X_L\coloneqq \{z^2=F_L\}$$ branched over $S_L$ 
is the {\it Calabi--Yau threefold associated to $L$}. 
\end{definition}

Then $X_L$ is easily
seen to be $K$-trivial by the Riemann--Hurwitz formula.
It has $64$ ordinary double points,
corresponding to the $64$ ordinary double points of the 
surface $S_L$.
For general $L$, these singularities are the 
points $(\ell_0,\ell_1,\ell_2)\in (\bP^1)^3$
for which $\dim(L\cap K(\ell_0,\ell_1,\ell_2))=2$.
Let $\wX_L\to X_L$ be the blow-up of the $64$ nodes,
which is a resolution of singularities,
and $\iota\colon \wX_L\to \wX_L$ be the lift of the 
double cover involution.\smallskip

The smooth threefold $\wX_L$
admits three genus $1$ fibrations, 
$$\pi_i\colon \wX_L\to (\bP^1)^2$$ for $i\in \{0,1,2\}$,
given by composing $\wX_L\to (\bP^1)^3\to (\bP^1)^2$
with the projection excluding the $i$th factor.
The general fiber $F_i$ is a torsor over 
the $j=0$ elliptic curve $\bC/\bZ[\zeta_3]$.
Setting $E_i={\rm Pic}^0(F_i)$, we may define a rational 
self-map of degree $3$ as follows:
\begin{align*} 
\alpha_i\colon \wX_L & \dashrightarrow \wX_L \\
P&\mapsto P + \zeta_3\cdot (P-\iota(P)),
\end{align*} 
where $P\in F_i$ and 
$P-\iota(P)\in E_i$ admits a canonical $\mu_3$-action. 
Since $\alpha_i$ acts fiberwise by $1+2\zeta_3$,
it follows from Leray for $\pi_i$ that
$$\gamma_i = \tfrac{1}{2}(\alpha_i^*-1)\colon 
H^3(\wX_L,\bZ)_{\rm tf}\to H^3(\wX_L,\bZ)_{\rm tf}$$
is an integral automorphism of order $3$, which is Hodge. 
The actions of $\gamma_i$ for $i=0,1,2$ commute, so
it follows that there is
an action of $$\mu_3\times \mu_3\times \mu_3$$
by Hodge isometries on $H^3(\wX_L,\bZ)_{\rm tf}$. We may simultaneously
diagonalize the Hodge spaces according to its characters,
which we label as $\{0,1,2\}$ for each $\mu_3$ factor.
\begin{align}\label{p7:table}\begin{array}{c|rrrr}
 & h^{3,0}&h^{2,1}&h^{1,2}&h^{0,3}\\ \hline
(1,1,1)&1&12&0&0\\
(2,1,1), (1,2,1), (1,1,2)&0&9&4&0\\
(1,2,2), (2,1,2), (2,2,1)&0&4&9&0\\
(2,2,2)&0&0&12&1
\end{array}
\end{align}
After rescaling the Hermitian form, the $(1,1,1)$-eigenlattice over $\cE$
is unimodular, hence isometric to $I_{12,1}^\cE$.
The desired occult period map
is the assignment $$L\mapsto H^{3,0}(\wX_L)\subset H^3(\wX_L, \cE)^{(1,1,1)}\otimes_\cE \bC,$$ 
which 
is a negative line with respect to  
$\alpha\cdot \beta = (3\sqrt{3} i)^{-1}\int_{\wX_L} \alpha\wedge \bar \beta$.

\section{Reflectivity}
We say that a Lorentzian Eisenstein lattice $\Lambda$ is {\it reflective} if the subgroup
of $\U(\Lambda)$ generated by complex reflections in vectors $v\in \Lambda$ 
of positive Hermitian norm $v\cdot v>0$ has finite index in $\U(\Lambda)$.

\begin{maintheorem}\label{p7:thm:B}
The lattice $I_{12,1}^\cE$ is reflective.
\end{maintheorem}

More precisely, the order two reflections in vectors of norm $2$
generate a normal subgroup of either index $6$ or $18$ in $\U(I_{12,1}^\cE)$.
Together with the order $6$ reflections in vectors of norm $1$,
they generate $\U(I_{12,1}^\cE)$.

Allcock proved reflectivity of $I_{n,1}^\cE$ for $n=1,2,3,4,7$ \cite{p7:AllcockNew}. Reflectivity for any $n\geq 8$ appears to have
been unknown.

\begin{figure}[htbp]
\centering
\includegraphics[width=.7\linewidth]{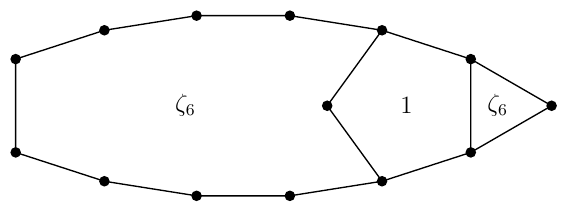}
\caption{Biflections generating a finite index
subgroup of $\U(I_{12,1}^\cE)$.
Two generators $s$, $t$ satisfy 
the braid relation $sts=tst$
if joined by an edge, and commute otherwise.
Each bounded face is labeled by $\prod_i (r_i\cdot r_{i+1})$,
where the roots $r_i$ are taken in counterclockwise order.}
\label{p7:fig:boat}
\end{figure}

Rather beautifully, one can give a geometric proof of Theorem \ref{p7:thm:B}. 
We realize the
period map of Theorem \ref{p7:thm:A} as the period map of the universal
 family of Calabi--Yau threefolds $X_L$
 from above. When two of the $64$ nodes collide, the monodromy
 on $H^3(\wX_L,\bQ)$ is trivial; non-trivial monodromy about
 a divisor in $\LG(6,W)$ arises rather
 when the Lagrangian $L\subset W$ 
 contains a vector of shape $v_0^3+v_1^3+v_2^3$
 with $v_i\in V_i$. Here, the local degeneration of $\wX_L$
 is of the form $$z^2+x_0^3+x_1^3+x_2^3=t$$
 with $\mu_3\times \mu_3\times \mu_3$ 
 acting by roots of unity on $(x_0, x_1, x_2)$. The Milnor
 number is $8$ and vanishing cycles get equidistributed amongst
 the eigenspaces in (\ref{p7:table}). It follows that the monodromy
 acts by a complex reflection on the $(1,1,1)$-eigenspace. 
 The order is $2$.
 
Since $\LG(6,W)$ is simply connected and the divisor above
is the only component of the discriminant
with nontrivial monodromy on $H^3(\wX_L,\bQ)$,
the monodromy group of the universal family is generated
by these order two reflections. By dominance of the period
map, proved below, this group has finite index in
$\PU(I_{12,1}^\cE)$. Theorem~\ref{p7:thm:B} follows.

\section{A royal road to Torelli}

We have roughly outlined above 
the construction of the period mapping
$\Phi\colon 
\LG(6,W)/G\dashrightarrow 
\Gamma\backslash \bB^{12}$. But we have neither
shown its dominance, nor generic injectivity.
We now sketch both.

\subsection{Dominance}
By Rollenske--Thomas \cite[{\S3}]{p7:RT}, contraction with a
holomorphic $3$-form identifies the space of locally trivial
first order deformations of $X_L$ with
$H^{2,1}(\wX_L)\simeq\bC^{51}.$
Consider those deformations for 
which the $\mu_3\times \mu_3\times\mu_3$-action
remains Hodge. It is identified with
$$H^{2,1}(\wX_L)^{(1,1,1)}\simeq\bC^{12}.$$

On the other hand, varying the Lagrangian $L$ gives a
$12$-dimensional family of such deformations. Indeed, the
assignment $L\mapsto[F_L]$ is finite, given by a base point
free subsystem of the Pl\"ucker system.
Thus our family is locally universal for deformations
preserving the $\mu_3\times \mu_3\times\mu_3$-action
on the Hodge structure. Hence, the period 
mapping is dominant.

\subsection{The degree}
Let $d=\deg\Phi$. We wish to prove $d=1$.
As $G^\circ\subset G$ has index $6$, 
the period map $\LG(6,W)/G^\circ\dashrightarrow
\Gamma\backslash\bB^{12}$
has degree $6d$. \smallskip

Let $\cA$ denote the Pl\"ucker bundle on $\LG(6,W)$ and let $\lambda$ the
Hodge line bundle with fiber $H^{3,0}(\wX_L)$ over $L\in \LG(6,W)$. 
We claim
$$\lambda^{\otimes 2}\simeq\cA.$$
Indeed, the universal triquartic on
$(\bP^1)^3\times\LG(6,W)$ is a section of
$\cO_{(\bP^1)^3}(4,4,4)\boxtimes\cA.$
The claim follows from Riemann--Hurwitz.

Thus a cusp form of weight $2m$ on $\Gamma\backslash \bB^{12}$
pulls back to a $G^\circ$-invariant section of 
$\cA^m$ over the locus
where the period map is defined. 
We claim that this section extends over all of $\LG(6,W)$.
This follows from the above description of the 
discriminant components, which show
that the period map extends in codimension $1$. 
Together with a Hodge norm estimate, which we elide, the extension follows by Hartogs' theorem.\smallskip

Put $Z\coloneqq\LG(6,W)$. We will bound $d$ by comparing
the growth rates of two spaces of sections. Write
$$\dim S_k(\Gamma)\sim v_{\rm Hod}\frac{k^{12}}{12!},
\qquad
\dim H^0(Z,\cA^m)^{G^\circ}\sim v_{\rm Lag}\frac{m^{12}}{12!},$$
where $S_k(\Gamma)$ denotes the space of cusp forms of weight
$k$, and the integers $k$, $m$ are sufficiently divisible.

\begin{proposition}\label{p7:ineq-1}
We have $6d\cdot 2^{12}v_{\rm Hod}\leq v_{\rm Lag}$.
\end{proposition}

\begin{proof}
Choose a basis $f_1,\ldots,f_{6d}$ of $\bC(Z)^{G^\circ}$
over $\bC(\Gamma\backslash\bB^{12})$. We may clear the
poles of all $f_i$ by a single invariant section $s\in H^0(Z,\cA^n)^{G^\circ}$, since
$\Pic(Z)=\bZ\cA$ and $G^\circ$ has no characters.
Multiplying the pullbacks of cusp forms of weight $2m$
by the sections $sf_i$ gives an injection
$$S_{2m}(\Gamma)^{\oplus 6d}\hookrightarrow
H^0(Z,\cA^{m+n})^{G^\circ}.$$
Indeed, any linear dependence would give a relation among
the $f_i$ over $\bC(\Gamma\backslash\bB^{12})$.
Comparing leading coefficients gives the inequality.
\end{proof}

It remains to compute the two volumes. We have that
 $v_{\rm Hod}$ is the top
self-intersection of the Hodge line bundle.
By Hirzebruch--Mumford proportionality \cite{p7:Mum} and the
minimum covolume theorem of Emery and Stover
\cite[{Thm.~1.1}]{p7:ES}, we have
\begin{align}\label{p7:ineq-2}2^{12}v_{\rm Hod}=\frac{2^{12}|\chi(\Gamma)|}{13}
\geq\prod_{j=1}^6\zeta(1-2j)L(-2j,\chi_{-3}),\end{align}
where $\chi(\Gamma)$ is the orbifold Euler characteristic
and $\chi_{-3}$ is the quadratic character modulo $3$.

On the other hand, $v_{\rm Lag}$ can be computed by equivariant
localization. A maximal torus of $G^\circ\simeq \prod_{i=0}^2 \SL_2(\bC)$ fixes $2^6$
points of $Z$, corresponding to the $2^6$ ways of choosing
one weight $w_r$ from each of the six pairs of $\SL_2$-weight vectors
$$\pm e_i,\qquad \pm 3e_i,$$
for $i=0,1,2.$
Let $w=(w_1,\ldots,w_6)$ denote such a choice.
By the holomorphic Lefschetz and the Weyl
integration formulas,
$$\dim H^0(Z,\cA^m)^{G^\circ}
=\frac18\left[\sum_w
\frac{x^{-m\sum_{r=1}^6 w_r}\prod_{i=0}^2(1-x_i^2)(1-x_i^{-2})}
{\prod_{1\leq r\leq s\leq 6}(1-x^{w_r+w_s})}\right]_0$$
where $[-]_0$ denotes the constant term.
Extracting the leading coefficient gives the equality
\begin{align}\label{p7:eq-3}v_{\rm Lag}=\frac{71\,272\,541}{3\,401\,222\,400}.\end{align}

Rather remarkably, these two entirely different computations
give sufficiently close answers to determine the degree:
$$1\leq d\leq\frac{v_{\rm Lag}}{6\cdot 2^{12}v_{\rm Hod}}
\leq\frac{635\,038\,340\,310}{630\,862\,444\,823}
=1.006619\ldots<2,$$
where we have combined Proposition \ref{p7:ineq-1}, (\ref{p7:ineq-2}), and (\ref{p7:eq-3}).
Since $d$ is an integer,
we deduce $d=1$, proving Theorem~\ref{p7:thm:A}.

\begin{remark}
As explained in \cite[{Entry~10}]{p7:zoo}, there is a $15$-dimensional
moduli space of Fano fourfolds whose period mapping realizes,
birationally, the universal family of orbifolds $[X_L/\iota]$
over $\Gamma\backslash\bB^{12}$. The relevant summand of the
primitive middle cohomology has Hodge numbers $(0,1,24,1,0)$
and is identified, up to a half twist, with the sum of the
$(1,1,1)$- and $(2,2,2)$-eigenspaces in (\ref{p7:table}).
\end{remark}

\subsection*{Acknowledgments}

The author thanks Daniel Allcock
for comments on an initial draft. The author 
was partially supported by NSF grant 
DMS-2441240 and a Sloan Research Fellowship.

\begin{aistatement}The author thanks Jane Street for supporting and hosting the Jane Street Math+AI Workshop, where
the material underlying this account was generated.
GPT-6.3 Astra was used interactively to understand the 
resulting arguments and help draft this note.
\end{aistatement}

\contributoraddress{}{University of Illinois Chicago}
\end{piece}

\begin{piece}{p17}
\contributionbookmark{Classification of hyperkähler manifolds}
\contribution{Classification of hyperk\"ahler manifolds}{Philip Engel and Lisa Marquand}{Philip Engel and Lisa Marquand}{Classification of hyperk\"ahler manifolds}
\begin{abstract}
The goal of this note is to highlight
key ideas behind the classification of hyperk\"ahler
manifolds with $b_2\geq 5$ and initiate
further study.
\end{abstract}

\section{Introduction}

\begin{artifact}\label{p17:thm:main}\!\!\footnote{We
do not claim to present a complete proof. For this reason, we refrain from using ``Theorem~\ref{p17:thm:main}''.
But in our experience, GPT Astra does not make
mathematically incorrect assertions.
A 220 page proof artifact is available upon request, generated at the Jane Street Math+AI Workshop. Since then, an alternative proof was claimed by \cite{p17:BajiHK}. We did not attempt to compare the two.
}
Let $X$ be a hyperk\"ahler manifold of dimension $2n$ with
$b_2(X)\geq 5$. Then $X$ is deformation equivalent to one of
the known types: ${\rm K3}^{[n]}$ for $n\geq 1$, ${\rm Kum}_n$ for $n\geq 2$,
${\rm OG}_6$, or ${\rm OG}_{10}$.
\end{artifact}

By Meyer's theorem, the Beauville--Bogomolov--Fujiki form
on $H^2(X,\bZ)$ represents zero. It follows from Torelli
\cite{p17:huy,p17:verb} and the description of the K\"ahler
cone \cite{p17:av,p17:AV20,p17:Markman11} that, after deformation, we may assume
$X$ is projective of Picard rank $2$, and admits a primitive
nef, isotropic class $e\in\Pic(X)$. Combining the
hyperk\"ahler SYZ theorem \cite{p17:em26}, the recent claim of
OpenAI on bases of Lagrangian fibrations \cite{p17:oai26},
and the work of Matsushita and Hwang \cite{p17:Matsushita99,p17:hwa}, we obtain a Lagrangian
fibration
\[
f\colon X\to B\simeq\bP^n.
\]
Moreover, $e=f^*\cO_B(1)$, see \cite{p17:kos}.

Leaving aside for the moment the two exceptional examples
discovered by O'Grady \cite{p17:OGrady6,p17:OGrady10}, the question is how to
reconstruct from $f$ a K3 or abelian surface.
For example, let $S$ be a K3 surface and
$L$ be a primitive very ample line bundle on $S$ with
$L^2=2n-2$. We may construct a Lagrangian fibration by taking the relative compactified Jacobian
\[
f\colon X\to B=|L|\simeq\bP^n
\]
of curves in $|L|$, see \cite{p17:Beauville91,p17:Mukai}. In this case, one can recover $S$
from the discriminant divisor $\Delta\subset B$ alone.
Indeed, under the embedding $S\subset\check B$ defined
by $|L|$, the singular members of $|L|$ correspond precisely
to the hyperplanes tangent to $S$. Thus, by biduality,
\[
S=\check\Delta\subset\check B.
\]

A sheaf-theoretic refinement of projective duality
plays a central role in the proposed proof of
Artifact~\ref{p17:thm:main}. Consider the incidence correspondence
$$
\check{B}\xlongleftarrow{p} \cI\xlongrightarrow{q} B,
\qquad
\cI=\{(z,b)\in\check B\times B\mid z\in H_b\},
$$
where $H_b\subset\check B$ denotes the hyperplane
corresponding to $b\in B$. The \emph{Radon transform} \cite{p17:Brylinski,p17:Beilinson}
of a constructible sheaf $\cF$ on $\check B$ is
$
\Rad(\cF):=Rq_*p^*\cF\in D^b_c(B),
$
in the bounded derived category of constructible
complexes on $B$. For each $b\in B$, we have
an isomorphism of the stalk
$$
\cH^1(\Rad(\cF))_b \simeq
H^{1}(H_b,\cF|_{H_b}).
$$

Let $f^\circ\colon X^\circ\to B^\circ=B\setminus\Delta$
denote the restriction of $f$ over its smooth locus, and set
$
\bV_\bZ:=R^1f^\circ_*\bZ.
$
In our example, the fiber over $b\in B^\circ$ is the
Jacobian of the curve $C_b=S\cap H_b$. Hence
$$
\bV_{\bZ,b}=H^1(\mathrm{Jac}(C_b),\bZ)
\simeq H^1(C_b,\bZ).
$$
Then the Radon transform
of the constructible sheaf $\bZ_S$
on $\check B$ gives
$
\bV_\bZ\simeq\cH^1(\Rad(\bZ_S))|_{B^\circ}.
$
This suggests a strategy in the general case:
\begin{question} Given a Lagrangian
fibration $f\colon X\to B$, can we recover a surface
$S\subset\check B$ from the \emph{inverse Radon
transform} of $\bV_\bZ$? \end{question}

The natural setting of this question is in the
category of perverse sheaves on $B$ and $\check{B}$.
To this end, it is more natural to work with the shifted
Radon transform $\cR(\cF)\coloneqq Rq_*p^*\cF[n-1]$ and
its inverse $\cR^{-1}(\cE)\coloneqq Rp_*q^*\cE[n-1]$. In \cite[{Thm.~3.1}]{p17:Brylinski},
Brylinski showed:

\begin{theorem}[Brylinski]\label{p17:thm: brylinski}
    The Radon transforms $\cR$ and $\cR^{-1}$ induce an equivalence between the categories of perverse sheaves on $\check B$ and $B$, modulo their respective
    subcategories of constant perverse sheaves.
\end{theorem}

We may assume that $f$ has maximal
variation, using \cite{p17:Bakker}. Then
$\bV\coloneqq \bV_\bZ\otimes \bQ$ is
absolutely irreducible \cite[{Thm.~1.3}]{p17:VarvakMono},
so its intermediate extension ${\rm IC}_B(\bV)$
is a simple perverse sheaf on $B$ \cite{p17:BBD}.
Because Brylinski's equivalence preserves simplicity,
there exists an irreducible local system $\bW$ supported
on a dense open subset of an irreducible subvariety $Z\subset \check{B}$
for which  ${\rm IC}_Z(\bW)=\cR^{-1}({\rm IC}_B(\bV))$.
Then the following trichotomy holds:

\begin{artifact}\label{p17:thm:trichotomy}
Let $f\colon X\to B$ be a Lagrangian
fibration as above, with $\dim B = n\geq 3$.
Write $\mathrm{IC}_Z(\bW)=\cR^{-1}(\mathrm{IC}_B(\bV))$.
Then either:
\begin{enumerate}
\item $n=5$, $Z\subset\check{B}= \check{\bP}^5$ is a smooth cubic
$4$-fold, and $\bW=\bQ_Z$.

\item $n=3$, $Z=\check{B}= \check{\bP}^3$, and $\bW$ has rank $6$.

\item\label{p17:item3} $Z$ is a surface and $\bW$ has rank $1$.
\end{enumerate}
\end{artifact}

The remaining sections sketch how
one deduces that $Z$ is a surface when $n\geq 6$,
how to classify this surface and identify $\bW$,
and finally how to recover, in this case,
the deformation class of $X$ from ${\rm IC}_Z(\bW)$.

\section{The case of \texorpdfstring{$n\geq 6$}{n >= 6} and moving blocks}

The key idea is to probe the local system $\bV$
by general lines $\ell\simeq \bP^1\subset \bP^n$. To this
end, let $\bV_\ell\coloneqq j_{\ell*}\bV\vert_{\ell\mkern1mu\cap\mkern1mu B^\circ}\simeq R^1f_*\bQ\vert_\ell$ \cite[{Lem.~2.15}]{p17:dms},
where $j_\ell\colon \ell\cap B^\circ\to \ell$
is the inclusion.
Consider the vector space $H^1(\ell, \bV_\ell)$.
There is a big open set $$B^\circ\subset B^+\subset B$$
over which Hwang--Oguiso \cite{p17:ho} described
the fibers of $f$---indeed, they have
a Kodaira-type
classification; see \cite[{Thm.~6.7}]{p17:efgms}.
Since $\rho(X)=2$, the general singular fibers
are reduced, of type $\mathrm{I}_m$, $\mathrm{II}$,
$\mathrm{III}$, or $\mathrm{IV}$ \cite[{Cor.~1.2}]{p17:kos}.
Imposing that $\ell\subset B^+$ and $\ell$
is transverse to $\Delta$ provides a Zariski open
set $${\rm Gr}^\circ \subset {\rm Gr}(2,n+1)$$
over which the spaces $H^1(\ell,\bV_\ell)$ form
a $\bQ$-polarized variation of Hodge structure $\bH$
of weight $2$; see \cite[{Thm.~7.12}]{p17:zucker}. By abuse,
we use the same letter to denote the intermediate extension
of $\bH$ over all of ${\rm Gr}(2,n+1)$.

\begin{definition}
Let $\bH_{\rm fix}\subset\bH$ denote the maximal
constant sub-variation, and let
$\bH_{\rm mov}\coloneqq (\bH_{\rm fix})^\perp$
denote its orthogonal complement.
We call these the \emph{fixed part} and
\emph{moving part} of $\bH$, respectively.
\end{definition}

The fixed part $\bH_{\rm fix}$ can be thought of as the
Leray filtered piece of
$H^2(X\vert_\ell)$
inherited from $H^2(X)$ itself,
whereas $\bH_{\rm mov}$ is the additional cohomology,
arising from the base locus of a pencil of hyperplane sections of  $Z$.

\begin{proposition} We have the following:
\begin{enumerate}
\item\label{p17:pt1} $\bH_{\rm fix}\simeq e^\perp/e$
as Hodge structures, viewing
$e\in H^2(X,\bQ)$.
\item\label{p17:pt2} $\bH_{\rm mov}$ has Hodge type $(1,1)$
and hence finite monodromy.
\item\label{p17:pt3} $\bH_{\rm mov}$ is absolutely irreducible.
\end{enumerate}
\end{proposition}

One can show that $\Delta$ has at least one
nonlinear irreducible component
${\Delta_0\subset \Delta}$.
Thus, there is an irreducible divisor
$D\subset {\rm Gr}(2,n+1)$ whose general point
parametrizes lines $\ell\subset B^+$ simply
tangent to $\Delta_0$ at one point
and otherwise intersect $\Delta$ transversely.

Let $\gamma\in \pi_1({\rm Gr}^\circ)$ denote
a meridian about $D$. The monodromy $\tau(\gamma)$
of $\bH_{\rm mov}$ along $\gamma$ is easily determined
from the Kodaira type:
${\rm I}_m$ gives a reflection, while
${\rm II}$, ${\rm III}$, ${\rm IV}$
give rotations of orders $3$, $4$, $6$, respectively.
Here, a \emph{rotation} is an orthogonal transformation
which rotates a rational $2$-plane and fixes its
orthogonal complement pointwise.
Let $\Gamma=\langle \!\langle \gamma\rangle\!\rangle
\unlhd\pi_1({\rm Gr}^\circ)$ be the
normal subgroup generated by $\gamma$.

\begin{theorem}\label{p17:thm:moving-blocks}
The irreducible summands
$\bH_{{\rm mov},\ell}=\bigoplus_{i\in I} H_i$
as a $\Gamma$-representation are called the
\emph{moving blocks}. They
are mutually orthogonal and permuted transitively
by $\pi_1({\rm Gr}^\circ)$.

If $d\coloneqq \dim H_i\geq5$, then $\Gamma$ acts on the block
$H_i$ as a Weyl group of type $A_d, B_d, D_d, E_6, E_7,
E_8$, its orientation-preserving subgroup, or
an exceptional complex reflection group
$G_{25}$ or $G_{32}$ acting on its underlying
rational vector space of dimension $6$ or $8$,
respectively.
\end{theorem}

\begin{proof}
Each conjugate of $\tau(\gamma)$ acts nontrivially
on exactly one block $H_i$ as it is either a reflection,
or a rotation of order $3$, $4$, or $6$. Since
$(\bH_{{\rm mov},\ell})^\Gamma=0$, the kernels of
$\Gamma\to{\rm O}(H_i)$ are pairwise distinct.
So the blocks are pairwise non-isomorphic
as $\Gamma$-representations, hence orthogonal,
even though they
are conjugate under $\pi_1({\rm Gr}^\circ)$
by the irreducibility of
$\bH_{\rm mov}$.
The last assertion follows
from the classification of finite groups generated by
reflections and rotations. The reflection
case is classical. In the rotation
case, the generators have order greater than $2$,
so cannot act nontrivially on a system of
imprimitivity of $2$-planes. Thus,
\cite[{Thm.~1, Lems.~5--7}]{p17:LM} leaves only
case~(i) and the primitive groups in case~(ii)
of {\it loc.cit.}
Among the latter, only $G_{25}$ and $G_{32}$
are generated by reflections of order greater
than $2$ \cite[{\S5}]{p17:Cohen}.
\end{proof}

Let $G$ denote the monodromy group
of $\bH_{\rm mov}$ and $E\coloneqq \bH_{\rm mov,\ell}(1)$ be the corresponding $G$-representation, Tate-twisted to have weight zero.

\begin{example} Consider the relative compactified
Jacobian $f\colon X\to B$
of hyperplane sections
of a K3 surface $S\subset \check{B}$ of degree $2n-2$.
A general line $\ell\subset B$ corresponds
to a pencil of curves on $S$ with base locus
$\{p_1,\ldots,p_{2n-2}\}$. The blow-up $\wS_\ell \to S$ of this
base locus
gives the total space of the pencil.
Then $F=L-\sum_{j=1}^{2n-2} e_j \in H^2(\wS_\ell)$ is the fiber class, where $e_j$ denote
the classes of exceptional curves.
We have
$$
E(-1)=\bH_{{\rm mov},\ell}\simeq
\left\{\textstyle \sum_{j=1}^{2n-2} a_j e_j \,:\, a_j\in\bQ,\
\sum_j a_j=0\right\}\subset F^\perp/F\simeq \bH_\ell.
$$
The moving part has type $A_{2n-3}$
with $G\simeq S_{2n-2}$
permuting the $e_j$. \end{example}

\begin{theorem}\label{p17:thm:surface}
For $n\geq 6$, $Z$ is a surface.
\end{theorem}

\begin{proof}[Sketch.]
Fix a very general point $b\in B^\circ$, and consider the lines
$\ell$ through $b$, parametrised by $\bP(T_bB)\simeq \bP^{n-1}$. By Lefschetz $(1,1)$ and (\ref{p17:pt2}),
a multiple of
each rational moving class $\mu\in \bH_{{\rm mov},\ell}$
lifts to a line
bundle $\cL_\mu$ on $X\vert_\ell$
for $\ell$ general. Restricting $\cL_\mu$
to the fiber $X_b$ gives
a rational map (in fact, it is a morphism) $\phi_\mu\colon P_b\to\Pic^0(X_b)$, where $P_b$ is
the normal,
finite branched Galois $G$-cover of $\bP(T_bB)$
trivializing $\bH_{\rm mov}$.

We claim that $Z$ is a surface as soon as
$C_b\coloneqq\phi_\mu(P_b)$ is a curve, for some
moving class $\mu$. Suppose this for now.
The
polarization $\theta$ and symplectic
form $\sigma$ give
$
T_0\Pic^0(X_b)\simeq_{\theta}
T_0 {\rm Aut}^0(X_b) \simeq_{\sigma} T_b^*B.
$
Thus, the tangent line to $C_b$ at a general point
determines a hyperplane in $B$ through $b$.
Varying $b\in B$ gives a rational map from the
$(n+1)$-dimensional total space of curves
$C\coloneqq \{C_b\}_{b\in B}\dashrightarrow \check B$.
A nontrivial computation
shows that $C\subset {\rm Pic}^0(X/B)$ is coisotropic
with respect to the dual $2$-form $\sigma^\vee$, and
the characteristic foliation of $C$ has
$(n-1)$-dimensional leaves, forming components of fibers
of $C\dashrightarrow \check{B}$.

Thus the image is a surface $\Sigma\subset\check B$.
Replace $C$ with its normalization in what follows.
Passing to the Stein factorization
$C\dashrightarrow S\xrightarrow{\nu}\Sigma$, one shows that
$C$ is birational over $B$ to the universal hyperplane
$S\times_{\check B}\cI\to S$.
Since $C_b$ generates $\Pic^0(X_b)$, its first
cohomology contains
$H^1(\Pic^0(X_b),\bQ)\simeq_\theta\bV_b$
as a summand. Thus $\cR(\nu_*{\rm IC}_S)$ contains
${\rm IC}_B(\bV)$ as a summand. Applying $\cR^{-1}$
shows $\Sigma=Z$, as every summand of $\nu_*{\rm IC}_S$ has support $\Sigma$.

\begin{observation}\label{p17:key-obs}
The decomposition
theorem, applied to the universal line
${\rm Bl}_bB\to \bP(T_bB)$
through $b\in B$, gives an injection
\begin{align*}
I\!H^3(\bP(T_bB), \bH_{\rm mov})\hookrightarrow
I\!H^4({\rm Bl}_bB, \bV)\simeq I\!H^4(B,\bV)
\oplus \bV_b(-2).\end{align*}
It follows that the $E$-isotypic component
of $I\!H^3(P_b,\bQ)$, under the deck action of $G$ on
$P_b\to\bP(T_bB)$, is a direct summand of
\begin{align}\label{p17:eq2}
E\otimes
(I\!H^4(B,\bV)(1)\oplus\bV_b(-1)).
\end{align}
Thus, the summand
$E\otimes\bV_b(-1)$
varying with $b\in B$
occurs with {\it multiplicity at most one}.
Another key consequence is
\emph{cubic vanishing}:~the map (defined via
a $G$-resolution of singularities of $P_b$
and the decomposition theorem)
\begin{align*}
E^{\otimes 3}\otimes H^{1,0}({\rm Pic}^0(X_b))^{\otimes 3}&\longrightarrow I\!H^3(P_b,\bC),\\
(\mu_1\otimes\mu_2\otimes\mu_3) \otimes (\alpha_1\otimes \alpha_2\otimes\alpha_3 )&\longmapsto
\phi_{\mu_1}^*\alpha_1\wedge
\phi_{\mu_2}^*\alpha_2\wedge
\phi_{\mu_3}^*\alpha_3
\end{align*}
vanishes on the $E$-isotypic component of
$E^{\otimes 3}$.
Indeed, the projection to the constant summand
${E\otimes I\!H^4(B,\bV)(1)}$ of (\ref{p17:eq2}) vanishes by a
monodromy argument relying on the absolute irreducibility of
the local system of $H^1({\rm Pic}^0(X_b),\bQ)\simeq_\theta \bV_b$, while the varying summand $E\otimes\bV_b(-1)$ of (\ref{p17:eq2}) has no $(3,0)$-part.
\end{observation}

Fix a moving block $H_i$ with
dual bases
$e_j$, $e_j^*$. The multiplicity one condition
implies that the maximal dimension
of $\phi_\mu(P_b)$ ranging over $\mu\in H_i$ is either $1$
or $n-1$. In the former case, $\phi_\mu(P_b)$
is a curve for some $\mu$.
Otherwise, one applies
cubic vanishing to the
$G$-map $E\to E^{\otimes 3}$
given on each block by
$x\mapsto\sum_j e_j\otimes e_j^*\otimes x$.
One can use this
to show that for any nonzero
holomorphic $1$-form
$\alpha$ on $\Pic^0(X_b)$, the map
$H_i\otimes\bC\to T_p^*P_b$ sending
$\mu\mapsto(\phi_\mu^*\alpha)_p$
is surjective at a general point $p\in P_b$.
Hence $n-1\leq d$.\smallskip

{\bf Cases $G_{25},G_{32}$:} Let $J$ denote
the natural complex structure on $H_i$.
Applying cubic vanishing instead to
$x\mapsto\sum_j e_j\otimes Je_j^*\otimes Jx$ (on each block)
shows that the image of the dual map
$T_pP_b\to H_i^\vee\otimes\bC\simeq H_i\otimes\bC$
is isotropic for the alternating form
$\omega(v,w)=(Jv,w)$.
Hence $n-1\leq d/2\leq 4$, which contradicts $n\geq 6$.\smallskip

{\bf Cases $A_d,B_d,D_d$:}
Let $e_j$
be the standard basis in types $B_d,D_d$.
Signed permutations respect
$e_j\mapsto e_j^{\otimes3}$,
which thus defines a $G$-map
$E\to E^{\otimes 3}$. Hence cubic vanishing implies that
$\smash[t]{\phi_{e_j}^*}$ kills all holomorphic $3$-forms.
So $\smash[t]{\dim\phi_{e_j}(P_b)\leq 2}$.
Using hard Lefschetz, a surface would contribute two copies of
$E\otimes\bV_b(-1)$ to $I\!H^3(P_b,\bQ)$,
contradicting multiplicity one.
Thus $\smash[t]{\phi_{e_j}(P_b)}$ is a curve.
A more involved argument gives the same conclusion
in type $A_d$ for the vectors
$$\textstyle \mu=e_j-\frac{1}{d+1}\sum_{k=1}^{d+1}e_k.$$

{\bf Cases $E_6,E_7,E_8$:}
Nine possibilities remain for $(n,d)$,
since $6\leq n\leq d+1$.
Let $\theta^\vee$ denote the primitive polarization
on $\Pic^0(X_b)$. For each root $\mu$
(and each minuscule weight in types $E_6,E_7$),
consider the intersection numbers
$$
[(\phi_\mu^*\theta^\vee)^k\cdot h^{n-1-k}]_{P_b}
$$
where $h$ is the pullback of the hyperplane
class on $\bP(T_bB)$.
Viewed as polynomials in $\mu$, these intersection
numbers satisfy differential identities arising
from cubic vanishing. Combined with Weyl invariance,
integrality, and bounds coming from Riemann--Roch,
these identities rule out
all nine cases.
\end{proof}

\begin{example} Let $f\colon
X\to \bP^5$ be the LSV
construction associated to a smooth cubic $4$-fold $Z\subset \check{\bP}^5$ \cite{p17:LSV,p17:SaccaIJ},
so $X$ is a hyperk\"ahler
manifold of ${\rm OG}_{10}$-type.
Then $\bH_{\rm mov}$ consists
of a single moving block of type $E_6$.
It is the primitive cohomology of
the cubic surfaces which are base loci
of pencils $\ell\subset \bP^5$
of hyperplane sections of $Z$.
Up to translation and multiplication:~for
$\mu$ a minuscule weight,
$\phi_\mu(P_b)\subset {\rm IJ}(H_b\cap Z)$
is the Fano surface, and
for $\mu$ a root,
$\phi_\mu(P_b)$ is the theta divisor.
For no $\mu$ is
$\phi_\mu(P_b)$ a curve,
as then, the argument of Theorem \ref{p17:thm:surface} would apply
to prove that $Z$ is a surface.
\end{example}

\section{When \texorpdfstring{$Z$}{Z} is a surface}

Heavier casework is involved for
$2 \leq n \leq 5$. We omit it, in part out of
ignorance, and in part to focus on the main case.

\begin{theorem}
Suppose $n\geq6$. The
normalization of $Z$
is either:
\begin{enumerate}
\item[(K3)] an ADE K3 surface, with $\bW$ trivial;
\item[(Abelian)] an abelian surface, with $\bW$ trivial;
\item[(Prym)] the quotient $S/\iota$ of an ADE K3
surface by an antisymplectic involution, with
$\bW$ the associated sign local system.
\end{enumerate}
\end{theorem}

\begin{proof}[Sketch.]
Suppose first that the dual
$\check Z$ is a hypersurface.
Let $\rho$ be the monodromy of $\bV$ about the
irreducible component $\check Z\subset\Delta$---note
that $\check{Z}$ lies in the discriminant because
the Radon transform of ${\rm IC}_Z(\bW)$ fails to extend as a local
system over $\check Z$.
Via the Radon transform, $\rho$ is identified
with the Picard--Lefschetz transformation
associated to a nodal hyperplane section of $Z$,
with cohomology coefficients in $\bW$.
This monodromy is unipotent, so $\check Z$ has
Kodaira type ${\rm I}_m$. Hence
$\rk\bW=\rk(\rho-1)=1$.

When $Z$ is dual-defective, it is either a cone
or a tangent developable \cite[{p.~79}]{p17:MT04}. An analogous analysis
of hyperplanes through the vertex or containing
a ruling line, respectively, excludes the cone case
and gives $\rk\bW=1$ for the tangent developable.
Since $\bW$ is polarizable of rank $1$,
its monodromy is a character
with values in $\{\pm1\}$.

Consider the Stein factorization
$
C\dashrightarrow S\to Z
$
of the map from the proof of Theorem~\ref{p17:thm:surface}.
One shows that
$S\to Z$ is precisely the cover trivializing
$\bW$. The characteristic foliation of $C$ induces
a holomorphic $2$-form on $S$,
anti-invariant in the double cover case.
In fact, the minimal
model of $S$ is symplectic, hence K3 or abelian.
The possibility of an abelian surface
with an antisymplectic involution is excluded
by monodromy considerations.
\end{proof}

\subsection{K3 and Abelian cases}
We explain how one recovers the deformation type of
$X$ in the K3 and abelian cases. Assume $Z$ is smooth
for simplicity. Working in the category
of mixed Hodge modules \cite{p17:Saito88}, the Radon transform
$\cR(\bQ_Z[2])$ recovers $\bV$ as a $\bQ$-VHS.
It follows that $f\colon X\to B$ is, generically, a torsor over
an abelian fibration {\it isogenous to} the degree $0$
Beauville--Mukai system $g\colon Y\to B$ for the universal
hyperplane section of $Z$ \cite{p17:Beauville91,p17:Mukai,p17:Debarre99,p17:Yoshioka}.
The isogeny arises because
we only identified $\bV$ as a $\bQ$-VHS.

To determine the $\bZ$-lattice, one notes that the $\pi_1(B^\circ)$-orbit of a vanishing cycle $\delta\in H_1(Y_b,\bZ)$ near
a general point of $\Delta$ in fact generates $H_1(Y_b,\bZ)$
integrally. Using $\pi_1(X)=0$, primitivity
of $f^*\cO_B(1)$, and Leray arguments of \cite{p17:dms}, one proves the analogous statement
for $X_b$. Thus, an isogeny $X^{\rm Alb}\to Y$ over $B$ must
be multiplication by an integer, allowing us to identify
$X$ with a torsor over $Y$.

An analysis of the Brauer group of the universal
curve, cf.~\cite{p17:HM}, shows that after a degenerate
twistor deformation \cite{p17:AR}, $X$ is birational
to a Beauville--Mukai system $M$ of some degree $d$.
By \cite[{Prop.~4.3}]{p17:Sacca}, $M$ admits a symplectic
resolution, necessarily an
isomorphism because $\rho(X)=2$ and $\rho(M)\geq 2$.
The deformation type is identified
via \cite{p17:PRtype,p17:Huybrechts99} as either ${\rm K3}^{[n]}$
or ${\rm Kum}_n$.

\subsection{The Prym case}
Finally, suppose that $n\geq6$ and, for the sake
of contradiction, that $X$ is of neither
known deformation type. Choose primitive isotropic classes
$e,e'\in H^2(X,\bZ)$ with $q(e,e')>0$ as small as possible.
Deform $X$ so that $e=f^*\cO_B(1)$
and $e'$ is relatively ample.

As $X$ has unknown
deformation type,
we must be in the Prym case. So $X^{\rm Alb}$
is generically isogenous to the relative Prym associated
to $S\to Z$ and the curves in $|\cO_Z(1)|$,
as in Markushevich--Tikhomorov
systems \cite{p17:MT07,p17:BCGPSV}.
The isogeny may be nontrivial, but can be
chosen with kernel killed by $2$. A painstaking analysis
of (i) integral monodromy (the failure of vanishing
cycles to generate a saturated lattice can be
used to obstruct smooth
fillings in codimension $2$ over $B$)
and (ii) Riemann--Roch leaves only
one of Nikulin's $75$ deformation types \cite{p17:Nikulin}
of K3 surfaces with antisymplectic involution that could theoretically
produce a smooth total space $X$.

In this remaining case,
the fixed locus of the involution on $S$
must consist of $8$ disjoint rational
curves. Moreover, $b_2(X)=6$, $n\geq 15$, and each of
the $8$ branch curves has odd degree.
Even subsets of the $8$ branch curves, modulo
taking complements, give a group $G\simeq(\bZ/2)^6$ of
fiberwise translations acting trivially on $H^2(X,\bZ)$.
The commutator pairing  \cite[{\S1}]{p17:Mumford66}
on $G$ associated to the line
bundle of class $e'$ is
$
c_{e'}(I,J)=(-1)^{|I\cap J|}
$
and is nondegenerate.

Now, we reverse the roles of $e$ and $e'$.
On a further deformation of $X$, we obtain a second
Lagrangian fibration with base class $e'$. The action
of $G$ deforms with $X$
\cite[{Thm.~2.1}]{p17:HT13} and is faithful on the new
base, by nondegeneracy of the commutator pairing.
The dual action preserves the new inverse Radon
surface and is faithful on it, since this surface
spans the dual projective space. But this surface
is again rational, contradicting Beauville's bound
of $4$ on the rank of an elementary abelian
$2$-subgroup of the plane Cremona group
\cite{p17:BeauvilleCremona}.

\subsection*{Acknowledgments}

We thank Mirko Mauri and Evgeny Shinder
for valuable comments
on an initial draft. PE was supported by NSF grant DMS-2441240 and a Sloan Research Fellowship.

\begin{aistatement}We thank Jane Street for supporting and hosting the Jane Street Math+AI Workshop, where
the material underlying this account was generated.
GPT-6.3 Astra was used by the authors to help
interpret and understand these arguments,
and was essential for translating the content of the proof
artifact into material that the authors could understand.
\end{aistatement}

\contributoraddress{Philip Engel}{University of Illinois Chicago}
\contributoraddress{Lisa Marquand}{Rutgers University}
\end{piece}

\begin{piece}{p18}
\contributionbookmark{Open problems in algebraic geometry arising from AI-assisted exploration}
\contribution{Open problems in algebraic geometry arising from AI-assisted exploration}{Philip Engel, James Hotchkiss, Kimoi Kemboi, Lisa Marquand, Alexander Perry, and Stefan Schreieder}{Engel, Hotchkiss, Kemboi, Marquand, Perry, and Schreieder}{Open problems in algebraic geometry}
\begin{abstract}
  We collect open questions that arose during a series of investigations carried out by AI models. Most concern cubic fourfolds, K3 surfaces, hyperk\"ahler manifolds and abelian varieties. Others concern derived categories of Fano varieties, Hodge loci, Calabi--Yau threefolds, fourfold flops and arithmetic geometry in positive characteristic.  
\end{abstract}

\section*{Introduction}
We present a series of open questions in algebraic geometry.
These questions grew out of two weeks spent exploring problems with the help of artificial intelligence. The initial list was selected by AI, and human edited for mathematical taste. Some of the questions below are classical open problems, while
others are more specific questions, which arose from
the investigations
carried out during the workshop. 
To the best of our knowledge, the questions posed 
here remain open at the time of writing.

We work over $\C$ unless otherwise stated.
\section*{Contents}

\begin{enumerate}
    \item[1.] \nameref{p18:sec:cubics}
    \item[2.] \nameref{p18:sec:k3}
    \item[3.] \nameref{p18:sec:fano}
    \item[4.] \nameref{p18:sec:periods}
    \item[5.] \nameref{p18:sec:abelian}
    \item[6.] \nameref{p18:sec:calabi-yau}
    \item[7.] \nameref{p18:sec:arithmetic}
\end{enumerate}

\section{Cubic fourfolds}\label{p18:sec:cubics}

Let $X\subset\PP^5$ be a smooth cubic fourfold with hyperplane class $h$.
Write $F(X)$ for its variety of lines and $\Ku(X)$ for its Kuznetsov
component. Set
\[
 A(X)=H^{2,2}(X)\cap H^4(X,\Z),\qquad T(X)=A(X)^\perp.
\]
The Hassett divisor $\mathcal C_d$ parametrises cubics for which $A(X)$
contains a saturated rank-two lattice of discriminant $d$ containing $h^2$.
Here $d>6$ and $d\equiv0,2\pmod6$ \cite{p18:Has}. We call $X$ and $Y$ {\it Fourier--Mukai partners} if $\Ku(X)$
and $\Ku(Y)$ are Fourier--Mukai equivalent.

\begin{problem}[Birationality of Fourier--Mukai partners]\label{p18:p:partners}
Huybrechts conjectured that Fourier--Mukai partners are birational
\cite[{Conjecture~2.5}]{p18:Huy}. Baji announces counterexamples for infinitely
many discriminants \cite[{Theorem~1.1}]{p18:Baji}.
For very general $X\in\mathcal C_d$, how many birational classes occur
among its Fourier--Mukai partners?
\end{problem}

\begin{problem}[Integral correspondences between partners]\label{p18:p:integral}
A Fourier--Mukai equivalence $\Ku(X)\simeq\Ku(Y)$ induces a
Hodge isometry $\tau\colon T(X)\to T(Y)$
\cite[{Proposition~3.4}]{p18:Huy17}, realised by a correspondence
with rational coefficients \cite[{Theorem~5.6}]{p18:FV}.
Is some odd multiple of $\tau$ induced by an integral cycle
in $\CH^4(X\times Y)$?
\end{problem}

\begin{problem}[An effective bound for irrationality]\label{p18:p:bound}
OpenAI has announced that there exists a constant $d_0$ such that for every $d>d_0$ admitting an associated K3 surface, a very general $X\in\mathcal C_d$ is irrational \cite{p18:OpenAIHuy}.
During the workshop, we initiated a search for an explicit value of $d_0$.
Our current bound, obtained through a detailed analysis of the geometry of the K3 surfaces that can arise in the argument, is $d_0 = 700\,000\,000$.
How small can one take $d_0$?
\end{problem}

\begin{problem}[Singular centres]\label{p18:p:links}
Suppose $\Bl_S X\simeq\Bl_T Y$ for nonisomorphic smooth cubic
fourfolds $X,Y$ and integral surfaces $S\subset X$, $T\subset Y$.
When both centres are smooth, they are either Veronese surfaces
or Fano models of Enriques surfaces \cite[{Theorem~1.6}]{p18:BM}.
See also \cite{p18:FanLaiCremona}.

Classify the pairs $(S,T)$ with at least one singular centre.
Can either centre fail to be a local complete intersection?
\end{problem}

\begin{problem}[Birational automorphisms]\label{p18:p:birgroup}
Let $I(X)\unlhd \Bir(X)$ be the subgroup generated by all
involutions. For very general $X\in\cC_d$, how do $\Bir(X)$ and $\Bir(X)/I(X)$
vary with $d$? Can either distinguish $X$ from a very general
cubic in the full moduli space? See \cite{p18:BLZ,p18:LS}.
\end{problem}

\begin{problem}[Degree-two self-maps]\label{p18:p:cubicself}
Every smooth cubic fourfold admits a unirational parametrisation
of degree two \cite[{Theorem~2.2}]{p18:ACTP}.

Does a very general cubic fourfold $X$ admit a dominant rational
self-map of degree two? Equivalently, does $X$ admit a birational
involution whose quotient is birational to $X$?
For which $d$ does this hold for very general
$X\in\mathcal C_d$?
\end{problem}

\begin{problem}[Rational curves of degree nine]\label{p18:p:nonics}
Let $X$ be a very general cubic fourfold and let $v$ be a
primitive class of square $26$ in the algebraic Mukai lattice
$A_2$ of $\Ku(X)$, for instance $4\lambda_1+\lambda_2$
in a basis of simple roots.

For a $v$-generic stability condition
$\sigma\in\operatorname{Stab}^{\dagger}(\Ku(X))$, the moduli
space $M_\sigma(v)$ has dimension $v^2+2=28$
\cite[{Theorem~29.2}]{p18:BLMNPS}, the expected dimension of
$\overline M_{0,0}(X,9)$.

For some such $v,\sigma$, is there a dominant generically finite
rational map to $M_\sigma(v)$ from a component of
$\overline M_{0,0}(X,9)$ whose general member is an embedding?
See also \cite[{Question~5.19}]{p18:Pertusi}.
\end{problem}

\section{K3 surfaces and hyperk\"ahler varieties}\label{p18:sec:k3}

Throughout, a hyperk\"ahler manifold is a smooth projective
irreducible holomorphic symplectic manifold.

\subsection*{Dominant rational maps}
For the very general hyperk\"ahler $2n$-folds $M$ in the next
three problems, the transcendental Hodge structure
\[
    T(M)_\Q:=\NS(M)_\Q^\perp\subset H^2(M,\Q)
\]
has only scalar endomorphisms
\cite[{Lemma~9}]{p18:vGV}, \cite{p18:BD}, \cite[{\S2.1}]{p18:OG}.
Consequently, a dominant rational self-map acts on
$H^{2,0}(M)$ by a scalar $a\in\Q$ and has degree
$a^{2n}$, with $a\in\Z$.
For K3 surfaces see \cite{p18:Dedieu}.

\begin{problem}[K3 surfaces]\label{p18:p:k3self}
Does a very general primitively polarised K3 surface of genus $g\ge2$ admit a dominant rational self-map of degree greater than one?
Can degree $16$ occur for $4\le g\le35$, or degree $25$ for $g=2,3$?
\end{problem}
The range of genera is motivated by a preliminary calculation
suggesting that degree $16$ can be excluded whenever
$H^2\ge70$, equivalently $g\ge36$.

\begin{problem}[The variety of lines on a cubic fourfold]\label{p18:p:fanoself}
For a very general cubic fourfold $X$, Voisin's map
$\varphi\colon F(X)\dashrightarrow F(X)$ sends a general line
$\ell$ to the residual line $\ell'$ in a plane section
$2\ell+\ell'$ and has degree $16$ \cite{p18:VVol,p18:GG}.

Which fourth powers occur as degrees of dominant rational self-maps
of $F(X)$? Can one obtain a degree outside $\{16^r:r\ge0\}$,
for instance $81$?
\end{problem}

\begin{problem}[The Hilbert cube of a K3 surface]\label{p18:p:selfcube}
Let $S\subset\PP^5$ be a very general complete intersection of
three quadrics. Does $S^{[3]}$ admit a dominant rational self-map of degree
greater than one? Can the smallest degree allowed by the
numerical constraint, $64$, occur?
\end{problem}

\begin{problem}[Iterates of Voisin's map]\label{p18:p:iterate}
The geometric monodromy of Voisin's map $\varphi$ in
Problem~\ref{p18:p:fanoself} is $S_{16}$ \cite[{Theorem~4.4}]{p18:GG}.
Is that of $\varphi^2$ the full wreath product
$S_{16}^{16}\rtimes S_{16}$? More generally, does the monodromy
of $\varphi^r$ act as the full automorphism group of the rooted
tree of preimages through level $r$?
\end{problem}

\begin{problem}[Domination by simple abelian varieties]\label{p18:p:simple}
For any abelian surface $B$, the product $B^2$ dominates both
the generalised Kummer fourfold $K_2(B)$ and
$\operatorname{Km}(B)^{[2]}$.

Can a \emph{simple} abelian fourfold dominate a hyperk\"ahler
fourfold by a rational map? For related questions on Galois
covers see \cite{p18:Verni}.
\end{problem}

\subsection*{Curves on K3 surfaces}
Let $\mathcal U_n$ parametrise smooth plane sextics with $n$
ordered transverse lines, up to projectivity. Lifting the lines
to the associated double plane defines
\[
    \varphi_n\colon\mathcal U_n\longrightarrow\mathcal M_2^n,
    \qquad \dim\mathcal U_n=19+2n.
\]
\begin{problem}[Recovering a double plane]\label{p18:p:sextic}
For $n=19$, both spaces have dimension $57$. How many sextics
with ordered lines realise nineteen given general curves of
genus two, up to projectivity? Is $\varphi_{20}$ generically
injective?
\end{problem}

\begin{problem}[Rational equivalence on a quartic]\label{p18:p:orbits}
Let $S$ be a very general quartic K3 surface. For each normalisation
$\nu\colon E\to C\subset S$ of an integral curve of geometric genus
one, allow moves $\nu(p)\mapsto\nu(q)$ whenever $[p-q]$ is torsion
in $\Pic^0(E)$. Such moves preserve the class in $\CH_0(S)$
by Roitman's theorem \cite{p18:Roit}.

For very general $x\in S$, can every $y$ with $[y]=[x]$ be reached
from $x$ in finitely many moves?
\end{problem}

\subsection*{Compactifications of K3 moduli}

For a general primitively polarised K3 surface $(S,H)$ of degree
$d=H^2$, let $R$ be the sum of the rational curves in $|H|$.
Write $\overline{\mathcal F}_d^R$ for the normalisation of the
KSBA compactification of the pairs $(S,\epsilon R)$ for
$0<\epsilon\ll1$ \cite{p18:AE}.

\begin{problem}[Double planes marked by bitangents]\label{p18:p:bitangents}
In degree two, $R$ is the sum of the pullbacks of the $324$
bitangents to the branch sextic. Determine the cones of the
Alexeev--Engel semifan for $\overline{\mathcal F}_2^R$ at the
zero-dimensional Baily--Borel cusp, up to its arithmetic stabiliser.
How do they compare with those associated to the ramification divisor \cite{p18:AET}?
\end{problem}

\begin{problem}[Kummer quartics]\label{p18:p:kummerboundary}
Let $Z\subset\overline{\mathcal F}_4^R$ be the closure of the
periods of Kummer quartics $A/\{\pm1\}$ for principally polarised
abelian surfaces $A$. Normalise $Z$ in the function field of
$\mathcal A_2$.
Is the resulting compactification of $\mathcal A_2$ toroidal, for the barycentric subdivision of the second
Voronoi fan?
\end{problem}

\subsection*{Lagrangian surfaces and fibrations}

Every smooth rational surface in a hyperk\"ahler fourfold is
Lagrangian. For example, let $B$ be the blowup of $\PP^2$ at
the fifteen intersections of six general lines. The double
cover $S\to B$ branched along their strict transforms is a
K3 surface \cite[{Example~3.1}]{p18:LP}. Its fibres define an embedding
$B\hookrightarrow S^{[2]}$ \cite[{\S3.1}]{p18:Beau}.

\begin{problem}[Plane blowups as Lagrangian surfaces]\label{p18:p:blowups}
For which $r$ can the blowup of $\PP^2$ at $r$ distinct points
embed in a hyperk\"ahler fourfold? Is $r$ bounded?

For very general points, is $13$ the optimal upper bound?
\end{problem}

The bound $r\le13$ for very general points comes from a dimension
count. Smooth rational surfaces are rigid in a fixed hyperk\"ahler
fourfold, and polarised fourfolds containing such a surface vary
in at most $19$ moduli, whereas configurations of $r$ general
points in $\PP^2$ have $2r-8$ moduli.

\begin{problem}[Two Lagrangian fibrations]\label{p18:p:twofibres}
Let $M$ be of $\mathrm{K3}^{[2]}$-type with Lagrangian fibrations
$f_i\colon M\to\PP^2$. Suppose the classes $L_i=f_i^*\cO(1)$
generate $\Pic(M)$ and have Beauville--Bogomolov pairing
$(L_1,L_2)=3$. By the Fujiki relation \cite{p18:Fuj}, two general
fibres, one from each fibration, meet in
\[
    \int_M L_1^2L_2^2=2(L_1,L_2)^2=18
\]
points. In each deformation component, fix a very general triple
$(M,f_1,f_2)$. As the two fibres vary, is the monodromy group
on these $18$ points the full symmetric group $S_{18}$?
\end{problem}
The above problem is motivated by the following example. A general double EPW quartic admits two Lagrangian fibrations $f_i:M\to \PP^2$
whose associated divisor classes have Beauville--Bogomolov
pairing $2$ \cite[{\S3.1}]{p18:IKKR}. Their product map $(f_1,f_2)$ has degree eight and factors through the covering involution, so its
monodromy preserves a partition into four pairs, and hence cannot be the full symmetric group $S_8$.
We ask whether full symmetric monodromy
occurs when the pairing is $3$.

\subsection*{Constructions of symplectic varieties}
Bottini constructs manifolds of $\mathrm{OG}10$-type as connected
components of moduli spaces of semistable sheaves on hyperk\"ahler
fourfolds, parametrising only slope-stable bundles
\cite[{Theorem~1.2}]{p18:Bottini}.

\begin{problem}[O'Grady sixfolds as moduli spaces]\label{p18:p:ogsimpson}
Set $W=\operatorname{Km}(A)^{[2]}$ for a principally polarised
abelian surface $A$ of Picard number one. Can one choose $A$, a
polarisation $H$ and a Chern character $v$ on $W$ so that the
moduli space $M_H(v)$ of Gieseker-semistable sheaves has a smooth
connected component of $\mathrm{OG}6$-type consisting entirely of
stable sheaves?
\end{problem}

\begin{problem}[The second Betti number]\label{p18:p:large-betti}
Liu--Liu--Xu construct an irreducible symplectic variety
with $b_2\ge24$ \cite[{Theorem~1.2}]{p18:LLX}, and Carini constructs
an example with $b_2=24$ \cite{p18:Carini}.
Does there exist a projective $\Q$-factorial terminal primitive
symplectic variety $X$ with $b_2(X)>24$? 
Can one construct such an $X$ admitting
a Lagrangian fibration?
\end{problem}

\section{Fano varieties and derived categories}\label{p18:sec:fano}
\begin{problem}[Phantoms on Fano threefolds]\label{p18:p:phantom}
A phantom is a nonzero admissible subcategory with vanishing Grothendieck group and Hochschild homology.
Although del Pezzo surfaces admit no phantoms \cite{p18:Pirozhkov}, other rational surfaces do.
For instance, Krah constructed a phantom on the blowup $S$ of $\PP^2$ at ten very general points \cite{p18:Krah}.
The surface $S$ embeds in $\PP^4$ as a Bordiga surface, and the blowup $Y = \Bl_S\PP^4$ turns out to be a Fano fourfold. 
In particular, the derived category of $Y$ contains Krah's phantom by Orlov's blowup formula.
Taking products with $\PP^n$ then gives examples of smooth Fano varieties admitting phantoms in every dimension at least four.
This leaves only dimension three open.
Can a Fano threefold admit a phantom?
\end{problem}

\begin{problem}[Torelli for phantoms]
Let $S$ be the blowup of $\PP^2$ at ten very general points and let $\mathcal A_S$ be Krah's phantom.
Does the equivalence class of $\mathcal A_S$ determine $S$ up to isomorphism?
Does it determine the configuration of ten points up to projective equivalence?
\end{problem}

\begin{problem}[Exceptional pairs on Fano threefolds of genus four]
Let $X\subset\PP^5$ be a smooth complete intersection of a quadric $Q$ and a cubic.
If $Q$ is smooth, the restriction of a spinor bundle together with $\cO_X$ gives an exceptional pair.
Conversely, does the existence of an exceptional pair in $D^b(X)$ imply that $Q$ is smooth?
\end{problem}

\begin{problem}[Exceptional pairs on $\PP^3$]\label{p18:p:admissible}
Is every admissible subcategory $\mathcal A\subset D^b(\PP^3)$
with $\operatorname{rk}K_0(\mathcal A)=2$
generated by an
exceptional pair? See \cite{p18:Pirozhkov,p18:NVdB}.
\end{problem}

\begin{problem}[The Kuznetsov component of a cubic fivefold]\label{p18:p:fivefold}
Let $W\subset\PP^6$ be a very general cubic fivefold. The Serre
functor of $\Ku(W)=\langle\cO_W,\ldots,\cO_W(3)\rangle^\perp$
satisfies $S_{\Ku(W)}^3\simeq[7]$ \cite[{Corollary~4.1}]{p18:Kuz}.
Can $\Ku(W)$ embed as an admissible subcategory of $D^b(Y)$
for a smooth projective threefold $Y$?
\end{problem}

\begin{problem}[Semiorthogonal decompositions in families]
Let $f\colon\mathcal X\to B$ be a smooth projective family of Fano threefolds.
Is the moduli space of semiorthogonal decompositions of Belmans--Okawa--Ricolfi separated over $B$?
\end{problem}

\section{Periods and Hodge loci}\label{p18:sec:periods}
For $d=5,6$ and $t^d\ne1$, set
\[
    X_{d,t}=\left\{\sum_{i=0}^{d-1}x_i^d
    =dt\prod_{i=0}^{d-1}x_i\right\}\subset\PP^{d-1},\qquad
    G_d=\left\{(\zeta_i)\in\mu_d^d:\prod_i\zeta_i=1\right\}/\mu_d.
\]
Write
\[
    V_{d,t}=H^{d-2}_{\mathrm{prim}}(X_{d,t},\Q)^{G_d}.
\]
The Hodge numbers $h^{a,d-2-a}(V_{d,t})$ are all equal to one
\cite[{Lemma~8.8}]{p18:Katz}.

The following questions concern fields of definition of Hodge
loci. For their algebraicity see \cite{p18:CDK}, and for fields of
definition see \cite{p18:VHL}. 
We note that the recently announced results \cite{p18:goel-hodge-loci,p18:ZY-hodge-loci} would yield answers to most of the following questions. 

\begin{problem}[The Dwork sextic]\label{p18:p:dwork}
For which $t$ is the line $V_{6,t}^{2,2}$ defined over $\Q$?
Must every such $t$ be algebraic? Is the line rational at $t=2$?
\end{problem}

\begin{problem}[The mirror quintic]\label{p18:p:mirror}
For background on the mirror quintic see \cite{p18:DM}.
Let $a\colon V_{5,s}\to V_{5,t}$ be a rational Hodge
isomorphism preserving the polarisation up to a positive
rational multiple.

If $(s,t)$ is isolated in the locus where the local flat
transport of $a$ remains a Hodge morphism, must $s$ and $t$
both be algebraic?
\end{problem}

\section{Jacobians, abelian varieties and algebraic cycles}\label{p18:sec:abelian}

\subsection*{Abelian varieties as quotients of Jacobians}

Let $g_{\min}(A)$ be the least genus of a smooth connected projective
curve $D$ whose Jacobian surjects onto the abelian variety $A$.
Then $g_{\min}(A)\ge\dim A$, with equality precisely when $A$ is
isogenous to a Jacobian. 

\begin{problem}[Hyperelliptic Jacobians]\label{p18:p:cubicij}
What is the maximal dimension of an irreducible subvariety of
the moduli space of smooth cubic threefolds whose very general
member $Y$ has intermediate Jacobian $J(Y)$ isogenous to a
hyperelliptic Jacobian of genus five? Is this dimension $7$ or larger?
\end{problem}

For a cyclic cover $\pi\colon\widetilde C\to C$ with deck group
generated by $\sigma$, the Prym $P=\ker(\operatorname{Nm}_\pi)^0$
equals $(1-\sigma)J(\widetilde C)$ \cite{p18:LO}.
Hence $\dim P\le g_{\min}(P)\le g(\widetilde C)$.

\begin{problem}[Intermediate Jacobians of cubic threefolds]\label{p18:p:leastgenus}
Determine $g_{\min}(J(Y))$ for a very general cubic threefold $Y$.
The non-isogeny of $J(Y)$ to a Jacobian, first stated by
Naranjo and Pirola \cite[{Theorem~1.2}]{p18:NP}, follows from a more
general result of de Gaay Fortman and Schreieder
\cite[{Theorem~1.2}]{p18:dGFS}.
Projection from a general line realises $J(Y)$ as the Prym of an
\'etale double cover of a plane quintic \cite{p18:CGHL}.
Thus $6\le g_{\min}(J(Y))\le11$.
\end{problem}

\begin{problem}[A cyclic Prym of a plane quartic]\label{p18:p:prym}
Let $s$ be an ordinary flex of a smooth plane quartic $C$ with
tangent divisor $3s+p$. Projection from $p$ gives the pencil
$|K_C-p|=|3s|$. For general $R\in|3s|$, let $P$ be the Prym of
the cyclic triple cover $\widetilde C\to C$ defined by $\cO_C(s)$
and $R$. Riemann--Hurwitz gives $g(\widetilde C)=10$, so
$7\le g_{\min}(P)\le10$. For very general $(C,s,R)$, is the
lower bound attained?
\end{problem}

\subsection*{The Hodge conjecture in codimension two}

Write $D^2(X)\subset H^4(X,\Q)$ for the span of products of
divisor classes.

\begin{problem}[Isogenies and integral Hodge classes]\label{p18:p:divided}
Let $Q$ be isogenous to a product $A\times B$ of two independently
very general polarised abelian surfaces. Then $D^2(Q)$ is the space
of rational Hodge classes in degree four \cite[{Theorem~0.1(iv)}]{p18:MZ}.
Is every integral Hodge class in $H^4(Q,\Z)$ algebraic?

Motivated by the corrected period--index conjecture
\cite[{Conjecture~1.4}]{p18:Perry}, take
$Q=(A\times B)/\operatorname{Graph}(u)$ for an isomorphism
$u\colon A[p]\to B[p]$ with $p\ge5$ prime.
If the images $A_Q,B_Q$ of the factors have congruent classes
modulo $p$ in $H^4(Q,\Z)$, is $([B_Q]-[A_Q])/p$ the class
of a cycle in $\CH^2(Q)$?
\end{problem}

\begin{problem}[The square of a Mumford fourfold]\label{p18:p:mumford}
Let $A$ be a very general abelian fourfold on a Mumford Shimura curve.
In $H^4(A\times A,\Q)$ the space of Hodge classes has dimension eight
and $D^2(A\times A)$ has dimension six \cite[{\S5.1}]{p18:BHPS}.
Is there a codimension-two cycle on $A\times A$ whose class lies
outside $D^2(A\times A)$?
\end{problem}

Zheng \cite[{Theorem~1.1}]{p18:Zheng} announces a positive answer when
the defining quaternion algebra $D$ over the totally real cubic field
$F$ contains $F(i)$ or $F(\sqrt{-3})$.
Take $F=\Q(\zeta_7+\zeta_7^{-1})$ and $D$ ramified precisely at
two real places and two places above $13$. Both extensions split
at these finite places, so neither embeds in $D$.

\section{Calabi--Yau threefolds and fourfold flops}\label{p18:sec:calabi-yau}

A Calabi--Yau threefold is a smooth projective threefold $X$ with
$K_X\simeq\cO_X$ and $H^1(X,\cO_X)=H^2(X,\cO_X)=0$. The first two
questions are motivated by \cite{p18:GLSW} and Li's proposed proof
of the cone conjecture in dimension three \cite{p18:Li}.

\begin{problem}[Minimal models of the banana manifold]\label{p18:p:schoen}
Let $S\to\PP^1$ be the rational elliptic surface obtained by
blowing up the base points of a general pencil of plane cubics.
The banana manifold
\[
    X=\Bl_{\Delta_S}(S\times_{\PP^1}S)
\]
is a small resolution of the twelve ordinary double points of
the fibre product \cite[{\S5}]{p18:Bryan}.
How many smooth projective minimal models does $X$ have up to
isomorphism? Describe them explicitly.
\end{problem}

\begin{problem}[Degrees of contraction targets]\label{p18:p:cartier}
Fix a Calabi--Yau threefold $X$ with a very ample divisor $A$.
Let $Y$ vary over smooth projective minimal models of $X$ and
$f\colon Y\to Z$ over crepant birational contractions with
connected fibres onto normal non-$\Q$-factorial varieties $Z$
of Picard number one.

Let $H_Z$ be the ample generator of $N^1(Z)_\Z$.
Can one bound $H_Z^3$ explicitly in terms of $A^3$ and
$c_2(X)\cdot A$ alone?
\end{problem}

\begin{problem}[A fourfold flop with a surface fibre]\label{p18:p:flop}
Let $X_+\to Z\leftarrow X_-$ be a flop of smooth projective
fourfolds over a normal Gorenstein variety. Suppose all fibres
on both sides have dimension at most one except over a single
point, where the maximum fibre dimension is two.

Must there be a $Z$-linear Fourier--Mukai equivalence
$D^b(X_+)\simeq D^b(X_-)$, even for a reducible or nonreduced
surface fibre? Can the kernel be a Cohen--Macaulay sheaf on
$X_+\times_Z X_-$? Compare \cite{p18:Brid,p18:VdB}.
\end{problem}

\section{Arithmetic geometry in positive characteristic}\label{p18:sec:arithmetic}

\begin{problem}[Closed points of odd degree]\label{p18:p:index}
Let $K=k((t))$ with $k$ algebraically closed of characteristic two.
For a smooth degree-twelve hypersurface $V\subset\PP^4_K$ of
index one, how large can the least odd degree of a closed point be?
Can it exceed $81$? The index is the gcd of all closed-point
degrees, including inseparable degrees. Compare \cite{p18:ELW}.
\end{problem}
There is an explicit example with closed points of degrees $4$
and $81$ for which every closed point of odd degree has degree
divisible by $81$. Thus the index is one, but the least odd
degree is $81$.

\begin{problem}[Nonliftability in characteristic seven]\label{p18:p:nonlift}
Over an algebraically closed field $k$ of characteristic seven,
does there exist a Calabi--Yau threefold admitting no smooth
proper lifting over any mixed-characteristic discrete valuation
ring with residue field $k$? Can one arrange $b_3=0$, as in
characteristic five \cite{p18:BCCO}?
\end{problem}

\begin{problem}[Frobenius on supersingular K3 surfaces]\label{p18:p:frob}
Fix an odd prime $p$ and $1\le\sigma\le10$. Which characteristic
polynomials of geometric Frobenius on
$\NS(S_{\overline{\mathbb F}_p})\otimes\Q$ occur for supersingular
K3 surfaces $S/\mathbb F_p$ of Artin invariant $\sigma$?
See \cite{p18:Liedtke}.
\end{problem}

For the next two problems, let $k$ be algebraically closed of
characteristic $p>0$ and let $\ell\ne p$ be prime.

\begin{problem}[Two affine pencils]\label{p18:p:etale}
For nonconstant $f\in k[x,y]$ and $g\in k[z,w]$, set
$V=\{f(x,y)=g(z,w)\}\subset\mathbb A^4_k$.
Is $\dim_{\Q_\ell}H^i_{\mathrm{\acute{e}t}}(V,\Q_\ell)$ independent
of $\ell$ for every $i$, without assumptions at infinity?
Here we use ordinary cohomology. See \cite{p18:vDdB}.
\end{problem}

\begin{problem}[Multiplication covers of a semiabelian surface]\label{p18:p:semiabelian}
Let $G$ be an extension of an elliptic curve $E/k$ by $\mathbb G_m$
whose class in $\Pic^0(E)(k)$ has infinite order. Given a morphism
$X\to G$ from a separated $k$-scheme of finite type, set
$X_N=X\times_{G,[N]}G$ for $N\ge1$ prime to $p$.

Is there a single $M$ prime to $p$ such that, for every $i$ and
$\ell$, the ordinary and compactly supported $\ell$-adic Betti
numbers of $X_N$ in degree $i$ are polynomial in $N$ on each
residue class modulo $M$? For related results on rank-one local systems in positive
characteristic, see \cite{p18:EK}.
\end{problem}

\begin{problem}[Gaps in Witt lengths]\label{p18:p:witt}
Fix a prime $p$ and let $A/\overline{\mathbb F}_p$ be a
principally polarised supersingular abelian variety.
Let $U_A$ be the unipotent quasi-algebraic group associated
to the $p$-primary Brauer group of $A$ in
\cite[{Introduction}]{p18:GSY}. Up to isogeny, write
\[
    U_A\sim\prod_{i=1}^r W_{n_i},
    \qquad 1\le n_1\le\cdots\le n_r,
\]
where $W_n$ denotes the group of Witt vectors of length $n$.

What is the least dimension in which some $1\le j<n_r$
is absent from the list of lengths? Can this happen in
dimension nine?
\end{problem}

\begin{problem}[Extra automorphisms]\label{p18:p:automorphisms}
Fix $g\ge4$ and $1\le c\le\lfloor g/2\rfloor$. Among polarised
superspecial abelian $g$-folds $(A,\lambda)$ over
$\overline{\mathbb F}_p$ with $\ker\lambda\simeq\alpha_p^{2c}$,
what is the sharp asymptotic order, as $p\to\infty$, of the
proportion with $\operatorname{Aut}(A,\lambda)\ne\{\pm1\}$?

Count each isomorphism class once, without the automorphism
weights appearing in the mass formula
\cite[{Theorem~2.4(2)}]{p18:KYY}.
\end{problem}

\begin{aistatement}The questions in this article arose during the two-week Math+AI Workshop, hosted generously by Jane Street.
During the workshop, AI was used to explore problems in algebraic geometry. 
At the end, we used AI to extract a list of problems based on the material we generated during the workshop.  
The authors subsequently selected and
edited the questions for mathematical interest and clarity.

\end{aistatement}

\contributoraddress{Philip Engel}{University of Illinois Chicago}
\contributoraddress{James Hotchkiss}{Columbia University}
\contributoraddress{Kimoi Kemboi}{Princeton University}
\contributoraddress{Lisa Marquand}{Rutgers University}
\contributoraddress{Alexander Perry}{University of Michigan}
\contributoraddress{Stefan Schreieder}{Leibniz University Hannover}
\end{piece}

\begin{piece}{p20}
\contributionbookmark{A zoo of exotic geometries}
\contribution{A zoo of exotic geometries}{Philip Engel, James Hotchkiss, Kimoi Kemboi, Lisa Marquand, Alexander Perry, and Stefan Schreieder}{Engel, Hotchkiss, Kemboi, Marquand, Perry, and Schreieder}{A zoo of exotic geometries}
\begin{abstract}
This paper is a catalogue of geometries that came up in a series of
investigations carried out by AI models.
Most concern symplectic varieties, Hodge structures of K3 type, and period
maps to ball quotients and Type~IV domains. Others concern Calabi--Yau
threefolds, Fano varieties, surfaces, and abelian varieties. We
give the construction, and describe some invariants and the features that make each
example worth studying.
\end{abstract}

\section*{Introduction}

\subsection*{Conventions}
We work over $\bC$.
Write $\zeta_m=e^{2\pi i/m}$ and
$\cE\coloneqq\bZ[\zeta_3]$. For lattices, $U$ is the hyperbolic plane and
$L(m)$ is $L$ with its pairing multiplied by $m$.

A weight $2$ Hodge structure is of {\it K3 type} if $h^{2,0}=1$. An
\emph{irreducible symplectic variety} is a normal
projective variety $X$ with canonical singularities, admitting a non-degenerate reflexive $2$-form,
whose pullback generates the algebra of
reflexive forms on every quasi-\'etale cover, see \cite[{Def.~8.16}]{p20:GKP}. We write
$T(X)$ for the transcendental lattice in $H^2(X)$.

Two companion papers in these proceedings discuss the classification of
hyperk\"ahler manifolds \cite{p20:HKproc} and a period map to an Eisenstein
$12$-ball quotient \cite{p20:Ballproc}. We use the results appearing in them freely.

\subsection*{Status of the entries}
The results here are provisional. We try to indicate where an argument is incomplete, where an extra
hypothesis is needed, and where a calculation relies on a computer.

The statements
and assertions here have been comprehended,
but their proposed proofs have not been verified.
Therefore, we invite researchers to explore and use these geometries as they see fit. We hope
we have given enough detail to reconstruct the examples, and would be
particularly interested to see them put to uses that we have not anticipated.
We would also be grateful for corrections and for references to earlier
work we have overlooked.

\section*{Catalogue}
\zoogroup{sec:k3}{A 21-dimensional variation of Hodge structure of K3 type}
\zooitem{e:v4-24node}{A surface with $24$ nodes and $21$ periods}
\zooitem{e:signconic}{A singular Fano $4$-fold with the same periods}
\zooitem{e:og12}{Periods of polarized O'Grady $10$-folds of degree $12$}
\zooitem{e:signpencil}{A $17$-fold with a $2$-form of rank $10$}
\zoogroup{sec:blocks}{Symplectic varieties with exceptional moving blocks}
\zooitem{e:tetra}{An $E_7$ eightfold}
\zooitem{e:e8tenfold}{An $E_8$ tenfold}
\zooitem{e:prymD}{Moving blocks of type $D$ in every rank at least $5$}
\zooitem{e:gauss}{Gauss degrees $56$, $126$, and $240$}
\zoogroup{sec:periods}{Period maps as universal families}
\zooitem{e:qgr26}{O'Grady $10$-folds as fibers of Fano period maps}
\zooitem{e:tri-cyperiod}{A Fano period and the double triquartic}
\zoogroup{sec:rank}{Hodge structures of K3 type with large transcendental rank}
\zooitem{e:census5000}{A census of $4$-folds and two rational examples of rank $26$}
\zooitem{e:rank30}{Rank $30$ periods on elliptic surfaces}
\zooitem{e:rank24}{Rank $24$ periods on elliptic surfaces}
\zoogroup{sec:misc}{Miscellanea}
\zooitem{e:z3-kummer12}{An O'Grady $6$-fold of projectivities with $12$ tangencies}
\zooitem{e:hyperhol}{Rigid hyperholomorphic bundles of every odd rank}
\zooitem{e:quintic5ball}{A compact unirational $5$-ball quotient from $I$-surfaces}
\zooitem{e:z3-34425}{A non-Hecke correspondence of degree $34{,}425$ on $\cA_4$}

\section{A 21-dimensional variation of Hodge structure of K3 type}\label{p20:sec:k3}

Projecting a smooth cubic $4$-fold from a general line gives
a conic bundle over $\bP^3$ whose discriminant
is a quintic surface with $16$ nodes. On the double
cover of the quintic surface given by labeling the two lines of a reducible fiber, the primitive anti-invariant cohomology,
with its intersection form halved,
gives the same period as the cubic fourfold,
and in turn, its Fano variety of lines \cite{p20:BD85},
\cite[{Thm.~1.2}]{p20:HuyNodal}. Can one construct a
$21$-dimensional period space of K3 type by
changing the threefold $\bP^3$ or the
discriminant surface inside it? We describe a surface
and a $4$-fold conic bundle
which do so. An analogue of the
Fano variety of lines
remains elusive.

\begin{entry}{A surface with $24$ nodes and $21$ periods}\label{p20:e:v4-24node}
Let $\vec{x}=[x_0:x_1:x_2:x_3:x_4:x_5]$
be projective coordinates on $\bP^5$.
Consider the $7$-dimensional family of complete intersection
K3 surfaces
\[
 S=(Q_0=Q_1=Q_2=0)\subset\bP^5,\qquad Q_0=x_0x_2-x_1^2,
\]
with $4$ nodes on the vertex plane $(x_0=x_1=x_2=0)$
of $Q_0$ and an even set of $8$ further nodes. The
relevant $7$-dimensional space of K3 moduli is
characterized by the condition that its general member $S$
lies on no other rank-$3$ quadric.
On the minimal resolution
$\wS\to S$, let $H$ be the hyperplane class and
$E_1,\ldots,E_{12}$ the exceptional curves. Then
\[
 L=\tfrac12(3H-E_1-\cdots-E_{12})
\]
is an integral base-point-free divisor class. A general member
of $|L|$ maps isomorphically to a
smooth curve $\Gamma\subset S$ of
degree $12$ and genus $7$ passing through all $12$ nodes.

Take a general pencil $\langle Q_1,Q_2\rangle$
in the net of quadrics containing $S$, and
let $B\coloneqq (Q_1=Q_2=0)$. Choose a general cubic section
$D=(F=0)$ of $B$ cutting out $2\Gamma\in|\cO_S(3)|$ on $S$. Thus $S$ and
$D$ are tangent along $\Gamma$. Then, the surface $D$ has precisely
$24$ nodes, all lying on $\Gamma$.

Consider the double cover of $\bP^5$ given by
 $(y^2=Q_0(\vec{x}))\subset\bP^6\to\bP^5.$
The normalization $\hD$ of the inverse image of $D$ is
smooth and branched precisely
over the $24$ nodes of $D$. The anti-invariant
part of $H^2(\hD)$ has Hodge numbers $(1,22,1)$.
The rational map
\[
 \hD\dashrightarrow
 (y^2=Q_0(x_0,x_1,x_2))\subset\bP^3,\qquad
 [x_0:\cdots:x_5:y]\mapsto[x_0:x_1:x_2:y]
\]
has degree $8$ and is equivariant for the involution
$y\mapsto-y$. On the target quadric surface $(y^2=Q_0(x_0,x_1,x_2))\subset \bP^3$, this involution
exchanges the two rulings. The difference
of the two ruling classes pulls back to
an anti-invariant algebraic class $\delta\in {\rm NS}(\hD)^-$ of
square $-8$.

The choices of $S$, $B$, $\Gamma$, $D$ amount
to $7+2+7+6=22$ parameters, respectively. A computer-assisted
calculation of the period differential shows that the periods
of the Hodge structure $\delta^\perp\subset H^2(\hD)^-$ of type $(1,21,1)$ fill an open subset
of the associated
$21$-dimensional Type~IV domain. Thus,
the general fibers
of the period map are curves.
\end{entry}

\begin{question}
Is the general fiber of the period map irreducible?
What is its geometric genus?
\end{question}

\begin{entry}{A singular Fano $4$-fold with the same periods}\label{p20:e:signconic}
Employing the notation of Entry~\ref{p20:e:v4-24node}, write
$D=B\cap(F=0)$ for the $24$-nodal cubic section of $B=(Q_1=Q_2=0)\subset \bP^5$.
Consider the complete intersection
Fano fourfold $X_0\subset\bP^7$ of type $(2,2,3)$
defined by
\[
 Q_1(\vec{x})=Q_2(\vec{x})=0,\qquad
 x_0u^2+2x_1uv+x_2v^2+F(\vec{x})=0.
\]
Blowing up the singular line $\vec{x}=\vec{0}$ gives
a conic bundle over $B$ with discriminant $S\cup D$.
Blowing up its reduced singular locus gives a smooth
fourfold $X$ with $h^{3,1}(X)=1$. Let
$Z\subset\hD\times X$ be the universal family of lines of the reducible conics
over $D$. For very general data, we expect an integral Hodge
isometry (up to a rescaling by $-\tfrac{1}{2}$)
\[
 \tfrac12 Z_*\colon
 \delta^\perp
 \xrightarrow{\sim} H^4(X,\bZ)_{\rm tr}(1),
\]
mod torsion. Compare to \cite[{Prop.~8}]{p20:EvenNodal}.
\end{entry}

\begin{entry}{Periods of polarized O'Grady $10$-folds of degree $12$}\label{p20:e:og12}
We continue by exploring the lattice
theory of Entries~\ref{p20:e:v4-24node} and \ref{p20:e:signconic}.
With half the cup product, $H^2(\hD,\bZ)^-$ is unimodular
and $\delta$ is a characteristic vector
of square $-4$. Hence, its orthogonal
complement is
\[
 \delta^\perp \simeq 2U\oplus 2E_8(-1)\oplus A_3(-1).
\]
This lattice is precisely the primitive cohomology lattice of an ${\rm OG}_{10}$
variety \cite{p20:OG99}
with a polarization of square $12$ and divisibility $3$
\cite{p20:RapOG}, \cite[{\S3, Example~1}]{p20:GHSog}. Observe,
furthermore, that such varieties vary in a $21$-dimensional
complete family.
Gritsenko, Hulek and Sankaran \cite[{after Cor.~4.3}]{p20:GHSog}
conjectured unirationality of the moduli spaces of non-split
polarized O'Grady $10$-folds of degrees $12$, $30$, $48$.
We propose a resolution of this question
in degree $12$.

Indeed, the data $S$, $B$, $\Gamma$, $D$ of
Entry~\ref{p20:e:v4-24node} are successively parametrized
by open subsets of projective spaces.
Furthermore, every isometry of $\delta^\perp$ acts on $(\delta^\perp)^\vee/\delta^\perp \simeq\bZ/4$ by a sign,
so extends, up to sign, to an isometry of the ${\rm OG}_{10}$
lattice fixing the polarization.
By Borel's theorem
\cite{p20:BorelExt} and integral
Torelli \cite[{Thm.~2.11}]{p20:BBBFog}, the
construction of Entry~\ref{p20:e:v4-24node}
thus defines
a unirational parameterization
of the moduli
space of such polarized O'Grady $10$-folds.

\begin{conjecture}\label{p20:conj}
The corresponding polarized O'Grady $10$-fold admits a geometric
construction directly from the Fano fourfold $X_0$ of
Entry~\ref{p20:e:signconic}.
\end{conjecture}

This would answer a question of \cite[{p.~62}]{p20:GHSog} and give
the first explicit geometric construction of a locally complete
family of polarized ${\rm OG}_{10}$ varieties with very general
Picard rank $1$.
\end{entry}

\begin{entry}{A $17$-fold with a $2$-form of rank $10$}\label{p20:e:signpencil}
Attempts to construct from
Entries~\ref{p20:e:v4-24node} and \ref{p20:e:signconic}
a fibered symplectic variety
with $b_2\geq 25$ failed. The following
construction is partial progress.

For a general hyperplane $H\subset\bP^5$, let $C_H=D\cap H$
and let $\hC_H$ be its inverse image in $\hD$.
The resulting \'etale double cover $\hC_H\to C_H$
has a $12$-dimensional Prym variety $P_H$. 
The relative Prym over the full linear system of hyperplane
sections gives, after compactification and resolution, a
smooth projective $17$-fold
\[
 f\colon Y\to \check{\bP}^5.
\]
The Abel--Prym correspondence \cite[{\S3}]{p20:MumfordPrym} induces an injection
$H^2(\hD,\bQ)^-\hookrightarrow H^2(Y,\bQ)$.
Together with the base and relative polarization classes,
this gives $b_2(Y)\geq26$. Moreover $h^{2,0}(Y)=1$ and,
for very general data, $T(Y)_\bQ\simeq (\delta^\perp)_\bQ$.

The holomorphic $2$-form $\sigma$ on $Y$ has generic rank
$10$. Its kernel is tangent to the Prym fibers and admits
a geometric description. Recall the contact curve
$\Gamma\subset D$ of Entry~\ref{p20:e:v4-24node}. The tangent
lines to the Abel--Prym curve at the points lying over
$H\cap\Gamma$, translated to the origin of $P_H$, span
this $7$-dimensional kernel.

It is tempting to obtain the desired symplectic $10$-fold
of Conjecture \ref{p20:conj} by
quotienting by the leaves of $\ker\sigma$. However, the very
general Prym is simple, so every leaf in a very general
fiber is Zariski dense.
There is also a Hodge-theoretic obstruction. A projective
${\rm OG}_{10}$ admitting a Lagrangian fibration
has transcendental rank  $\leq 22$, whereas
$\rk T(Y)=23$ for very general data.
\end{entry}

\section{Symplectic varieties with exceptional moving blocks}\label{p20:sec:blocks}

We recall the notion of a {\it moving block} from the classification
paper in these proceedings \cite{p20:HKproc}. Let
$f\colon X\to B=\bP^n$ be a Lagrangian fibration and put
$\bV\coloneqq R^1f^\circ_*\bQ$ on its smooth locus $B^\circ$.
For a general line $\ell\subset B$, denote the inclusion by
$j_\ell\colon\ell\cap B^\circ\hookrightarrow\ell$. As $\ell$
varies, the spaces
\[
 \bH_\ell\coloneqq H^1(\ell,j_{\ell*}\bV|_{\ell\cap B^\circ})
\]
form a polarized variation of Hodge structure of weight $2$, cf.~\cite[{Thm.~7.12}]{p20:Zucker}.
Write $\bH=\bH_{\rm fix}\oplus\bH_{\rm mov}$, where
$\bH_{\rm fix}$ is the largest constant subvariation.

Choose a nonlinear component $\Delta_0$ of the discriminant of the fibration $f$.
Consider the monodromy of $\bH_{\rm mov}$ as two points of
$\ell\cap\Delta_0$ coalesce, i.e., around the divisor of lines
simply tangent to $\Delta_0$. Let $\Gamma$ be the group generated
by all conjugates of this monodromy. The irreducible summands
of $\bH_{{\rm mov},\ell}\otimes_\bQ\bR$ as a real $\Gamma$-representation are
the \emph{moving blocks}. They can
depend on the choice of
component $\Delta_0$, as we will see in Entry
\ref{p20:e:prymD}.

For example, consider the Laza--Sacc\`a--Voisin fibration $X\to \bP^5$
of ${\rm OG}_{10}$-type, associated to a smooth cubic fourfold
$V\subset \check{\bP}^5$ \cite{p20:LSV}. A line $\ell\subset \bP^5$ parametrizes
a pencil of hyperplane sections of $V$ with base locus a cubic
surface $S$. The total space of the pencil is $\Bl_S V$, and
the blowup formula gives
\[
 \bH_\ell\simeq
 \underbrace{H^4_{\rm prim}(V,\bQ)(1)}_{\bH_{{\rm fix},\ell}}
 \oplus
 \underbrace{H^2_{\rm prim}(S,\bQ)}_{\bH_{{\rm mov},\ell}}.
\]
Thus the moving part consists of a single block of type $E_6$,
coming from the primitive cohomology $(K_S)^\perp\subset\Pic(S)$.

Can one realize $E_7$ and $E_8$ blocks by replacing the cubic
surface with a del Pezzo surface of lower degree \cite{p20:CGL}?
It turns out that the answer is {\it yes}, if we are willing
to sacrifice smoothness of the symplectic varieties
constructed. The base dimensions are as follows:
\[
\begin{array}{clcc}
 \dim B & S & (K_S)^2 & (K_S)^\perp\\ \hline
 5&\text{cubic surface}&3&E_6(-1)\\
 4&\text{quartic double plane}&2&E_7(-1)\\
 5&\text{sextic in }\bP(1,1,2,3)&1&E_8(-1)
\end{array}
\]
The next two entries propose analogues of the LSV
fibration realizing the last two rows. In both cases, the relevant Fano $4$-fold is singular.

\begin{entry}{An $E_7$ eightfold}\label{p20:e:tetra}
For a very general quadratic form $Q$, consider the double
cover of $\bP^4$,
\[
 V_7\colon\quad w^2=x_1x_2x_3x_4+x_0^2\cdot Q(x_0,x_1,x_2,x_3,x_4).
\]
The branch quartic is singular along the six edges of the
coordinate tetrahedron in $(x_0=0)$. Thus, a general hyperplane
section of $V_7$ is a $6$-nodal quartic double solid. It is
irrational \cite[{Thm.~1.2}]{p20:CPS} and its resolution has a
$4$-dimensional intermediate Jacobian \cite{p20:Clemens}.
A preliminary computation of the symplectic form along the
boundary suggests that \cite[{Thm.~1.1}]{p20:LLX} applies, giving
a compactification of the relative intermediate
Jacobian fibration
\[
 f_7\colon X_7\to\check{\bP}^4
\]
to a Lagrangian fibration
of a terminal irreducible symplectic $8$-fold.

The base locus of a general pencil $\ell$ misses all six edges, so
its inverse image is a smooth del Pezzo surface $S$ of degree
$2$. We expect that
$(K_S)^\perp\simeq E_7(-1)$ accounts for the
entire moving part of $\bH_\ell$. The $36$ transvections in
the pencil give $\dim\bH_\ell=36-16=20$, leaving a
$13$-dimensional fixed part and predicting $b_2(X_7)=15$.

By hyperk\"ahler classification \cite{p20:HKproc}, such an $X_7$
must be singular. A source of singularities is
visible in codimension two. Hyperplanes containing a fixed
edge of the tetrahedron form a plane in $\check{\bP}^4$. Near a general point
of this plane sufficiently close to $[x_0=0]$ in $\check{\bP}^4$, the
vanishing cycles in the abelian fibers are $e_1+e_2$ and $e_1-e_2$ for a basis $e_1,e_2$ of a
saturated lattice. Each is primitive, but together they
span a sublattice of index two, obstructing a smooth
filling.
\end{entry}

\begin{entry}{An $E_8$ tenfold}\label{p20:e:e8tenfold}
Embed $\bP(1,1,2,2,2)$ as a rank-$3$ quadric in $\bP^5$
using the coordinates $[u^2:uv:v^2:x:y:z]$. For a general
weighted quartic $Q$, consider the double cover
\[
 V_8\colon\quad w^2=xyz+u^2Q(u,v,x,y,z)
       \quad\text{in }\bP(1,1,2,2,2,3).
\]
The branch sextic cuts out the coordinate
triangle $(xyz=0)$ on the
plane $(u=v=0)$. The resolution of a general hyperplane
section of $V_8$ has a $5$-dimensional intermediate Jacobian.

As in Entry~\ref{p20:e:tetra}, we expect the family of intermediate
Jacobians to compactify to a Lagrangian fibration
$
 f_8\colon X_8\to \check{\bP}^5
$
of a terminal irreducible symplectic $10$-fold.

The base locus $S$ of a general pencil $\ell$ is a smooth
sextic in $\bP(1,1,2,3)$, hence a del Pezzo surface of degree
$1$. Its $240$ exceptional curves $E$ correspond via
$E\mapsto E+K_S$ to the roots of $(K_S)^\perp\simeq E_8(-1)$.
Again we expect this lattice to account for the entire moving
part of $\bH_\ell$. Here, there are $42$ transvections in a general pencil, giving
$\dim\bH_\ell=42-20=22$,
and leaving a $14$-dimensional fixed
part, which would indicate that $b_2(X_8)=16$.

We expect to recover the $E_7$ system from the $E_8$ system
by characteristic reduction, after specializing $V_8$ to
acquire a node in $(u\ne0)$.
Indeed, projection from the node gives a birational map
to a double cover $V_7$, with one of the four faces
of the tetrahedron distinguished. Hyperplanes through the node of $V_8$ correspond
to hyperplanes in the target $\bP^4$. Over a general such
hyperplane, the intermediate Jacobian
in the construction of $X_8$ degenerates to an
extension of the corresponding intermediate Jacobian for
$V_7$ by $\bC^*$. Quotienting by this $\bC^*$ should give
the desired characteristic reduction.

Note that this geometric picture agrees
with the proposed second Betti numbers
$b_2=15$ and $b_2=16$ for Entries
\ref{p20:e:tetra} and \ref{p20:e:e8tenfold},
respectively.
\end{entry}

\begin{entry}{Moving blocks of type $D$ in every rank at least $5$}\label{p20:e:prymD}
Write $d=k+4m$ with $5\leq k\leq8$ and $m\geq0$. Let $T$ be
a del Pezzo surface of degree $k$, obtained by blowing up
$9-k$ general points of $\bP^2$. Let $F$ be the class of a
line through the first point and put
\[
 L=-K_T+mF,\qquad L^2=d,\qquad |L|=\bP^{k+3m}.
\]
Take a very general K3 double cover $\pi\colon S\to T$
branched along $R\in|-2K_T|$. By \cite[{Thms.~1.4, 7.2}]{p20:BCGPSV},
the relative Prym varieties of the double covers
$\pi^{-1}C\to C$, for $C\in|L|$, compactify to a Lagrangian
fibration on an irreducible symplectic variety.

A general pencil $\ell\subset|L|$ has $d$ base points, each
lifting to a pair of points on $S$. Blowing up these pairs
gives exceptional curves $E_i^\pm$. Taking the anti-invariant
part of the cohomology of the blowup gives
a decomposition
\[
 \bH_\ell\simeq
 \underbrace{H^2(S,\bQ)^-}_{\bH_{{\rm fix},\ell}}\ \oplus\
 \underbrace{\textstyle \bigoplus_{i=1}^d\bQ e_i}_{\bH_{{\rm mov},\ell}},
 \qquad e_i=[E_i^+]-[E_i^-].
\]
The full monodromy of the moving part is the signed
permutation group $W(B_d)$. Indeed, pencils containing a fixed
general $C$ cut out the complete linear series $|\cO_C(L)|$,
so the base points have monodromy $S_d$. Moving a base point
around a point of $C\cap R$ interchanges its two lifts, resulting in a sign change in one of the
$d$ summands of $\bH_{{\rm mov},\ell}$.

There are two types of loops in the space of pencils $\ell\subset |L|$,  corresponding
to the two components of the discriminant $\Delta=\Delta_0+\Delta_1\subset |L|$. A pencil simply tangent
to the component $\Delta_0\subset \Delta$ parameterizing nodal curves
in $|L|$ has the node as
a base point of multiplicity $2$.
For a suitable choice of signs,
the meridian about lines tangent to $\Delta_0$
exchanges $e_1$ and $e_2$.
Its conjugates are the reflections in $e_i\pm e_j$, giving
a single block of type $D_d$.

The second component $\Delta_1\subset \Delta$ parametrizes curves tangent to $R$.
A general pencil tangent to this component has one base
point on $R$. The meridian about lines tangent to $\Delta_1$
changes one sign, so its conjugates give $d$ blocks
of type $A_1$.
\end{entry}

\subsection*{Which blocks occur?}
By \cite{p20:HKproc}, the monodromy
around the divisor of lines simply tangent to $\Delta_0$
is either a reflection or a rotation. This description should persist for terminal
symplectic varieties fibered over $\bP^n$, as
the models of singular fibers in codimension $1$
are the same.
The classification
of finite groups generated by such transformations
\cite{p20:LangeM,p20:Cohen76} gives the following possibilities
for the group generated on a single moving block of
dimension $d\geq5$.
\[
\begin{array}{@{}cll@{}}
 \text{Kodaira type} & \text{Tangency monodromy}
 & \text{Possible block groups}\\ \hline
 {\rm I}_m & \text{reflection}
 & W(A_d),\ W(D_d),\ W(E_d)\\
 {\rm II} & \text{rotation of order }3
 & W(A_d)^+,\ W(D_d)^+,\ W(E_d)^+,\ G_{25},\ G_{32}\\
 {\rm III} & \text{rotation of order }4
 & W(B_d)^+\\
 {\rm IV} & \text{rotation of order }6
 & \text{none}
\end{array}
\]
Here $+$ denotes the orientation-preserving subgroup,
and $E_d$ occurs only for $d=6,7,8$. The exceptional complex
reflection groups $G_{25}$ and $G_{32}$ act in real dimensions
$6$ and $8$.
Entry~\ref{p20:e:prymD} illustrates why $W(B_d)$ is absent from
the first row. It has two conjugacy classes of reflections and the first conjugacy class generates $W(D_d)$ while the second generates
$W(A_1)^d$.

\begin{question}
Which of the above moving blocks occur for Lagrangian
fibrations of irreducible symplectic varieties over
$\bP^n$? In particular, can $G_{25}$ or $G_{32}$ occur?
\end{question}

\begin{entry}{Gauss degrees $56$, $126$, and $240$}\label{p20:e:gauss}
Recall that the \emph{Gauss degree} of a subvariety $Z$
of an abelian variety $A$ is the number of smooth points
$z\in Z$ at which a general holomorphic one-form on $A$
annihilates $T_zZ$. Equivalently, it is the degree of the
projectivized conormal map
$
 \bP(N_{Z/A}^*)\dashrightarrow \bP(T_0^*A).
$
For a smooth cubic threefold, the Fano surface and theta
divisor in its intermediate Jacobian have Gauss degrees
$27$ and $72$, respectively \cite[{\S\S3--4}]{p20:Kraemer}.

Let $b\in B$ parametrize a general hyperplane $H_b$
in either Entry~\ref{p20:e:tetra} or~\ref{p20:e:e8tenfold}.
Let $Y_b$ be its inverse image on $V_7$ or $V_8$, 
and put $A=J(\wY_b)$, the intermediate
Jacobian of its resolution. The Lagrangian structure
identifies $\bP(T_0^*A)$ with $\bP(T_bB)$, i.e.~the space
of pencils containing $H_b$. The inverse image of the axis
of a general pencil $\ell$ is a del Pezzo surface $S_\ell$
of degree $2$ or $1$, respectively. Marking the exceptional
curves on $S_\ell$ gives a Weyl cover of the projective space
$\bP(T_bB)$, see \cite{p20:HKproc}.

Fix a weight $\lambda$ of the corresponding root system.
For a general pencil $\ell$ containing $H_b$, the surface
$S_\ell$ avoids the singularities of $Y_b$. So we get an
inclusion $i_\ell\colon S_\ell\hookrightarrow\wY_b$
into the resolution. We may realize $\lambda$ as a class in
$(K_{S_\ell}^\perp)^\vee$ and lift it to a divisor class
on $S_\ell$ as in the table below.
Its pushforward under $i_\ell$ is a $1$-cycle on
$\wY_b$. Subtracting a fixed homologous
reference cycle and applying the Abel--Jacobi mapping
gives a map from the Weyl cover of $\bP(T_bB)$ to $A$,
well-defined up to translation. Let $Z_\lambda\subset A$
be the closure of its image. We expect
the following Gauss degrees:
\[
\begin{array}{cclcc}
 \text{block}&\dim A&\text{lift of }\lambda\text{ in Pic}(S_\ell) &\dim Z_\lambda &\text{Gauss degree}\\ \hline
 E_7&4&\text{exceptional curve}&2&56\\
 E_7&4&\text{root}&3&126\\
 E_8&5&\text{exceptional curve}&3&240
\end{array}
\]

Fix a general pencil $\ell$ and let $\eta_\ell$ be the
corresponding $1$-form on $A$, defined up to scale.
For each weight $\mu$ in the Weyl orbit of $\lambda$,
let $z_\mu\in Z_\lambda$ be the Abel--Jacobi image of
its lift on $S_\ell$. The key calculation is
that $\eta_\ell$ annihilates $T_{z_\mu}Z_\lambda$.
We expect the points $z_\mu$ to be distinct and to
exhaust the zeros of $\eta_\ell$ on the smooth locus
of $Z_\lambda$. Thus the predicted Gauss degree is
the size of the Weyl orbit of $\lambda$.
\end{entry}

\section{Period maps as universal families}\label{p20:sec:periods}

We describe two surprising situations in which a moduli
space itself turns out to be the universal family of varieties
for some other moduli problem. This was a recurrent theme
in our explorations of moduli of Fano varieties.

\begin{entry}{O'Grady $10$-folds as fibers of Fano period maps}\label{p20:e:qgr26}
Let $Q\subset\bP(W)=\bP^4$ be a smooth quadric threefold and $V$ be a vector space
with $\dim V=6$. A general linear map $A\colon W\to\bigwedge^2 V^\vee$
defines a Fano $10$-fold and a K3 surface of
degree $6$, by
\begin{align*}
 X_A&\coloneqq \{(x,\Pi)\in Q\times\Gr(2,V):A(x)|_\Pi=0\},\\
 S&\coloneqq Q\cap C,\quad\textrm{where } C\coloneqq \{\Pf(A)=0\}.
\end{align*}
Mark a line $\ell\subset \Pi$. For fixed $(x,\ell)$, the planes $\Pi\supset \ell$
with $(x,\Pi)\in X_A$ form a $\bP^3$, jumping to a $\bP^4$ when
$\ell\subset\ker A(x)$. This jump locus is a $\bP^1$-bundle
over $S$. Let $I$ be the incidence variety of triples $(x,\ell,\Pi)$.
By the Cayley trick \cite[{Cor.~3.4}]{p20:Jiang}, the locus
$\ell\subset\ker A(x)$ induces an isomorphism
\[
 T(S)(-4)\simeq H^{10}(I)_{\rm tr}
 \simeq H^{10}(X_A)_{\rm tr}
\]
where the second isomorphism follows from the
projective bundle formula.

\begin{sloppypar}
The moduli space
of such $X_A$, modulo the natural actions of
$\Aut(Q)$ and $\PGL(V)$, has dimension
$74-10-35=29$. The period map for $H^{10}(X_A)$ has rank $19$. By Torelli
for K3 surfaces, a very general period determines the
polarized K3 surface $(S,H)$ and hence the unique quadric
$Q$ containing $S$.
The cubics $C$ containing $S$ form a $\bP^5$. For fixed
smooth $C$, its Pfaffian representations up to congruence
account for the remaining $5$ parameters
\cite[{Cor.~1.3}]{p20:BeauCubic}.
\end{sloppypar}

Both the choice of $C$ and a Pfaffian representation
of it are encoded by a vector bundle on $S$.
Indeed, the Pfaffian representation defines a rank $2$
vector bundle $E_A$ on $C$ by the resolution
\[
 0\to\cO_{\bP^4}(-2)^6\xrightarrow{A}
 \cO_{\bP^4}(-1)^6\to E_A\to 0.
\]
Its restriction to $S$ has Mukai vector $(2,0,-2)$.
Conversely, the linear resolution of $E_A|_S$ on $Q$
recovers $A$ up to congruence and hence also $C$
\cite[{Lem.~8.3, Prop.~8.4}]{p20:BeauCubic}.
Thus, the general period fiber is birational to the
moduli space of sheaves 
$M_H(2,0,-2)$, whose symplectic resolution
is an O'Grady $10$-fold \cite{p20:OG99}. 

Remembering only
the cubic $C$ gives a rational Lagrangian fibration
over $\bP^5$ \cite[{example after Prop.~6}]{p20:BeauvilleFanoK3}.
More precisely, the second Chern class $c_2(E_A)$
identifies the general fiber of this Lagrangian fibration
birationally with the degree $2$ intermediate Jacobian
torsor $J^2(C)$ \cite[{Cor.~6.4}]{p20:BeauCubic}.

For the second construction, take $Q$ to be a rank-$4$
quadric with vertex $v$ and put $\omega\coloneqq A(v)$.
The lines $L\subset Q$ through $v$ are parametrized
by $\bP^1\times\bP^1$. Consider the Fano $8$-fold
\[
 Y_A\coloneqq\{(L,\Pi):A(x)|_\Pi=0
 \textrm{ for all }x\in L\}.
\]
Since $\omega$ is nondegenerate, $Y_A$ is a hypersurface
of multidegree $(1,1,1)$ in the product
$\bP^1\times\bP^1\times{\rm IGr}_\omega(2,V)$.

Again mark a line $\ell\subset\Pi$. For fixed $(L,\ell)$,
the choices of $\Pi$ form a $\bP^2$, jumping to a
$\bP^3$ when $\ell\subset\ker A(x)$ for some $x\in L$.
Thus the jump locus is again a $\bP^1$-bundle over $S$.
The two rulings of $Q$ induce genus-one pencils on $S$
whose fiber classes generate $\NS(S)\simeq U(3)$
very generally. The moduli dimension and period rank
drop to $28$ and $18$, respectively, with the same
description of the general period fiber,
which is again birational to an O'Grady $10$-fold.
\end{entry}

\begin{entry}{A Fano period and the double triquartic}\label{p20:e:tri-cyperiod}
For a general quadratic form $Q$ in six variables, consider the quasismooth
weighted Fano fourfold
\[
 Y_Q=\left\{ p_0^3+p_1^3+p_2^3+Q(z_0^3,z_0 p_0,
 z_1^3,z_1 p_1,z_2^3,z_2 p_2)=0\right\}
 \subset\bP(1,1,1,2,2,2).
\]
Let $s=(s_i)\in\mu_3^3$ act by $(z_i,p_i)\mapsto(s_i z_i,s_i^{-1}p_i)$
and put $\chi(s)=s_0s_1s_2$. The line $H^{3,1}(Y_Q)_\chi$
gives a period point in the Eisenstein ball quotient
$\Gamma\backslash \bB^{12}$ of \cite{p20:Ballproc}.

To see the proposed comparison, put $W=\bigoplus_{i=0}^2\Sym^3 V_i$ with
$\dim V_i=2$ and the $\SL(V_i)$-invariant symplectic form on each summand.
Choose bases $e_i,f_i$ of $V_i$ and write
$\ell_i'=\langle f_i\rangle$. In the dual frames
$(e_i^3,3e_i^2f_i)$ and $(f_i^3,-e_if_i^2)$,
the first two coordinates of
$(z_i e_i+(p_i/z_i)f_i)^3$ are $z_i^3,z_ip_i$.
Thus the graph of $dQ$ defines a Lagrangian
$L\subset W$ transverse to $K(\ell')$, where
$K(\ell)=\bigoplus_{i=0}^2\ell_i^2V_i$.
The determinant $F_L(\ell)$ of the pairing between $L$ and $K(\ell)$ has
tridegree $(4,4,4)$ in $(\bP^1)^3$.
Let $E=\bC/\bZ[\zeta_3]$ be the Fermat elliptic curve and
$X_L\coloneqq\{w^2=F_L(\ell)\}$ the singular Calabi--Yau threefold of \cite{p20:Ballproc}.
A correspondence induces an isomorphism
\[
 (H^{3,1}(Y_Q)_\chi\otimes H^{1,0}(E))(1)
 \simeq H^{3,0}(\wX_L),
\]
where $\wX_L$ is a resolution of $X_L$.

Modulo the three line stabilizers in $\SL_2$ and block permutations, $Q$
has $21-6=15$ parameters. Forgetting the lines $(\ell_0',\ell_1',\ell_2')\in (\bP^1)^3$
leaves the $12$ parameters
of $L\in {\rm LG}(6,W)$, modulo the
natural action of $S_3\ltimes \prod_{i=0}^2\SL(V_i)$.
By Torelli \cite{p20:Ballproc}, a very general period
determines $L$ up to the action of this group,
leaving the three
lines $\ell_i'$ free to vary in $(\bP^1)^3$.

Although the period is constant along (an open subset of) this $(\bP^1)^3$-fiber, the
monodromy on $H^4(Y_Q,\bC)_\chi$ is nontrivial. It acts
by $-1$ around the triquartic $F_L(\ell)=0$. Thus the
double cover trivializing the monodromy is birational
to $X_L$. Equivalently, the general period fiber admits
a natural compactification as the quotient stack
$[X_L/\iota]$, where $\iota$ is the
covering involution.
\end{entry}

\section{Hodge structures of K3 type with large transcendental rank}\label{p20:sec:rank}

For a weighted hypersurface $X$ of dimension $2k$, put
$V_X\coloneqq H^{2k}_{\rm prim}(X,\bQ)(k-1)$, using ordinary
cohomology. If $V_X$ is of K3 type, let $T_X$ be the smallest
rational Hodge substructure whose complexification contains
$V_X^{2,0}$. How large can $\rk T_X$ be in this circumstance?

Let  $X=(f=0)$ be well-formed and quasismooth of degree $d$ and weights $w_i$.
The Griffiths--Steenbrink formula \cite[{Thm.~4.3.2}]{p20:Dolgachev82} gives an identification
\[
 H^{2k-p,p}_{\rm prim}(X)\simeq (R_f)_{(p+1)d-\sum w_i},
 \qquad R_f=\bC[x_0,\ldots,x_{2k+1}]/(\partial_{x_i} f)
\]
with appropriate graded pieces of the Jacobian ring.
Compare to \cite{p20:BFMT21} for smooth Fano fourfolds and \cite{p20:BDFG25} for
$\sum w_i=2d$ with singular locus of dimension at most $1$. We allow
$2$-dimensional singular loci in the following discussion.

\begin{entry}{A census of $4$-folds and two rational examples of rank $26$}\label{p20:e:census5000}
Consider well-formed quasismooth $4$-folds of degree
$d\leq5000$ with $\sum w_i<2d$, $h^{4,0}=0$ and $h^{3,1}=1$.
Counting weights up to permutation, the monomial criterion
\cite[{Thm.~8.1}]{p20:IanoFletcher} and the Jacobian ring formula
give $2{,}378{,}978{,}117$ presentations. All but $1{,}037{,}657$ have two weights summing to $d$.
In these cases the general equation takes the form
$xy+f(z_0,z_1,z_2,z_3)=0$ after a change of coordinates.
Thus $X$ is rational and its transcendental Hodge structure
comes from the surface $(f=0)$ of geometric genus $1$,
cf.~\cite[{Prop.~3.2}]{p20:BDFG25}. In particular,
$\rk T_X\leq21$. The first five rows attain
$\rk T_X=26$ very generally. The last column counts
polynomial moduli and the last row is included
even though it is beyond
the $d\leq 5000$ cutoff.
\[
\begin{array}{r@{\quad}l@{\quad}c}
 d & (w_0,\ldots,w_5)&\dim (R_f)_d\\ \hline
1734 &(63,96,102,557,578,867)&6\\
3174 &(117,132,138,1019,1058,1587)&6\\
3468 &(63,192,204,1135,1156,1734)&6\\
4830 &(168,333,345,966,1499,1610)&3\\
4830 &(210,279,345,924,1517,1610)&3\\ \hline
5082 &(333,363,420,1583,1694,462)&3
\end{array}
\]
The computation for $d\leq 5000$ gives $202$ further rows of rank $24$ and ranks at most $22$ elsewhere. The count and bounds have not been independently verified.

Consider the first and last rows of the table.
In both cases, after
rescaling, the general equation has the following form:
\[
 x_4^3+x_0x_3^3+F(x_0,x_1,x_2,x_5)=0.
\]
Both fourfolds are rational. Indeed, putting $t=x_4/x_3$
gives
\[
 x_3^3=-\frac{F(x_0,x_1,x_2,x_5)}{t^3+x_0}.
\]
Since $3$ divides the weights of $t,x_0,x_1,x_2,x_5$
but not that of $x_3$, weighted scaling identifies the
three possible values of $x_3$.

The fourfold of degree $1734$ is Fano, with $h^{3,1}=1$
since $x_0^4x_1^2x_2^2x_3$ is the unique monomial of
weight $2d-\sum w_i=1205$. More surprisingly, the
fourfold of degree $5082$ has ample canonical class
$K_X=\cO_X(227)$, with no monomials of weight $227$.
Its rationality is made possible by the noncanonical
singularity at the $x_3$-vertex. Eliminating $x_0$ gives
a quotient singularity of type
$\frac1{1583}(111,363,420,462)$, where the weights sum
to $1356<1583$ \cite[{Thm.~4.11}]{p20:Reid87}.

When $t^3+x_0=F=0$, the coordinate $x_3$ varies freely.
The resulting rational curves are parametrized by the
triple cover
\[
 \pi\colon\Sigma=\{F(-t^3,x_1,x_2,x_5)=0\}
 \longrightarrow S=\{F(x_0,x_1,x_2,x_5)=0\},
 \qquad x_0=-t^3.
\]
The incidence correspondence identifies
\[
 V_X\simeq\ker\bigl(\pi_*\colon H^2(\Sigma,\bQ)
 \to H^2(S,\bQ)\bigr).
\]
This Hodge structure has Hodge numbers $(1,24,1)$.
The automorphism $x_4\mapsto\zeta_3x_4$ puts the two
period images, of dimensions $6$ and $3$, respectively,
in a $12$-ball defined by an Eisenstein lattice
of signature $(12,1)$.
We expect both families to realize the $\chi$-periods
of special Fano fourfolds $Y_Q$ of
Entry~\ref{p20:e:tri-cyperiod}, hence, up to a half twist,
the periods of the corresponding Calabi--Yau double
triquartics $X_L$ of \cite{p20:Ballproc}.
\end{entry}

\begin{question}
Is each of these $4$-folds $\mu_3$-equivariantly
birational to a fourfold $Y_Q$ of Entry~\ref{p20:e:tri-cyperiod}
with the same period, where $\mu_3$ acts on $Y_Q$ by
$(z_i,p_i)\mapsto(\zeta_3z_i,\zeta_3^{-1}p_i)$
for some $i\in \{0,1,2\}$?
\end{question}

\begin{entry}{Rank $30$ periods on elliptic surfaces}\label{p20:e:rank30}
Consider the isotrivial elliptic K3 surface
$S\colon y^2=x^3+t^3(t-1)^4$. It has fibers of type
${\rm I}_0^*$, ${\rm IV}^*$, ${\rm II}^*$ over $t=0,1,\infty$, respectively. Pull back
the elliptic fibration along a map
$\phi\colon\bP^1_u\to\bP^1_t$ of degree $144$ with ramification
profiles
\[
 2^{72},\qquad 3^{48},\qquad 5^{18}6^9
\]
over $0,1,\infty$, respectively, and one further simple branch
value. Let $Y$ be the relatively minimal elliptic
surface obtained by
this base change.

The first two ramification
profiles kill the monodromies of types
${\rm I}_0^*$ and ${\rm IV}^*$ \cite[{\S5.2, Table~3}]{p20:SchuettShioda}.
Over the ${\rm II}^*$ fiber at infinity, only the $18$
points of ramification
index $5$ give singular fibers, all of type
${\rm II}$. Thus $e(Y)=36$, $\chi(\cO_Y)=3$ and $b_2(Y)=34$.

Let $\pi\colon Y\dashrightarrow S$ be the induced map.
The fiber and zero section give two classes in $H^2(Y)$.
The rank $2$ lattice $\pi^*T(S)$ accounts for one of the two
holomorphic $2$-forms. The orthogonal complement $V(\phi)$ of
these four classes has Hodge numbers $(1,28,1)$.
A computer-assisted calculation singles out a
component of the Hurwitz space
isomorphic to $\bP^1$ minus $497$ points and predicts
$\rho(Y)=2$ very generally, with algebraic monodromy
$\SU(1,14)$ on $V(\phi)$ as the additional branch value varies in $\bP^1\setminus \{0,1,\infty\}$.
\end{entry}

\begin{entry}{Rank $24$ periods on elliptic surfaces}\label{p20:e:rank24}
Let $S\to\bP^1_t$ be a general member of the
$4$-dimensional family of elliptic K3 surfaces with
fibers of type ${\rm IV}^*$ and ${\rm II}^*$
over $0$ and $\infty$, respectively, and six further
fibers of type ${\rm I}_1$.
As in Entry~\ref{p20:e:rank30}, pull back the elliptic
fibration along a map
$\phi\colon\bP^1_u\to\bP^1_t$, this time given by
\[
 t=u^2(u+\lambda)^3.
\]
The additional simple branch value supplies a fifth
moduli parameter.

Over the ${\rm IV}^*$ fiber, the points of ramification
indices $2$ and $3$ give a fiber of type ${\rm IV}$
and a smooth fiber, respectively. Over the ${\rm II}^*$
fiber we get a fiber of type ${\rm II}$. Thus the
relatively minimal pullback $Y$ has singular fibers
${\rm IV}$, ${\rm II}$, $30{\rm I}_1$ and again
$\chi(\cO_Y)=3$ and $b_2(Y)=34$.

Very generally $\rho(S)=16$ and $\rho(Y)=4$.
For the induced map $\pi\colon Y\dashrightarrow S$,
the orthogonal complement $T(\phi)$ of $\pi^*T(S)$ in $T(Y)$
has Hodge numbers $(1,22,1)$. Its period map has
rank $5$, with connected algebraic monodromy
${\rm SO}(2,22)$. The same periods arise from the primitive middle
cohomology of Fano fourfolds of degree $105$ in
$\bP(15,16,21,25,30,35)$.

It is possible to collide
the six type ${\rm I}_1$ fibers in pairs,
to form three type ${\rm II}$ fibers. This gives a
$3$-dimensional family of isotrivial elliptic surfaces,
whose periods lie in an Eisenstein $11$-ball.
\end{entry}

\begin{question} Can larger geometric families, extending
the periods realized by Entries \ref{p20:e:rank30} or 
\ref{p20:e:rank24} be found, whose period map dominates
the relevant ball quotient?
\end{question}

\section{Miscellanea}\label{p20:sec:misc}

\begin{entry}{An O'Grady $6$-fold of projectivities with $12$ tangencies}\label{p20:e:z3-kummer12}
Let $A\to K\subset\bP^3$ be the Kummer map of a
very general principally polarized abelian surface $(A,\Theta)$.
Consider the locus of projectivities $M\in\PGL_4(\bC)$ for which
$K\cap M^{-1}K$ is an integral curve avoiding the singularities
of both quartics, with precisely $12$ ordinary nodes and no
other singularities. The naive dimension count gives
$15-12=3$, one condition per tangency. Remarkably, this locus
has a $6$-dimensional component birational to O'Grady's
$6$-fold \cite{p20:z3OG03}.
\end{entry}

\begin{entry}{Rigid hyperholomorphic bundles of every odd rank}\label{p20:e:hyperhol}
A preliminary argument suggests that for any polarization
$h$ on a projective eightfold $X$ of ${\rm K3}^{[4]}$-type
orthogonal to no algebraic class of square $-4$, there
exist rigid $h$-stable hyperholomorphic bundles of every
odd rank $r\geq3$.

For a very general cubic fourfold, flop the zero section
of the LSV intermediate Jacobian fibration.
By \cite[{Thm.~4.1}]{p20:Sacca}, the strict transform of the
relative theta divisor contracts onto a variety birational
to the eightfold of Lehn--Lehn--Sorger--van Straten
\cite[{Thm.~B}]{p20:LLSvS}. We expect that deforming this
contraction gives a $\bP^1$-bundle
$p\colon E\to X$ as a smooth divisor of Beauville square
$-2$ on a manifold $Y$ of ${\rm OG}_{10}$-type.
A single such $\bP^1$-bundle supplies all odd ranks. Indeed, for any $j\geq1$,
put
\[
 \cV_j\coloneqq p_*\cO_E(-jK_{E/X}).
\]
These are the bundles associated to the irreducible
representations of $\PGL_2$ on
$H^0(\bP^1,\cO(2j))$, of dimension $2j+1$.
The Beauville--Bogomolov form $q_X$ on $H^2(X,\bQ)$
induces a dual quadratic form on $H_2(X,\bQ)$, giving in turn an element
$q_X^\vee\in\Sym^2 H^2(X,\bQ)\subset H^4(X,\bQ).$
One computes
\[
 c_1(\cV_j)=0,\qquad
 c_2(\cV_j)=\tfrac16j(j+1)(2j+1)
 (6q_X^\vee-4c_2(X)).
\]

These classes are invariant under the quaternionic action,
so slope stability implies hyperholomorphicity
\cite[{Thm.~2.5}]{p20:VerbHyp}. Moreover, $c_2(\cV_j)$ is never
proportional to $c_2(X)$, ruling out a construction from
representations of the holonomy group of $X$.
\end{entry}

\begin{entry}{A compact unirational $5$-ball quotient from $I$-surfaces}\label{p20:e:quintic5ball}
Consider the $5$-parameter family of surfaces
$X\subset\bP(1,1,2,5)$ given by
\[
 w^2=x^{10}+y^{10}+z^5+a_0x^5y^5
 +x^2yz(a_1x^5+a_2y^5)+a_3x^4y^2z^2+a_4xy^3z^3.
\]
The smooth members are $I$-surfaces, i.e., minimal surfaces of
general type with $(K^2,p_g,q)=(1,2,0)$
\cite[{Thm.~3.3(i)}]{p20:FPR}. They admit an automorphism
\[
 g\colon(x,y,z,w)\mapsto(\zeta_5 x,y,\zeta_5^{-2}z,w).
\]
The holomorphic $2$-forms corresponding to $x$, $y$ have eigenvalues
$1$, $\zeta_5^{-1}$ under $g$, respectively. Thus the orthogonal complement
$V\coloneqq (H^2(X,\bQ)^{g=1})^\perp$
of the invariant classes is of K3 type. It has Hodge numbers
$(1,22,1)$ and very general endomorphism field $K=\bQ(\zeta_5)$.

The associated Hermitian form over $K/\bQ(\sqrt5)$ is
$\langle\tfrac{1+\sqrt5}{2}\rangle\oplus\langle-1\rangle^{\oplus5}$.
At one real place it has signature $(1,5)$, giving a $5$-ball.
At the other real place, it is negative definite. Hence there is an associated compact arithmetic ball quotient.
A Jacobian ring calculation shows that $a_0,a_1,a_2,a_3,a_4$
are local period coordinates at the weighted Fermat hypersurface.
The period map is thus a dominant
rational map from $\bP^5$ to the compact ball quotient.
\end{entry}

\begin{entry}{A non-Hecke correspondence of degree $34{,}425$ on $\cA_4$}\label{p20:e:z3-34425}
Let $(A,\Theta)$ be a very general principally polarized abelian fourfold
with smooth symmetric theta divisor. We construct from it
a finite collection of abelian fourfolds, all non-isogenous to $A$.

First, take $0\neq\eta\in A[2]\simeq A^\vee[2]$ and pull
$\Theta$ back along the corresponding degree-$2$ isogeny.
This gives an \'etale double cover $X_\eta\to\Theta$
\cite[{\S2.2}]{p20:z3CC}. A lift of negation on $A$ splits the
anti-invariant part $H^3(X_\eta,\bQ)^-$ for the deck
involution into two eigenspaces. One contains the unique
anti-invariant holomorphic $3$-form and has Hodge numbers
$(1,7,7,1)$. The other, $W_\eta$, has Hodge numbers
$(0,4,4,0)$. Thus $W_\eta(1)$ gives an abelian fourfold up to isogeny.

On the integral lattice $\Lambda_\eta$ in $W_\eta$ modulo
torsion, half of the negated cup product is a polarization of type $(1,2,2,2)$.
Now choose a Lagrangian in the discriminant group
$\Lambda_\eta^\vee/\Lambda_\eta\simeq\eta^\perp/\eta$,
which is a symplectic space of dimension $6$ over $\bF_2$. Each of
the $(2+1)(4+1)(8+1)=135$ choices gives a unimodular
overlattice, hence a principally polarized fourfold in
this isogeny class. The predicted
degree of the resulting irreducible correspondence
is $(2^8-1)\cdot135=34{,}425$.

Very generally the outputs are distinct and fall into $255$
isogeny classes, one per $\eta$. No such isogeny class
contains $A$, so the
correspondence cannot be Hecke.

\begin{sloppypar}
We expect a stronger form of independence. Mark $A[2]$ and
put $W_0=H^1(A,\bQ)(-1)$ with lattice $\Lambda_0=H^1(A,\bZ)(-1)$.
Although all $256$ systems vary over the same $10$ parameters,
their joint monodromy should have finite index in
$\prod_{\eta\in A[2]}\Sp(\Lambda_\eta)$. Thus, up to finite
index, one should be able to realize
any symplectic transformation on one
factor while fixing the others.
\end{sloppypar}
\end{entry}

\begin{aistatement}This document was initially generated by
instructing AI to find interesting geometric
constructions from the 
data generated during the Jane Street Math+AI Workshop.
In many but not all cases,
a second AI model acted as
referee for the proof artifacts, 
seeing only the statement and the 
proposed proof. 
Some arguments
underwent several such reviews, but these checks do not constitute human peer
review.

It was subsequently human-edited and significantly
reduced in length, both for clarity
of exposition and mathematical taste.
\end{aistatement}

\contributoraddress{Philip Engel}{University of Illinois Chicago}
\contributoraddress{James Hotchkiss}{Columbia University}
\contributoraddress{Kimoi Kemboi}{Princeton University}
\contributoraddress{Lisa Marquand}{Rutgers University}
\contributoraddress{Alexander Perry}{University of Michigan}
\contributoraddress{Stefan Schreieder}{Leibniz University Hannover}
\end{piece}

\begin{piece}{p19}
\contributionbookmark{Cubic fourfolds, lines, and Kuznetsov components}
\contribution{Cubic fourfolds, lines, and Kuznetsov components}{Kimoi Kemboi and Lisa Marquand}{Kimoi Kemboi and Lisa Marquand}{Cubic fourfolds, lines, and Kuznetsov components}
\begin{abstract}
    We investigate the relationship between the birational geometry of a cubic fourfold, its Kuznetsov component, and its Fano variety of lines.
    We show that Fourier--Mukai partnership is preserved under specialization in smooth families and use recent work of Baji to exhibit nonbirational cubic fourfolds with isomorphic Fano varieties of lines.
    We prove that the Kuznetsov component determines the birational class of the Fano variety of lines whenever the rank of the lattice of algebraic classes is at least thirteen, and that this bound is sharp.
    Finally, we give two ways of recovering this birational class, one by blowing up a point on the cubic and the other by adjoining a single exceptional object to its Kuznetsov component.
\end{abstract}

\section{Introduction}

Given two smooth cubic fourfolds, when are they birational?
This question is closely related to the classical problem of determining which cubic fourfolds are rational.
Two influential approaches to the latter problem are due to Hassett \cite{p19:hassett} and Kuznetsov \cite{p19:Kuznet}, using Hodge theory and derived categories, respectively. 
Central to both is the question of whether a cubic fourfold has an associated K3 surface.

Let $X \subset \bP^5$ be a smooth cubic fourfold over $\bC$, and let $\DCoh(X)$ denote the bounded derived category of coherent sheaves on $X$. 
The \emph{Kuznetsov component} of $X$, denoted $\ku(X)$, is the full subcategory of $\DCoh(X)$ consisting of objects $E$ that receive no nonzero maps in any degree from the line bundles $\cO_X, \cO_X(1), \cO_X(2)$.
We say that $\ku(X)$ is \emph{geometric} if $\ku(X) \simeq \DCoh(S)$ for some K3 surface $S$.
By \cite{p19:AT14} and \cite[{Cor.~29.7}]{p19:MR4292740}, this is equivalent to $X$ admitting an associated K3 surface in the sense of Hassett. 
Motivated by the known examples of rational cubic fourfolds at the time, Kuznetsov made the following conjecture \cite[{Conj.~1.1}]{p19:Kuznet}.

\begin{conjecture}[Kuznetsov] \label{p19:conj:Kuz}
    A smooth cubic fourfold $X$ is rational if and only if $\ku(X)$ is geometric.
\end{conjecture}

We say that two cubic fourfolds $X$ and $Y$ are \emph{Fourier--Mukai (FM) partners} if there is a $\bC$-linear exact equivalence $ \ku(X) \simeq \ku(Y)$.
Kuznetsov's conjecture predicts that every FM partner of a rational cubic fourfold is also rational.
Huybrechts {\cite[{Conj.~7.3.21}]{p19:Huybrechtscubicsbook}} proposed the following generalization.

\begin{conjecture}[Huybrechts]\label{p19:conj:FMimpliesBE}
    Fourier--Mukai partners are birational.
\end{conjecture}

A geometric counterpart to Huybrechts' conjecture arises from the variety $F(X)$ of lines in $X$.
By a theorem of Kemboi and Segal \cite[{Thm.~A}]{p19:KS25}, there is an equivalence
$\DCoh(F(X))\simeq\Sym^2(\ku(X))$. 
Together with a recent result of Guo and Zhang \cite[{Cor.~1.2}]{p19:GZ}, this gives
\[
    \ku(X)\simeq\ku(Y)
    \quad\Longleftrightarrow\quad
    \DCoh(F(X))\simeq\DCoh(F(Y)).
\]
In particular, since birational projective hyperk\"ahler fourfolds of $\mathrm{K3}^{[2]}$-type are derived equivalent \cite{p19:N03,p19:K02}, cubic fourfolds with birational Fano varieties of lines are FM partners. 
Thus, Conjecture~\ref{p19:conj:FMimpliesBE} implies the following conjecture of Brooke, Frei, and Marquand \cite[{Conj.~1.2}]{p19:BFM}.
\begin{conjecture}[BFM Conjecture] \label{p19:conj:BFimpliesBE}
    Let $X$ and $Y$ be smooth cubic fourfolds. If $F(X)$ and $F(Y)$ are birational, then $X$ and $Y$ are birational.   
\end{conjecture}

A very general cubic fourfold has no nontrivial FM partners \cite[{Thm.~1.5(i)}]{p19:Hu}.
Thus Conjectures \ref{p19:conj:FMimpliesBE} and \ref{p19:conj:BFimpliesBE} are only interesting for \textit{special} cubic fourfolds. 
Recall that the lattice $A(X) := H^4 (X, \bZ) \cap H^{2,2}(X)$ of algebraic classes of a cubic fourfold $X$ always contains the square $h^2$ of the hyperplane class. 
Following Hassett \cite[{Thm.~1.0.1}]{p19:hassett}, we say that $X$ is \textit{special} if $A(X)$ contains a saturated rank two sublattice of discriminant $d$ containing $h^2$.
The locus of such cubics forms an irreducible divisor $\cC_d$ in the moduli of smooth cubic fourfolds whenever $d>6$ and $d\equiv 0, 2 \pmod 6$, and is empty otherwise. 

\begin{remark}
    Alas, all three conjectures turn out to be false!
    \begin{enumerate}
        \item OpenAI \cite{p19:OpenAIHuy} recently claimed that there is a $d_0$ such that for every $d > d_0$ for which $\cC_d$ parametrizes cubic fourfolds with an associated K3 surface, the very general member of $\cC_d$ is irrational. 
        This gives counterexamples to the converse of Conjecture \ref{p19:conj:Kuz}, but the bound $d_0$ is ineffective. 
        Their arguments also imply that any rational cubic fourfold does indeed have an associated K3 surface (see also \cite{p19:Gu}).
        \item Even more recently, Baji \cite{p19:Baji} claims to have constructed arbitrarily large collections of pairwise nonbirational Fourier--Mukai partners, disproving Conjecture \ref{p19:conj:FMimpliesBE}.
        Again, the bound on the discriminant is ineffective.
        \item It is perhaps less clear why the examples of \cite{p19:Baji} should also provide counterexamples to Conjecture \ref{p19:conj:BFimpliesBE}. 
        Indeed, FM partners need not have birational Fano varieties of lines \cite[{Thm.~6.1}]{p19:BFM}. 
        We will show in Section \ref{p19:S:BFM_counterex} that infinitely many of their counterexamples can be chosen to have isomorphic Fano varieties of lines, hence disproving Conjecture \ref{p19:conj:BFimpliesBE}.
    \end{enumerate} 
\end{remark}

This article grew out of our experiments with the AI systems at the Jane Street Math+AI Workshop.
We began with the perhaps ambitious goal of resolving Huybrechts' conjecture.
While we did not succeed, our investigations led to a number of interesting observations that we thought were worth sharing. 
In view of the counterexamples mentioned above, our guiding question throughout is the following.

\emph{ What does the Kuznetsov component of a cubic fourfold still remember about the geometry of the cubic and its Fano variety of lines?}

\subsection*{Outline}
We begin by characterizing FM partners in terms of
their transcendental lattices
(Proposition~\ref{p19:lem:FM_transcendental}).
As a first application, we show that FM partnership
is preserved under specialization
(Theorem~\ref{p19:thm:specialization}).

In Theorem~\ref{p19:prop:bir}, we establish a partial
converse to Huybrechts' conjecture by showing that
birational cubic fourfolds with nongeometric
Kuznetsov components are FM partners.
We then prove the remaining ingredient needed to
disprove Conjecture~\ref{p19:conj:BFimpliesBE}
(Proposition~\ref{p19:prop:pell} and
Corollary~\ref{p19:cor:BFM}).

Turning to the Fano variety of lines, we show in
Theorem~\ref{p19:thm:rank13} that its birational class
is determined by the Kuznetsov component whenever
$\rk A(X)\geq 13$.
Perhaps surprisingly, in rank twelve there exist
arbitrarily large collections of FM partners with
pairwise nonbirational Fano varieties of lines,
even when their Kuznetsov components are geometric
(Proposition~\ref{p19:prop:rank12}).

Finally, we give two ways of recovering the birational
class of the Fano variety of lines, one by blowing up
a point on the cubic (Theorem~\ref{p19:prop:points})
and the other by adjoining a single exceptional
object to its Kuznetsov component
(Theorem~\ref{p19:thm:clifford}).

\subsection*{Notation and conventions}
Let $Z$ be a smooth projective variety over $\bC$, and let $\cA \subset \DCoh(Z)$ be an admissible subcategory. 
By work of Perry \cite[{Prop.~5.4}]{p19:P22}, the topological $K$-group $K_0^{\rm top}(\cA)$ has a natural weight zero Hodge structure and an Euler pairing $\chi$.
For a cubic fourfold $X$, the \emph{Addington--Thomas lattice} is
\[
    \widetilde{H}_X := K_0^{\mathrm{top}} (\ku(X))(-1)
\]
endowed with the pairing $(-,-) = - \chi(-,-)$.
This is an even unimodular lattice of signature $(4,20)$, abstractly isomorphic to $\widetilde{\Lambda} = U^{\oplus 4} \oplus E_8(-1)^{\oplus 2}$,
and equipped with a weight two Hodge structure of K3 type. 
We denote its algebraic part by $N_X:= \widetilde{H}_X \cap \widetilde{H}^{1,1}_X$.

Let $\ell \subset X$ be a line and let $\mathrm{pr}_X$ denote the left adjoint to the inclusion $\ku(X) \subset \DCoh(X)$. 
The classes
\begin{equation}
    \lambda_i := \left[ \mathrm{pr}_X (\cO_\ell(i)) \right] \qquad i = 1,2,
\end{equation}
are independent of the choice of the line $\ell$ and generate a distinguished copy of $A_2 \subset N_X$ with Gram matrix 
\begin{equation}
     \begin{pmatrix}
        2 & -1\\
        -1 & 2
    \end{pmatrix}. \label{p19:eq:gram_matrix_A_2}
\end{equation}
By \cite[{Prop.~2.3}]{p19:AT14} and \cite[{Prop.~7}]{p19:addington}, we have Hodge isometries
\[
A_2^\perp \simeq H^4_{\mathrm{prim}} (X, \bZ) (1), \qquad \lambda_1^\perp \simeq H^2 (F(X), \bZ), \qquad N_X^{\perp} \simeq T(X)(1),
\]
where $T(X) := A(X)^\perp \subset H^4 (X, \bZ)$
is the transcendental lattice of $X$.

For an integral lattice $L$, we denote by
$D(L)=L^\vee/L$ its discriminant group, equipped with
the induced bilinear form and, when $L$ is even,
the induced quadratic form.

\section{Fourier--Mukai partners and the transcendental lattice}\label{p19:subsec:FM_partner_transcendental}

We begin with the following key observation which we will use throughout the article.

\begin{proposition}\label{p19:lem:FM_transcendental}
Two smooth cubic fourfolds $X$ and $Y$ are Fourier--Mukai partners if and only if there exists a Hodge isometry $T(X) \simeq_{\mathrm{Hdg}} T(Y).$
\end{proposition}

\begin{proof}
An equivalence $\ku(X) \simeq \ku(Y)$ is induced by a Fourier--Mukai kernel \cite[{Thm.~1.3}]{p19:LPZ}, so it induces a Hodge isometry of the Addington--Thomas lattices by \cite[{Prop.~3.4}]{p19:Hu}, and hence of their transcendental parts.

For the converse, suppose we have a Hodge isometry $\varphi \colon T(X)(1) \xrightarrow{\sim} T(Y)(1).$
By the derived Torelli theorem of Guo and Zhang \cite[{Thm.~1.1}]{p19:GZ}, it suffices to extend $\varphi$ to an orientation preserving Hodge isometry of the Addington--Thomas lattices. 
For this, we follow the argument in the proof of \cite[{Prop.~6.1}]{p19:GZ}.

Since $\widetilde{H}_X$ is unimodular, we have a natural anti-isometry of discriminant forms
\[
    \gamma_X \colon D(N_X)
    \xrightarrow{\sim} D(T(X)(1))
\]
and similarly for $Y$.
Thus, by \cite[{Sect.~1.4}]{p19:Nik}, it suffices to find an isometry $\psi\colon N_X\xrightarrow{\sim}N_Y$ inducing the isometry of discriminant forms $\gamma_Y^{-1}\circ\overline{\varphi}\circ\gamma_X$.

Let $n=\rk N_X=\rk N_Y$. If $n=2$, then $N_X\simeq N_Y\simeq A_2$ and every isometry of the discriminant forms is induced by $\pm\id$.

Suppose that $n\geq 3$. Then $N_X, N_Y$ are indefinite of signature $(2,n-2)$. 
Write $d_1\mid\cdots\mid d_n$ for the invariant factors of a Gram matrix of $N_X$. 
Since $N_X$ contains a primitive copy of $A_2$, we may choose a basis such that the corresponding Gram matrix contains the block \eqref{p19:eq:gram_matrix_A_2}. 
It follows that $d_1=1$ and $d_2\mid 3$. 
By \cite[{Chap.~VIII, Cor.~7.8(1)}]{p19:MM}, the lattice $N_X$ is uniquely determined by its signature and discriminant form, and the natural map
\[
    O(N_X)\longrightarrow O(D({N_X}))
\] 
is surjective. 
Thus the desired isometry $\psi$ exists.

Consequently, $\psi\oplus\varphi$ extends to a Hodge isometry $\widetilde H_X \cong \widetilde H_Y$.
Composing with a reflection in a root of $A_2$ if necessary, we may assume that this isometry is orientation-preserving \cite[{Lemma~2.3}]{p19:Hu} as desired.
\end{proof}

\subsection{Specialization of Fourier--Mukai partners}
As a first application, we obtain an analog of Kontsevich and Tschinkel's specialization theorem for birationality \cite[{Thm.~1}]{p19:KT19}.

\begin{theorem}
    \label{p19:thm:specialization}
    Let $\cX, \cY\to B$ be two smooth projective families of cubic fourfolds over a smooth connected complex algebraic variety $B$. 
    Suppose that $X_b$ and $Y_b$ are Fourier--Mukai partners for very general $b\in B$. Then they are Fourier--Mukai partners for every $b$.
\end{theorem}
\begin{proof}
    As we saw in the proof of the preceding proposition, two cubics are FM partners if and only if their Addington--Thomas lattices are Hodge isometric. 
    By \cite[{Prop.~5.7, Ex.~6.7}]{p19:P22}, the Addington--Thomas lattices of the fibers of $\cX, \cY\to B$ form integral variations of Hodge structure of weight two over $B$.
    After passing to a universal cover $p \colon \widetilde B \to B$ and trivializing the local systems, we obtain holomorphic period maps $\cP_X, \cP_Y \colon \widetilde B \to \bP(\widetilde \Lambda_\bC)$.

    For each isometry $g\in O(\widetilde \Lambda)$, the locus 
    \[
    Z_g=\{b\in \widetilde{B} \mid g\cP_X(b)=\cP_Y(b)\}
    \]
    is a closed analytic subset of $\widetilde B$. 
    Since $Z_g$ is the locus where $g$ is a Hodge isometry, $\bigcup_g Z_g$ is the inverse image under $p$ of the Fourier--Mukai locus in $B$. 
    By assumption, there are countably many proper closed algebraic subsets $D_i\subset B$ such that 
    \[
    \widetilde{B}=\bigcup_{g\in O(\widetilde \Lambda)}Z_g\cup \bigcup_{i\in \mathbb{N}} p^{-1}(D_i).
    \]
    Since $O(\widetilde \Lambda)$ is countable and every proper closed analytic subset of a connected complex manifold has empty interior, the Baire category theorem implies that $Z_g=\widetilde{B}$ for some $g\in O(\widetilde\Lambda).$
    
\end{proof}

\section{Birationality of cubic fourfolds}

\subsection{A partial converse to Huybrechts' Conjecture}

The converse of Huybrechts' conjecture is false for a simple reason. 
A cubic fourfold has only finitely many FM partners up to isomorphism \cite[{Thm.~1.1}]{p19:Hu}, whereas rational cubic fourfolds occur in positive dimensional families. 
But are birational irrational cubic fourfolds necessarily FM partners? 
We give a partial answer.

\begin{theorem}\label{p19:prop:bir}
Let $X$ and $Y$ be birational smooth cubic fourfolds.
If $\ku(X)$ is nongeometric, then $X$ and $Y$ are Fourier--Mukai partners.
\end{theorem}

\begin{proof}
By Proposition~\ref{p19:lem:FM_transcendental}, it suffices to show
that $T(X)\simeq_{\mathrm{Hdg}}T(Y)$.

Consider a weak factorization of a birational map $f\colon X\dashrightarrow Y$ into blowups and blowdowns along smooth connected centers \cite[{Thm.~0.1.1}]{p19:AKMW}.
Throughout the proof, we consider integral cohomology modulo torsion.
For a smooth projective surface or fourfold $V$, we denote by $T(V)$ the orthogonal complement of the integral Hodge classes in its middle cohomology.

The blowup formula gives an integral Hodge isometry
\[
    \Phi\colon T(X)\oplus\bigoplus_{i\in I}T(S_i)(-1)
    \xrightarrow{\sim}
    T(Y)\oplus\bigoplus_{j\in J}T(S_j)(-1),
\]
where the $S_i$ and $S_j$ are the surface centers of the blowups and blowdowns, respectively.
Here we omit the surfaces with vanishing geometric genus.

The key observation is that $\Phi$ identifies $T(X)$ with an entire summand on the right hand side. 
We adapt here an argument of \cite[{Lem.~3.8}]{p19:OpenAIHuy}, originally used to study the rationality problem for cubics. 
While the classical blowup formula tells us that blowing up a surface adds its entire transcendental lattice, it is much less clear that a subsequent blowdown must remove one of these summands. 
The remarkable idea here is to use Gromov--Witten invariants to distinguish the summands.

For each fourfold $V$ appearing in the weak factorization, consider the subalgebra $G_V\subseteq\operatorname{End}_{\mathrm{Hdg}}(T(V)_{\bQ})$ of \cite[{Def.~3.2}]{p19:OpenAIHuy}.
Since $V$ is rationally connected, by \cite[{Prop.~6}]{p19:Gu} this algebra is generated by the endomorphisms $A$ defined by
\[
    (Au, v) = \langle u,v,\gamma_1, \ldots, \gamma_n \rangle ^V_{0,\beta},
\]
where $u,v \in T(V)_\bQ$, the $\gamma_i$ are rational Hodge classes, and $\beta$ ranges over numerical curve classes.
It turns out that blowing up a surface $S$ with positive geometric genus gives the decomposition
\[
    G_{\textrm{Bl}_SV} = G_V \times \bQ,
\]
where the additional factor acts by scalars on $T(S)_\bQ(-1)$ and trivially on $T(V)_\bQ$ \cite[{Thm.~3.3}]{p19:OpenAIHuy}.
Thus, conjugating by $\Phi$ induces an isomorphism
\[
    G_X\times\prod_{i\in I}\bQ
    \xrightarrow{\sim}
    G_Y\times\prod_{j\in J}\bQ.
\]

Recall that $T(X)_{\bQ}$ and $T(Y)_{\bQ}$ are simple Hodge structures, since $h^{3,1}(X)=h^{3,1}(Y)=1$ and neither transcendental lattice contains any nonzero Hodge classes.
In particular, $G_X$ and $G_Y$ have no nontrivial idempotents.
Thus, the primitive idempotents of the above algebras are precisely the projectors onto the summands.
Since conjugation by $\Phi$ permutes these idempotents, it identifies entire summands over $\bQ$, and hence also over $\bZ$ by saturation.

Now suppose that $T(X)\not\simeq_{\mathrm{Hdg}}T(Y)$. 
Then $T(X)\simeq_{\mathrm{Hdg}}T(S_j)(-1)$ for some $j\in J$.
It follows that $S_j$ has geometric genus one, so by \cite[{Thm.~1(i)}]{p19:Mo}, there exists a projective K3 surface $\Sigma$ such that
\[
T(X)\simeq_{\mathrm{Hdg}}T(S_j)(-1) \simeq_{\mathrm{Hdg}}T(\Sigma)(-1).
\]
In particular, $X$ has an associated K3 surface by \cite[{Thm.~1}]{p19:addington}, contradicting our assumption.
Thus $T(X)\simeq_{\mathrm{Hdg}}T(Y)$ as desired.
\end{proof}

\subsection{Failure of the BFM Conjecture} \label{p19:S:BFM_counterex}

We now turn to the counterexamples to Huybrechts'
conjecture constructed by Baji \cite{p19:Baji}.
The following proposition is independent of Baji's
nonbirationality result, which we use only in the
subsequent corollary.

\begin{proposition}\label{p19:prop:pell}
Let $p,q$ be distinct primes congruent to $-1$ modulo $24$ and put $d=2pq$. Let $X\in\cC_d$ be very general and $Y$ its unique nontrivial FM partner \cite[{Thm.~1.1}]{p19:FL25}.
Then $F(X)$ and $F(Y)$ are birational.
Moreover, if either prime is congruent to $\pm1$ modulo $5$, then $F(X)\simeq F(Y)$.
\end{proposition}

\begin{proof}
Let $T:=NS(F(X))^\perp$, and define $T'$ similarly for $Y$.
The Abel--Jacobi map gives a Hodge isometry $T \simeq T(X)(1)$.
Applying Proposition~\ref{p19:lem:FM_transcendental}, we obtain a Hodge isometry $f\colon T\to T'$.
By birational Torelli \cite[{Thm.~1.3, Lem.~9.2}]{p19:Mar}, it suffices to extend $f$ to a Hodge isometry of the second cohomology lattices of the Fano varieties of lines.
    
Choose a basis $h^2, S$ of $A(X)$ with $(h^2,S)=1$ and $S^2=(d+1)/3$.
Note that $\frac{3S-h^2}{d}$ generates the discriminant group $D(A(X)).$ 
It follows from the unimodularity of $H^4(X,\bZ)$ that there exists a generator $[t]\in D(T(X))$ such that $\frac{3S-h^2}{d}+t\in H^4(X,\bZ).$
Since $A(Y)$ also has rank $2$ and discriminant $d$, we may choose a similar basis for $A(Y)$. 
We use primes to denote the corresponding classes and lattices for $Y$.

Under the Abel--Jacobi isomorphism, denote the images of $h^2, S$ by $g,s$ respectively, where $g$ is the Pl\"ucker class in $H^2(F(X),\bZ)$. 
Putting $\lambda=3s-g$, we have
$$N:=\NS(F(X))=\langle g,s\rangle,\qquad
  g^2=6,\quad (g,\lambda)=0,\quad \lambda^2=-6pq.$$
We continue to denote the image of $t$ under the Abel--Jacobi map by $t$. 
We thus obtain an integral class
$$\frac{\lambda}{d}+t\in H^2(F(X),\bZ).$$ 
Since $|\det N|=2d$ and $|\det T|=d$, the sublattice
$N\oplus T$ has index $d$ in $H^2(F(X),\bZ)$.
Hence
\[
 H^2(F(X),\bZ)=(N\oplus T)+\bZ\left(\frac{\lambda}{d}+t\right).
\]

The isometry $f\colon T\to T'$ induces an isomorphism $\bar f \colon D(T)\to D(T')$. 
Write $\bar f[t]=u[t']$ for some element $u\in (\bZ/d\bZ)^\times$. 
Since
\[
    t^2\equiv (t')^2\equiv\frac{3}{d}\pmod{\bZ},
\]
we have $u^2\equiv1\pmod d$.
If $u\equiv\pm1\pmod d$, then, after replacing $f$
by $-f$ if necessary, $f$ glues with the isometry
\[
 A(X)\longrightarrow A(Y),\qquad
 h^2\longmapsto (h')^2,\quad S\longmapsto S'
\]
to give a Hodge isometry $H^4(X,\bZ)\simeq H^4(Y,\bZ)$
preserving the square of the hyperplane class.
By cubic Torelli \cite{p19:V,p19:Verr}, this contradicts
$X\not\simeq Y$. Thus $u$ has opposite signs modulo
$p$ and $q$, i.e.,  $u$ is congruent to $1$ modulo one prime
and $-1$ modulo the other.

We now return to the Fano varieties of lines.
To extend $f$ to a Hodge isometry of the second
cohomology lattices, it suffices to find an isometry
$\gamma\colon N\to N'$ satisfying
\[
    \gamma\left(\frac{\lambda}{d}\right)
    \equiv u\frac{\lambda'}{d}\pmod{N'}.
\]
Crucially, we are free to choose the image of the Pl\"ucker class $g$. 
We seek an isometry of the form $\gamma(g)=ag'+b\lambda'$ for some $a,b\in\bZ$. The condition $\gamma(g)^2=6$ gives the Pell equation
\[
    a^2-Db^2=1,
\]
where $D=pq$.
Let $(a,b)$ be its fundamental positive solution. 
We claim that $a$ also has opposite signs modulo $p$ and $q$.
Since $D\equiv1\pmod4$, $b$ is even and the coprime integers
$(a-1)/2$ and $(a+1)/2$ have product $D(b/2)^2$.
If $a\equiv1\pmod D$, they are of the form $Dw^2,v^2$,
giving a smaller solution $(v,w)$ to the Pell equation.
If $a\equiv-1\pmod D$, they are of the form $v^2,Dw^2$,
which is impossible since $-1$ is a nonsquare modulo $p$.
Since $a$ and $u$ are both odd, replacing $f$ by $-f$ if necessary, we have
$a\equiv u\pmod d$.
The isometry
\[
 \gamma\colon g\longmapsto ag'+b\lambda',\qquad
 \lambda\longmapsto Db g'+a\lambda'
\]
satisfies
\[
 \gamma(s)=\frac{(D-1)b}{3}g'+(a+b)s',
 \qquad
 \gamma(\lambda/d)=\frac b2g'+a\lambda'/d.
\]
Since $D\equiv1\pmod3$, the first equality, applied also to $\gamma^{-1}$, shows that $\gamma(N)=N'$. The second shows that
$\gamma\oplus f$ extends to an integral Hodge isometry
of the second cohomology lattices, proving birationality.

Finally, suppose, without loss of generality, that $p\equiv\pm1\pmod5$. A wall of the ample cone of $F(Y)$ would give a class $(xg'+y\lambda')/3$ of square $-2$ or $-10$ \cite[{Theorem~5.1}]{p19:DM}, hence $x^2-Dy^2=-3$ or $-15$.
Neither equation has a solution modulo $p$, since $\left(\frac{-3}{p}\right)=-1$ and $\left(\frac5p\right)=1$.
Thus $\gamma(g)$ is ample, as $(\gamma(g),g')=6a>0$, and the result follows by Torelli.

\end{proof}

\begin{corollary}\label{p19:cor:BFM}
For infinitely many discriminants $d$, a very general
$X\in\cC_d$ admits a nonbirational FM partner $Y$
such that $F(X)\simeq F(Y)$.
In particular, Conjecture~\ref{p19:conj:BFimpliesBE} is false.
\end{corollary}

\begin{proof}
Take $k=2$ in \cite[{Theorem~1.1}]{p19:Baji}. In the proof
of \cite[{Proposition~2.5}]{p19:Baji}, enlarge the finite set
of primes $\Sigma$ to include $5$ before applying
\cite[{Lemma~2.6}]{p19:Baji}. The primes $p,q$ can therefore
be chosen congruent to $-1$ modulo $120$.
The result follows from Proposition~\ref{p19:prop:pell}.
\end{proof}

\begin{remark}
The cubics in the above corollary have nongeometric Kuznetsov components, since their discriminants are divisible by odd primes congruent to $2$ modulo $3$ \cite[{Thm.~1.0.2}]{p19:hassett}.
Thus Theorem~\ref{p19:prop:bir} applies to these examples.
In particular, any smooth cubic fourfold birational to either $X$ or $Y$ must be isomorphic to it.
\end{remark}

\section{Birationality of Fano varieties of lines}
In the preceding section, we saw that FM partners of algebraic rank two can have isomorphic Fano varieties of lines.
On the other hand, Brooke, Frei, and Marquand
\cite[{Thm.~6.1}]{p19:BFM} constructed FM partners of the same algebraic rank whose Fano varieties are not birational.
This begs the question:
how large can the algebraic rank be for such an example to exist?

\begin{theorem}\label{p19:thm:rank13}
    Let $X$ and $Y$ be smooth cubic fourfolds with $\rk(A(X)) \ge 13$. Then 
    \[
        X \text{ and } Y \text{ are Fourier--Mukai partners } \iff F(X) \text{ and } F(Y) \text{ are birational.}
    \]
    Moreover, this bound is sharp.
\end{theorem}

\begin{proof}
It remains to show that under this rank assumption, FM partners have birational Fano varieties of lines.
By the birational Torelli theorem of Verbitsky and Markman \cite[{Thm.~1.3 and Lem.~9.2}]{p19:Mar}, it suffices to produce a Hodge isometry $H^2(F(X),\bZ) \xrightarrow{\sim} H^2(F(Y),\bZ)$. 

Recall that the Addington--Thomas lattice $\widetilde{H}_X$ contains a distinguished copy of $A_2$ generated by classes $\lambda_1, \lambda_2$ with intersection matrix \eqref{p19:eq:gram_matrix_A_2}.
Moreover, by \cite[{Prop.~7}]{p19:addington}, we have a Hodge isometry $H^2 (F(X), \bZ) \simeq \lambda_1^\perp \subset \widetilde{H}_X$.
We denote the corresponding classes in $\widetilde{H}_Y$ by $\lambda_1',\lambda_2'$.

Now, Proposition~\ref{p19:lem:FM_transcendental} furnishes a Hodge isometry $\varphi \colon T(X) (1) \xrightarrow{\sim} T(Y)(1)$, and as in the proof of that proposition, we would like to extend $\varphi$ to a Hodge isometry of the Addington--Thomas lattices such that $\lambda_1$ is mapped to $\lambda_1'$.

Consider the lattice $M = T(X)(1) \oplus \langle 2 \rangle$. 
We have primitive embeddings $M \hookrightarrow \widetilde{H}_X$ and $M \hookrightarrow \widetilde{H}_Y$ given by the identity and $\varphi$, respectively, on the first summand and $\lambda_1$ (respectively $\lambda_1'$) on the second summand. 
Primitivity follows because $(\lambda_1, \lambda_2) = -1$.

If $r = \rk (A(X))$, then $r \ge 13$ implies that $\rk M = 24 -r \le 11$.
Thus, by \cite[{Thm.~1.14.4}]{p19:Nik}, the two embeddings are equivalent under an isometry of the ambient lattices. 
Since it extends $\varphi$, it is necessarily a Hodge isometry. 
Restricting to the orthogonal complements of $\lambda_1$ and $\lambda_1'$ finishes the proof. 
\end{proof}

The following proposition shows that the rank assumption is sharp. 

\begin{proposition}\label{p19:prop:rank12}
    For every $k\ge 1$, there exist a K3 surface $S$ and $2^k$ smooth cubic fourfolds $X_i$ of algebraic rank $12$ such that $\ku(X_i) \simeq \DCoh(S)$ for all $i$, and the $F(X_i)$ are pairwise nonbirational.
\end{proposition}
\begin{proof}
Let $m$ be a product of $k$ distinct primes congruent to $1 \pmod {12}$.
Choose a projective K3 surface $S$ with 
\[
    \NS(S) = U(m) \oplus E_8(-m) \oplus \langle -2m \rangle.
\]
This lattice can be embedded primitively into a K3 lattice, so such surfaces exist by \cite[{Rem.~2.11}]{p19:Mo84}.
The algebraic part of its Mukai lattice is then $N = U \oplus \NS(S)$, where the hyperbolic plane $U$ is spanned by $H^0(S,\bZ)$ and $H^4(S,\bZ)$.

We are looking for cubic fourfolds whose Addington--Thomas lattices are Hodge isometric to $\widetilde{H}(S,\bZ)$. 
Note that any such cubic will have Kuznetsov component equivalent to $\DCoh(S)$ by \cite[{Prop.~33.1}]{p19:MR4292740} and \cite[{Thm.~3.3}]{p19:Orl}, and since $T(X)(1) \simeq T(S)$, we have that $\rk(A(X)) = \rho(S) + 1 = 12$. 
To construct such cubics, we vary the distinguished copy of $A_2$ in $N$. 
Recall that $\lambda_1^\perp \simeq H^2(F(X), \bZ)$, thus by birational Torelli, our goal is to find embeddings of $A_2$ in $N$ such that the corresponding classes $\lambda_1$ lie in distinct orbits under the group of Hodge isometries of $\widetilde{H}(S,\bZ)$.

To this end, identify $U \oplus U(m)$ with the lattice of integral matrices of the form 
\[
\begin{pmatrix}
        a & mb\\
        c & d
    \end{pmatrix}
\]
with quadratic form $2\det$. 
Fix a matrix $A$ of the above form with determinant $1$ and trace $-1$. 
Such a matrix exists because $x^2+x+1 \equiv 0 \pmod m$ has a solution. 

Now, for every matrix $M$ of determinant $1$, the classes $M, MA$ span a copy of $A_2$. 
Its orthogonal complement in $N$ has squares divisible by $2m$ because modulo each prime dividing $m$, the pairing on $N$ has rank $2$ and is nondegenerate on $A_2$. 
Therefore each of these embeddings gives rise to a smooth cubic fourfold $X_M$ by \cite[{Thm.~1.1}]{p19:Laz}. 

Let's denote by $a$ the upper left entry of $M$. 
We claim that the birational class of $F(X_M)$ determines the quadratic character of $a$ modulo every prime dividing $m$.
Indeed, if $F(X_M)$ and $F(X_{M'})$ are birational, there is a Hodge isometry $g$ of $\widetilde{H}(S,\bZ)$ taking $M$ to $M'$ up to sign.
Since $T(S)_\bQ$ is simple of odd rank, we may assume (up to sign and reflection in $M'$) that $g$ fixes $T(S)$ pointwise and also has determinant $1$.
A direct computation of its spinor norm using \cite[{Thm.~6.2}]{p19:GM02} gives that $a,a'$ have the same quadratic character modulo every prime dividing $m$.
Since every integer coprime to $m$ occurs as the upper left entry of such a matrix $M$, the Chinese remainder theorem gives $2^k$ such examples as desired. 
\end{proof}

\section{Recognizing Fourier--Mukai partners and birational Fano varieties of lines: blowups and Clifford algebras}

By Voisin's Torelli theorem \cite{p19:V,p19:Verr}, a smooth cubic fourfold $X$ is determined up to isomorphism by its integral Hodge structure on $H^4(X, \bZ)$ together with the square of the hyperplane class $h^2$.
Since $h^2=\tfrac19 K_X^2$, it is natural to ask to what extent this remains true after a birational modification of $X$.

Let us consider the blowup $W_j(X)$ of $X$ at $j$ distinct points. 
What can we recover if we forget some of the exceptional classes?
To this end, we set 
\[
    B_j(X) := \left( H^4(W_j(X),\bZ), c_j(X) \right), \qquad c_j(X) := \frac{1}{9} K_{W_j}^2 .
\]

\begin{theorem}\label{p19:prop:points}
Let $X$ and $Y$ be smooth cubic fourfolds. Then
\[
\begin{aligned}
 B_0(X)\simeq B_0(Y)&\quad\Longleftrightarrow\quad X\simeq Y,\\
 B_1(X)\simeq B_1(Y)&\quad\Longleftrightarrow\quad F(X)\text{ and }F(Y)\text{ are birational},\\
 B_2(X)\simeq B_2(Y)&\quad\Longleftrightarrow\quad \ku(X)\simeq\ku(Y).
\end{aligned}
\]
In particular, blowing up two points on each of two Fourier--Mukai partners gives fourfolds with Hodge isometric integral middle cohomology.
\end{theorem}

\begin{proof}
Let $f_i$ be the class of a plane in the $i$th exceptional divisor $E_i$. Since $E_i^2=-f_i$, the blowup formula gives
\[
 H^4(W_j(X),\bZ)=H^4(X,\bZ)\oplus\bigoplus_{i=1}^j\bZ f_i,\qquad
 f_i^2=-1,\qquad c_j=h^2-\sum_{i=1}^j f_i .
\]
Here we used $K_{W_j}=-3h+3\sum_i E_i$. 

For one point, $c_1(X)^\perp$ consists of the vectors $v-(v,h^2)f_1$ for
$v\in H^4(X,\bZ)$. The pairing on these vectors is
\[
 (v,v')-(v,h^2)(v',h^2)=-q\big(\alpha(v),\alpha(v')\big),
\]
where $\alpha:H^4(X,\bZ)\to H^2(F(X),\bZ)$ is the Abel--Jacobi map and $q$ is the Beauville--Bogomolov form.
Indeed, $\alpha(h^2)=g$ is the Pl\"ucker class of square six, and $\alpha$ reverses
the form on primitive cohomology \cite{p19:BD}. 
Any Hodge isometry $c_1(X)^\perp\cong c_1(Y)^\perp$ can be extended to an isometry taking $c_1(X)$ to $c_1(Y)$, as the discriminant group has order two, thus giving a Hodge isometry between $H^2(F(X),\bZ)$ and $H^2(F(Y),\bZ)$. It follows from
\cite[{Theorem~1.3 and Lemma~9.2}]{p19:Mar} that $F(X)$ and $F(Y)$ are birational.

For two points, one can show that $c_2(X)^2=1$, and for all $v\in H^4(W_2(X),\bZ)$ we have $v^2\equiv (v,c_2(X))\pmod 2,$ which vanishes for $v\in c_2(X)^\perp.$ It follows that $H^4(W_2(X),\bZ)=\langle c_2(X)\rangle \oplus c_2(X)^\perp,$ and that $c_2(X)^\perp$ is an even unimodular lattice.
In particular, $c_2(X)^\perp$ contains $H^4_{\mathrm{prim}}(X,\bZ)$ as a primitive sublattice. The orthogonal complement of $H^4_{\mathrm{prim}}(X,\bZ)$ in $c_2(X)^\perp$ has basis
\[
 f_1-f_2,\qquad h^2-2f_1-f_2
\]
and Gram matrix $\left(\begin{smallmatrix}-2&1\\1&-2\end{smallmatrix}\right)$.
It follows that $c_2(X)^\perp \simeq \widetilde H_X(-1)$ as Hodge structures. Indeed, both are unimodular extensions
of $H^4_{\mathrm{prim}}(X,\bZ)\oplus A_2(-1)$ by \cite[{Proposition~2.3}]{p19:AT14}. The two gluings differ by an
automorphism of the discriminant group of $A_2(-1)$, which is cyclic of order three. Each lifts to a sign on this summand \cite[{Proposition~1.6.1}]{p19:Nik}.
Hence we have the following Hodge isometry:
\[
 H^4(W_2(X),\bZ)\cong \langle c_2(X)\rangle\oplus\widetilde H_X(-1).
\]
The last assertion thus follows from derived Torelli as in the proof of Proposition~\ref{p19:lem:FM_transcendental}.
\end{proof}

We observe that the above identifications are compatible with pullbacks. 
Indeed, we may choose the above identification $c_2(X)^\perp (1) \simeq \widetilde{H}_X$ such that $f_1 - f_2$ is sent to $\lambda_1$ and $h^2 - 2f_1 - f_2$ to $\lambda_2$. 
So $\lambda_1 + \lambda_2$ corresponds to $c_2(X) - f_2$, and the inclusions induced by pullback become
\[
    A_2 ^\perp \subset (\lambda_1 + \lambda_2)^\perp \subset \widetilde{H}_X.
\]

Can we go in the opposite direction?
Starting with $\ku(X)$, can we recover first the birational class of $F(X)$ and then $X$ itself?
There are reconstruction theorems of the cubic starting with its Kuznetsov component if one fixes a particular autoequivalence, the rotation functor \cite[{Cor.~3.10}]{p19:HR}. 
But in view of the previous theorem, what we have forgotten in passing from $X$ to $\ku(X)$ is the distinguished copy of $A_2$ in the Addington--Thomas lattice: remembering one of the two classes $\lambda_1, \lambda_2$ suffices to recover the birational class of $F(X)$, but remembering both recovers the isomorphism class of $X$. 
There are analogous reconstructions where we instead adjoin to $\ku(X)$ exceptional objects in a suitable derived category of modules over a sheaf of Clifford algebras. 
Let's explain the construction.

Let $\ell \subset X$ be a line that is not contained in any plane in $X$. 
Projecting from $\ell$ gives a conic fibration 
\[
    \pi\colon \Bl_\ell X \rightarrow \bP^3 .
\]
Let $\cB_0$ be the sheaf of even Clifford algebras associated to $\pi$, and define $\DCoh(\bP^3, \cB_0)$ to be the derived category of coherent right $\cB_0$-modules. 
It is shown in \cite[{Prop.~7.7}]{p19:BLMS} that there is a fully faithful functor $\Xi: \ku(X) \hookrightarrow \DCoh(\bP^3,\cB_0)$ that fits in a semiorthogonal decomposition
\begin{equation}
    \DCoh(\bP^3, \cB_0) = \langle \Xi \ku(X), \cB_1, \cB_2, \cB_3  \rangle, 
\end{equation}
where $\cB_1$ is the odd part of the Clifford algebra and $\cB_{i+2} := \cB_i(1)$.
For $j=1,2$, we define 
\begin{equation}
    D_j(X, \ell) := \langle \Xi\ku(X), \cB_1, \ldots, \cB_j \rangle. 
    \label{p19:eq:sod_clifford_module}
\end{equation}
In what follows, we work with the natural dg enhancements of these categories.

\begin{theorem}\label{p19:thm:clifford}
    Let $\ell \subset X$ and $\ell' \subset Y$ be lines not contained in a plane. Then 
    \[
    \begin{aligned}
        D_1(X,\ell) \simeq D_1(Y,\ell') & \quad \implies \quad F(X) \text{ and } F(Y) \text{ are birational}, \\
        D_2(X,\ell) \simeq D_2(Y,\ell') & \quad \implies \quad X \simeq Y .
    \end{aligned}
    \]
\end{theorem}

\begin{proof}
The semiorthogonal decomposition \eqref{p19:eq:sod_clifford_module} gives a decomposition
\[
    K_0^{\mathrm{top}}\left( D_j(X,\ell)  \right) (-1) = \widetilde{H}_X \oplus \bigoplus_{i=1}^j \bZ[\cB_i].
\]
Recall the Serre functor of $\ku(X)$ is shift by $2$, so it acts trivially on $\widetilde{H}_X$.
We would like to figure out which classes remain fixed by the Serre functor as we begin to adjoin the exceptional objects $\cB_i$.

Let $R_j$ denote the sublattice of $K_0^{\mathrm{top}} (D_j(X,\ell))(-1)$ fixed by the Serre functor.
By the nondegeneracy of the Euler pairing, a class $x$ is in $R_j$ if and only if $\chi(x,y) = \chi (y,x)$ for all classes $y$.
Let $p_i = \left[ \Xi^!\cB_i \right]$, where $\Xi^!$ denotes the right adjoint of $\Xi$. 
Then using the mutations of \cite[{Lem.~7.6 and Prop.~7.7}]{p19:BLMS}, one computes that 
\[
    p_1 = \lambda_1 + \lambda_2 \qquad p_2 - 2p_1 = \lambda_2
\]
Now, if $x$ is a class in $\widetilde{H}_X$, then semiorthogonality and adjunction gives $\chi(\cB_i,x) = 0$ and $\chi(x, \cB_i) = \chi(x,p_i) = -(x, p_i)$.
Since the $p_i$ are linearly independent, pairing against classes in $\widetilde{H}_X$ shows that classes in $R_j$ already lie in $\widetilde{H}_X$.
Furthermore, pairing with the exceptional objects then gives 
\[
    R_j = \langle p_1, \ldots, p_j \rangle^\perp.
\]
Thus, we recover the sequence of inclusions $ A_2^\perp \subset ( \lambda_1 + \lambda_2)^\perp \subset \widetilde{H}_X$ that also appeared in the previous theorem.
Since equivalences commute with Serre functors, the results follow by derived Torelli.
\end{proof}

\subsection*{Acknowledgments}
The authors would like to thank both Jane Street and the participants of the Jane Street Math+AI Workshop for a fun and interactive working environment. We are especially grateful to James Hotchkiss and Abigail Thomas for their help with designing an efficient workflow.

\begin{aistatement}The authors used AI systems during the Jane Street Math+AI Workshop to explore the questions considered in this article.
In preparing the article, GPT-6.3 Astra was used interactively to understand the resulting arguments, check references, and for final edits.
The content was written by the authors who take full responsibility for its correctness.
\end{aistatement}

\contributoraddress{Kimoi Kemboi}{Princeton University}
\contributoraddress{Lisa Marquand}{Rutgers University}
\end{piece}

\begin{piece}{p15}
\contributionbookmark{Resolution of singularities in large characteristic}
\contribution{Resolution of singularities in large characteristic}{Alexander Perry and Stefan Schreieder}{Alexander Perry and Stefan Schreieder}{Resolution of singularities in large characteristic}
\begin{abstract} 
We sketch a proof of resolution of singularities for varieties over perfect fields of characteristic sufficiently large relative to the dimension. 
\end{abstract}

\section{Introduction} 

Resolution of singularities is one of the oldest and most fundamental problems in algebraic geometry. 
Given a variety $X$ over a perfect field, it asks for a \emph{resolution} of $X$, i.e. a proper birational morphism $Y \to X$ with $Y$ smooth. 
Here and throughout, a variety is an integral separated scheme of finite type over a field. 

For curves, normalization suffices, but in higher dimensions the problem becomes much more subtle. 
In characteristic $0$, building on foundational work of Zariski in dimensions two and three \cite{p15:zariski39,p15:zariski44}, Hironaka established resolution in full generality in 1964 \cite{p15:hironaka}. 

In positive characteristic, progress has been much slower. 
For surfaces, Abhyankar proved resolution in 1956 \cite{p15:abhyankar56}, as well as for threefolds in characteristic $p > 5$ in 1966 \cite{p15:abhyankar66}. 
Cossart and Piltant later removed the restriction on $p$ for threefolds \cite{p15:cp08,p15:cp09}. 
In arbitrary dimension, de Jong made a major breakthrough in 1996 with his theory of alterations \cite{p15:alterations}, which solves the problem if we only require $Y \to X$ to be dominant and generically finite instead of birational. 

The goal of this note is to sketch a proof of resolution in arbitrary dimension for sufficiently large characteristic; an expanded account will appear elsewhere, with complete proofs. 
Throughout, we work over a fixed perfect field $k$ of characteristic~$p$. 
Set 
\begin{equation*}
    p(d) \coloneqq 3\cdot 2^{2d-1}d\,d!. 
\end{equation*}
We say that a resolution $Y \to X$ of a variety is projective if the morphism is projective. 

\begin{theorem} 
\label{p15:theorem-resolution}
Let $d \geq 1$ and assume $p > p(d)$. 
Then for any variety $X$ over $k$ of dimension~$d$, there exists a projective resolution $Y \to X$. 
\end{theorem}

\begin{remark}
A few days after we obtained an AI-generated proof of Theorem~\ref{p15:theorem-resolution} at the Jane Street Math$+$AI Workshop, an anonymously authored Lean project containing a proof of resolution in arbitrary positive characteristic, among many other results, was released \cite{p15:lean-resolution}. 
Our proof is independent of this work and follows a different strategy. 
While the bound $p(d)$ can be improved by a more delicate analysis, 
it is unclear how to completely remove the restriction on the characteristic using our approach.  
\end{remark} 

To prove Theorem~\ref{p15:theorem-resolution} by induction on dimension, we establish the following stronger result. 

\begin{theorem} 
\label{p15:theorem-log-resolution} 
Let $d \geq 1$ and assume $p > p(d)$. 
Let $X$ be a normal, geometrically integral, projective variety over $k$  
of dimension~$d$, and let $\cJ \subset \mathcal O_X$ be a nonzero coherent ideal sheaf. 
Then there exists a projective resolution 
$Y \to X$ such that 
$\mathcal J\mathcal O_Y = \mathcal O_Y(-E)$ for an effective Cartier
divisor $E$ whose reduction is a simple normal crossings divisor.
\end{theorem}

To deduce Theorem~\ref{p15:theorem-resolution}, 
choose a compactification $X \subset \overline{X}$. 
By Chow's lemma and normalization, there is a projective birational morphism $X' \to \overline{X}$ with $X'$ normal and projective over~$k$. 
Then $k' = \rH^0(X', \cO_{X'})$ is a perfect field and $X'$ is geometrically integral and projective over~$k'$. 
Applying Theorem~\ref{p15:theorem-log-resolution} over $k'$ to $X'$ with $\cJ = \cO_{X'}$ gives a projective resolution $Y' \to X'$, and restricting the composite $Y' \to \overline{X}$ over $X$ gives the desired resolution $Y \to X$.  

In \S\ref{p15:section-strategy} we explain the strategy of the proof of Theorem~\ref{p15:theorem-log-resolution}, which builds on Jung's method \cite{p15:jung} for resolving complex surface singularities and its higher-dimensional analogue in characteristic $0$ due to Bogomolov and Pantev~\cite{p15:bogomolov-pantev}. 
The key to adapting these ideas to positive characteristic is to produce a model $V$ of $X$ with a finite morphism $f \colon V \to \bP^d$ satisfying two tameness conditions. 
In \S\ref{p15:section-jung-presentations} we sketch the proof of the main technical ingredient (Theorem~\ref{p15:theorem-jung-presentations-exist}), which allows us to produce the required model by bounding the local degrees of $f$ and of a finite projection of an associated boundary divisor $D \subset \bP^d$ in terms of the dimension alone. 
In \S\ref{p15:section-from-jung-presentation-to-resolution} we finish the proof of Theorem~\ref{p15:theorem-log-resolution}, following de Jong's strategy of induction on dimension via families of marked curves \cite{p15:alterations}; here, an important input is an extension theorem for such families due to Saito \cite{p15:saito}. 

\subsection*{Acknowledgements} 
AP was partially supported by NSF grant DMS-2143271. 
SS received funding from the European Research Council (ERC) under the European Union’s Horizon 2020 research and innovation programme under grant agreement N\textsuperscript{\underline{o}} 948066 (ERC-StG RationAlgic).
We thank Jane Street for generous support of the Math$+$AI Workshop where this work originated.

\section{The strategy of the proof} 
\label{p15:section-strategy} 

The proof of Theorem~\ref{p15:theorem-log-resolution} has its roots in Jung's method \cite{p15:jung} for resolving complex surface singularities. 
Given a complex projective surface $X$, the idea is to choose a finite projection $X \to \bP^2$, take a log resolution $S \to \bP^2$ of the branch locus, and let $W$ be the normalization of $S$ in the function field $\bC(X)$. 
Then $W$ has at worst cyclic quotient singularities, which can be resolved explicitly. 

The passage from a log resolution of the branch locus to a resolution of the covering variety works in any dimension and characteristic under an appropriate tameness hypothesis.
To state the result, recall that a finite separable field extension $L/K$ is tamely ramified at a discrete valuation $v$ of $K$ if for every extension $w$ of $v$ to $L$, the ramification index $e(w/v)$ is prime to $p$ and the residue field extension $\kappa(w)/\kappa(v)$ is separable.

\begin{lemma}
\label{p15:lemma-jung-general}
    Let $f \colon V \to T$ be a finite, surjective, generically \'{e}tale morphism from a normal variety to a smooth variety over $k$. 
    Suppose that there exists a projective birational morphism $u \colon T' \to T$ with $T'$ smooth and a normal crossings divisor $B \subset T'$ such that 
    \begin{enumerate}
        \item \label{p15:jung-general-1} the preimage in $T'$ of the branch locus of $f$ is contained in $B$,  and 
        \item \label{p15:jung-general-2} the extension of function fields $k(V)/k(T)$ is tamely ramified along $B$. 
    \end{enumerate}
    Then there exists a projective resolution $Y \to V$ fitting into a commutative diagram 
    \begin{equation*}
    \xymatrix{
    Y \ar[r] \ar[d] & V \ar[d]^{f} \\ 
    T' \ar[r]^{u} & T
    }
    \end{equation*} 
    such that the reduced preimage of $B$ in $Y$ is a simple normal crossings divisor. 
\end{lemma}

\begin{proof} 
Let $f' \colon V' \to T'$ be the normalization of $T'$ in $k(V)$. 
By~\eqref{p15:jung-general-1} the morphism $f'$ is \'{e}tale away from $B$, and by~\eqref{p15:jung-general-2} it is tamely ramified along $B$. 
Therefore, we may apply Abhyankar's lemma \cite[{Expos\'{e} XIII, 5.2--5.3}]{p15:SGA1} to conclude that the pair $(V', (f'^{-1} B)_{\mathrm{red}})$ is toroidal. 
Then toroidal resolution \cite[{Theorem~4.3}]{p15:orgogozo14} gives a resolution of $V'$ and hence of $V$ with the desired properties.  
\end{proof} 

Given a variety $X$, there are serious difficulties in finding a suitable model $V$ with a cover $f \colon V \to T$ and a morphism $u \colon T' \to T$ for which the above hypotheses~\eqref{p15:jung-general-1} and~\eqref{p15:jung-general-2} hold. 

\subsection{Bogomolov and Pantev's approach in characteristic $0$}
\label{p15:section-bogomolov-pantev}
In characteristic~$0$, 
hypothesis~\eqref{p15:jung-general-2} is automatic. 
In \cite{p15:bogomolov-pantev}, Bogomolov and Pantev showed how to achieve~\eqref{p15:jung-general-1}, 
thereby giving a new proof of resolution of singularities.  

Given a normal projective variety $X$ of dimension $d$, they first choose a finite surjective morphism $f \colon X \to \bP^d$. 
For any point $o \in \bP^d(k)$ outside the branch divisor $D \subset \bP^d$, projection from $o$ gives a $\bP^1$-bundle $P = \Bl_o \bP^d \to \bP^{d-1}$ in which $D \subset P$ sits as a multisection. 

Letting $V \to P$ be the pullback of $X$ along the blowup, they use a relative version of Belyi's trick to construct a new $\bP^1$-bundle $T \to \bP^{d-1}$ with a morphism $P \to T$ such that the composite $V \to T$ is finite with branch divisor a union of sections \cite[{Theorem~2.1}]{p15:bogomolov-pantev}. 
Arguing by induction on dimension and using ideas from de Jong's work on alterations, they then produce a morphism $u \colon T' \to T$ with a normal crossings divisor $B \subset T'$ satisfying hypothesis~\eqref{p15:jung-general-1} 
\cite[{Proposition~3.1}]{p15:bogomolov-pantev}. 

\subsection{Our approach} 
\label{p15:section-our-approach}
In positive characteristic, hypothesis~\eqref{p15:jung-general-2} is  essential to the argument in Lemma~\ref{p15:lemma-jung-general}, because wildly ramified covers can have non-toroidal singularities even over a smooth branch divisor. 
A significant difficulty is that~\eqref{p15:jung-general-2} requires control over ramification along divisors introduced in the course of achieving~\eqref{p15:jung-general-1}. 
For example, the Belyi trick used by Bogomolov and Pantev to achieve~\eqref{p15:jung-general-1} can introduce wild ramification. 

We therefore work directly with the multisection $D \subset P$. 
To achieve~\eqref{p15:jung-general-1}, we use an extension theorem for families of marked curves due to Saito \cite[{Theorem~1}]{p15:saito}. 
This requires an additional tameness hypothesis on the projection 
\begin{equation*}
    \pi_o \colon D \to \bP^{d-1} 
\end{equation*} 
from the chosen point $o \in \bP^d(k)$. 
The key idea of our proof is to guarantee this tameness hypothesis, as well as the one in~\eqref{p15:jung-general-2} above, at the outset. 

This relies on the following simple criterion for tameness. 
Let $h \colon W \to S$ be a finite morphism from a reduced $k$-scheme to a normal $k$-variety. 
Let $w \in W(\bar{k})$ be a $\bar{k}$-point and let $\Gamma$ be a \emph{formal branch} at $w$, i.e. an irreducible component of $\Spec \widehat{\cO}_{W_{\bar{k}}, w}$. 
The \emph{local degree of $h$ along $\Gamma$} is defined as the degree of the finite morphism $\Gamma \to \Spec \widehat{\cO}_{S_{\bar{k}}, s}$ (taken to be $0$ if the morphism is not dominant), where $s = h(w)$. If $W$ is normal, 
then $\widehat{\cO}_{W_{\bar k},w}$ is a normal domain, so there is a unique formal branch at $w$, whose local degree we denote by $\deg_w(h)$. 

\begin{proposition}
\label{p15:proposition-tame-everywhere}
Assume that all local degrees of the above morphism $h\colon W\to S$ are less than $p$.
Then $h$ is generically \'etale and for every irreducible
component $W_i$ of $W$ dominating $S$, the field extension
$k(W_i)/k(S)$ is tamely ramified at every discrete valuation
of $k(S)$ admitting a center on $S$.

In particular, for any proper birational morphism $S'\to S$ with $S'$ normal, the extension $k(W_i)/k(S)$ is tamely ramified along every prime divisor of $S'$, including those exceptional over $S$.
\end{proposition}

\begin{proof}
As normalization preserves the generic fiber and local degrees of $h \colon W \to S$, we may assume $W$ is normal. 
We may also discard the irreducible components of $W$ which do not dominate $S$, since their images are proper closed subsets of $S$.
Moreover, the assertion of the proposition is \'{e}tale local on $S$. 
By standard arguments (for instance using  \cite[{\href{https://stacks.math.columbia.edu/tag/02LO}{Tag 02LO}}]{p15:stacks-project}), 
we may therefore assume that $W = \coprod_{i \in I} W_i$ 
where each $W_i$ is integral and finite over $S$ of degree less than $p$. 
Working component by component, we may thus reduce to the case where $W$ is integral and $h \colon W \to S$ is dominant of degree less than $p$. 

In this case, the extension $k(W)/k(S)$ has degree less than $p$ and is thus separable, so $h$ is generically \'{e}tale.
Moreover, for any discrete valuation $v$ of $k(S)$ and extension $w$ to $k(W)$, the fundamental inequality \cite[{\href{https://stacks.math.columbia.edu/tag/09E5}{Tag 09E5}}]{p15:stacks-project} gives 
\begin{equation*}
    e(w/v)[\kappa(w) : \kappa(v)] \leq [k(W) : k(S)] < p. 
\end{equation*}
In particular, $e(w/v)$ and $[\kappa(w) : \kappa(v)]$ are both less than $p$, so $k(W)/k(S)$ is tame at $v$. 
\end{proof}

There is, however, an immediate obstruction to applying this criterion directly to a finite projection $f \colon X \to \bP^d$ of a normal variety. 
Indeed, the local degree of $f$ at any point $x \in X(\bar{k})$ is at least the multiplicity of $X$ at $x$, which cannot be bounded in terms of the dimension alone. 
We are thus led to consider diagrams 
\begin{equation*}
X\xleftarrow{\ g\ }V\xrightarrow{\ f\ } \bP^d,
\end{equation*}
where $g$ is a projective birational morphism and $f$ is a finite surjective morphism. 

The main technical ingredient in our approach is that, if the characteristic $p$ is sufficiently large in terms of the dimension $d$, then we can choose such a diagram and a point $o \in \bP^d(k)$ away from the branch divisor $D$ of $f$ such that the local degrees of both $f \colon V \to \bP^d$ and $\pi_o \colon D \to \bP^{d-1}$ are less than~$p$, and hence these morphisms are tamely ramified along prime divisors on any normal birational model of the base. This is the content of the next section.

\section{Jung presentations} 
\label{p15:section-jung-presentations} 

Fix a normal, geometrically integral, projective variety $X$ over $k$ of dimension $d \geq 2$ and a nonzero coherent ideal sheaf $\cJ \subset \cO_X$. 
Motivated by the discussion above, we introduce the following terminology. 

\begin{definition}
\label{p15:definition-jung-presentation}
    A \emph{Jung presentation} of $(X, \cJ)$ is a diagram 
    \begin{equation*}
        X\xleftarrow{\ g\ }V\xrightarrow{\ f\ } \bP^d,
    \end{equation*}
    where $V$ is normal, $g \colon V \to X$ is a projective birational morphism such that $\cJ \cO_V$ is invertible, and 
    $f \colon V \to \bP^d$ is a finite, surjective, generically \'{e}tale morphism. 

    Let $Z = \Supp(\cO_V/\cJ\cO_V) \subset V$ be the reduced support of the effective Cartier divisor defined by $\cJ \cO_V$, and let $\Br(f) \subset \bP^d$ be the branch locus of $f$. 
    The \emph{boundary} of the Jung presentation is the reduced union 
    \begin{equation*}
        D \coloneqq f(Z) \cup \Br(f) \subset \bP^d. 
    \end{equation*} 
    A \emph{pointed Jung presentation} is a Jung presentation equipped with a chosen point $o \in \bP^d(k) \setminus D$, called the \emph{vertex}.
\end{definition}

The case where $\cJ = \cO_X$ is the one relevant to the discussion at the end of \S\ref{p15:section-our-approach}; we allow a general auxiliary ideal to prove the form of resolution needed for induction on dimension (Theorem~\ref{p15:theorem-log-resolution}). 
By purity of the branch locus and finiteness of $f$, the boundary of a Jung presentation is a divisor if nonempty. 
Since the vertex $o$ of a pointed presentation does not lie on $D$, projection from $o$ induces a finite morphism 
\begin{equation*}
    \pi_o \colon D \to \bP^{d-1}.
\end{equation*}

Now we come to the key technical ingredient alluded to in \S\ref{p15:section-our-approach}. 

\begin{theorem}
\label{p15:theorem-jung-presentations-exist}
Assume $p > p(d)$. 
Then $(X, \cJ)$ admits a pointed Jung presentation 
\begin{equation*}
X\xleftarrow{\ g\ }V\xrightarrow{\ f\ } \bP^d,
\end{equation*}
such that all local degrees of both $f$ and $\pi_o$ are bounded by $p(d)$. 
\end{theorem}

\begin{proof}[Sketch of proof] 
For simplicity, we will assume that $k$ is algebraically closed.
Replacing $X$ by the normalization of the blowup of $\cJ$, we may assume that $\cJ$ is invertible.
Let us first explain how to bound the local degrees of $f$ if we disregard the condition on $\pi_o$.
We will then indicate how to modify the construction to obtain both bounds simultaneously. 

For a fixed closed point $x \in X$ and a general linear projection $X\to\bP^d$, the sum of the local degrees along the formal branches at $x$ is the multiplicity $\operatorname{mult}_x X$.
It is thus natural to try to bound these multiplicities universally from above.

\begin{step}{1}
\label{p15:bounding-multiplicities}
There is a projective birational morphism $W\to X$ with $\operatorname{mult}_w W\leq d!$ for all closed points $w\in W$.
\end{step}

We use a variant of the classical projection argument of Albanese, as generalized by Abhyankar \cite[{\S12}]{p15:abhyankar66}. 
The classical argument produces a birational model with multiplicities bounded by $d!$; our variant ensures in addition that the model admits a birational morphism to $X$. 

We embed $X$ into a large projective space $\bP^N$ by a high power $L^{\otimes m}$ of a very ample line bundle $L$.
The first observation is that 
\[
 \deg X=m^dL^d\qquad\text{and}\qquad
 N=h^0(X,L^{\otimes m})-1=\frac{m^dL^d}{d!}+O(m^{d-1}),
\]
where the last equality uses that $m$ is sufficiently large. 
In particular,
\[
 \lim_{m\to\infty}\frac{\deg X}{N}=d!.
\]
We may thus choose $m$ sufficiently large so that
\begin{equation}\label{p15:eq:bound:degX}
 \deg X\leq (d!+1)N.
\end{equation}

Pick a closed point $x\in X$ of maximal multiplicity and let $W\subset\bP^{N-1}$ be the closure of the image of the projection from $x$.
Assume for the moment that this projection is birational onto its image. 
Then we have
\[
 \deg X=\deg W+\operatorname{mult}_x X.
\]
If $\operatorname{mult}_x X>d!$, then
\[
 \deg W=\deg X-\operatorname{mult}_x X
 \leq (d!+1)N-(d!+1)=(d!+1)(N-1).
\]
Hence the inequality \eqref{p15:eq:bound:degX} remains true for $W\subset\bP^{N-1}$ and we can repeat the argument.

To ensure that the projection is birational onto its image, we keep one embedding $X\hookrightarrow\bP^r$ by $L$ fixed and project only in the second factor of
\[
 X\hookrightarrow\bP^r\times\bP^N.
\]
Moreover, we compute degrees with respect to $\mathcal O(1,1)$, i.e.~with respect to the Segre embedding of $\bP^r\times\bP^N$.
Since the restriction of $\mathcal O(1,1)$ to $X$ is $L\otimes L^{\otimes m}=L^{\otimes(m+1)}$, the initial degree is now $(m+1)^dL^d$ and hence \eqref{p15:eq:bound:degX} still holds for $m$ sufficiently large. 
At each stage, if $x=(a,b)$ is a point of multiplicity greater than~$d!$ on the current model $W$, we project the second factor from $b$ and keep the first factor unchanged.

In the Segre embedding this corresponds to the projection from the linear space $\bP^r\times\{b\}$.
Equivalently, we may project first from $x$ and then successively (images of) $r$ other points which together with $x$ originally spanned $\bP^r\times\{b\}$. 
All these projections are birational onto their images since the projection to the first factor recovers $X$. 
The projection from $x$ lowers the degree by $\operatorname{mult}_x W$, while the remaining projections do not increase the degree. 
Moreover, the dimension of the second factor drops by one.
Hence \eqref{p15:eq:bound:degX} continues to hold with $N$ the dimension of the second factor of $\bP^r\times\bP^N$.
We cannot reach $N=0$, since this would force the degree to be zero by \eqref{p15:eq:bound:degX}.
Hence we arrive at a model $W$ mapping birationally to $X$ with all multiplicities at most $d!$.
This concludes Step \ref{p15:bounding-multiplicities}.

\begin{step}{2}
\label{p15:step-bounding-local-degrees-f}
Let $\nu \colon V \to W$ be the normalization of the model of $X$ produced in Step~\ref{p15:bounding-multiplicities}. 
Then there is a finite morphism $f \colon V \to \bP^d$ whose local degrees are at most $2^dd!$. 
\end{step}

For each fixed closed point $v\in V$, a general linear projection of $V$ has local degree 
\begin{equation*}
    \operatorname{mult}_v V\leq\operatorname{mult}_{\nu(v)}W\leq d!
\end{equation*} 
at $v$.
The difficulty is that the projection may depend on $v$, while we want to produce a single finite morphism $f \colon V \to \bP^d$ which has the required bound on local degrees at all closed points $v \in V$ simultaneously. 

Let $L$ be a very ample line bundle on $V$. 
We claim that $d+1$ general sections of $L^{\otimes(d+1)}$ define a finite morphism $f\colon V\to\bP^d$ whose local degrees are bounded by~$2^d d!$.
Since $\dim V=d$, it suffices to show that for each fixed
closed point $v\in V$, the locus of tuples $(s_0,\dots,s_d)\in \rH^0(V,L^{\otimes(d+1)})^{d+1}$ that define a finite morphism $f\colon V\to\bP^d$ with $\deg_v(f)>2^d d!$ has codimension at least $d+1$.

The idea to achieve this is as follows.
Let $u_0,\dots,u_d\in \rH^0(V,L)$ be general sections.
In particular, $u_0(v)\neq 0$ and we obtain regular
functions in a neighborhood of $v$ given by
$$
 \ell_i\coloneqq\frac{u_i}{u_0},\qquad i=1,\dots,d.
$$
Since the $u_i$ were chosen to be general, the values $a_i\coloneqq\ell_i(v)$ are pairwise distinct and the map $(\ell_1,\dots,\ell_d)\colon V\dashrightarrow \bA^d$ has local degree $\operatorname{mult}_v V$ at $v$.

Let $P\in k[T]$ be a nonconstant polynomial of degree
at most $d+1$ and consider the rational map
$$
 f_P\coloneqq
 (P(\ell_1)-P(a_1),\dots,P(\ell_d)-P(a_d))
 \colon V\dashrightarrow\bA^d,
$$
which is defined at $v$ and maps $v$ to the origin.
Let $m_i$ denote the ramification index of $P$ at $a_i$.
Since $p>d+1$, the derivative $P'$ is nonzero and vanishes at $a_i$ to order $m_i-1$.
Since the $a_i$ are pairwise distinct, we thus get
$$
 \sum_{i=1}^d(m_i-1)\leq\deg P'\leq d.
$$
By multiplicativity of local degrees, it follows that
$$
 \deg_v(f_P)=m_1\cdots m_d\cdot\operatorname{mult}_v V
 \leq\left(\frac{m_1+\dots+m_d}{d}\right)^d d!
 \leq 2^d d!,
$$
where we used the arithmetic--geometric mean inequality and the fact that $\sum_{i=1}^d m_i\leq 2d$ from above.

To conclude, fix $s_0\in \rH^0(V,L^{\otimes(d+1)})$ with
$s_0(v)\neq 0$ and consider the sections
$$
 s_i(P)\coloneqq u_0^{d+1}(P(\ell_i)-P(a_i))
 \in \rH^0(V,L^{\otimes(d+1)}),\qquad i=1,\dots,d.
$$
Since $u_0^{d+1}/s_0$ is a unit in $\mathcal O_{V,v}$, the coordinate functions of $f_P$ and the functions $s_i(P)/s_0$ generate the same ideal in $\mathcal O_{V,v}$.
The maps $[s_0:s_1(P):\dots:s_d(P)]$ and $f_P$ 
therefore have the same local degree at $v$, which is at most $2^dd!$.

We now let $P$ vary over all polynomials of degree at most $d+1$ without constant term and obtain a $(d+1)$-dimensional linear subspace of $\rH^0(V,L^{\otimes(d+1)})^d$ which meets the closed cone of tuples $(s_1,\dots,s_d)$ that violate the desired bound on the local degree at $v$ only at the origin.
(Here we count a tuple as violating the bound if the associated map is not quasi-finite at $v$.)  
This proves that the cone of tuples that violates the local degree bound at $v$ has codimension at least $d+1$, as we want.
This concludes Step~\ref{p15:step-bounding-local-degrees-f}. 

\begin{step}{3}
    Bounding the local degrees of $\pi_o \colon D \to \bP^{d-1}$. 
\end{step}
To bound the local degrees of $\pi_o$ as well, we need to refine both Steps~\ref{p15:bounding-multiplicities} and~\ref{p15:step-bounding-local-degrees-f}.

In Step~\ref{p15:bounding-multiplicities}, let $\nu\colon V\to W$ be the normalization of the current model, put $L=\nu^*\mathcal O_W(1)$, and write
$$
 \chi(V,L^{\otimes t})=\delta\binom{t+d-1}{d}
 -b\binom{t+d-2}{d-1}+O(t^{d-2}).
$$
Instead of the degree $\delta$ of $W$ used in Step~\ref{p15:bounding-multiplicities}, we now consider the more involved invariant
$$
 \Pi\coloneqq(d+1)\delta+2b+L^{d-1}\cdot Z,
$$
where $Z = \Supp(\mathcal O_V/\mathcal J\mathcal O_V)$. 
Roughly speaking, $\delta$ and $b$ control the degree of $W\subset \bP^N$ and the degree of the branch locus of a general linear projection of $W$ to $\bP^d$, while $L^{d-1}\cdot Z$ is the degree of the marked divisor $Z$. 
Similarly to Step~\ref{p15:bounding-multiplicities}, by successively projecting from points where the relevant multiplicities are large, we can decrease the invariant $\Pi$ and eventually arrive at a model where these multiplicities are bounded. 
Since the local degree of $\pi_o$ along any fixed formal branch of $D$ equals its multiplicity for general $o$,  
a variant of the argument in Step~\ref{p15:bounding-multiplicities} gives the desired bounds locally at a given point $v \in V$ for general $f$ and~$o$. 
A similar trick as in Step~\ref{p15:step-bounding-local-degrees-f} then allows us to find a single projection $f$ and vertex~$o$ that work simultaneously at all points.

Over an algebraically closed field, this leads to the bound $3\cdot 2^{d-1}d\,d!$ for the local degrees of both maps.
Over arbitrary perfect fields, we lose an additional factor of $2^d$, giving the bound $p(d)$ stated in the theorem. 
\end{proof}

\section{From Jung presentations to resolutions} 
\label{p15:section-from-jung-presentation-to-resolution}

In this section, we explain how to construct resolutions of singularities from pointed Jung presentations. 
The following result isolates the inductive step in the proof of our main result, Theorem~\ref{p15:theorem-log-resolution}. 
Notably, it applies in arbitrary positive characteristic, rather than depending on the particular bound $p(d)$. 

\begin{theorem}
\label{p15:theorem-resolution-from-jung}
    Let $d \geq 2$. Suppose that for every reduced hypersurface $A \subset \bP^{d-1}$, there exists a projective birational morphism $W \to \bP^{d-1}$ with $W$  smooth, such that the reduced preimage of $A$ is a normal crossings divisor. 
    Let $X$ be a normal, geometrically integral, projective variety over $k$ of dimension $d$, and let $\cJ \subset \cO_X$ be a nonzero coherent ideal sheaf. 
    Assume that  
    \begin{equation*}
    X\xleftarrow{\ g\ }V\xrightarrow{\ f\ } \bP^d
    \end{equation*}
    is a pointed Jung presentation of $(X,\mathcal J)$ with vertex $o$ and boundary $D$, such that all local degrees of both 
    \begin{equation*}
        f \colon V \to \bP^d \qquad \text{and} \qquad \pi_o \colon D \to \bP^{d-1}
    \end{equation*}
    are less than $p$. 
    Then there exists a projective resolution $Y \to V$ such that $\cJ \cO_Y = \cO_Y(-E)$ 
    for an effective Cartier divisor $E$ whose reduction is a simple normal crossings divisor. 
\end{theorem}

\begin{proof}[Proof of Theorem~\ref{p15:theorem-log-resolution} assuming Theorem~\ref{p15:theorem-resolution-from-jung}]
    We argue by induction on $d$. 
    For $d = 1$, the result is immediate since a normal curve over $k$ is smooth and the ideal sheaf $\cJ \subset \cO_X$ is necessarily invertible. 

    Suppose $d \geq 2$ and $p > p(d)$.  
    Since $p(d) > p(d-1)$, the induction hypothesis applied to $(\bP^{d-1}, \cI_A)$, where $\cI_A$ is the ideal sheaf of any reduced hypersurface $A \subset \bP^{d-1}$, gives the 
    hypothesis of Theorem~\ref{p15:theorem-resolution-from-jung}. 
    Moreover, by Theorem~\ref{p15:theorem-jung-presentations-exist}, there exists a pointed Jung presentation of $(X, \cJ)$ with all local degrees of $f$ and $\pi_o$ bounded by $p(d) < p$. 
    Theorem~\ref{p15:theorem-resolution-from-jung} thus gives the result. 
\end{proof}

\begin{proof}[Proof of Theorem~\ref{p15:theorem-resolution-from-jung}]
    Set $T = \bP^{d}$ and $S = \bP^{d-1}$. 
    If the boundary $D \subset T$ of the given Jung presentation is empty, then $f$ is \'{e}tale and $\cJ \cO_V = \cO_V$, so we may take $Y = V$. 
    Thus we may assume $D \neq \varnothing$. 

\begin{step}{1}
\label{p15:step-reduction-to-constructing-u}
Reduction to constructing a projective birational morphism $u \colon T' \to T$ with $T'$ smooth and $u^{-1}(D)$  contained in a normal crossings divisor $B \subset T'$.
\end{step} 

Suppose we have constructed such a $u \colon T' \to T$ and $B \subset T'$. 
Since the branch divisor $\Br(f) \subset T$ is contained in $D$, hypothesis~\eqref{p15:jung-general-1} of Lemma~\ref{p15:lemma-jung-general} holds. 
Moreover, due to the assumption that the local degrees of $f \colon V \to T$ are less than $p$, Proposition~\ref{p15:proposition-tame-everywhere} applies to show that $k(V)/k(T)$ is tamely ramified along $B$, so that hypothesis~\eqref{p15:jung-general-2} of Lemma~\ref{p15:lemma-jung-general} also holds. 
Hence Lemma~\ref{p15:lemma-jung-general} gives a projective resolution 
$Y \to V$ fitting into a commutative diagram 
    \begin{equation*}
    \xymatrix{
    Y \ar[r] \ar[d] & V \ar[d]^{f} \\ 
    T' \ar[r]^{u} & T
    }
    \end{equation*} 
    such that the reduced preimage of $B$ in $Y$ is a simple normal crossings divisor. 
    As $\cJ \cO_V$ is invertible, we have $\cJ \cO_Y = \cO_Y(-E)$ for an effective Cartier divisor $E$ on~$Y$. 
    If as in Definition~\ref{p15:definition-jung-presentation} we denote by $Z$ the reduced support of the Cartier divisor defined by $\cJ \cO_V$, then the support of $E$ is the preimage of $Z$, which is contained in the preimage of $D$ and hence in the preimage of $B$. 
    The reduction of $E$ is thus a union of irreducible components of the reduced preimage of $B$, and hence is a simple normal crossings divisor, as desired. 

\smallskip 
For the next step of the proof, which is preparation for the construction of $u \colon T' \to T$, we let 
\begin{equation*}
\rho \colon P = \Bl_o T \to S
\end{equation*}
be the projection from $o$, so that as in \S\ref{p15:section-bogomolov-pantev} the boundary $D$ sits in $P$ as a multisection. 
Via the blowdown morphism $b \colon P \to T = \bP^d$, we view $\rho$ as a family of lines in $\bP^d$ marked by their intersections with $D$. 

\begin{step}{2} 
Adding sections of $\rho$ to $D$ to obtain a multisection $M \subset P$ such that
\begin{enumerate}
\item Zariski locally on $S$, $M$ contains at least three pairwise disjoint sections of $\rho$, and 
\item the projection $\pi \colon M \to S$ is generically \'{e}tale. 
\end{enumerate}
\end{step}

    Choose $d+1$ hyperplanes $H_0, \dots, H_{d} \subset T$ avoiding $o$ with empty common intersection, and let $M \subset P$ be the reduced union of $D$ and the $d+2$ auxiliary sections of $\rho \colon P \to S$ given by the exceptional divisor of $b \colon P \to T$ and the strict transforms of the $H_i$. 
    We claim that every fiber of $\rho \colon P \to S$ meets the union of the auxiliary sections in at least three distinct points; in particular, Zariski locally on $S$, three of these sections are pairwise disjoint. 
    Indeed, let $\ell \subset T$ be a line through $o$, corresponding to a fiber of $\rho \colon P \to S$. 
    Then $\ell$ meets each $H_i$ in a unique point $t_i \neq o$, and the points $t_i$ cannot all coincide, else they would correspond to a point in the intersection of the $H_i$. 
    Since $\ell$ also meets the exceptional divisor of $b \colon P \to T$ at $o$, this proves the claim. 

    By assumption, all local degrees of $\pi_o \colon D \to S$ are less than $p$, so the same holds for the projection $\pi \colon M \to S$ as it is obtained from $\pi_o$ by taking the union with sections of $\rho \colon P \to S$. 
    Hence, by Proposition~\ref{p15:proposition-tame-everywhere}, $\pi$ is generically \'{e}tale. 

    \begin{step}{3} 
    Construction of a morphism $u \colon T' \to T$ and divisor $B \subset T'$ as in Step~\ref{p15:step-reduction-to-constructing-u}. 
    \end{step} 
    
    Choose a reduced hypersurface $A \subset S$ such that $M$ is \'{e}tale over $S \setminus A$. 
    By the hypothesis of Theorem~\ref{p15:theorem-resolution-from-jung}, there exists a projective birational morphism $\mu \colon S' \to S$ with $S'$ smooth, such that the reduced preimage $A' \subset S'$ of $A$ is a normal crossings divisor. 

    Setting $U' = S' \setminus A'$ and base changing $M \subset P$ along $U' \to S$, we obtain a family $P' \to U'$ of projective lines equipped with a divisor $M' \subset P'$ which is finite \'{e}tale over $U'$ of degree at least $3$. 
    Moreover, by Proposition~\ref{p15:proposition-tame-everywhere}, $M' \to U'$ is tamely ramified along every component of $A'$. 
    Therefore, we may apply the implication (3) $\implies$ (1) of Saito's extension theorem \cite[{Theorem~1}]{p15:saito} to the morphism $P' \to U' = S' \setminus A'$ with the divisor $M' \subset P'$ (where the assumption on the Jacobian of $P' \to U'$ in (3) is automatic, as the Jacobian of the projective line is trivial). 
    This gives an extension of $P' \to U'$ to a projective morphism $T' \to S'$ with $T'$ regular, such that 
    \begin{equation*}
        P' \setminus M' \subset P' \subset T'
    \end{equation*}
    is the complement of a normal crossings divisor $B \subset T'$. As $k$ is perfect, $T'$ is smooth over~$k$. 

    We claim that the birational map $T'\dashrightarrow P$ 
    given by  
    \begin{equation*}
        T'_{U'} = P' \to P
    \end{equation*}
    extends to a morphism $T' \to P$. 
    This can be checked locally on $S$, so by the construction of $M$ we may assume that it contains three disjoint sections of $\rho \colon P \to S$. 
    Using these sections to trivialize $P \cong S \times \bP^1$ so that they correspond to $0, 1, \infty \in \bP^1$,  we are reduced to showing that the induced rational map $\varphi \colon T' \dashrightarrow \bP^1$ extends to a morphism. 
    The map $\varphi$ corresponds to a pencil $\Lambda$ of divisors on $T'$ without fixed components. 
    Since $P' \setminus M'$ maps to $P \setminus M$ under the morphism $P' \to P$, we have $\varphi(P' \setminus M') \subset \bP^1 \setminus \set{0,1,\infty}$. 
    Thus, the divisors $F_0, F_1, F_{\infty} \in \Lambda$ corresponding to $0,1,\infty \in \bP^1$ are supported on the complement $B$ of $P' \setminus M' \subset T'$.  
    As no two of $F_0, F_1, F_{\infty}$ share an irreducible component and $B$ is normal crossings, the intersection $F_0 \cap F_1 \cap F_{\infty}$ has codimension at least $3$. 
    On the other hand, the intersection of any two distinct members of the pencil $\Lambda$ is its base locus, which has codimension at most $2$ if nonempty. Hence $\Lambda$ is base point free, proving our claim. 

    By construction, the composition 
    \begin{equation*}
        u \colon T' \to P \xrightarrow{\, b \,} T
    \end{equation*}
    is projective, birational, and maps $P' \setminus M'$ into $T \setminus D$. 
    Hence $u^{-1}(D)$ is contained in the complement $B$ of $P' \setminus M' \subset T'$. 
    This completes the construction required by Step~\ref{p15:step-reduction-to-constructing-u} and hence the proof of Theorem~\ref{p15:theorem-resolution-from-jung}. 
\end{proof}

\begin{aistatement}\label{p15:section-AI-statement} 
The original proof of Theorem~\ref{p15:theorem-resolution} was obtained by iteratively prompting GPT-6.2 Astra agents over the course of a week at the Jane Street Math$+$AI Workshop.
All of the new mathematical ideas underlying the proof are due
to the AI. 
The authors subsequently worked through the argument in detail and, with the assistance of GPT-6.3 Astra through their personal accounts, simplified and refined it into the form presented here. 
The authors wrote the article and take full responsibility for its contents.

\end{aistatement}

\contributoraddress{Alexander Perry}{University of Michigan}
\contributoraddress{Stefan Schreieder}{Leibniz University Hannover}
\end{piece}

\begin{piece}{p24}
\contributionbookmark{Algebraic Cobordism and the Lazard Ring}
\contribution{Algebraic Cobordism and the Lazard Ring}{Jonathan Buchanan}{Jonathan Buchanan}{Algebraic Cobordism and the Lazard Ring}
\begin{abstract}
We sketch a proof that the canonical map from the Lazard ring to Annala's non-$\mathbb{A}^1$-invariant algebraic cobordism ring is an isomorphism for a finite-dimensional noetherian local ring.
\end{abstract}

\section{Introduction}\label{p24:sec:introduction}

The Thom spectrum $\mathrm{MU}$ is a central object in homotopy theory. Its homotopy groups $\pi_*(\mathrm{MU})$ have a close relationship with both algebraic geometry and differential topology:
\begin{itemize}
    \item Quillen~\cite{p24:MR253350} proved that the ring $\pi_* (\mathrm{MU})$ is the Lazard ring $L$ (the commutative ring hosting the universal formal group law) using the formal group law on $\pi_*(\mathrm{MU})$ that calculates the first Chern class of a tensor product of complex line bundles.
    \item The ring $\pi_*(\mathrm{MU})$ is isomorphic to the bordism ring of closed, stably almost complex manifolds by the Pontryagin--Thom isomorphism.
\end{itemize}

Now let $R$ be a noetherian commutative ring. Voevodsky~\cite{p24:MR1648048} constructed a \emph{motivic stable homotopy category} $\mathrm{SH}(R)$ that is home to cohomology theories for smooth $R$-schemes in much the same way that the category of spectra is home to cohomology theories for CW-complexes. In particular, there is an object $\mathrm{MGL} \in \mathrm{SH}(R)$ analogous to the spectrum $\mathrm{MU}$. This object is constructed using an algebro-geometric version of Thom's construction for $\mathrm{MU}$. Over fields, the relationship between the homotopy groups of $\mathrm{MGL}$ and formal group laws is the same, at least if you look in a certain range of bidegrees:

\begin{theorem}[Hopkins--Morel, Bachmann--Hopkins~\cite{p24:bachmannHopkins2026Motivic}]
    \label{p24:thm:mgl_field}
    For any field $k$, the natural map $L \to \mathrm{MGL}^{2*, *}(k)$ is an isomorphism.
\end{theorem}

Now suppose $R = k$ is a field of characteristic zero. Levine and Morel~\cite{p24:MR2286826} defined a cohomology theory $\Omega^*(X)$ for smooth $k$-schemes $X$ called \emph{algebraic cobordism}. This cohomology theory is designed to emulate the aspects of $\mathrm{MU}$ that we understand using the Pontryagin--Thom isomorphism: roughly speaking, the cocycles for algebraic cobordism are certain $X$-schemes, which are subjected to a cobordism-like relation. Levine proved an analog of the Pontryagin--Thom isomorphism in this situation:

\begin{theorem}[Levine~\cite{p24:MR2567421}]
    \label{p24:thm:levine}
    For quasi-projective smooth schemes $X$ over $k$, the natural ring homomorphism $\Omega^*(X) \to \mathrm{MGL}^{2*, *}(X)$ is an isomorphism.
\end{theorem}

More recently, Annala~\cite{p24:MR4346005} defined a version of algebraic cobordism $\Omega^*(X)$ for any derived scheme $X$ that is noetherian, divisorial, and of finite dimension. There is a graded ring homomorphism $\Omega^*(X) \to \mathrm{MGL}^{2*, *}(X)$. It is expected that $\Omega^*(X) \cong \mathrm{MGL}^{2*, *}(X)$ for certain nice schemes $X$.\footnote{For a specific conjecture that applies to more general $X$ and a slightly different version of $\mathrm{MGL}$, see~\cite{p24:MR4810064}.} We now know this expectation is true for some $X$ given the recent proof of resolution of singularities (specifically using strict log resolution):

\begin{theorem}
    \label{p24:thm:omega_mgl_iso}
    The natural map $\Omega^*(X) \to \mathrm{MGL}^{2*, *}(X)$ is an isomorphism whenever $X$ is a quasi-projective smooth scheme over a perfect field $k$.
\end{theorem}

This result was known to experts, assuming resolution of singularities, weak factorization, and the results of Bachmann and Hopkins~\cite{p24:bachmannHopkins2026Motivic}. The general strategy involves an analysis of both sides of the isomorphism. The analysis of $\mathrm{MGL}^{2*, *}(X)$ is similar to Levine's
proof~\cite{p24:MR2567421}, so we will focus on $\Omega^*(X)$, where we have the following result whose proof we will outline.

\begin{theorem}
    \label{p24:thm:lazard_iso}
    If $R$ is a noetherian local ring of finite dimension, then the canonical map $L \to \Omega^*(\mathrm{Spec}(R))$ classifying the formal group law is an isomorphism.
\end{theorem}

\section{Algebraic Cobordism of Local Rings}
From now on, we work in the framework of derived schemes, derived pullbacks, etc. In particular, the term \emph{scheme} will refer to derived schemes unless otherwise stated, and the pushforward of quasicoherent sheaves is to be understood as a functor between derived categories.

Annala~\cite{p24:Annala2023Spivak} proved that the map $L \to \Omega^*(\mathrm{Spec}(R))$ is injective by adapting Quillen's argument~\cite{p24:MR290382} for the analogous topological statement, so we only need to prove surjectivity. This is done by adapting more of Quillen's argument to the algebraic case. From now on, we assume $R$ is a noetherian local ring of finite dimension and we let $X = \mathrm{Spec}(R)$. Let $k = R/\mathfrak{m}$ denote the residue field of $R$. The \emph{closed fiber} of a map of schemes $Y \to X$ is the fiber product $Y_k = Y \times_X \mathrm{Spec}(k)$. The \emph{geometric closed fiber} is $Y_{\overline{k}} = Y \times_X \mathrm{Spec}(\overline{k})$.

\begin{lemma}
    \label{p24:lem:positive_degree_vanishing}
    For all $n > 0$, $\Omega^n(\mathrm{Spec}(R)) = 0$.
\end{lemma}
\begin{proof}[Proof sketch]
    Suppose we have a projective quasi-smooth morphism $f : Y \to X$ of virtual relative dimension $-n$ for $n > 0$. We show that the induced class $f_! 1 \in \Omega^*(X)$ vanishes by induction on $\dim t_0(Y_k)$.

    For the base case ($\dim t_0(Y_k) = -\infty$) of the induction, we use the fact that since $R$ is a local ring and $Y$ is proper over $X$, $Y = \emptyset$.

    For the induction step, factor $f$ as a closed embedding $i : Y \to \mathbb{P}^N_X$ followed by the projection $\pi : \mathbb{P}^N_X \to X$. Let $b : B \to \mathbb{P}^N_X$ be the blow-up of $Y$ in $\mathbb{P}^N_X$ and let $E \subseteq B$ denote the exceptional divisor. We then have the following \emph{residual identity}, where $c = N + n$:
    \begin{equation}
        \label{p24:eqn:residual_identity}
        i_! 1 = -b_!(c_1(\mathcal{O}(-E))^c) + i_! \sum_{|I| > 0} \lambda_I c_I(N_i)
    \end{equation}
    where $I$ ranges over all multi-indices, $N_i$ denotes the normal bundle of the closed embedding $i$, and $\lambda_I \in L$ are elements of negative degree.

    By establishing some moving lemmas, it follows that a product of first Chern classes can be written as an $L$-linear combination of successive divisors, i.e. divisors, divisors on divisors, and so on. So the first term in~(\ref{p24:eqn:residual_identity}) can be represented by an $L$-linear combination of schemes of closed fiber dimension at most $\max \{ -n, \dim t_0(Y_k) - 1 \}$. Similar arguments show that the same is true for any monomial in Chern classes of a vector bundle after passing to the flag bundle. Hence the terms of the sum can also be represented by schemes of closed fiber dimension $\leq \dim t_0(Y_k) - 1$ because they are positive weight Chern monomials. By the induction hypothesis, all of these terms vanish.
\end{proof}

\begin{lemma}
    \label{p24:lem:smooth_generation}
    As an $L$-module, $\Omega^*(X)$ is generated by the classes of projective smooth $X$-schemes.
\end{lemma}
\begin{proof}[Proof sketch]
    Again, suppose we have a projective quasi-smooth morphism $f : Y \to X$ of virtual relative dimension $n$. Let $Z \subseteq t_0(Y_{\overline{k}})$ denote the nonsmooth locus of $Y_{\overline{k}}$. By induction on $\dim Z$, we prove that $f_! 1$ can be replaced by an $L$-linear combination of projective smooth $X$-schemes. If the dimension of $Z$ is $-\infty$, i.e. it is empty, then we are done, so assume $\dim Z$ is finite. Then as in the proof of Lemma~\ref{p24:lem:positive_degree_vanishing}, we factor $f$ as $i : Y \to \mathbb{P}^N_X$ and the projection and form the blow-up $b : B \to \mathbb{P}^N_X$ with exceptional divisor $E \subseteq B$. We will use the residual identity~(\ref{p24:eqn:residual_identity}). The dimension of the non-smooth part geometric closed fiber of the blow-up is at most $\dim Z + c - 1$, where $c = N - n$. Writing $\mathcal{O}(-E)$ as a ratio of very ample line bundles, we can use Bertini's theorem to reduce the dimension of the non-smooth locus to $\dim Z - 1$ if we are able to choose certain sections. These sections can always be chosen if $k$ is infinite. If the residue field is finite, we have to pass to two \'etale extensions of $R$ of sufficiently large coprime degrees such that these sections become available. Then in $\Omega^*(-)$, restriction followed by transfer is multiplication by the degree of the extension. If necessary, the first term of the residual identity can be written in terms of restriction followed by transfer for these two \'etale extensions (by the coprime degrees assumption), and so in any case we can reduce the dimension of the non-smooth locus by $1$ for this term.

    The other terms in the residual identity can be dealt with similarly using flag bundles. Inducting on $\dim Z$ then gives the result.
\end{proof}

Let $B^*(X) = \Omega^*(X) \otimes_L \mathbb{Z}$, where $L \to \mathbb{Z}$ is the map corresponding to the additive formal group law over $\mathbb{Z}$. Now that these lemmas have been established, we only need to show that $B^*(X) \cong \mathbb{Z}$ in order to show that the map $L \to \Omega^*(X)$ is surjective.

\begin{lemma}
    \label{p24:lem:degree_zero}
    The commutative ring $\Omega^0(X)$ is $\mathbb{Z}$.
\end{lemma}
\begin{proof}[Proof sketch]
    By Lemmas~\ref{p24:lem:positive_degree_vanishing} and~\ref{p24:lem:smooth_generation}, $\Omega^0(X)$ is generated as an abelian group by finite \'etale maps $Y \to X$, so suppose $Y$ is finite \'etale. In the case that $Y \cong \mathrm{Spec}(S)$ where $R \to S$ is a monogenic \'etale extension of degree $d$, $Y$ is the zero locus $i : Y \to \mathbb{P}^1_X$ of a section of $\mathcal{O}(d)$ in $\mathbb{P}^1_X$. In $\Omega^*(\mathbb{P}^1_X)$, we have $i_! 1 = [d](c_1(\mathcal{O}(1))) = d \cdot c_1(\mathcal{O}(1))$, as $c_1(\mathcal{O}(1))^2 = 0$, so the higher terms of the formal group law drop out. So we get $f_! 1 = d\pi_! c_1(\mathcal{O}(1)) = d \in \mathbb{Z} \subseteq \Omega^0(X)$. A similar argument involving transfers for two \'etale extensions of large coprime degrees handles the non-monogenic case.
\end{proof}

The negative degrees are handled by the following lemmas.
\begin{lemma}
    \label{p24:lem:factorial_torsion}
    If $n > 0$, then $B^{-n}(X)$ is $n!$-torsion.
\end{lemma}
\begin{proof}[Proof sketch]
    Suppose we have a class $x \in B^{-n}(X)$ that comes from a projective smooth morphism $f : Y \to X$. We can take $f$ to be a closed embedding $i : Y \to \mathbb{P}^{2n + 1}_X$ (by choosing generic linear projections to embed into a projective space of dimension $2n + 1$; we may need to pass to large \'etale extensions of coprime degrees, using similar arguments as above, to actually make these choices) followed by the projection $\pi : \mathbb{P}^{2n + 1}_X \to X$. Since $R$ is a local ring, $K^0(X) \cong \mathbb{Z}$. The projective bundle formula implies $c_{n + 1}(i_* \mathcal{O}_Y) = m \cdot c_1(\mathcal{O}(1))^{n + 1}$ for some $m \in \mathbb{Z}$. Applying a Riemann--Roch theorem without denominators to this equation and then $\pi_!$ gives $(-1)^n n! x = m [\mathbb{P}^n] = 0$, since $[\mathbb{P}^n] \in L^{-n}$.
\end{proof}

For a vector bundle $V$ on $X$, define its \emph{Euler class} to be
\[
    E_t(V) = \prod_{a = 1}^{q - 1} \prod_i (at + x_i) \in B^*(X)[t]
\]
where the $x_i$ are the Chern roots of $V$. This can be extended to virtual vector bundles by the formula $E_t(V - W) = \frac{E_t(V)}{E_t(W)} \in B^*(X)[t^{\pm 1}]$.

To complete the proof of Theorem~\ref{p24:thm:lazard_iso}, for each prime $q$, we develop a power operation in algebraic cobordism along with a $\mu_q$-fixed point localization formula similar to Quillen's power operation \cite{p24:MR290382}. This is used to prove that if $f : Y \to X$ is a projective quasi-smooth map, then $f_! E_t(-T_f) \in B^*(X)[t^{\pm 1}]/q$ is a polynomial in $t$. Note that a priori, $E_t(-T_f)$ is only a Laurent polynomial because $-T_f$ is generally a virtual vector bundle. This is proved using an equivariant localization formula whose proof uses projective space approximations of $\mathbb{G}_m$-classifying spaces and the projective bundle formula. This localization formula applies to the $\mu_q$-fixed points of a projective quasi-smooth $\mathbb{G}_m$-equivariant $X$-scheme that admits a closed embedding into $\mathbb{P}(V)_X$ for a $\mathbb{G}_m$-representation $V$.

If $R = R[q^{-1}]$, Quillen's construction of the power operation largely carries over to the algebraic case, because we can pass to an \'etale extension containing a primitive $q$th root of unity, giving us an identification of $\mu_q$ with $C_q$. In this case, the $\mu_q$-action comes from restricting the $\mathbb{G}_m$ action on $((\mathbb{P}^N_X)^{\times_X q} \times_X \mathbb{P}^1_X)/C_q$, where $C_q$ acts on the first factor by cyclic permutations and on the second factor by multiplication by a primitive $q$th root of unity.

However, when $\mathrm{char}(k) = q$, the situation becomes quite a bit more subtle. We still want to use the localization formula, so we want to look for the $\mu_q$-fixed points of some $\mathbb{G}_m$-action. However, in this situation, the groups $\mu_q$ and $C_q$ are quite different, so we cannot hope to form an analog of the $q$-fold fiber product power of $Y \to X$ with the permutation action as a $\mu_q$-equivariant object. Instead, take the moduli stack $\mathcal{M}$ of genus-zero stable maps of bidegree $(1, q - 1)$ to
\[
    \mathbb{P}^1_X \times_X \mathbb{P}\left(\mathcal{O}^{N + 1} \otimes \bigoplus_{a = 0}^{q - 1} \chi^{\otimes a}\right)_X,
\]
where $\chi$ is the standard character of $\mathbb{G}_m$. This has a $\mathbb{G}_m$-action where $\mathbb{G}_m$ acts by multiplication on the first factor and as the projectivization of the representation $\mathcal{O}^{N + 1} \otimes \bigoplus_{a = 0}^{q - 1} \chi^{\otimes a}$ on the second factor. Let $\mathcal{C}$ denote the universal curve above this stack, with evaluation maps $\zeta : \mathcal{C} \to \mathbb{P}^1_X$ and $e : \mathcal{C} \to \mathbb{P}\left(\mathcal{O}^{N + 1} \otimes \bigoplus_{a = 0}^{q - 1} \chi^{\otimes a}\right)_X$ and forgetful map $\pi : \mathcal{C} \to \mathcal{M}$. Next, let $\mathcal{R} = \mathrm{Hilb}^q(\mathcal{C}/\mathcal{M})$, the relative length-$q$ Hilbert scheme (in this case, a stack). Now apply the functorial destackification of Bergh and Rydh~\cite{p24:bergh2019functorialdestackificationweakfactorization} (the output of which may still be a stack) to produce a stack $\mathcal{S}$. At this point, we restrict the $\mathbb{G}_m$-action on this destackification along the group homomorphism $\mathbb{G}_m \to \mathbb{G}_m$ given by the $m$th power map, where $m \notin (q)$ is the least common multiple of the root indices of the destackification. We then form a finite flat cover $S$ of the coarse moduli space of this destackification of degree prime to $q$ that has certain roots of the line bundles corresponding to the exceptional divisors (obtained from destackification) with their canonical sections. The scheme $S$ turns out to be a projective quasi-smooth scheme over $X$, so it has a pushforward in algebraic cobordism. Let $\mathcal{T} \subset \mathcal{C} \times_{\mathcal{M}} \mathcal{R}$ be the subscheme such that $\mathcal{T} \to \mathcal{R}$ is the finite flat map of rank $q$ whose fiber over a point of $\mathcal{R}$ is the corresponding length-$q$ subscheme. Let $T = \mathcal{T} \times_{\mathcal{R}} S$.

Finally, form the $X$-scheme $Y'$ by taking the pullback
\[
    \begin{tikzcd}
        \arrow[from=1-1, to=1-2]
        \arrow[from=1-1, to=2-1]
        \arrow[from=1-2, to=2-2]
        \arrow[from=2-1, to=2-2]
        Y' & \mathrm{Res}_{T/S}(Y \times_X T) \\
        S & \mathrm{Res}_{T/S}\left(\mathbb{P}\left(
        \mathcal{O}^{N + 1} \otimes \bigoplus_{a = 0}^{q - 1} \chi^{\otimes a}\right)_T\right)
    \end{tikzcd}
\]
Here $\mathrm{Res}_{T/S}(-)$ denotes Weil restriction. The $X$-scheme $Y'$ is a projective quasi-smooth $\mathbb{G}_m$-equivariant $X$-scheme. The bottom arrow is induced by the evaluation map $e$, and the right arrow comes from applying $\mathrm{Res}_{T/S}(-)$ to the map $(y, t) \mapsto [i(y) \otimes (1, \zeta(t), \ldots, \zeta(t)^{q - 1})]$. This pullback square imposes ``membership in $Y$''.

There is a \emph{support line bundle} $L_0$ on the Hilbert scheme $\mathcal{R}$, which is the pullback of $\mathcal{O}_{\mathbb{P}_X^q}(1)$ along the map $\mathcal{R} \to \mathbb{P}_X^q$ encoding the divisor induced by the image of the length-$q$ subscheme under $\zeta$, counting multiplicity. This pulls back to a $\mathbb{G}_m$-equivariant line bundle on $Y'$. Also, $\mathcal{M}$ has a $\mathbb{G}_m$-equivariant line bundle $\Lambda$ called the \emph{determinant line bundle} given by the formula
\[
    \Lambda = \det \pi_*(\zeta^* \mathcal{O}_{\mathbb{P}^1}(1 - q) \otimes e^* \mathcal{O}_{\mathbb{P}\left(\mathcal{O}^{N + 1} \otimes \bigoplus_{a = 0}^{q - 1} \chi^{\otimes a}\right)_X}(1))
\]
Let
\[
    \alpha = c_1^{\mathbb{G}_m}(\Lambda)^{q - 1} \prod_{a = 0}^{q - 1} c_1^{\mathbb{G}_m}(L_0 \otimes \chi^{ma})
\]
in the $\mathbb{G}_m$-equivariant algebraic cobordism of $Y'$. If we apply the localization formula to $\alpha$, the factors of $\alpha$ coming from $\Lambda$ and $L_0$ cancel with some other factors coming from the moving part of the virtual tangent bundle of $Y'$ restricted to $(Y')^{\mu_q}$, resulting in the expression $D f_! E_{mt}(-T_f)$, which is a polynomial in $t$ by the localization formula. Here $D \in \mathbb{F}_q^\times$.

\begin{lemma}
    \label{p24:lem:mod_prime}
    If $n > 0$, then for every prime $q$, $B^{-n}(X)/q = 0$.
\end{lemma}
\begin{proof}[Proof sketch]
    If $f : Y \to X$ is a projective smooth morphism of relative dimension $n > 0$ and the $x_i$ are Chern roots for $T_f$, we have
    \begin{align*}
        f_! E_t(-T_f) & = f_!\left( \prod_{a = 1}^{q - 1} \prod_{i = 1}^n (at + x_i)^{-1} \right) \\
        & = f_!\left( \prod_{a = 1}^{q - 1} \prod_{i = 1}^n \frac{1}{at} \left( 1 - \frac{x_i}{at} + \frac{x_i^2}{(at)^2} + \cdots \right) \right).
    \end{align*}
    The sums terminate because the Chern roots are nilpotent. The greatest power of $t$ that can appear is $t^{-(q - 1)n}$, which has coefficient $((q - 1)!)^{-n} f_! 1$. But by the fact that this expression is polynomial, we get $((q - 1)!)^{-n} f_! 1 = 0$. Modulo $q$, $(q - 1)!$ is invertible, and therefore $f_! 1 = 0$ in $B^{-n}(X)/q$.
\end{proof}

Combining Lemmas~\ref{p24:lem:positive_degree_vanishing}, \ref{p24:lem:degree_zero},
\ref{p24:lem:factorial_torsion}, and~\ref{p24:lem:mod_prime}, we get that $B^*(X) \cong \mathbb{Z}$, and therefore $L \to \Omega^*(X)$ is surjective.
Combining this with Annala's injectivity result~\cite{p24:Annala2023Spivak}, we get Theorem~\ref{p24:thm:lazard_iso}.

\section{Additional Results}

The proof of Theorem~\ref{p24:thm:omega_mgl_iso} involves similar ideas, but is more complicated. For example, Lemma~\ref{p24:lem:positive_degree_vanishing} becomes the statement that $\Omega^n(X)$ vanishes when $n$ is larger than $d = \dim(X)$ and the analogue of Lemma~\ref{p24:lem:smooth_generation} states that $\Omega^n(X)$ is generated by smooth $k$-schemes projective over $X$ of dimension $d - n$ (assume $X$ is equidimensional here for simplicity). The analysis of the power operations is more subtle: care must be taken to identify the coefficient of $1 = t^0$ in $f_! E_t(-T_f)$.

Here are some other interesting results that were obtained in this vein:
\begin{theorem}
    \label{p24:thm:mixed_characteristic}
    For any excellent mixed-characteristic DVR $R$, the comparison map $\Omega^*(\mathrm{Spec}(R)) \to \mathrm{MGL}^{2*, *}(\mathrm{Spec}(R))$ is an isomorphism in all degrees $*$.
\end{theorem}
\begin{theorem}
    \label{p24:thm:small_dimension}
    If $X$ is a quasi-projective smooth variety of dimension $d < p$ over a field $k$ of characteristic $p$, then the comparison map $\Omega^*(X) \to \mathrm{MGL}^{2*, *}(X)$ is an isomorphism in all degrees $*$.
\end{theorem}

\begin{aistatement}These results were obtained using Astra~6.2 for mathematical reasoning and
Opus~5.5 for coordinating agents. The author takes no credit for any of the results,
methods, or ideas presented here. Everything in this article was written by the author and reflects his partial understanding of the results. These results have not yet
been completely verified, and the author does not claim to completely understand all the results at this time.
\end{aistatement}

\contributoraddress{}{Massachusetts Institute of Technology}
\end{piece}

\begin{piece}{p23}
\contributionbookmark{Descendability of L\_T(2)K(L\_K(1) S)}
\contribution{Descendability of $L_{T(2)}\mathrm{K}(L_{K(1)} \mathbb{S})$}{Sanath K. Devalapurkar, Jeremy Hahn, David Jongwon Lee, and Allen Yuan}{Devalapurkar, Hahn, Lee, and Yuan}{Descendability of $L_{T(2)}\mathrm{K}(L_{K(1)} \mathbb{S})$}
\begin{abstract}
At every prime $p$, we prove that the unit map
\[
  L_{T(2)}\mathbb{S} \longrightarrow
  L_{T(2)}\mathrm{K}(L_{K(1)}\mathbb{S})
\]
is descendable.  In particular, the poset of smashing localizations
of $T(2)$-local spectra satisfies descent along this map. The main ingredient is an AI-generated proof that \[L_{T(2)} \mathbb{S} \to L_{T(2)} \left((L_{T(2)}\mathbb{S})^{tS^1} \right)\]
is descendable.
\end{abstract}

\section{Introduction}\label{p23:sec:main}

For decades, a central challenge in homotopy theory has been to understand the $T(2)$-local stable homotopy category, for example by understanding the poset of smashing localizations of that category.

The recent disproof of Ravenel's telescope conjecture \cite[{Conjecture~10.5}]{p23:Ravenel} in \cite[{Theorem~6.25}]{p23:BHLS} proves that
\[L_{T(2)} \mathrm{K}(L_{K(1)} \mathbb{S}) \not \simeq L_{K(2)} \mathrm{K}(L_{K(1)}\mathbb{S}).\]
In particular, $K(2)$-localization is a naturally defined smashing localization that is not the identity on $T(2)$-local spectra.  A third a priori distinct smashing
localization is \emph{cyclotomic completion}
$X \mapsto X^{\wedge}_{\mathrm{cyc}}$
\cite[{Proposition~6.19}]{p23:BCSY}
(see also \cite[{Recollection~6.16}]{p23:BHLS}).
However, it follows from
\cite[{Theorems~6.1 and~6.18}]{p23:BHLS} and \cite[{Theorem~1.4.6}]{p23:HRWFiltration}
(see also the proof of \cite[{Theorem~7.21}]{p23:BHLS}) that
\begin{equation}\label{p23:eq:cyclotomic-comparison}
L_{T(2)}\mathrm{K}(L_{K(1)} \mathbb{S})^{\wedge}_{\mathrm{cyc}} \simeq L_{K(2)} \mathrm{K}(L_{K(1)}\mathbb{S}).
\end{equation}
In other words, the algebraic $K$-theory of the $K(1)$-local sphere is incapable of distinguishing cyclotomic completion from $K(2)$-localization.

Continuing on in this manner, it is plausible that powerful theorems about algebraic $K$-theory and topological cyclic homology allow for a fine-grained understanding of Bousfield localizations of $L_{T(2)}\mathrm{K}(L_{K(1)} \mathbb{S})$-modules.  There remains, however, the concern that the category of $T(2)$-local $L_{T(2)}\mathrm{K}(L_{K(1)}\mathbb{S})$-modules may be substantially simpler than the category of $T(2)$-local spectra.  The main result of this note is that we need not worry:

\begin{theorem} \label{p23:thm:main}
At every prime $p$, the morphism
\[L_{T(2)} \mathbb{S} \to L_{T(2)} \mathrm{K}(L_{K(1)} \mathbb{S})\]
is descendable.
\end{theorem}

Theorem~\ref{p23:thm:main} provides a strong guarantee that redshifted algebraic $K$-theory faithfully reflects the whole Bousfield lattice between $T(2)$-localization and $K(2)$-localization. In particular, $T(2)$-local Bousfield localizations are distinct if and only if they are after base change to $L_{T(2)}\mathrm{K}(L_{K(1)}\mathbb{S})$, and they are smashing if and only if they are after base change (see \cite[{Corollary~9.11}]{p23:BCHNPS}). Combining Theorem~\ref{p23:thm:main} with \eqref{p23:eq:cyclotomic-comparison} immediately implies the following unpublished result of Burklund--Clausen--Levy:

\begin{corollary}[Burklund--Clausen--Levy]
In the category of $T(2)$-local spectra, cyclotomic completion and $K(2)$-localization are naturally equivalent smashing localizations.
\end{corollary}

\begin{remark}
For $p\geq 5$, we will prove that the tenth tensor power of the natural map
\[
 \mathrm{fib}\left(
 L_{T(2)}\mathbb{S}\longrightarrow
 L_{T(2)}\mathrm{K}(L_{K(1)}\mathbb{S})
 \right)\longrightarrow L_{T(2)}\mathbb{S}
\]
is null. In particular, for every $T(2)$-local spectrum $X$,
the $L_{T(2)}\mathrm{K}(L_{K(1)}\mathbb{S})$-based Adams
spectral sequence in $T(2)$-local spectra computing $\pi_*X$
has the horizontal vanishing line
\[
 E_{11}^{s,t}=0\qquad\text{for all }s\geq 10
\]
on its $11$th page \cite[{Proposition~2.29}]{p23:MathewExamples}.
\end{remark}

As was anticipated before the current work, the proof of Theorem~\ref{p23:thm:main} follows by combining a construction of Yuan with the following result:

\begin{theorem} \label{p23:thm:desc}
At any prime $p$, the morphism
\[L_{T(2)} \mathbb{S} \to L_{T(2)} \left((L_{T(2)}\mathbb{S})^{tS^1} \right)\]
is descendable.
\end{theorem}

The main body of this note is an exposition of an AI-generated proof of Theorem~\ref{p23:thm:desc}.

\begin{remark}
While it is easiest to deduce Theorem~\ref{p23:thm:main} from Theorem~\ref{p23:thm:desc} using a construction of Yuan \cite[{\S3}]{p23:Yuan}, the idea that these two theorems are linked was heavily inspired by forthcoming work of Devalapurkar--Heuts--Schlank on a higher chromatic Beilinson fiber square.
\end{remark}

\begin{remark}
It is more straightforward to prove that
\[L_{T(1)} \mathbb{S} \to L_{T(1)} \left((L_{T(1)}\mathbb{S})^{tS^1} \right)\]
is descendable.  In parallel to our height $2$ discussion here, this descendability reduces the height $1$ telescope conjecture to the isomorphism
\[L^f_1 \mathrm{K}(\mathbb{Q}_p) \simeq L_1 \mathrm{K}(\mathbb{Q}_p).\]
Chedalavada gave a different reduction of the height $1$ telescope conjecture to this same isomorphism \cite[{proof of Corollary~4.3 and Theorem~4.4}]{p23:Chedalavada}.
\end{remark}

Our work here leaves open the following question, which is also closely related to \cite[{Question~1.1 and Remark~1.2}]{p23:BenMoshe}.

\begin{question}
Is it true, at all primes $p$ and for all heights $n$, that
\[L_{T(n)} \mathbb{S} \to L_{T(n)} \left((L_{T(n)}\mathbb{S})^{tS^1} \right)\]
is descendable?
\end{question}

\section{Proof of Theorem~\ref{p23:thm:main} given Theorem~\ref{p23:thm:desc}}

To deduce Theorem~\ref{p23:thm:main} from Theorem~\ref{p23:thm:desc}, it suffices to construct an $\mathbb{E}_{\infty}$-morphism
\[L_{T(2)} \mathrm{K}(L_{K(1)}\mathbb{S}) \to L_{T(2)} \left((L_{T(2)}\mathbb{S})^{tS^1} \right).\]
Note by purity \cite[{Theorem~A(ii)}]{p23:LMMT} and the height $1$ telescope conjecture \cite[{Theorem~4.4}]{p23:Chedalavada} that
\[
  L_{T(2)}\mathrm{K}(L_1^f\mathbb{S})
  \xrightarrow{\ \simeq\ }
  L_{T(2)}\mathrm{K}(L_{K(1)}\mathbb{S}),\]
so it suffices to construct an $\mathbb{E}_{\infty}$-ring map
\[ L_{T(2)}\mathrm{K}(L_1^f\mathbb{S}) \to L_{T(2)} \left((L_{T(2)}\mathbb{S})^{tS^1} \right).\]

Yuan's construction \cite[{\S3}]{p23:Yuan}, in the form given by
Ben-Moshe \cite[{Proposition~6.5}]{p23:BenMoshe}, provides for any $T(2)$-local $\mathbb{E}_{\infty}$-ring $E$ a map of
$\mathbb{E}_\infty$-rings
\[
  L_{T(2)}\mathrm{K}(E^{tC_p})
  \longrightarrow L_{T(2)}(E^{tS^1}).
\]
Setting $E=L_{T(2)}\mathbb{S}$, it remains only to note that $(L_{T(2)}\mathbb{S})^{tC_p}$ is $L_1^f$-local.  Indeed, Kuhn's Tate vanishing theorem \cite[{Theorem~1.5}]{p23:Kuhn} implies that this Tate construction is $T(2)$-acyclic, but it is also $L_2^f$-local because $L_2^f$-local spectra are closed under limits and colimits.

\section{Proof of Theorem~\ref{p23:thm:desc}}

We work in the category of $T(2)$-local spectra at a fixed prime $p$, and denote the unit by
$\mathbf{1}=L_{T(2)}\mathbb{S}$. For a space $X$, we write $\mathbf{1}[X]$ for $L_{T(2)} \Sigma^{\infty}_+ X$, and we write $\mathbf{1}^X$ for the spectrum of maps $\mathrm{Hom}(\mathbf{1}[X],\mathbf{1})$.  We write $\mathbf{1}^{tS^1}$ for the $T(2)$-localization
of the Tate construction for the trivial circle action on $\mathbf{1}$.

Consider the fiber sequence
\[
  I\xrightarrow{f} \mathbf{1} \to \mathbf{1}^{tS^1}.
\]
We will soon show that:
\begin{itemize}
\item If $p \ge 5$, then $f^{\otimes 10} \simeq 0$.
\item If $p=3$, then $3^4 f^{\otimes 10} \simeq 0$.
\item If $p=2$, then $2^{14} f^{\otimes 10} \simeq 0$.
\end{itemize}
Upon accomplishing this, Theorem~\ref{p23:thm:desc} is proved for $p\ge 5$ (see \cite[{Definitions~2.28 and~2.30}]{p23:MathewExamples}).  When $p=2$ or $p=3$, we are done by the following proposition:

\begin{proposition}
Let $A$ denote $\mathbf{1}^{tS^1}$, or more generally any commutative algebra in the category of $T(2)$-local
spectra, and let
\[
  I\xrightarrow{f}\mathbf{1}\to A
\]
be the fiber sequence associated to its unit map.
Suppose that there exist positive integers $k$ and $m$ such that
\[
  p^k f^{\otimes m}=0.
\]
Then $A$ is descendable.
\end{proposition}

\begin{proof}
Consider the Adams tower
\[
  P=\bigl(\cdots\longrightarrow I^{\otimes 3}
  \longrightarrow I^{\otimes 2}
  \xrightarrow{\mathrm{id}\otimes f} I
  \xrightarrow{f}\mathbf{1}\bigr).
\]
As a pro-object in $T(2)$-local spectra, $P \otimes P \simeq P$, and it follows that $P$ admits a canonical cocommutative coalgebra structure with counit $P \to \mathbf{1}$.

The spectrum of maps of pro-objects in $T(2)$-local spectra from $P$ to $\mathbf{1}$, or more explicitly
\[E=\mathrm{colim}_{j \ge 0} \mathrm{Hom}(I^{\otimes j},\mathbf{1}),\]
is therefore canonically an $\mathbb{E}_{\infty}$-ring spectrum.  Note that the colimit defining this $\mathbb{E}_{\infty}$-ring $E$ is taken in spectra (rather than $T(2)$-local spectra).

By hypothesis, $p^k=0$ in $\pi_0 E$. On the other hand, each
term in the colimit defining $E$ is $T(2)$-local and hence $L_2^f$-local. Since $L_2^f$
is smashing, $E$ is itself $L_2^f$-local. By the May nilpotence theorem of Mathew--Naumann--Noel
\cite[{Theorem~A}]{p23:MNN}, $E$ is trivial.
\end{proof}

\subsection{From the circle to finite $p$-groups}
\label{p23:sec:circle-tate-transfer}

There is a canonical commutative diagram
\[
\begin{tikzcd}[column sep=25pt,row sep=16pt]
  I\arrow[r,"f"]\arrow[d]
   & \mathbf{1}\arrow[r]\arrow[d,"\mathrm{const}"]
   & \mathbf{1}^{tS^1}\arrow[d,equal]\\
  \Sigma\mathbf{1}[BS^1]\arrow[r,"\mathrm{Nm}"']
   & \mathbf{1}^{BS^1}\arrow[r] & \mathbf{1}^{tS^1},
\end{tikzcd}
\]
where the left-hand square is a pullback.

Fix an integer $s \ge 1$, and consider the inclusion of the cyclic group $C_{p^s}$ of order $p^s$ into $S^1$.  Pulling back the map $I \to \Sigma \mathbf{1}[BS^1]$ along the map $\Sigma \mathbf{1}[BC_{p^s}] \to \Sigma \mathbf{1}[BS^1]$, we obtain the following pasting of two pullback squares:

\[
\begin{tikzcd}[column sep=25pt,row sep=16pt]
 I_s\arrow[r]\arrow[d] & I\arrow[r,"f"]\arrow[d]
   & \mathbf{1}\arrow[d,"\mathrm{const}"]
 \\
 \Sigma\mathbf{1}[BC_{p^s}]\arrow[r]
   & \Sigma\mathbf{1}[BS^1]\arrow[r,"\mathrm{Nm}"']
   & \mathbf{1}^{BS^1}.
\end{tikzcd}
\]

We write $f_{s}$ to denote the composite $I_s\to I \to\mathbf{1}$.  Soon, we will prove the following for an arbitrary $s \ge 1$:

\begin{itemize}
\item If $p \ge 5$, then
\[f_s^{\otimes 5}:I_s^{\otimes 5} \to \mathbf{1} \]
is null.
\item If $p=3$, then
\[9f_{s}^{\otimes 5}:I_s^{\otimes 5} \to \mathbf{1}\]
is null.
\item If $p=2$, then
\[2^7 f_s^{\otimes 5}:I_s^{\otimes 5} \to \mathbf{1}\]
is null.
\end{itemize}

Since we are working in a $p$-complete context,
\[I\simeq\operatorname*{colim}_s I_s.\]
After the above is proved, we will know that the restriction of
\[f^{\otimes 5}:I^{\otimes 5} \to \mathbf{1}\] along
$I_s^{\otimes 5} \to I^{\otimes 5}$ is killed by a fixed power of $p$ for every $s \ge 1$. The difficulty is that these nullhomotopies need not be compatible as $s$ varies, but the following standard trick shows this does not matter after taking a tensor square:

\begin{proposition}\label{p23:prop:tensor-sequential-colimits}
Let $\mathcal{C}$ be a stable symmetric monoidal $\infty$-category
admitting countable colimits, in which the tensor product preserves
countable colimits separately in each variable.
Suppose that $X\simeq\operatorname*{colim}_s X_s$ is a sequential
colimit and that $g\colon X\to Y$ restricts to a null map on
each $X_s$. Then $g^{\otimes 2}$ is null.
\end{proposition}

\begin{proof}
Consider the cofiber sequence
\[
 \bigoplus_s X_s
 \xrightarrow{1-\mathrm{shift}}
 \bigoplus_s X_s
 \longrightarrow X
 \xrightarrow{\delta}
 \Sigma\bigoplus_s X_s.
\]
By assumption, $g$ factors through $\delta$.

On the other hand, writing $g_s$ for the restriction of $g$
to $X_s$, naturality of the above construction gives
a commutative diagram
\[
\begin{tikzcd}[column sep=50pt,row sep=24pt]
 X^{\otimes 2}
   \arrow[r]
   \arrow[d,"g\otimes\mathrm{id}"']
 & \displaystyle\Sigma\bigoplus_s X_s^{\otimes 2}
   \arrow[d,"{\Sigma\bigoplus_s(g_s\otimes\mathrm{id})}"]\\
 Y\otimes X
   \arrow[r,"\mathrm{id}\otimes\delta"']
 & \displaystyle\Sigma\bigoplus_s (Y\otimes X_s).
\end{tikzcd}
\]
Here we have used that
$X^{\otimes 2}\simeq\operatorname*{colim}_s X_s^{\otimes 2}$
by cofinality of the diagonal.

The right vertical map is null by assumption. It follows that
$(\mathrm{id}\otimes\delta)\circ(g\otimes\mathrm{id})$ is null.
Since $g$ factors through $\delta$, so is $g^{\otimes 2}$.
\end{proof}

\subsection{A diagram for each power of the Fourier class}

It remains to study tensor powers of $f_s:I_s \to \mathbf{1}$ for a fixed $s\geq 1$. As we will explain, it will be convenient to do so after first base-changing to a height $2$ cyclotomic extension $\mathbf{1}[\zeta_{p^r}]$ of the $T(2)$-local sphere.

For any integer $r\geq s$, consider the pullback square
\[
\begin{tikzcd}[column sep=32pt,row sep=18pt]
 BC_{p^s}\times(S^1/C_{p^r}) \arrow[r,"\rho_r"]\arrow[d]
    & BC_{p^r}\arrow[d]\\
 BC_{p^s}\arrow[r] & BS^1.
\end{tikzcd}
\]
The upper left corner is a product since $C_{p^s}$ acts trivially
on $S^1/C_{p^r}$. The restriction of $\rho_r$ to $BC_{p^s}$ is
the inclusion, and its restriction to the circle classifies the
cover $S^1\to S^1/C_{p^r}$.

We claim that the composite
\[
 \Sigma\mathbf{1}[BC_{p^s}]\longrightarrow
 \Sigma\mathbf{1}[BS^1]\xrightarrow{\mathrm{Nm}}
 \mathbf{1}^{BS^1}\longrightarrow\mathbf{1}^{BC_{p^r}}
\]
is the framed transfer along the left vertical map, followed by
$(\rho_r)_*$ and the finite group norm $\mathbf{1}[BC_{p^r}] \to \mathbf{1}^{BC_{p^r}}$. Indeed, the circle norm pairing is framed transfer along
the diagonal of $BS^1$ followed by collapse
(see \cite[{Theorem~I.4.1 and Corollary~I.4.3}]{p23:NSCyclic}). Pulling this diagonal
back in the second variable to $BC_{p^r}$ gives the composite
\[
 BC_{p^r}\xrightarrow{\Delta} BC_{p^r}\times BC_{p^r}
 \longrightarrow BS^1\times BC_{p^r}.
\]
Thus restriction of the circle norm to $BC_{p^r}$ is transfer
along $BC_{p^r}\to BS^1$ followed by the finite norm. The claim
now follows by base change in the pullback square above.

By Tate vanishing \cite[{Theorem~1.5}]{p23:Kuhn}, the
finite norm is an equivalence.
Inverting it and using the defining pullback square for $I_s$,
we obtain a commutative diagram
\begin{equation}\label{p23:eq:circle-tate-transfer}
\begin{tikzcd}[column sep=24pt,row sep=20pt]
 I_s\arrow[rr,"f_s"]\arrow[d]
    &&\mathbf{1}\arrow[d,"{\int_{BC_{p^r}}}"]\\
 \Sigma\mathbf{1}[BC_{p^s}]\arrow[r,"\mathrm{tr}"']
    &\mathbf{1}[BC_{p^s}\times(S^1/C_{p^r})]
       \arrow[r,"{(\rho_r)_*}"']
    &\mathbf{1}[BC_{p^r}].
\end{tikzcd}
\end{equation}
Here the right vertical map is the composite of the unit $\mathbf{1} \to \mathbf{1}^{BC_{p^r}}$ with the inverse norm. Precomposing with it integrates
a cochain over $BC_{p^r}$.

Write $|X|=\int_X 1$ for the semiadditive cardinality of a
$\pi$-finite space $X$ \cite[{Definition~2.1.5}]{p23:AmbiHeight}.
Since the framing of the circle is translation invariant, the
bottom row followed by the augmentation is the composite
\[
 \Sigma\mathbf{1}[BC_{p^s}]
 \xrightarrow{\Sigma\mathrm{aug}}\Sigma\mathbf{1}
 \xrightarrow{\eta}\mathbf{1},
\]
where $\eta$ is the class of the framed circle. Since $2\eta=0$,
we obtain
\begin{equation}\label{p23:eq:circle-tate-aug}
  2\,|BC_{p^r}|\,f_s=0.
\end{equation}

Write $\mathbf{1}[\zeta_{p^r}]$ for the $p^r$-th cyclotomic
extension at height $2$. Consider the cochain
\[
 \kappa\colon\mathbf{1}[(BC_{p^r})^2]
 \xrightarrow{\smile}\mathbf{1}[B^2C_{p^r}]
 \longrightarrow \mathbf{1}[\zeta_{p^r}]
\]
given by the cup product followed by the universal primitive
root of unity \cite[{Definition~4.7 and Proposition~4.8}]{p23:CSYCyclotomic}. We call $\kappa$ the Fourier class. Since it takes
values in the units of $\mathbf{1}[\zeta_{p^r}]$, we can form
$\kappa^j$ for any integer $j$.

Taking the tensor square of \eqref{p23:eq:circle-tate-transfer}
and using the Fubini formula for integration
\cite[{Proposition~2.1.18}]{p23:CSYAmbidexterity}, we obtain for
every $j\in\mathbb{Z}$ a commutative diagram
\begin{equation}\label{p23:eq:circle-tate-fourier}
\begin{tikzcd}[column sep=17pt,row sep=39pt]
 I_s^{\otimes 2}
   \arrow[rr,"f_s^{\otimes 2}"] \arrow[d]
 &&[22pt] \mathbf{1}
   \arrow[d,"{\int_{(BC_{p^r})^2}}"']
   \arrow[dr,"{\int_{(BC_{p^r})^2}\kappa^j}"]
 & \\
 \Sigma^2\mathbf{1}[(BC_{p^s})^2]
   \arrow[r,"{\mathrm{tr}^{\otimes 2}}"']
 & \mathbf{1}\big[(BC_{p^s}\times(S^1/C_{p^r}))^2\big]
   \arrow[r,"{(\rho_r\times\rho_r)_*}"']
 & \mathbf{1}[(BC_{p^r})^2]
   \arrow[r,"\kappa^j"']
 & \mathbf{1}[\zeta_{p^r}].
\end{tikzcd}
\end{equation}
We will use the top row to compare the resulting maps for
different values of $j$, and the bottom row to find a relation
among them.

\subsection{Integrals of powers of the Fourier class}

In order to apply \eqref{p23:eq:circle-tate-fourier}, we will want to have some understanding of the integral, over $(BC_{p^r})^2$, of various powers of $\kappa$.

\begin{remark}
For any integer $j$ prime to $p$, multiplication by $j$ is an
automorphism of $BC_{p^r}$. Thus a change of variables in the
first factor gives
\[
 \int_{(BC_{p^r})^2}\kappa^j(x,y)
 =\int_{(BC_{p^r})^2}\kappa(jx,y)
 =\int_{(BC_{p^r})^2}\kappa(x,y).
\]
\end{remark}

\begin{lemma}
Suppose $R$ is a $T(n)$-local commutative ring spectrum, and suppose that $X$ and $Y$ are $\pi$-finite abelian group spaces which are Fourier dual over $R$ (so that $R$ has appropriate higher roots of unity).  Denote by $\kappa(x,y) \in R^{X\times Y}$ the duality class.  Then the class $\int_{X\times Y} \kappa(x,y) \in \pi_0(R)$ is a unit.
\end{lemma}

\begin{proof}
Observe that the composite
\[
\theta_{Y,X}: R^Y \simeq R[Y] \simeq R^X
\]
of the ambidexterity isomorphism with the Fourier isomorphism can be thought of as
\[
f(y) \mapsto \int_Y \kappa(x,y)f(y).
\]

Now let us consider the composite
\begin{equation}\label{p23:int}
R^Y \simeq R^X \simeq R^Y \xrightarrow{\int_Y} R
\end{equation}
where the first two maps are $\theta_{Y,X}$ and $\theta_{X,Y}$, and the last is semiadditive integration.  By the above, this composite sends $f(y)$ to
\begin{align*}
\int_{x\in X, y,z\in Y} \kappa(x,z)\kappa(x,y)f(y) &= \int_{x\in X, y,z\in Y} \kappa(x,y+z) f(y)\\
 &=  \int_{x\in X, y,z\in Y} \kappa(x,z) f(y)\\
 &= \left(\int_{X\times Y}\kappa(x,y)\right)\int_Y f(y),
\end{align*}
where the second equality is the change of variables in $y,z \in Y\times Y$ by a shear.

On the other hand, \eqref{p23:int} has a section because $\int_Y$ has a section, given by semiadditive integration along the map $\mathrm{pt} \to Y$.  It follows that $\int_{X\times Y}\kappa(x,y) \in \pi_0(R)$ is a unit.
\end{proof}

\begin{remark}
In fact, GPT-6.3 Astra has claimed that if $X$ and $Y$ are $n$-truncated and $p$-finite, then
\[
\int_{X\times Y}\kappa(x,y) = |B^n X|^{(-1)^n} = |B^n Y|^{(-1)^n},
\]
where $|-|$ denotes semiadditive cardinality \cite[{Definition~2.1.5}]{p23:AmbiHeight}, but we will not need to use this.
\end{remark}

\subsection{The tensor square over a cyclotomic extension}
\label{p23:sec:circle-tate-fourier}

We now take $r=2s$. We will show that the composite
\begin{equation}\label{p23:eq:circle-tate-square}
 I_s^{\otimes 2}\xrightarrow{f_s^{\otimes 2}}\mathbf{1}
 \longrightarrow \mathbf{1}[\zeta_{p^r}]
\end{equation}
is null for $p\geq 5$, is killed by $3$ for $p=3$, and is
killed by $8$ for $p=2$.

Let us first consider the top row of
\eqref{p23:eq:circle-tate-fourier}. By the chromatic Fourier
transform \cite[{Theorem~7.33}]{p23:BCSY}, applied to
$\Sigma \mathbb{Z}/p^r$, the pairing $\kappa$ exhibits
$BC_{p^r}$ as Fourier dual to itself over
$\mathbf{1}[\zeta_{p^r}]$. Thus, by the preceding lemma and
the change of variables above, for every $j$ prime to $p$ we have
\[
 \int_{(BC_{p^r})^2}\kappa^j
 =\int_{(BC_{p^r})^2}\kappa
 \in\bigl(\pi_0\mathbf{1}[\zeta_{p^r}]\bigr)^\times.
\]

We turn to the bottom row of \eqref{p23:eq:circle-tate-fourier}.
The point of taking $r=2s$ is that the composite
\[
 (BC_{p^s})^2\longrightarrow (BC_{p^r})^2
 \xrightarrow{\smile} B^2C_{p^r}
\]
is null. Indeed, the inclusion $C_{p^s}\to C_{p^r}$ identifies
$C_{p^s}$ with the square-zero ideal
$p^s\mathbb{Z}/p^{2s}$ in $\mathbb{Z}/p^{2s}$.

Write $u=(\rho_r\times\rho_r)^*\kappa$. We have just seen
that $u$ restricts to $1$ on the copy of $(BC_{p^s})^2$
over the basepoint of the torus $(S^1/C_{p^r})^2$.
Thus we may regard $u-1$ as a reduced cochain on the torus
with coefficients in $\mathbf{1}[\zeta_{p^r}]^{(BC_{p^s})^2}$.
In particular,
\[
 (u-1)^3=0,
\]
since the reduced triple diagonal of the torus is a map
from a $2$-dimensional space to a $2$-connected space.

It follows that $u^{-1}=1-(u-1)+(u-1)^2$. Hence, for every
positive integer $j$,
\begin{align*}
 u^j-1
 &= j(u-1)+\binom{j}{2}(u-1)^2\\
 &= \binom{j+1}{2}(u-1)+\binom{j}{2}(u^{-1}-1).
\end{align*}

Now precompose this identity with the tensor square of
\[
 I_s\longrightarrow\Sigma\mathbf{1}[BC_{p^s}]
 \xrightarrow{\mathrm{tr}}
 \mathbf{1}[BC_{p^s}\times(S^1/C_{p^r})].
\]
If $j$ is prime to $p$, diagram \eqref{p23:eq:circle-tate-fourier}
identifies the three maps obtained from $u^j-1$, $u-1$ and
$u^{-1}-1$ with the same map, namely
\[
 \left(\int_{(BC_{p^r})^2}\kappa-|BC_{p^r}|^2\right)
 f_s^{\otimes 2}\colon I_s^{\otimes 2}
 \longrightarrow\mathbf{1}[\zeta_{p^r}].
\]
Since the two binomial coefficients sum to $j^2$, we obtain
\[
 (j^2-1)\left(\int_{(BC_{p^r})^2}\kappa-|BC_{p^r}|^2\right)
 f_s^{\otimes 2}=0.
\]
The term involving $|BC_{p^r}|^2$ vanishes by
\eqref{p23:eq:circle-tate-aug}. Indeed, at odd primes $2$ is
invertible, and at $p=2$ the integer $j^2-1$ is even.
Since the integral of $\kappa$ is a unit, we conclude that
$j^2-1$ kills \eqref{p23:eq:circle-tate-square}.

At odd primes, taking $j=2$ shows that
\eqref{p23:eq:circle-tate-square} is null for $p\geq 5$ and
killed by $3$ for $p=3$. At $p=2$, taking $j=3$ shows that
it is killed by $8$.

\subsection{From the cyclotomic extension back to the sphere}
\label{p23:sec:circle-tate-descent}

We have just shown that tensoring $af_s^{\otimes 2}$ with
$\mathbf{1}[\zeta_{p^{2s}}]$ gives a null map, where $a$ is
$1$ for $p \ge 5$, $3$ for $p=3$, or $8$ for $p=2$.
We now explain how to use this to study $f_s^{\otimes 5}$ before base change to the cyclotomic extension.

Let $d=1$ if $p$ is odd and $d=2$ if $p=2$. Consider the subgroup
\[
 H=\ker\bigl((\mathbb{Z}/p^{3s})^\times
       \longrightarrow(\mathbb{Z}/p^d)^\times\bigr).
\]
The reason for the choice of $d$ is that $H$ is cyclic in
either case. Its order is $p^{3s-d}$, so we may identify it
with the subgroup of $S^1$ of this order. The point of passing
to level $3s$ is that under this identification
\[
 C_{p^s}=\ker\bigl((\mathbb{Z}/p^{3s})^\times
       \longrightarrow(\mathbb{Z}/p^{2s})^\times\bigr).
\]

By the Galois theorem of Carmeli--Schlank--Yanovski
\cite[{Proposition~5.2}]{p23:CSYCyclotomic},
we therefore have
\begin{align*}
 \mathbf{1}[\zeta_{p^{3s}}]^{hC_{p^s}}
 &\simeq \mathbf{1}[\zeta_{p^{2s}}],\\
 \mathbf{1}[\zeta_{p^{3s}}]^{hH}
 &\simeq \mathbf{1}[\zeta_{p^d}].
\end{align*}
Indeed, the natural maps from right to left can be checked to be
equivalences after tensoring with the faithful dualizable algebra
$\mathbf{1}[\zeta_{p^{3s}}]$. By the Galois property, both
sides then identify with functions on the corresponding
quotient group with values in $\mathbf{1}[\zeta_{p^{3s}}]$.

Since $3s-d\geq s$, we can now apply
\eqref{p23:eq:circle-tate-transfer} with $r=3s-d$, so that
$C_{p^r}=H$. Write
\[
 \rho\colon BC_{p^s}\times(S^1/H)\longrightarrow BH
\]
for the map in that diagram. Regard $\mathbf{1}[\zeta_{p^{3s}}]$
as a local system on $BH$ via the Galois action, and put
\[
 Q=\operatorname*{colim}_{BC_{p^s}\times(S^1/H)}
       \rho^*\mathbf{1}[\zeta_{p^{3s}}].
\]
We claim that the composite
$I_s\xrightarrow{f_s}\mathbf{1}\to\mathbf{1}[\zeta_{p^d}]$
factors through $Q$.

Indeed, consider the commutative diagram
\[
\begin{tikzcd}[column sep=28pt,row sep=25pt]
 I_s \arrow[r,"f_s"] \arrow[d]
   & \mathbf{1}\arrow[d,"{\int_{BH}}"']\arrow[ddr]
   & \\
 \mathbf{1}[BC_{p^s}\times(S^1/H)]
   \arrow[r,"\rho_*"']\arrow[d]
   & \mathbf{1}[BH]\arrow[d]
   & \\
 Q\arrow[r]
   & \mathbf{1}[\zeta_{p^{3s}}]_{hH}
       \arrow[r,"\mathrm{Nm}","\simeq"']
   & \mathbf{1}[\zeta_{p^{3s}}]^{hH}.
\end{tikzcd}
\]
The upper left square is \eqref{p23:eq:circle-tate-transfer},
with the transfer incorporated into the left vertical map.
The lower left square is induced by the unit
$\mathbf{1}\to\mathbf{1}[\zeta_{p^{3s}}]$, and the triangle
on the right commutes by naturality of the norm.

To compute $Q$, first take the colimit over $BC_{p^s}$.
Since $\rho$ restricts to the inclusion on this factor, we
obtain a local system on the circle $S^1/H$ with fiber
\[
 \mathbf{1}[\zeta_{p^{3s}}]_{hC_{p^s}}
 \xrightarrow[\simeq]{\mathrm{Nm}}
 \mathbf{1}[\zeta_{p^{3s}}]^{hC_{p^s}}
 \simeq \mathbf{1}[\zeta_{p^{2s}}].
\]
Writing $\gamma$ for its monodromy, we obtain a cofiber sequence
\[
 \mathbf{1}[\zeta_{p^{2s}}]
 \xrightarrow{1-\gamma}\mathbf{1}[\zeta_{p^{2s}}]
 \longrightarrow Q
 \longrightarrow\Sigma\mathbf{1}[\zeta_{p^{2s}}].
\]

It follows that tensoring $a^2 f_s^{\otimes 4}$ with $Q$
gives a null map. Indeed, consider the composite
\[
 I_s^{\otimes 4}\otimes Q
 \xrightarrow{af_s^{\otimes 2}\otimes\mathrm{id}}
 I_s^{\otimes 2}\otimes Q
 \xrightarrow{af_s^{\otimes 2}\otimes\mathrm{id}} Q.
\]
By naturality and \eqref{p23:eq:circle-tate-square}, the composite
of the first map with the boundary map to
$I_s^{\otimes 2}\otimes\Sigma\mathbf{1}[\zeta_{p^{2s}}]$
is null. Thus the first map lifts to
$I_s^{\otimes 2}\otimes\mathbf{1}[\zeta_{p^{2s}}]$.
A second application of \eqref{p23:eq:circle-tate-square} shows
that the second map is null on this object.

Tensoring the factorization of
$I_s\to\mathbf{1}\to\mathbf{1}[\zeta_{p^d}]$ through $Q$
with $a^2 f_s^{\otimes 4}$, we conclude that the composite
\begin{equation}\label{p23:eq:circle-tate-fifth}
 I_s^{\otimes 5}\xrightarrow{a^2 f_s^{\otimes 5}}\mathbf{1}
 \longrightarrow\mathbf{1}[\zeta_{p^d}]
\end{equation}
is null.

At odd primes, averaging over $\mathbb{F}_p^\times$ splits
the unit $\mathbf{1}\to\mathbf{1}[\zeta_p]$, so we already
have $a^2 f_s^{\otimes 5}=0$. To see what happens at $2$,
we give an argument that works at every prime. We compute
the dimension of $\mathbf{1}[B^2C_{p^s}]$ in two ways.

The cyclotomic splitting of Carmeli--Schlank--Yanovski
\cite[{Proposition~4.5 and Definition~4.7}]{p23:CSYCyclotomic} gives
\[
 \mathbf{1}[B^2C_{p^s}]
 \simeq \mathbf{1}^{\oplus d}
 \oplus\bigoplus_{i=d}^s\mathbf{1}[\zeta_{p^i}].
\]
Here at $p=2$ we have used that
$\mathbf{1}[\zeta_2]\simeq\mathbf{1}$, since its Galois group
is trivial. For $i\geq d$, the summand
$\mathbf{1}[\zeta_{p^i}]$ is a module over
$\mathbf{1}[\zeta_{p^d}]$, so tensoring with it kills
$a^2 f_s^{\otimes 5}$ by \eqref{p23:eq:circle-tate-fifth}.
Taking the trace in this factor shows that its dimension
also kills $a^2 f_s^{\otimes 5}$. Thus
\[
 \dim\bigl(\mathbf{1}[B^2C_{p^s}]\bigr)\,a^2 f_s^{\otimes 5}
 =a^2 d f_s^{\otimes 5}.
\]

On the other hand, the free loop formula of
Carmeli--Schlank--Yanovski \cite[{Corollary~3.3.12}]{p23:CSYAmbidexterity} gives
\[
 \dim\bigl(\mathbf{1}[B^2C_{p^s}]\bigr)
 =|\operatorname{Map}(S^1,B^2C_{p^s})|
 =|B^2C_{p^s}|\,|BC_{p^s}|.
\]
By \eqref{p23:eq:circle-tate-aug} with $r=s$, this acts by zero
on $a^2 f_s^{\otimes 5}$, since $2$ is invertible at odd
primes and $a=8$ at $p=2$. Comparing the two calculations
gives
\[
 a^2 d f_s^{\otimes 5}=0.
\]
This proves the promised bounds from Section~\ref{p23:sec:circle-tate-transfer}, since $a^2 d$ is $1$ for $p \ge 5$,
$9$ for $p=3$, and $2^7=128$ for $p=2$.

\begin{aistatement}The argument presented above was discovered by the AI tools available to the participants of the Jane Street Math+AI Workshop. The original argument had a more convoluted way (using phantom maps and special arguments for $p=2,3$) to deduce the nullity of $f^{\otimes 10}$ from $p^k f_s^{\otimes 5}$ being null.
Other than these simplifications, we do not take any credit for the results; our primary contribution was understanding the argument and rewriting it in a way that we believed would be helpful to other humans.
\end{aistatement}

\contributoraddress{Sanath K. Devalapurkar}{Johns Hopkins University and Institute for Advanced Study}
\contributoraddress{Jeremy Hahn}{Massachusetts Institute of Technology}
\contributoraddress{David Jongwon Lee and Allen Yuan}{Northwestern University}
\end{piece}

\begin{piece}{p25}
\contributionbookmark{The motivic spectral sequence for TC(BP) and the image of the sphere}
\contribution{The motivic spectral sequence for $\TC(BP)$\\and the image of the sphere}{Sanath K. Devalapurkar, Jeremy Hahn, David Jongwon Lee, and Allen Yuan}{Devalapurkar, Hahn, Lee, and Yuan}{The motivic spectral sequence for $\TC(BP)$}
\begin{abstract}
We study the map from the Adams--Novikov $E_2$-page of the sphere to the motivic $E_2$-page of $\TC(\BP)$. We describe the image in low Adams filtration and give charts at the primes $2$ and $3$. Using this data, we suggest several questions and conjectures concerning the Hurewicz image, the images of the Greek letter elements, and detection under the map to the motivic $E_2$-page of $\TC(\BP\langle n\rangle)$.
\end{abstract}

\section{Introduction}\label{p25:tcbp:sec:statements}

Fix a prime $p$.  The goal of this document is to present, largely without proofs, experimental data about the $p$-completion of $\mathrm{TC}(\BP)$. We investigate this topological cyclic homology via its motivic spectral sequence, which begins with the bigraded groups
 \[\pi_{2w-a}\gr^w_{\mot/\MU}\TC(\BP)_p\]
 defined in \cite[{Variant~A.1.9}]{p25:hrw}. Computer calculations of these bigraded groups at the primes $2$ and $3$ appear at the end of the document.  At the prime $2$ we present a complete calculation through the $33$-stem, and at the prime $3$ we present a complete calculation through the $97$-stem.  In addition to this raw data, we use this opportunity to state questions and conjectures, many of which arose from computer experiments.

Henceforth, we write $\TC(\BP)$ for its $p$-completion.

\section{Motivic Differentials}

Perhaps the most significant open question is whether there are \emph{any} motivic differentials in the motivic spectral sequence converging to $\pi_*\TC(\BP)$.  This was asked for $\TC(\MU)$ in \cite[{Question~3.11}]{p25:hahn-icm}.  In the range of our charts \textbf{no differentials occur}.

With the hope of inspiring further work in the area, we pose the following perhaps overly ambitious conjecture:

\begin{conjecture}\label{p25:tcbp:nodiff}
There are no differentials in the motivic spectral
sequence for $\TC(\BP)$.
\end{conjecture}

A few observations greatly limit potential differentials.  First, note that many bigraded groups vanish.

\begin{proposition}[Sharp vanishing curve]\label{p25:tcbp:sharp}
For each Adams filtration $a\geq2$, let
\[
    w_a=p+p^2+\cdots+p^{a-1}=\frac{p^a-p}{p-1}.
\]
Then
\[
 \pi_{2w-a}\gr^w_{\mot/\MU}\TC(BP)
 \cong\begin{cases}
 0&\text{if }w<w_a,\\
 \Z/p&\text{if }w=w_a.
 \end{cases}
\]
Equivalently, the first nonzero group on the $a$-line
is cyclic of order $p$ and occurs in stem
$s_a=2w_a-a=2(p^a-p)/(p-1)-a$.
\end{proposition}

A second observation concerns the change in weight. At odd
primes, there is a filtered operation $\psi^\ell$ for an
integer $\ell$ generating $\F_p^\times$ modulo $p$, which acts on
weight $w$ of the associated graded by $\ell^w$.

\begin{proposition}[Sparsity of motivic differentials]\label{p25:tcbp:sparse}
A differential $d_r$ can be nonzero only if
$r\equiv1\pmod{2(p-1)}$. In particular, $E_2=E_{2p-1}$.
\end{proposition}
\begin{proof}
The even-length differentials vanish for degree reasons, so we may assume
$p$ is odd. Since $d_{2k+1}$ increases motivic weight by $k$, naturality
with respect to $\psi^\ell$ gives
\[
 \ell^{w+k}d_{2k+1}=\ell^w d_{2k+1},\qquad
 (\ell^k-1)d_{2k+1}=0.
\]
If $(p-1)\nmid k$, then $\ell^k-1$ is a $p$-adic unit, and
consequently $d_{2k+1}=0$.
\end{proof}

Since the $0$-line consists entirely of permanent cycles,
Proposition~\ref{p25:tcbp:sparse} implies that any nonzero
differential must land in Adams filtration at least $2p$.
Combining this observation with the vanishing curve of
Proposition~\ref{p25:tcbp:sharp} gives the following:

\begin{corollary}[A uniform collapse range]\label{p25:tcbp:collapse}
The motivic spectral sequence for $\TC(BP)$ collapses
at the $E_2$-page through stem
\[
 s_{2p}-1=2\left(\frac{p^{2p}-p}{p-1}\right)-2p-1.
\]
\end{corollary}

\begin{example}
The bound is $23$ at $2$ and $719$ at $3$. At $p=5$, the
motivic spectral sequence for $\TC(BP)$ collapses through
stem at least $4{,}882{,}799$.
\end{example}

\begin{remark}
At $p=2$, the first differential permitted by degree
considerations is a $d_3$ from the $1$-line in stem
$25$ to the $4$-line in stem $24$. A more detailed
analysis by Astra suggests that there are no
differentials through stem $94$.
\end{remark}

\section{Hurewicz images and Greek letter elements}

We are interested in which elements of $\pi_*\Sph_p$
are detected in $\pi_*\TC(\BP)$. This was asked for $\TC(\MU)$ in \cite[{Question~3.12}]{p25:hahn-icm}. As a first
approximation to this question, we study the map
from the Adams--Novikov $E_2$-page of the sphere to
the motivic $E_2$-page of $\TC(\BP)$ induced by the unit:
\[
 U\colon \pi_*\gr^*_{\ev}\Sph_p
 \longrightarrow \pi_*\gr^*_{\mot/\MU}\TC(\BP).
\]
In what follows, the Hurewicz image means the
image of $U$.
For background on the Adams--Novikov spectral sequence and the Greek
letter families, see Ravenel~\cite{p25:rav}. 

We summarize the results, line by line, mainly with the aim of formulating questions and conjectures.

\begin{proposition}
On the $0$-line the Hurewicz map is the identity
on $\Z_p$ in stem $0$ and has trivial domain and
codomain in all other stems.
\end{proposition}

\begin{proposition}\label{p25:tcbp:one}
At every prime $p$, the Hurewicz map on the $1$-line is injective, with image
exactly the torsion subgroup of the target.
\end{proposition}
\begin{remark}
For $p>2$ there is a height-one analogue of
Proposition~\ref{p25:tcbp:one} after inverting $\tau$.
The spectrum $L_{K(1)}\TC(\Z_p)$ is a retract of
$L_{K(1)}\TC(\MU)$ by \cite[{Remark~4.3.6}]{p25:devalapurkar-raksit},
and $L_{K(1)}\Sph$ is a retract of $L_{K(1)}\TC(\Z_p)$ by
\cite{p25:bokstedt-madsen,p25:bokstedt-madsen-local}.
\end{remark}

\begin{proposition}\label{p25:tcbp:two}
At every prime $p$, the map on the $2$-line is injective on the
subgroup generated by the divided $\beta$-classes. For $p>2$, the
divided $\beta$-classes generate the entire $2$-line of the source,
so the map on the $2$-line is injective.

At $p=2$, let $a_m$ denote a generator of the $1$-line in stem
$2m-1$, so that $a_1=\eta$. Then the kernel on the $2$-line is
precisely $\bigoplus_{k\geq 2}\Z/2\{\eta a_{2k}\}$.
The image is the direct sum of the subgroup generated by the images
of the divided $\beta$-classes and the subgroup $\bigoplus_{k\geq
0}\Z/2\{U(\eta a_{2k+1})\}$.
\end{proposition}

As for the third line, the first nonzero Hurewicz image at $p=2$ occurs in stem $33$, which is the final stem in our charts. It is cyclic of order $2$ and generated by the image of $\eta \beta_6$.  At every odd $p$, the first nonzero Hurewicz image on the $3$-line is the image of $\alpha_1 \beta_{p/p}$.  In particular, $\gamma_1=\pm \alpha_1 \beta_{p-1}$ is in the kernel since it is in a smaller stem.

At primes $p\geq 5$, Astra reports that the ordinary
$\gamma$-classes $\gamma_m$, for $2\leq m\leq p$,
and the divided $\gamma$-classes $\gamma_{ap/j}$,
for $1\leq a,j<p$, all have nonzero Hurewicz image
of order $p$.

We make the following conjecture:
\begin{conjecture}
At large primes (e.g., $p\ge 5$), all indecomposable
elements of the divided $\gamma$-family have
nontrivial Hurewicz image.
\end{conjecture}

At $p=2$ and $p=3$, Astra reports that the kernel contains indecomposable divided $\gamma$-classes, such as $\gamma_{4/2}$ at $p=2$ and $\gamma_2$ at $p=3$.

\begin{question}
At a fixed prime $p$, is the Hurewicz image nontrivial on arbitrarily high lines?  
\end{question}

\begin{remark}
After base change to $BP_*/(p,v_1,v_2,\ldots)$,
the Hurewicz image vanishes in every filtration strictly
greater than $p$, and this bound is sharp.

The analogous integral statement already fails at $p=2$,
where $\eta\beta_6$ has nonzero Hurewicz image in
filtration three. This image becomes zero upon reduction
modulo $2$.
\end{remark}

\subsection{Miscellaneous further questions}

At every prime, the Hurewicz image on the $1$-line
is already detected by $\TC(\Z_p)$. At odd primes,
the Hurewicz image on the $2$-line is already
detected by $\TC(\BP\langle 1\rangle)$.

\begin{qst}\label{p25:tcbp:conj:main}
For $a\leq n+1$, is the map
\[
 E_2^{a,2w}(\TC(BP))\longrightarrow E_2^{a,2w}(\TC(BP\langle n\rangle))
\]
injective on the Hurewicz image?
\end{qst}

\begin{qst}\label{p25:tcbp:beta}
At every odd prime and for every $r\geq1$, is the map
\[
 \Ext^{2,2w}_{BP_*BP}(BP_*,BP_*)/p^r\longrightarrow
 \bigl(\pi_{2w-2}\gr^w_{\mot/\MU}\TC(BP)\bigr)/p^r
\]
injective? Equivalently, does the image of the divided $\beta$-family
split off additively in each weight?
\end{qst}

\section{Charts of the motivic \texorpdfstring{$E_2$}{E2}-page}\label{p25:tcbp:sec:charts}

The following charts were generated autonomously using the AI and computational resources available during the workshop.  The idea for the charts arose in forthcoming work of Devalapurkar--Hahn--Raksit--Yuan, where a more detailed exposition of the methods will also appear\footnote{However, we note that it was not necessary to input this work to the LLM.}.  The key inputs are the motivic filtration of \cite{p25:hrw} and the cyclotomic base structure on $\MU$, which has also appeared in independent work of Carmeli--Luecke \cite{p25:carmeli-luecke}; these allow one to study $\TC(\MU)$ via descent along the map $\mathrm{THH}(\MU) \to \MU$ of cyclotomic $\mathbb{E}_\infty$-rings.

Figures~\ref{p25:tcbp:fig:p2}--\ref{p25:tcbp:fig:p3c} show the additive groups of
the motivic $E_2$-page of $\TC(BP)$. As in Isaksen's chart of the
classical Adams spectral sequence~\cite{p25:isaksen}, we plot the stem
$s=2w-a$ horizontally and Adams filtration $a$ vertically.

A red circle labeled $k$ denotes one copy of $\Z/p^k$, and a blue
square labeled $r$ denotes $\Z_p^{\oplus r}$. Take the direct sum
of all the symbols at a given bidegree. For example, at $p=3$ in
stem $22$ and filtration $2$, the square labeled $1$ and the circle
labeled $4$ give $\Z_3\oplus\Z/81$. An empty position denotes the
zero group. The charts show only additive structure.

\begin{figure}[!htb]
  \vspace{28pt}
  \centering
  \setlength{\abovecaptionskip}{10pt}
  \makebox[.9\linewidth][c]{\hspace{-11pt}\includegraphics[width=1.073\linewidth]{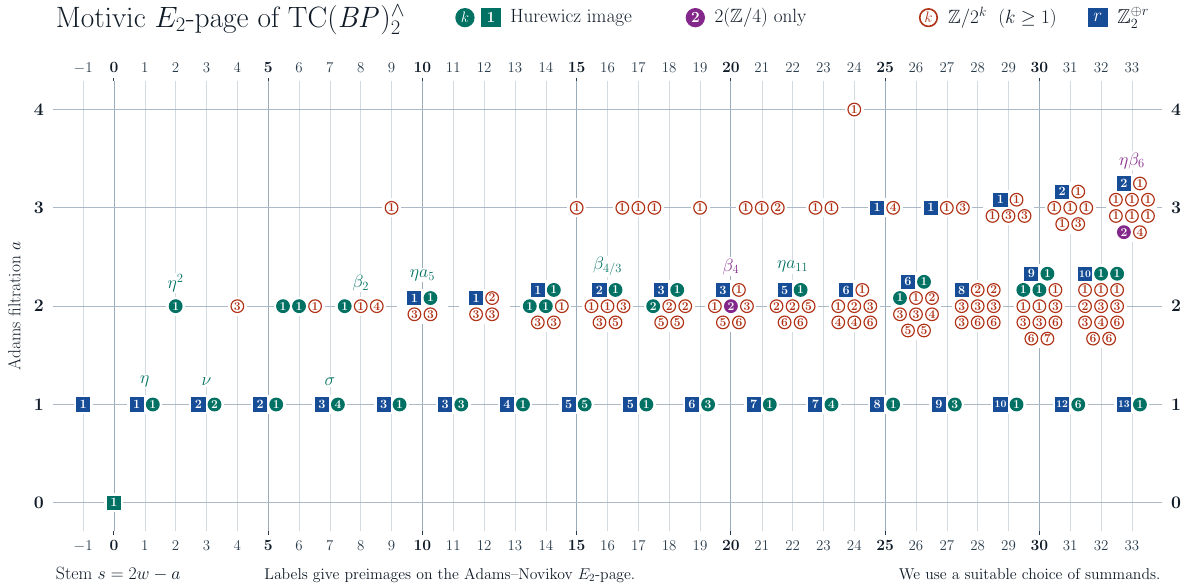}}%
  \caption{The prime $2$, stems $-1$ through $33$.}\label{p25:tcbp:fig:p2}
  \vspace{12pt}
\end{figure}

\subsection{The prime two}
In Figure~\ref{p25:tcbp:fig:p2} the $3$-line begins in stem $9$, but its
first nonzero Hurewicz image occurs in stem $33$.
In a suitable decomposition, the classes $U(\beta_4)$ and
$U(\eta\beta_6)$ are each twice a generator of an order-four summand.
The only group on the $4$-line through stem $33$ is the $\Z/2$ in stem
$24$. The sphere has a $(\Z/2)^2$ in this bidegree,
and the map is zero.

\subsection{The prime three}
The class in stem $-1$ has weight zero. In Figure~\ref{p25:tcbp:fig:p3a}
the $2$-line in stem $14$ is cyclic of order nine, and the
$3$-line begins in stem $21$. Its first nonzero Hurewicz image
occurs in stem $37$ (Figure~\ref{p25:tcbp:fig:p3b}). Through stem $104$,
the image on the $3$-line is nonzero precisely in stems $37$, $57$,
$61$, $85$, and $89$. The classes in stems $57$ and $89$
are both indecomposable in the Adams--Novikov
$E_2$-page.
The only group on the $4$-line in Figure~\ref{p25:tcbp:fig:p3c} is the
$\Z/3$ in stem $74$. Its weight is $39$, whereas the generators of
$BP_*$ and $BP_*BP$ at $3$ have even weight. Thus the sphere has
no class in this bidegree.

\begin{figure}[p]
  \centering
  \setlength{\abovecaptionskip}{10pt}
  \makebox[.9\linewidth][c]{\hspace{-11pt}\includegraphics[width=.96\linewidth]{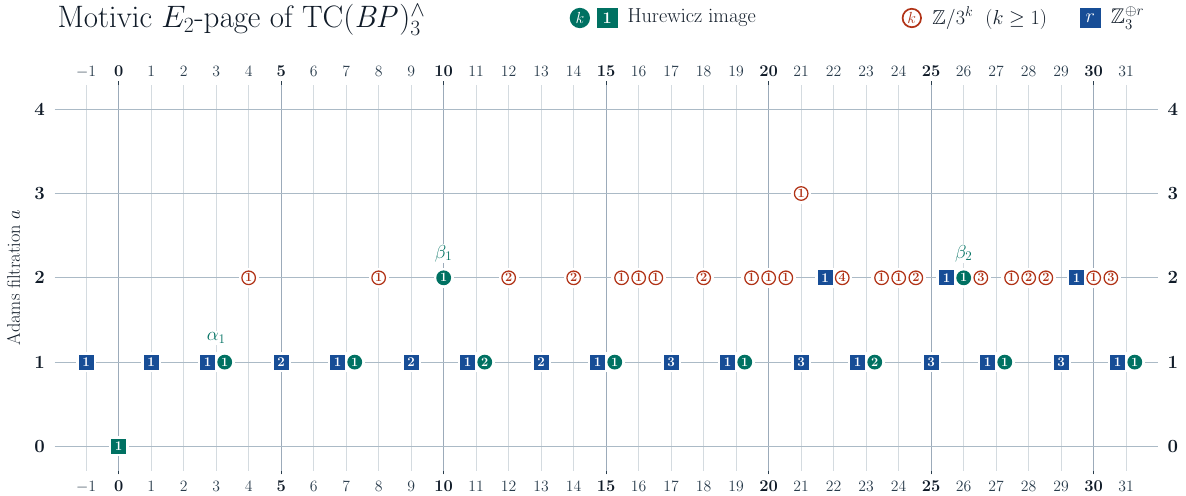}}%
  \caption{The prime $3$, stems $-1$ through $31$.}\label{p25:tcbp:fig:p3a}

  \vspace{21pt}
  \makebox[.9\linewidth][c]{\hspace{-11pt}\includegraphics[width=.96\linewidth]{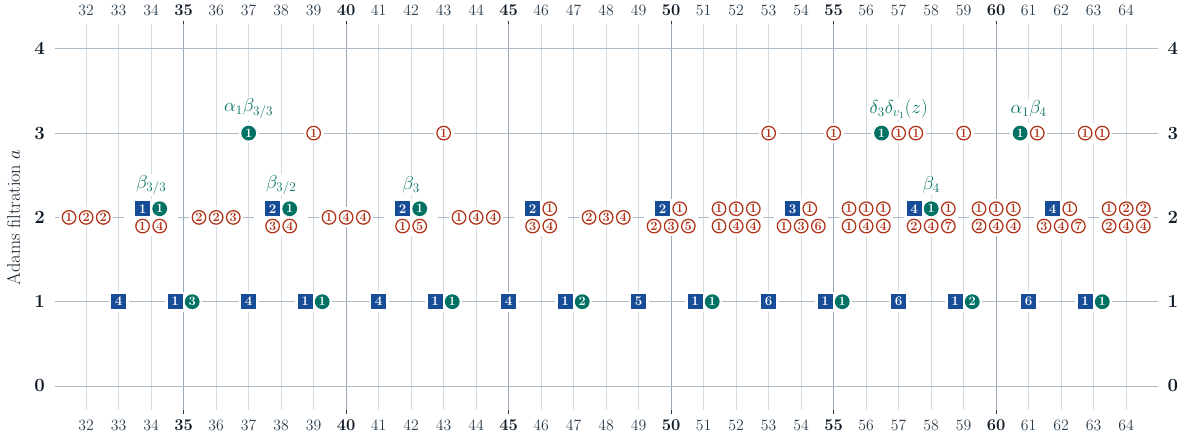}}%
  \caption{The prime $3$, stems $32$ through $64$.}\label{p25:tcbp:fig:p3b}

  \vspace{21pt}
  \makebox[.9\linewidth][c]{\hspace{-11pt}\includegraphics[width=.96\linewidth]{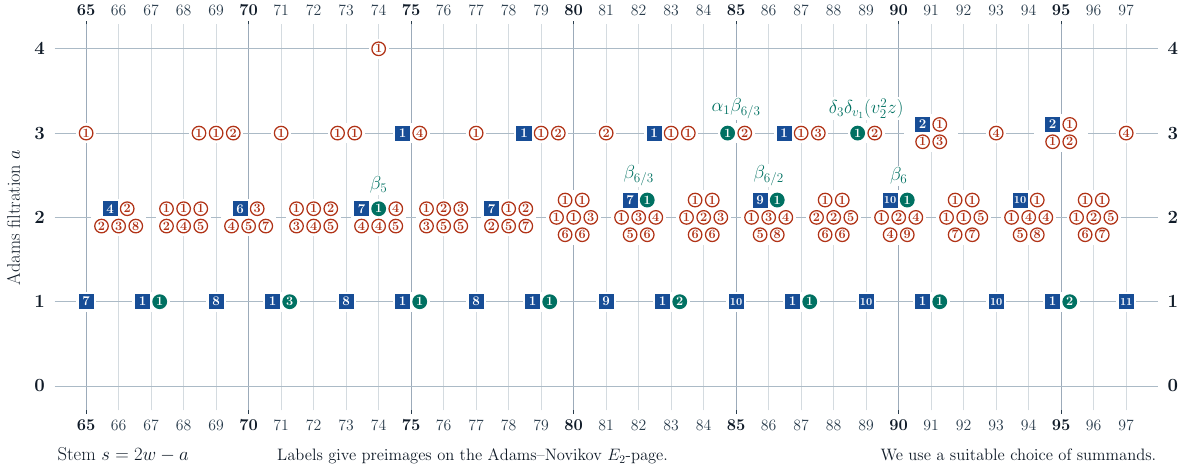}}%
  \caption{The prime $3$, stems $65$ through $97$.}\label{p25:tcbp:fig:p3c}
\end{figure}

\begin{aistatement}The data on the charts was generated autonomously during the Jane Street Math+AI Workshop. Astra 6.3 was used to analyze the output (to explain it in human-readable form, as well as in pattern observation), and to produce the charts displayed above. We do not claim to understand the details of the data presented.  The questions and conjectures we suggest are based on this analysis, and (with Proposition~\ref{p25:tcbp:sparse}) are essentially the only human mathematical contributions.

\end{aistatement}

\contributoraddress{Sanath K. Devalapurkar}{Johns Hopkins University and Institute for Advanced Study}
\contributoraddress{Jeremy Hahn}{Massachusetts Institute of Technology}
\contributoraddress{David Jongwon Lee and Allen Yuan}{Northwestern University}
\end{piece}

\begin{piece}{p6}
\contributionbookmark{Higher commutativity of the Brown–Peterson spectrum}
\contribution{Higher commutativity of the Brown--Peterson spectrum}{David Jongwon Lee}{David Jongwon Lee}{Higher commutativity of the Brown--Peterson spectrum}
\begin{abstract}
        We introduce some ideas behind the proof that $\mathrm{BP}$ is an $\mathbb E_{\max(2p-3,5)}$-$\mathrm{MU}$-algebra, which proves that the upper bounds of the coherence of Lawson and Senger are near optimal. In this report, we prove a weaker theorem that $\mathrm{BP}_p^\wedge$ is an $\mathbb E_{p-1}$-$\mathrm{MU}$-algebra.
    \end{abstract}

    The complex cobordism spectrum $\MU$ is of central interest in chromatic homotopy theory, connecting stable homotopy theory and the arithmetic of formal groups. For example, its homotopy groups $\pi_\ast\MU$ form the graded Lazard ring. After localizing at a prime $p$, the spectrum $\MU_{(p)}$ admits a ring retract called the Brown--Peterson spectrum $\BP$, whose homotopy groups represent $p$-typical formal group laws. The sparsity of the homotopy groups makes it useful in computations.

    However, while $\MU$ has a natural $\mathbb E_\infty$-ring structure coming from the direct sum of vector bundles, $\BP$ does not admit such a structure as shown by Lawson at $p=2$ \cite{p6:lawson} and Senger at $p>2$ \cite{p6:senger}. In this project, we study the $\MU$-linear version of the question.

    \begin{question}[{\cite[{Problem 1.3.4}]{p6:lawson}}]
        What is the maximal value of $n$ such that $\BP$ admits an $\mathbb E_n$-$\MU$-algebra structure?
    \end{question}

    Lawson and Senger proved that there does not exist an $\mathbb E_{2p+3}$-ring map $\MU\to \BP$, so that, in particular, $\BP$ cannot be given an $\mathbb E_{2p+3}$-$\MU$-algebra structure. Therefore, $2p+2$ is an upper bound on $n$.

    While the known upper bound grows with $p$, only a uniform lower bound was known. In \cite{p6:BM}, Basterra and Mandell proved that $\BP$ is an $\mathbb E_4$-ring retract of $\MU_{(p)}$, which implies that $\BP$ is an $\mathbb E_3$-$\MU$-algebra.

    In this project, we find a lower bound for the $\MU$-linear multiplication that is close to the upper bound of Lawson and Senger.

    \begin{theorem}[\cite{p6:paper}]
        The Brown--Peterson spectrum $\BP$ admits an $\mathbb E_{\max(5,2p-3)}$-$\MU$-algebra structure.
    \end{theorem}

    This is a combination of two statements, $\mathbb E_5$ and $\mathbb E_{2p-3}$, with separate arguments. The former is only meaningful for primes $p=2,3$. The argument for the $\mathbb E_5$-$\MU$-algebra structure is an $\MU$-linear version of the argument in \cite{p6:BM}. 

    In this report, let us prove the following weaker theorem. Later, we briefly discuss how to approach the above main theorem.
    \begin{theorem}
        The $p$-completed Brown--Peterson spectrum $\BP_p^\wedge$ admits an $\mathbb E_{p-1}$-$\MU$-algebra structure.
    \end{theorem}

    The key observation is that it is enough to find a sequence of connective $p$-complete $\mathbb E_{p-1}$-$\MU$-algebras $R_1, R_2,\dots$ such that for each fixed $i$, the composite
    \[
        \pi_i\BP_p^\wedge \xrightarrow{\text{Quillen}}  \pi_i\MU_p^\wedge\to  \pi_i R_n
    \]
    is an isomorphism for $n\gg0$. Given the above sequence of rings, we choose a nonprincipal ultrafilter $\mathcal U$ on $\mathbb Z_{\geq1}$ and form the ultraproduct
    \[
        \prod_{\mathcal U} R_n := \colim_{S\in\mathcal U^{op}} \prod_{n\in S}R_n
    \]
    which is also an $\mathbb E_{p-1}$-$\MU$-algebra. Then, we claim that the composite
    \[
        \BP_p^\wedge\to \MU_p^\wedge\to \left(\prod_{\mathcal U} R_n\right)_p^\wedge
    \]
    is an equivalence. To see this, we observe that for each fixed $k$ and $i$,
    \[
        \pi_i (\BP/p^k)\to \pi_i (R_n/p^k)
    \]
    is an isomorphism for $n\gg0$, so that
    \[
        \pi_i (\BP/p^k)\to \pi_i\left(\prod_{\mathcal U}R_n /p^k\right)
    \]
    is an isomorphism by the following lemma, which can be interpreted as saying that the ultraproduct captures the asymptotic property of the sequence.
    \begin{lemma}[{\cite[{Example 2.9}]{p6:ultra}}]
        Let $F$ be a finite set and $S_1, S_2,\dots$ be a sequence of sets. If there are functions $F\to S_n$ for each $n$ which are bijections for $n\gg0$, then
        \[
            F\to \prod_{\mathcal U} S_n
        \]
        is a bijection.
    \end{lemma}
    Finally, taking  the limit as $k\to \infty$, we obtain the $p$-completed equivalence between $\BP$ and the ultraproduct of $R_n$'s.

    To find such a sequence of rings, let us construct $R_n$ as a quotient of the completed Johnson--Wilson theory $\widehat{E(n)}$ at height $n$, whose homotopy groups are
    \[
        \pi_\ast\widehat{E(n)} = \mathbb Z_p[ v_1,v_2,\dots,v_{n-1},v_n^{\pm}]_{(p,v_1,\dots,v_{n-1})}^\wedge.
    \]
    Let us use without proof the fact that there is an $\mathbb E_\infty$-complex orientation
    \[
        \MU\to  \widehat{E(n)}
    \]
    making it an $\mathbb E_\infty$-$\MU$-algebra. The proof will appear in \cite{p6:paper}.

    Now, let
    \[
        R_n = \tau_{\geq0}\left(\widehat{E(n)} /(v_1^{e_1},\dots,v_{n-1}^{e_{n-1}})\right)
    \]
    where
    \[
        e_i = p + \left\lfloor \frac n{p^{2i}}\right\rfloor.
    \]
    Then, it is an $\mathbb E_{p-1}$-$\MU$-algebra by Burklund's obstruction theory \cite[{Theorem 1.4}]{p6:robert}. Also, we can show that
    \[
        |v_1^{e_1-1}\cdots v_{n-1}^{e_{n-1}-1}| = \sum_{i=1}^{n-1} 2(p^i-1)\left(p-1+\left\lfloor\frac{n}{p^{2i}}\right\rfloor\right) < |v_n|
    \]
    so that
    \[
        \pi_\ast R_n = \mathbb Z_p[v_1,\dots,v_{n-1},v_n]/(v_1^{e_1},\dots,v_{n-1}^{e_{n-1}})
    \]
    with no negative $v_n$ power. Since each $e_j$ goes to $\infty$ as $n\to\infty$, it is clear that for a fixed $i$, the composite $\pi_i\BP_p^\wedge\xrightarrow{\text{Quillen}}\pi_i\MU_p^\wedge\to \pi_iR_n$ is an isomorphism for $n\gg0$.

    \begin{remark}
        To generalize the above strategy to obtain an $\mathbb E_{2p-3}$ structure, we fix a positive integer $n$ and consider the quotient
        \[
            S_{m}=\tau_{\geq0}\left(\widehat{E(m)}/(v_1^{e_1},\dots, v_{\ell-1}^{e_{\ell-1}},v_{\ell}^p,\dots,v_{m-1}^p)\right)
        \]
        for $m\gg0$ (depending on $n$) where $\ell=\lfloor\log_p\sqrt m\rfloor$ and
        \[
            e_i=\max\left(2p, 1+\left\lfloor\frac{n}{p^i-1}\right\rfloor\right)
        \]
        for $i<\ell$. Then, it can be checked that $\pi_\ast\BP_p^\wedge\to \pi_\ast S_m$ is an isomorphism in the range $0\leq\ast\leq 2n$ and that $\pi_\ast S_m$ has no negative $v_m$ powers.

        While Burklund's obstruction theory applied directly to $S_m$ only gives us an $\mathbb E_{p-1}$ structure, it turns out that 
        if we lift the ultraproduct
        \[
            R_n = \left(\prod_{\mathcal U} S_m\right)_p^\wedge
        \]
        taken over $m$ to an appropriate category, then it has vanishing obstructions to becoming an $\mathbb E_{2p-3}$-algebra. Therefore, we can take this as our $R_n$ in the previous argument as $\pi_i\BP_p^\wedge\to\pi_i R_n$ is an isomorphism for $n\geq i/2$, and obtain an $\mathbb E_{2p-3}$-$\MU$-algebra structure on
        \[
            \BP_p^\wedge\simeq \left(\prod_{\mathcal U} R_n\right)_p^\wedge.
        \]
    \end{remark}

\begin{aistatement}This is a report of a project conducted during the Jane Street Math+AI Workshop. The proof of the main theorem was generated autonomously by AI. The report was written by a human, and the author of this report understands all parts of the argument.
\end{aistatement}

\contributoraddress{}{Northwestern University}
\end{piece}

\begin{piece}{p14}
\contributionbookmark{The Homotopy Index}
\contribution{The Homotopy Index}{Catherine Li}{Catherine Li}{The Homotopy Index}
\begin{abstract}
We introduce the Homotopy Index, an online database of computations in chromatic homotopy theory created during the Jane Street Math+AI Workshop. We give a description of its intended purpose and an example of how to use it. Then we discuss some observations about prompting Astra 6.3 that arose during the development of the agent skills used to create the website.
\end{abstract}

\section{Motivation and purpose}\label{p14:sec:motivation}

\href{https://homotopyindex.org/}{The Homotopy Index} is an index of computations related to chromatic homotopy theory. It has two purposes. The first is to provide a collection of explicit statements of computational results, such that each statement is self-contained and its notation is easy to parse. The second is to present concrete examples and calculations of abstract constructions in homotopy theory, with the aim of giving some heuristic understanding of how these constructions behave in practice.

Both of these purposes reflect what I would find useful in my own work. For instance, I frequently find myself wanting a reminder of the generators and relations of some algebra, or clarification about how to relate different presentations of the same ring, or an explicit description of a map on generators, etc. Similarly, I often struggle to find a good source online for simple, explicit examples of abstract constructions in familiar settings, or for results that tell me ``here's roughly how you should expect this construction to behave.'' For a long time, I've wished there were a simple and clear database containing all this stuff, where I could look up a computation and immediately find what I wanted.

Though I can always hunt through papers myself or ask an LLM to find what I'm looking for (and then verify and rewrite it for me), I think it's really useful to have a direct and predictable source whose principal goal is to be efficient, clear, and standardized in presenting computations and examples (as opposed to focused on providing good exposition or proofs). In essence, the hope is that whenever I search for a result on this site, I am guaranteed the following:

\begin{enumerate}
  \item the search will immediately bring me to the exact result I want in the form that I want it,
  \item the page I land on will address common sources of confusion relevant to my understanding (e.g.\ alternate presentations of the same ring, different definitions of the same object, etc.),
  \item the notation in each computation/example will be standard and/or introduced right next to the result itself (so that there's no need to go back and forth),
  \item the writing will actually be clear and understandable (i.e.\ not complete AI slop),
  \item a reference will be provided for each result, and the citation will name the exact theorem, formula, or sentence in which the result appears.
\end{enumerate}

\section{Using the Homotopy Index}\label{p14:sec:using}

The Index currently consists of 146 pages in eight categories.
\begin{itemize}
  \item Homotopy groups and coefficient rings
  \item Homology and cohomology
  \item Operations and cooperations
  \item Algebraic $K$-theory and trace methods
  \item Localization, duality, and invertible spectra
  \item Maps and orientations
  \item Morava stabilizer groups and their actions
  \item Equivariant homotopy theory
\end{itemize}

In deciding which pages to include, I relied mainly on three things: my own judgment of which computations I would find most useful; suggestions from an LLM based on a survey of the literature; and suggestions from others (mainly participants in the workshop). External contributions to the Index (see Section~\ref{p14:sec:contributions}) will hopefully help fill in existing gaps in content.

\subsection{Looking up a computation}\label{p14:sec:lookup}

We now illustrate the use of the Index with an example. Suppose you want to look up Ravenel and Wilson's calculation of the $K(n)$-homology of Eilenberg--MacLane spaces~\cite{p14:ravenel-wilson}. Here's what you might see as you type in your search.

\begin{center}
\href{https://homotopyindex.org/\#search?q=morava+k+thoery+of+em+spaces}{\includegraphics[width=\linewidth]{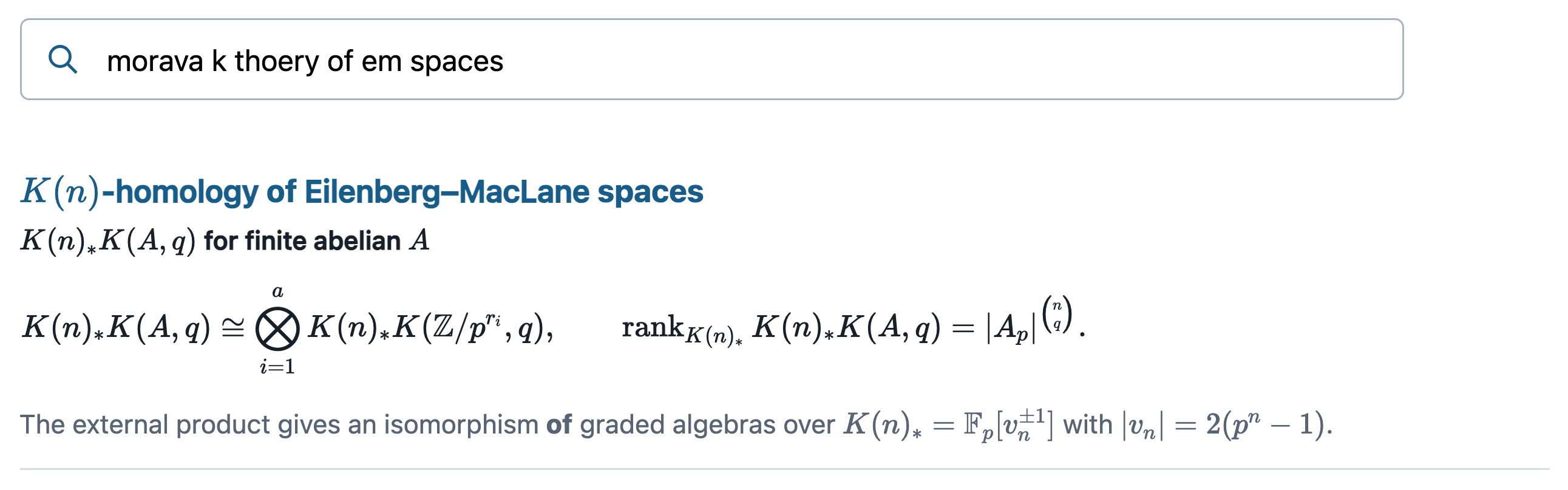}}
\end{center}

Then, for instance, if you want to specifically see the statement of $K(n)_*K(\mathbb Z/p^j,q)$ for $p$ odd and $j\geq 2$, you can click on the first result and then follow the second link under \emph{Cyclic groups at odd primes} in the table of contents. Below we give a screenshot of what you'd see.

\begin{center}
\href{https://homotopyindex.org/\#reference/morava-k-eilenberg-maclane?at=kn-eilenberg-maclane-prime-powers}{\includegraphics[width=\linewidth]{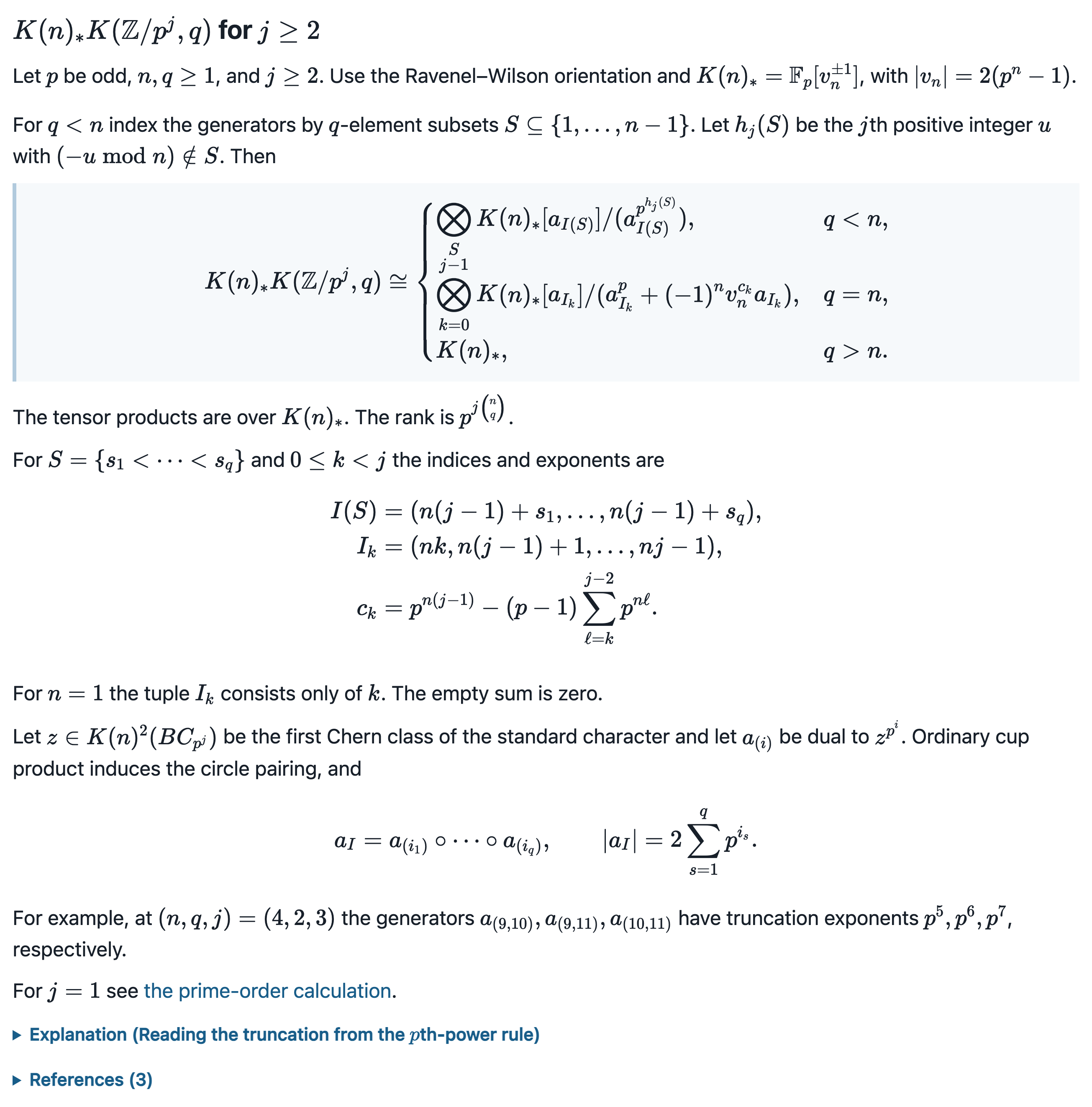}}
\end{center}

The main formula is highlighted in blue. You can expand \emph{Explanation} to see how the truncation exponents are computed, or \emph{References} to find the precise statements in the literature.

\subsection{Contributing to the Index}\label{p14:sec:contributions}

The website also provides a mechanism for \href{https://homotopyindex.org/\#contribute}{external contributions}, which will hopefully allow us to eventually fill gaps in the current collection and extend the coverage of the Index to newly proved results. For the time being, users can directly propose edits to individual pages by submitting pull requests to the \href{https://github.com/catlimath/homotopyindex}{public GitHub repository}. They can also use \href{https://github.com/catlimath/homotopyindex/issues/new}{GitHub Issues} to submit comments and suggest changes, which I then implement. Users may also contact me directly at \href{mailto:catli@uchicago.edu}{\nolinkurl{catli@uchicago.edu}}. The website provides links to a \href{https://github.com/catlimath/homotopyindex/blob/main/CONTRIBUTING.md}{contributor's guide} for making edits to the Index, as well as to the agent skills I used to create the existing entries (and a \href{https://github.com/catlimath/homotopyindex/blob/main/editorial/README.md}{guide for using them}).

Below we provide a screenshot of the ``Contribute'' tab of the website.

\begin{center}
\href{https://homotopyindex.org/\#contribute}{\includegraphics[width=.95\linewidth]{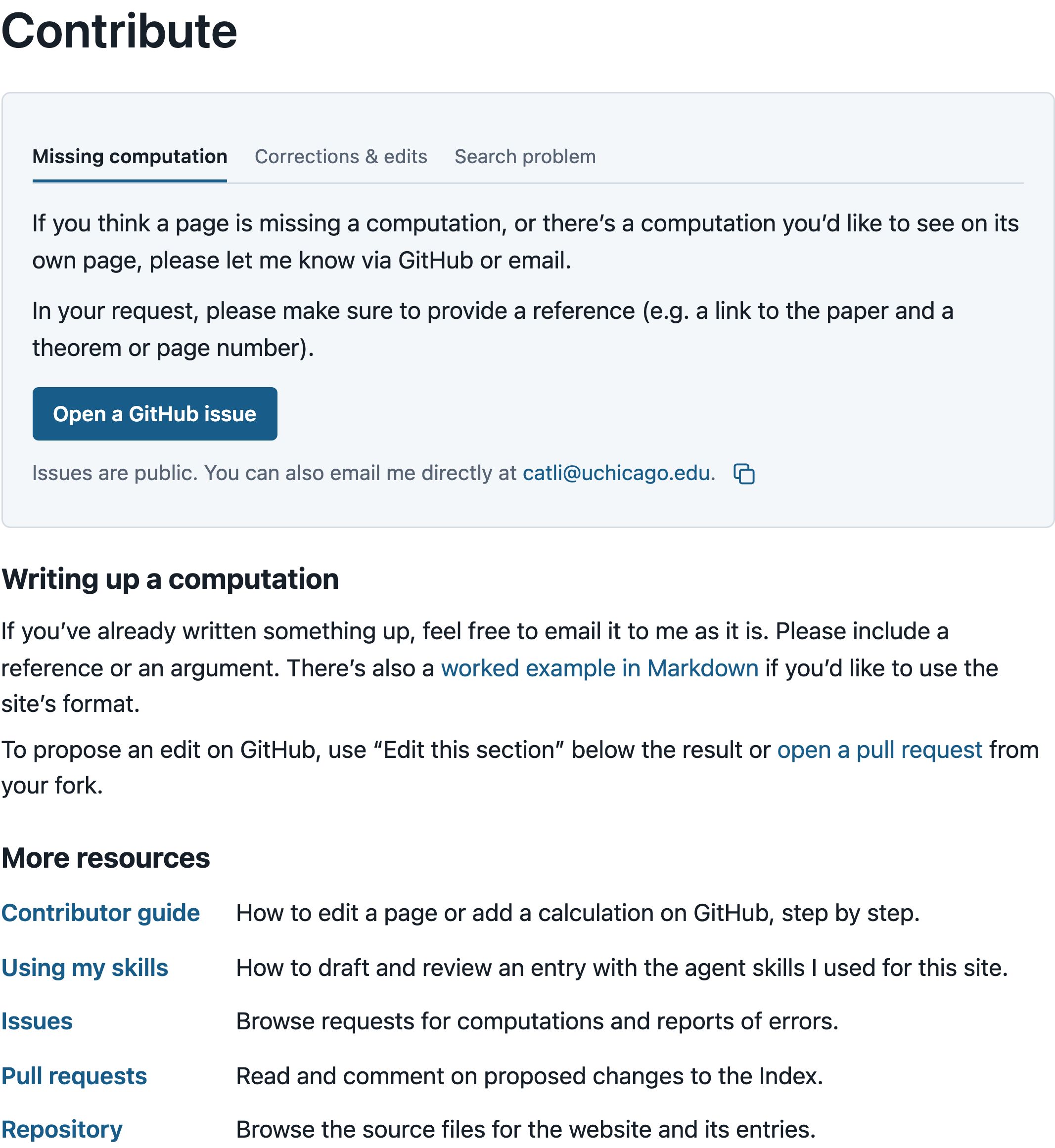}}
\end{center}

\section{Observations about prompting during the creation of the editorial skills}\label{p14:sec:prompting}

The purpose of this section is to discuss some prompting strategies I tested out in the past few weeks during the development of the \href{https://github.com/catlimath/homotopyindex/tree/main/editorial}{agent skills} used for page rewrites. These skills were created with the assistance of Astra 6.3, and their purpose was to enforce a good writing style and a high standard of mathematical presentation across the website.  Over the course of making many (failed) versions of these skills, I found that certain prompting strategies worked better for me than others, and I thought it could be a good idea to share what I've learned, in case this information is helpful (though it is not especially relevant to the website itself). In particular, the way I prompt has changed dramatically based on the following principles:
\begin{enumerate}
  \item It does not seem worthwhile to optimize prompts (to maximize writing clarity, specificity, logical flow, etc.); in fact, it frequently seems counterproductive to do so.
  \item Making requests about the ``second-order'' effects of something seems to work better than specifying my ``first-order'' preferences/guiding rules for the desired result.
  \item It is often better to demonstrate purely by example than to explain the principles of something.
\end{enumerate}
These principles are all examples of the same underlying concept: attempting to translate intuition into instructions for an LLM appears to be a counterproductive task. In other words, I think I'm extremely suboptimal at turning my intuitive sense of ``what I want'' into effective guidelines for the agents, whereas Astra is very good at this task. So, any attempt on my part to write ``good'' instructions only dilutes the actual ``sense of taste'' I hope to communicate.

Let me give some context for the thoughts in this section. Basically, since this project had a deadline, I didn't really have the time to individually read and edit 146 pages of content.\footnote{I did actually do this for the first 30 pages or so.} So instead I devoted several weeks to developing skills that I hoped would allow Astra 6.3 to perform the following task: receive a page topic, and write a complete entry about it with good ``hierarchy of information'' (i.e.\ the determination of which statements and examples to include, what sections to delineate and what order to give them, what context can be left out, etc.), locally good writing style, and unified compliance with certain set mathematical conventions and notation. This turned out to be extremely hard to do (for me, at least; I've had many, many failed attempts).

When I started making this website a few weeks ago, I think I treated the LLM like a student or assistant, in that I tried to ``teach'' it about how to write well with respect to the goals of this website. But a week or so ago, I learned about ``rage prompting'',\footnote{I first learned about rage prompting from The Coding Gopher's YouTube video \href{https://youtu.be/M7znDYBC70o}{\emph{Why Top AI Engineers Dropped Everything to Watch xQc Vibe Code}}~\cite{p14:coding-gopher}.} and I decided to give it a go; i.e. I was intentionally rude, blunt, vague, and demanding in my prompts.\footnote{Being rude turned out to have no positive effect, unlike the other things.} I found this to be immediately far more successful than what I originally did.

The following subsections contain examples of the three principles above, and a discussion about why I think my current prompting style works better for me. Note that all of these observations arose from attempts to improve Astra's mathematical writing style. I have no idea to what extent they can be applied to prompts about research questions. Furthermore, there's probably still a lot of awful writing/page design on the website, so it's not like these strategies worked perfectly. But some of my prompts were definitely more successful than others, and I'm hopeful that this information can be useful to someone else.

\subsection{Overoptimizing a prompt}\label{p14:sec:overoptimizing}

Let's begin with an example of how I used to prompt. The following is part of a prompt I gave Astra when I asked it to rewrite eight pages on the homology and cohomology of $\mathbb{CP}^\infty$ and $BU\langle 2k\rangle$.

\begin{quote}
\textbf{Catherine}~\textit{(December 17)}\textbf{:}\enspace
Again, you should be focusing on the general principles:
\begin{enumerate}
  \item[1.] If you were to design a page about this topic, what would you include? How does that compare to what's already there? What should you rewrite and what should you add? Are there related pages missing from this group that should be created?
  \item[2.] How do you organize the overall structure of the page so that it is clear and satisfying for someone wanting to quickly look up the concrete data of this object? Is the flow of the sections, the quantity of transition/introduction statements, hierarchy of information smooth, does it make sense?
  \item[3.] Is there enough information in each section such that someone directly arriving at a section from the search could understand it?
  \item[3.] Is there anything missing from the pages that should be included?  Are the titles and section titles accurate, informative, and standard in terms of terminology? Are the cross references updated?
  \item[4.] How good is the actual text/writing (mathematical notation usage, clarity, etc.)
\end{enumerate}
I don't want this list to be counterproductive; it may be worse than whatever you'd already be doing. So please take that into account and don't trust this too much.
\end{quote}

I wrote this prompt after thinking through the questions I'd ask myself if I were writing the sort of reference page I had in mind. It definitely wasn't a perfect list, but I did spend a substantial amount of time (like at least 10 minutes) writing it and adding qualifications. For instance, I added the warning at the end because I'd already seen cases where giving the LLM additional instructions made things much worse.

Unfortunately, this prompt didn't work very well. I was incredibly dissatisfied with the collection of pages Astra produced after receiving these instructions. It seemed that Astra interpreted this long list of ``principles to focus on'' as a set of rules to implement. In attempting to follow all of these rules, it lost sight of the overall goal of each page and disregarded other principles we'd established earlier. For example, it added verbose and unnecessary expository segments to the pages (decreasing visual clarity and readability), because I asked for sections to be self-contained. Overall, writing this list was a complete waste of time and mental effort on my part (at least in relation to my goal of achieving a set of well-written pages).

Later, I decided to redesign the computation skill from scratch using ``rage prompting.'' In particular, I decided to stop caring about grammar and worrying about communicating clearly, and I had Astra completely redo the skill based on informal, low-effort descriptions of my own intuition for what I wanted. I did not plan any prompts before sending them, and I attempted to communicate an idea before I figured out precisely what I meant. Below is the prompt I sent asking Astra to start over.

\begin{quote}
\textbf{Catherine}~\textit{(December 23)}\textbf{:}\enspace
okay, this workflow just seems bad. can we start over with the design for the computational branch? maybe i should start a new session in this project?

like yes, finding lots of interesting results is cool and all. but is the page USEFUL? that is literally the entire goal. it has to be useful. a person has to gain use from looking up this page, or browsing to read this page. this design is supposed to be focused towards ``does this help a mathematician'', not ``is this page comprehensive. is it well designed.'' etc.
\end{quote}

Interestingly, this prompt led to an issue where Astra over-indexed on the word ``useful'' and appeared to have an incorrect sense of what ``useful'' actually meant in this context, leading it to make some poor choices about content inclusion. The following prompt was sent in an attempt to clarify how to determine what ``useful'' means in this context (and I particularly discuss the page about $\mathrm{MU}_*$, whose prior drafts all listed Milnor's criterion for polynomial generators of $\mathrm{MU}_*$ before the Lazard ring presentation of $\mathrm{MU}_*$).

\begin{quote}
\textbf{Catherine}~\textit{(December 23)}\textbf{:}\enspace
my current feeling is that what is really lacking is familiarity with this whole thing of like. what it feeels like to learn about something. culturally what is the role of this computation in chromatic homotopy theory. how can one get confused when learnign about it, or when using this object concretely. etc. like for some reason, every single mu page test has put this milnor criterion thing first. like why would they all independently decide that this is the first thing you need to know about it? [\ldots{}] how frequently does someone interacting concretely with mu need to identify when a bordism class is a generator? like, not that often.
\end{quote}

After receiving this prompt, Astra then designed the skill around asking agents to first read a great deal of literature (much of it informal and expository) surrounding the topic. The resulting skill it produced was quite successful and is the basis for the ``computation skill'' used to write the majority of pages on the site.

Basically, in the December 17 prompt, I tried to give Astra instructions in the same way I'd try to teach someone something new: by presenting the main or important ideas in an organized way. I tried to decompose my intuitive feeling of ``what makes a good reference page'' into a system of principles, and in particular, I had already been trying these sorts of prompts for weeks with no success. Meanwhile, in the prompts from December 23, I directly spewed intuition at Astra. And not only did this appear to actually work, but, perhaps more importantly, I also spent far less effort doing it.

\subsection{Reactions vs. preferences}\label{p14:sec:reactions}

Now we discuss an example of the second principle I mentioned earlier. In giving Astra feedback on its work, I found that describing the ``effect'' of its work on me (or the ``feeling'' I had about it) was far more effective than directly communicating what I'd like it to change.

For instance, telling Astra that I wanted it to write ``like the most succinct, clear presentation of an isolated computation in a paper'' eventually led it to prioritize cutting out words whenever possible to reduce length, even when doing so sacrificed natural mathematical phrasing. Such a prompt, along with asking it to read well-presented computations and mimic them, did not prevent it from writing AI slop. However, I think that the following prompt was very effective in improving the (local) writing style Astra produced.

\begin{quote}
\textbf{Catherine}~\textit{(December 23)}\textbf{:}\enspace
i dont know. it also just is extremely ``punchy'' and ``discrete'', like the writing doesnt flow continuously from one place to another. weirdly spiky sentence structures are constantly used that i think are quite distracting or opaque (i guess thats along the lines of leading the reader to reconstruct the actual thought)
\end{quote}

In the above prompt, instead of giving Astra instructions about how I wanted it to write, I simply described how I felt about the writing style it naturally already produced. The following is an example of how the style of an explanation on the ``Homology of $BSU$'' page changed after Astra received this prompt:

\begin{quote}
\textbf{Homology of $BSU$}~\textit{(Before)}\textbf{:}\enspace
Given $z\in H_{2n}(BU;\mathbb Z)$, first check that $D(z)=c_1\frown z=0$. Then write $z=i_*w$. The coefficient of $b_n$ in $z$, divided by $m_n$, is the coordinate of $[w]$ on $[d_n]$. The class $w$ can serve as a polynomial generator precisely when this coordinate is $\pm1$.
\end{quote}

\begin{quote}
\textbf{Homology of $BSU$}~\textit{(After)}\textbf{:}\enspace
Suppose that $z\in H_{2n}(BU;\mathbb Z)$ satisfies $c_1\frown z=0$, so that $z=i_*w$ for some $w\in H_{2n}(BSU;\mathbb Z)$. If the coefficient of $b_n$ in $z$ is $a$, then
\[
  [w]=\frac{a}{m_n}[d_n]
\]
in the indecomposables. In particular, $w$ can be chosen as a polynomial generator precisely when $a=\pm m_n$.
\end{quote}

In the end, this prompt was included verbatim in the writing brief that the agent is required to read before revising each draft (we did some tests, and my exact wording seemed to work better than any paraphrasing Astra could write). So, basically, after our many failed versions of writing skills (all based on my explicit descriptions of which sentence structures, phrases, etc. I felt created the effect of AI slop), it seems that only this weird, almost metaphorical description of the issue (``weirdly spiky'') led to Astra producing consistently better wording on subsequent pages.

\subsection{Demonstrating by example}\label{p14:sec:example}

In this section, I talk about my experiences with demonstrating ``purely by example'' and how they impacted my prompting.

It seems to me that providing LLMs with examples of good writing style is already a common or well-known strategy. I was already giving Astra examples before I began ``rage-prompting''; indeed, the first (failed) versions of the writing skills all instructed drafting agents to read a specific list of papers that I had picked out as ``examples of good writing''. But I felt that this was insufficient, as Astra still produced a lot of slop despite those instructions. I think the issue with those versions of the skills lay within the fact that upon being given an example, Astra still had to intuit why the example was chosen as an example to begin with, and its success in doing so depended on the context it had.

For instance, at a certain point during the rewrite process, I had become really satisfied with the first few pages I had worked on. So I told Astra that it should implement those pages as examples to follow in the future. I thought, ``Oh, this is perfect, because these pages are good, and they are exactly the same type of object (i.e.\ entries on this website) as the ones I want Astra to create. So they should make the perfect example.'' But the pages Astra produced based on these examples were simply terrible, because Astra over-indexed on the wrong aspects of them: their formatting, the exact sections they had, the sentence structures they used, etc.

Then I had Astra edit the skill to instruct that agents should first examine the examples, and decide why they make good examples in the context of the website, i.e.\ answer questions like ``how do these passages write clearly'', ``what makes these statements of computations understandable at a glance'', ``how does a given sentence motivate the next'', etc. This improved Astra's writing a lot, but it again turned into a problem of ``translating intuition into principles'', and I was again effectively listing what style rules I thought were good.

What ended up being more effective was the following strategy. I took a passage of my own writing~\cite{p14:li-power} that I wanted Astra to use as an example of ``good narrative flow/direction'', and then I rewrote it as a pastiche of Astra (i.e.\ an attempt to accurately mimic Astra's style). Then I had Astra compare them. The following quotes display my prompts during this exchange.

\begin{quote}
\textbf{Catherine}~\textit{(From the original prompt)}\textbf{:}\enspace
why are you writing such ai slop. like let me give you a passage from my paper and then imitate how you, a complete slop churner, would write~it
\end{quote}

\begin{quote}
\textbf{Catherine}~\textit{(From the paper)}\textbf{:}\enspace
This project began as an attempt to understand how to compute power operations on homology, or specifically, how to compute operations on $KU[BU]$, $E_2[BU]$, and $E_2[BSU]$ [\ldots{}] Since the homology of $BU$ has an algebro-geometric meaning (as it classifies pointed maps to $\mathbb G_m$), one might naturally ask for the meaning of the total power operation through this lens.

Simultaneously, these rings are of general interest in chromatic homotopy theory. For instance, $\mathbb E_\infty$ maps $MU\to E$ correspond to $\mathbb E_\infty$ $E$-algebra maps $E[BU]\to E$, and thus the structure of $E[BU]$ can inform us about $\mathbb E_\infty$ complex orientations of $E$ [\ldots{}]
\end{quote}

\begin{quote}
\textbf{Catherine}~\textit{(Imitation of the agent)}\textbf{:}\enspace
okay now i feel like you'd write it like this (it is only much shorter bc obviously im not going to write everything out, like you'd write something much longer that contains somehow similar content but sounds terrible)

``Computing KU[BU] power operations is the first step in computing power operations on \mbox{homology.} The algebro-geometric meaning of Spf KU$_0$ BU gives the power operation map an interesting structure. The concreteness of this description gains us a hold on the organizaiton of orientations of E theories. Once this is understood, we can gain information about the heightwise successors of KU[BU], and the homologies of WIlson spaces as a whole.'' and continuing on.
\end{quote}

In writing this pastiche, I probably subconsciously emphasized the elements of AI slop writing that I was specifically trying to fix (abruptly changing subjects every sentence, writing weird phrases no mathematician uses like ``heightwise successors'', etc.), which Astra noticed during its comparison. Overall, this strategy seemed like a pretty direct way of communicating what I wanted, because I never had to write anything explicit about elements of writing style or rhetoric myself. We included this entire exchange (including the quoted passage and my pastiche) in the writing skill, with the instruction to ``read and internalize'' it before writing; this particular iteration of the skill ended up being the most effective in improving the ``narrative flow'' of Astra's writing.

\begin{aistatement}\label{p14:sec:ai}

The basic framework of the website (i.e.\ the design of the site and the first drafts of 119 pages) was created with the AI tools available at the Jane Street Math+AI Workshop. Subsequent changes to the website were made with Astra 6.3, including complete rewrites of the existing pages (some of which split from or merged with other pages), as well as the addition of 30 new pages. In preparing this report, I also used Astra 6.3 for assistance with proofreading, \LaTeX{} formatting, and retrieving the quotes from prior sessions that I listed in Section~\ref{p14:sec:prompting}.

I have not carefully checked all of the content of every page in the Index for correctness or completeness; certain pages contain excerpts which were directly written by me, but the remainder (and vast majority) of the mathematical content was written solely by Astra and should be regarded with appropriate skepticism. Each page should provide detailed and specific citations and references for the mathematical content, so that the original statements can be viewed in lieu of those given by~the~website.

The \href{https://github.com/catlimath/homotopyindex/tree/main/editorial}{agent skills} used for the rewrites, which I developed with the assistance of Astra 6.3 over the course of many failed attempts, are publicly available in the site's GitHub repository. Though I personally feel they ended up being relatively successful, each page still required a fair amount of revision in response to my feedback, and many of the pages may still contain AI slop.
\end{aistatement}

\contributoraddress{}{University of Chicago}
\end{piece}

\begin{piece}{p5}
\contributionbookmark{A short proof of convergence of embedding calculus}
\contribution{A short proof of convergence of embedding calculus}{Samuel Muñoz-Echániz}{Samuel Muñoz-Echániz}{A short proof of convergence of embedding calculus}
\begin{abstract}
We outline a new elementary proof of the convergence of smooth embedding calculus in handle codimension at least three. The proof combines corrugation, transversality and handle trading, and is independent of Goodwillie's multiple disjunction for concordance embeddings.
\end{abstract}

\section{Introduction}

Let $N$ be a smooth $d$-manifold, possibly with boundary, and let $(M;\partial_0M,\partial_1M)$ be a compact smooth manifold triad equipped with an embedding $e:\partial_0M\hookrightarrow\partial N$. We write $\Embo(M,N)$ for the space of smooth embeddings $M\hookrightarrow N$ that agree with $e\times\id$ near $\partial_0M$ with respect to chosen collars and send $M\backslash\partial_0M$ into $\interior(N)$. The purpose of this note is to give a short and elementary proof of the following foundational result in embedding calculus \cite[{Theorems 4.2.1 and 4.2.3}]{p5:GoodwillieKleinWeiss}.

\begin{thm}[Goodwillie--Klein--Weiss]\label{p5:thm:convergence}
Let $m\coloneq\hdim_{\partial_0M}(M)$ denote the handle dimension of $M$ relative to $\partial_0M$. If $d-m\geq3$, then the natural map
\[
    \Embo(M,N)\longrightarrow T_\infty\Embo(M,N)
\]
is an equivalence. That is, smooth embedding calculus converges in handle codimension $\geq 3$. In fact, the map $\eta_k\colon\Embo(M,N)\ra T_k\Embo(M,N)$ is $(1-m+k(d-m-2))$-connected for all $k\geq 1$.
\end{thm}

The original proof of this theorem \cite{p5:GoodwillieWeissII,p5:GoodwillieKlein} is rather involved, relying on multiple disjunction theorems for both Poincaré embeddings and smooth concordance embeddings, the latter being the main result of Goodwillie's PhD thesis \cite{p5:GoodwillieThesis}. The approach presented here is substantially shorter, and is independent of Goodwillie's thesis. Its main ingredient is a direct geometric proof of multiple disjunction for smooth embeddings (see Theorem \ref{p5:thm:multiple-dijsunction} and Lemma \ref{p5:lem:reduction-to-discs}), combining a ``corrugation'' argument with a suitable application of transversality. All of these new ideas appear in Section \ref{p5:section3}, whilst Section \ref{p5:section2} briefly explains a well-known reduction of Theorem \ref{p5:thm:convergence} to this multiple disjunction result. In this note, we restrict ourselves to a special case of the latter that already illustrates the main ideas of the general argument. The full proof will appear in a follow-up.

\begin{rem}
Goodwillie's proof of multiple disjunction for concordance embeddings uses multijet transversality and singularity theory, and hence does not clearly extend to the topological setting. In his recent ICM address, Kupers \cite[{Problem~4.3}]{p5:KupersICM} asked for a ``second generation'' proof of convergence of embedding calculus that would also apply for locally flat topological embeddings. In the follow-up, we will refine the techniques presented here to also establish convergence in this topological setting, as well as to recover the main result of Goodwillie's thesis as a relatively straightforward consequence of Theorem~\ref{p5:thm:multiple-dijsunction} below.
\end{rem}

\section{Reduction to multiple disjunction for smooth embeddings}\label{p5:section2}

We first reduce Theorem \ref{p5:thm:convergence} to \emph{multiple disjunction} for smooth embeddings.

\begin{thm}[Goodwillie--Klein]\label{p5:thm:multiple-dijsunction}
Let $N$ be as in Theorem~\ref{p5:thm:convergence}, and let $(P;\partial_0P,\partial_1P)$ be a compact smooth manifold triad of handle dimension $p\coloneq\hdim_{\partial_0P}(P)$, equipped with an embedding $e:\partial_0P\hookrightarrow\partial N$. For $r\geq1$, let $Q_1,\dots,Q_r\subset N$ be pairwise disjoint, neatly embedded compact smooth manifold triads with $\partial_0Q_i=Q_i\cap\partial N$, disjoint from $e(\partial_0P)$, and write $q_i\coloneq\hdim_{\partial_0Q_i}(Q_i)$. For $S\subseteq\{1,\dots,r\}$, write $Q_S\coloneq\bigcup_{i\in S}Q_i$. Then, if $p,q_i\leq d-3$ for all $i$, the $r$-cube
\[
    \{1,\dots,r\}\supseteq S\longmapsto\Embo(P,N\backslash Q_S)
\]
is $(1-p+\Sigma_{i=1}^r(d-q_i-2))$-cartesian.
\end{thm}

This is \cite[{Theorem~A}]{p5:GoodwillieKlein}\footnote{The statement in loc.\ cit.\ also allows $p,q_i\leq d-2$ when $d\neq3$, but the additional cases follow readily from those stated here, as explained in \cite[{Section~9}]{p5:GoodwillieKlein}.}. The reduction of Theorem~\ref{p5:thm:convergence} to this result is standard, and we briefly recall it following \cite[{Sections~1.3--1.4}]{p5:GoodwillieKlein} and \cite[{Example~2.2 and Theorem~2.3}]{p5:GoodwillieWeissII}. The first step is to use parametrised isotopy extension to reformulate Theorem~\ref{p5:thm:multiple-dijsunction} as a disjunction result in the source \cite[{Theorem~C}]{p5:GoodwillieKlein}. Namely, if $Q_0,\dots,Q_k\subset M\backslash\partial_0M$ are pairwise disjoint compact codimension-zero manifold triads with $\partial_1Q_i=Q_i\cap\partial_1M$ and $q_i=\hdim_{\partial_0Q_i}(Q_i)\leq d-3$, then, for $k\geq1$, the cube $\Embo(M\backslash Q_\bullet,N)$ is $(3-d+\Sigma_{i=0}^k(d-q_i-2))$-cartesian. To illustrate the argument, suppose $M$ is obtained from $\partial_0M\times[0,1]$ by attaching a single handle $H=D^q\times D^{\dim(M)-q}$ of index $q\leq d-3$. Choose pairwise disjoint subdiscs $A_0,\dots,A_k\subset\interior(D^q)$ and set $Q_i\coloneq A_i\times D^{\dim(M)-q}$. Consider the commutative square
\[
\begin{tikzcd}[row sep=15pt]
\Embo(M,N)\rar["\eta_k"]\dar & T_k\Embo(M,N)\dar["\simeq"]\\
\displaystyle\lim_{\varnothing\neq S\subseteq[k]}\Embo(M\backslash Q_S,N)\rar & \displaystyle\lim_{\varnothing\neq S\subseteq[k]}T_k\Embo(M\backslash Q_S,N).
\end{tikzcd}
\]
The right vertical map is an equivalence by $k$-excision \cite[{Definition~2.2 and Theorem~6.1(1)}]{p5:WeissI}, and the left vertical map has the desired connectivity by the source formulation of multiple disjunction. Since $M\backslash Q_S$ has handle dimension strictly less than $q$ whenever $S\neq\varnothing$, the connectivity of the lower horizontal map can be estimated inductively: the map is an equivalence if $\mathrm{hdim}_{\partial_0}(M)=0$ (and the number of $0$-handles is at most $k$). The inductive connectivity estimate improves by $k+1$ when the handle dimension decreases by one, whereas taking the limit over the punctured $(k+1)$-cube drops the connectivity by $k$ degrees. With this understood, we now turn our attention to Theorem~\ref{p5:thm:multiple-dijsunction}.

A further handle induction reduces Theorem \ref{p5:thm:multiple-dijsunction} to the following special case:

\begin{lem}\label{p5:lem:reduction-to-discs}
It suffices to prove Theorem \ref{p5:thm:multiple-dijsunction} in the case when $(P,\partial_0 P)=(D^p,\partial D^p)$ and $(Q_i,\partial_0 Q_i)=(D^{q_i},\partial D^{q_i})$ for all $i=1,\dots,r$.
\end{lem}

\begin{proof}
We only outline the argument, as it is pretty elementary. One first reduces to the case where $P$ and the $Q_i$'s are $d$-dimensional by replacing them with closed disc bundles of their normal bundles (this requires slightly more care for $P$, as one must consider all possible normal bundles of embeddings $P\hookrightarrow N$ relative to $\partial_0P$). One then inducts separately over the handles of $P$ and the $Q_i$'s to reduce to the case where these are $d$-dimensional handles of indices $p$ and $q_i$: for the $Q_i$'s, one uses a composition property for cartesian cubes \cite[{Proposition~1.8(i)}]{p5:GoodwillieII}, whilst for $P$ it pretty much follows from parametrised isotopy extension. Finally, reversing the initial thickening argument, one may replace each of these handles by their cores, arriving at the desired case. We leave the details to the reader.
\end{proof}

\begin{rem}\label{p5:rem:P-a-disc}
This reduction mostly simplifies the exposition. For $P$, it ensures that the normal bundle of any neat embedding $\varphi:D^p\hookrightarrow N$ is trivial, as $D^p\simeq *$. Thus, $\varphi$ extends to a neat embedding $\Phi:D^p\times\R^{d-p}\hookrightarrow N$ satisfying $\Phi(x,0)=\varphi(x)$. (Neatness identifies the normal bundle of $\partial\varphi:S^{p-1}\hookrightarrow\partial N$ with the restriction of that of $\varphi$, so the former is trivial too.) For a general $P$, the formulas in Section~\ref{p5:section:step1} would require local trivialisations and a compatibility argument on their overlaps. For the $Q_i$'s, the reduction ensures that their dimensions coincide with their handle dimensions, a fact used in the transversality argument of Section~\ref{p5:section:step2}.
\end{rem}

\section{Proof of Theorem~\ref{p5:thm:multiple-dijsunction} for
  \texorpdfstring{$P=D^p$, $Q_i=D^{q_i}$ and $r\leq 2$}{P = D\string^p and r <= 2}}\label{p5:section3}

\subsection{Setup and strategy overview}
Fix collar neighbourhoods $\partial P\times [0,1)\subset P$ and $\partial N\times [0,1)\subset N$ of the boundaries of $P$ and $N$. We will require all embeddings $\varphi:P\hookrightarrow N$ to have $\varphi^{-1}(\partial N)=\partial P$ and be such that there exists some $0<\epsilon<1$ for which $\varphi$ agrees with $e\times \id$ on $\partial P\times[0,\epsilon)$; in such case, we say $\varphi$ is \emph{$\epsilon$-neat}.

When $r=1$, Theorem~\ref{p5:thm:multiple-dijsunction} reduces to the classical disjunction result that the map $\alpha:\Embp(P,N\backslash Q)\ra\Embp(P,N)$ is $(d-p-q-1)$-connected when $p,q\leq d-3$. It follows by a routine transversality argument: one has to show that the relative homotopy groups $\pi_j(\alpha)$ vanish for $j\leq d-p-q-1$. A class $[\varphi]\in\pi_j(\alpha)$ is represented by a smooth map $\varphi:P\times D^j\ra N$, seen as a family of maps $\varphi_y:P\ra N$ parametrised by $y\in D^j$, such that (i) there is some $0<\epsilon<1$ for which $\varphi_y:P\hookrightarrow N$ is an $\epsilon$-neat embedding for every $y\in D^j$, and (ii) for each $y\in\partial D^j$, the image of $\varphi_y$ misses $Q$. The class $[\varphi]$ is trivial if it can be deformed, through families satisfying (i) and (ii), to one satisfying (ii) for \emph{all} $y\in D^j$. By a small perturbation away from $(\partial P\times D^j)\cup(P\times\partial D^j)$, make the total map $\varphi:P\times D^j\ra N$ transverse to $Q$. As being an embedding is an open condition on smooth maps with compact source, a small such perturbation preserves (i) and (ii). After perturbation, $\varphi^{-1}(Q)$ is a smooth compact submanifold of $P\times D^j$ of dimension $p+j-(d-q)$, so it is empty for $j\leq d-p-q-1$.

The case $r\geq 2$ is significantly more involved. In this note, we only explain the case $r=2$, as it is already as instructive as the general case $r\geq 3$ (which follows a similar argument with more bookkeeping). To this end, we need to show that 
\begin{equation}\label{p5:eq:2-obstacle-comparison}
\alpha:\Embp(P,N\backslash Q_{12})\ra \Embp(P,N\backslash Q_{1})\times_{\Embp(P,N)} \Embp(P,N\backslash Q_{2})
\end{equation}
is $\kappa\coloneq (1-p+\Sigma_{i=1}^2(d-q_i-2))$-connected; here $Q_{12}=Q_1\cup Q_2$ and $A\times_B C$ denotes the \emph{homotopy} pullback of a diagram $A\ra B\leftarrow C$. As in the previous case, we must show that the relative homotopy groups $\pi_j(\alpha)$ vanish for $j\leq \kappa$. Writing $I\coloneq [0,1]$, a class $[\varphi]\in \pi_j(\alpha)$ is now represented by a smooth map $\varphi: P\times D^j\times I\ra N$, again thought of as a family of smooth maps $\{\varphi_{y,t}:P\ra N\}_{(y,t)\in D^j\times I}$, satisfying:
\begin{enumerate}[label = (\roman*), itemsep = 4pt]
	\item there exists some $0<\epsilon<1$ such that the smooth map $\varphi_{y,t}$ is an $\epsilon$-neat embedding for each $(y,t)\in D^j\times I$;\label{p5:property1}
	
	\item for each $(y,t)\in \partial D^j\times I$, the embedding $\varphi_{y,t}:P\hookrightarrow N$ misses $Q_{12}$;\label{p5:property2}
	
	\item for each $(y,t)\in D^j\times \{0,1\}$, the embedding $\varphi_{y,t}:P\hookrightarrow N$ misses $Q_{1+t}$.\label{p5:property3}
\end{enumerate}
For $0<\epsilon<1$, we write $\rmF^j_\epsilon$ for the space of such families satisfying \ref{p5:property1}--\ref{p5:property3}, endowed with the Whitney $C^\infty$-topology, and equip $\rmF^j\coloneq \cup_{0<\epsilon<1}\rmF_\epsilon^j$ with the colimit topology. Thus, for $j\leq \kappa$, our goal is to construct a path in $\rmF^j$ from any given $\varphi\in \rmF^j$ to some $\varphi'$ that satisfies condition (ii) for all $(y,t)\in D^j\times I$. This will be achieved in three steps, which roughly are:
\begin{enumerate}[itemsep = 3pt]
    \item Perturb $\varphi$ slightly so that, for every smooth function $\tau:P\times D^j\ra I$ and $y\in D^j$, the map $x\mapsto \varphi_{y,\tau(x,y)}(x)$ is an immersion $P\looparrowright N$. \label{p5:step1}

    \item For $j\leq \kappa$, perturb $\varphi$ slightly so that for every $(x,y)\in P\times D^j$, its $\varphi$-\emph{trace} $T_\varphi(x,y)\coloneq \{\varphi_{y,t}(x)\mid t\in I\}\subset N$ does not intersect \emph{both} $Q_1$ and $Q_2$. \label{p5:step2}

    \item \label{p5:step3} Find an appropriate smooth function $\tau: P\times D^j\ra I$ satisfying:
    \begin{enumerate}[label=(\alph*)]
        \item if $T_\varphi(x,y)\cap Q_{1+t}\neq \varnothing$ for $t\in \{0,1\}$, then $\tau(x,y)=t$, and
        \item if $T_\varphi(x,y)\cap T_\varphi(x',y)\neq \varnothing$, then $\tau(x,y)=\tau(x',y)$.
    \end{enumerate}
\end{enumerate}
Then, the path in $\rmF^j$ is given at time $s\in [0,1]$ by $\{x\mapsto \varphi_{y,(1-s)t+s\tau(x,y)}(x)\}_{(y,t)\in D^j\times I}$. Note that the endpoint $\varphi'$ of this path is a family of embeddings: indeed, it is a family of immersions by Step \ref{p5:step1}, and it is injective since if $\varphi_{y,\tau(x,y)}(x)=\varphi_{y,\tau(x',y)}(x')$, then $T_\varphi(x,y)\cap T_\varphi(x',y)\neq \varnothing$; Step \ref{p5:step3}(b) then guarantees that $\tau(x,y)=\tau(x',y)$, which forces $x=x'$ as $\varphi_{y,t}$ is itself an embedding. Moreover, Steps \ref{p5:step2}, \ref{p5:step3}(a) and Property \ref{p5:property3} guarantee that $\varphi'$ misses $Q_{12}$: indeed, if there was some $(x,y)\in P\times D^j$ for which $\varphi_{y,\tau(x,y)}(x)\in Q_1$, then $T_\varphi(x,y)$ cannot intersect $Q_2$ by Step \ref{p5:step2} as it already intersects $Q_1$. Step \ref{p5:step3}(a) then implies that $\tau(x,y)=0$, contradicting Property~\ref{p5:property3}. (The same logic would apply if $\varphi_{y,\tau(x,y)}(x)\in Q_2$.)

Unfortunately, two technicalities appear in trying to construct such a smooth function $\tau$. The first one is that conditions (a) and (b) are somewhat incompatible, since it could happen that there are points $x, x_1, x_2 \in P$ and $y\in D^j$ such that, for $i=1,2$, we have $T_\varphi(x_{i},y)\cap Q_{i}\neq \varnothing$, which would make $\tau(x_1,y)\neq \tau(x_2,y)$ by (a), but also that $T_\varphi(x,y)\cap T_\varphi(x_i,y)\neq \varnothing$, which would force $\tau(x_1,y)=\tau(x,y)=\tau(x_2,y)$ by (b). To avoid such situations, an additional transversality argument refining Step \ref{p5:step2} will be necessary. The second more evident technical point is that, in general, such a function $\tau: P\times D^j\ra I$ will only be continuous. The fix is to approximate such a continuous function by an arbitrarily close smooth one, with the effect of changing the conclusion of condition (b) to $\tau(x,y)\approx \tau(x',y)$. To ensure that $\varphi'$ stays injective (as a family), we will need to refine Step \ref{p5:step1} to ensure that a meeting of traces $T_\varphi(x,y)$ and $T_\varphi(x',y)$ with $x\neq x'$ happens at sufficiently far apart times. From now on, we fix an initial $\varphi\in \rmF^j$.

\subsection{Step \ref{p5:step1}: corrugation} \label{p5:section:step1}

The goal of this section is to establish:

\begin{prop}\label{p5:prop:step1}
    Let $p\leq d-2$. There is a path in $\rmF^j$ from $\varphi$ to some $\psi$ satisfying:
    \begin{enumerate}[label = (1.\roman*), itemsep = 3pt]
        \item For any smooth function $\tau:P\times D^j\ra [0,1]$ and $y\in D^j$, the map \[P\longrightarrow N, \quad  x\longmapsto \psi_{y,\tau(x,y)}(x)\] 
        is an immersion. \label{p5:lem1.i}

        \item There exists some $\delta> 0$ such that if $\psi_{y,t}(x)=\psi_{y,t'}(x')$ for some $y\in D^j$, $t,t'\in I$ and $x,x'\in P$ with $x\neq x'$, then $|t-t'|\geq \delta$. \label{p5:lem1.ii}
    \end{enumerate}
\end{prop}

Before proving it, let us deal with the following toy example.

\begin{ex}\label{p5:ex:corrugation}
    Suppose $j=0$, $P=[0,1]$ and $N=\R^3$, and let $\varphi:[0,1]\times I\ra \R^3$ be the family of embeddings given by $\varphi_t(x)=(x-t,0,0)$ (technically, this is not a family of neat embeddings as $\varphi_t^{-1}(\partial \R^3)=\varnothing\neq \partial[0,1]$, but ignore this for now). Property \ref{p5:lem1.i} fails for $\varphi$ since, for $\tau(x)\coloneq x$, the map $\varphi_{\tau(x)}(x)=(0,0,0)$ is clearly not an immersion. Nevertheless, we can use the extra normal directions to introduce some \emph{corrugation}: namely, for $a,\omega>0$ let $c(t)\coloneq(a\cos(\omega t), a\sin(\omega t))$, and consider the function $\psi(x,t)=\psi_t(x)\coloneq(x-t,c(t))$, which is homotopic to $\varphi$ via $(x,t,s)\mapsto (x-t,s\cdot c(t))$. Then, for any smooth function $\tau:[0,1]\ra [0,1]$, the map $x\mapsto \psi_{\tau(x)}(x)=(x-\tau(x),a\cos(\omega\tau(x)), a\sin(\omega \tau(x))$ is an immersion: its $x$-derivative is $(1-\tau'(x),-a\omega \tau'(x)\sin(\omega \tau(x)), a\omega\tau'(x)\cos(\omega\tau(x)))$, whose first coordinate is non-zero except when $\tau'(x)=1$, in which case the last two coordinates are jointly non-zero. The resulting immersion need not be injective, however, as is seen by taking $\tau(x)=x$ and $\omega=2\pi$, as then both $x=0$ and $x=1$ would have the same image. This motivates condition~\ref{p5:lem1.ii}. Moreover, if the family of embeddings is required to miss a given fixed obstacle $Q\subset \R^3$, we can make $a$ small enough to arrange that the homotopy between $\varphi$ and $\psi$ also misses it.

    The use of $\omega$ becomes more apparent in the scenario where the family of embeddings also moves in the normal directions. Namely, suppose now that $\varphi(x,t)=(x-t, At,Bt)$ for some constants $(A,B)\in \R^2-\{(0,0)\}$. In this case, the family $\varphi$ does satisfy \ref{p5:lem1.i}, but $\psi(x,t)=(x-t,At-a\cos(\omega t), Bt-a\sin(\omega t))$ can fail it for some $\tau$---its derivative is $(1-\tau'(x), \tau'(x)(A+a\omega\sin(\omega\tau(x))),\tau'(x)(B-a\omega \cos(\omega\tau(x))))$, which is zero when $\tau'(x)=1$ and $(A,B)=a\omega(-\sin(\omega \tau(x)), \cos(\omega \tau(x)))$. Nevertheless, if $\lVert(A,B)\rVert<a\omega$, the latter never happens. Thus, we can always arrange \ref{p5:lem1.i} to hold for $\psi$ if we make the velocity $a\omega$ of the corrugation larger than the normal drift of $\varphi$. The proof of Proposition \ref{p5:prop:step1} follows this principle. 
\end{ex}

\begin{nota}\label{p5:notation1}
    Let us first fix some notation. As explained in Remark \ref{p5:rem:P-a-disc}, since $P\times D^j\times I\simeq *$, we can extend $\varphi: P\times D^j\times I\to N$ to a family of 
    embeddings $\Phi: P\times \R^{d-p}\times D^j\times I\to N$ satisfying all of conditions \ref{p5:property1}--\ref{p5:property3}, and with $\Phi_{y,t}(x,0)=\varphi_{y,t}(x)$. We can also arrange that for all $(y,t)\in D^j\times I$, the restriction $\Phi_{y,t}|_{\partial P\times [0,\epsilon)}\equiv\hat{e}\times \id$ for a fixed extension $\hat{e}: \partial P\times \R^{d-p}\hookrightarrow \partial N$ of $e$; we will write $\Phi_{\col}: \partial P\times\R^{d-p}\times [0,\epsilon)\hookrightarrow \partial N\times [0,\epsilon)\subset N$ for this neat collar embedding.

    We also fix closed sub-collars of $\partial P\times [0,\epsilon)\subset P$ by choosing $0<\epsilon_1<\epsilon_2<\epsilon_3<\epsilon$ and setting $C_i\coloneq \partial P\times [0,\epsilon_i]$ for $i=1,2,3$. We also write $\interior_P(C_i)\coloneq \partial P\times [0,\epsilon_i)$.
\end{nota}

\begin{proof}[Proof of Proposition~\ref{p5:prop:step1}]
    Since $d-p\geq 2$, we can define the corrugation function $c:I\ra \R^{d-p}$ by $c(t)\coloneq (a\cos(\omega t),a\sin(\omega t), 0,\dots, 0)$ as in Example \ref{p5:ex:corrugation}, where $a,\omega>0$ are constants that we will choose throughout the course of the proof. Fix some smooth bump function $\chi: P\ra [0,1]$ with $\chi|_{C_1}\equiv 0$ and $\chi|_{P\backslash \interior_P(C_2)}\equiv 1$. For $s\in [0,1]$, consider the smooth function
    \begin{equation}\label{p5:eq:psi-definition}
    \varphi^s: P\times D^j\times I\longrightarrow N, \quad (x,y,t)\longmapsto \varphi^s_{y,t}(x)\coloneq \Phi_{y,t}(x,s\chi(x)c(t)).
    \end{equation}
    Note that each $\varphi^s_{y,t}$ is an $\epsilon_1$-neat embedding by construction of $\Phi$ and $\chi$. Moreover, since $P\times D^j\times I$ is compact, we may choose $a>0$ small enough so that $\varphi^s_{y,t}$ misses $Q_S$ for $S\subset \{1,2\}$ whenever $\varphi_{y,t}$ does. Hence, $\{\varphi^s\}_{0\leq s\leq 1}$ gives rise to a path in $\rmF^j$ from $\varphi=\varphi^0$ to $\psi\coloneq\varphi^1$. We shall now show that for big enough $\omega>0$, the family $\psi$ satisfies conditions \ref{p5:lem1.i} and \ref{p5:lem1.ii}.

    We first deal with \ref{p5:lem1.i}. We show that for every $y\in D^j$, the function $(x,t)\mapsto \psi_{y,t}(x)$ is an immersion on $P\backslash \interior_P(C_2)\times I$. For this, it suffices to show that its partial derivative $\partial_t\psi_{y,t}(x)$ with respect to $t$ does not lie in the tangent space to $\psi_{y,t}(P)$ at $p\coloneq \psi_{y,t}(x)$. By the chain rule,
    \[
    \partial_t \psi_{y,t}(x)=(\partial_t\Phi_{y,t})(x,c(t))+(D_{(x,c(t))}\Phi_{y,t})(0,c'(t))\in T_{p}N.
    \]
    Choosing a Riemannian metric on $N$, let $\Pi: T_pN\ra (T_p\psi_{y,t}(P))^\perp$ denote the projection onto the orthogonal complement of $T_p\psi_{y,t}(P)$; we must argue that $\Pi(\partial_t\psi_{y,t}(x))\neq 0$. Set
    \[
    K \coloneqq \max_{\substack{x\in P,\;y\in D^j,\\t\in I,\; \lVert w\rVert\leq a}}
    \bigl\lVert(\partial_t\Phi_{y,t})(x,w)\bigr\rVert \quad\text{and}\quad
    b\coloneqq \min_{\substack{x\in P,\;y\in D^j,\;t\in I\\
    \lVert w\rVert\leq a,\;\lVert\eta\rVert=1}}
    \bigl\lVert \Pi\big(
    (D_{(x,w)}\Phi_{y,t})(0,\eta)\big)\bigr\rVert,  
\]
and pick some $\omega > \tfrac{2K}{ab}$ ($b>0$ as $\Phi_{y,t}$ is an embedding). By the triangle inequality,
\[
\lVert\Pi(\partial_t\psi_{y,t}(x))\rVert\geq |K-ab\omega|>0,
\]
as desired. Now let $\tau: P\times D^j\ra I$ be any smooth function. It follows from the argument above that $x\mapsto \psi_{y,\tau(x,y)}(x)$ is an immersion on $P\backslash \interior_P(C_2)$ for all $y\in D^j$. On $\partial P\times [0,\epsilon)$, this function is given by $\psi_{y,\tau(x,y)}(x)=\Phi_{\col}(x, \chi(x)c(\tau(x,y)))$, which is an immersion since it is in fact an embedding. This shows that $\psi$ satisfies \ref{p5:lem1.i}.

For \ref{p5:lem1.ii}, suppose for a contradiction that there exists $y_n\in D^j$, $x_n,x'_n\in P$ and $t_n,t'_n\in I$ such that $\psi_{y_n,t_n}(x_n)=\psi_{y_n,t'_n}(x'_n)$, $x_n\neq x'_n$ and $|t_n-t'_n|\ra 0$ as $n\ra\infty$. Upon taking convergent subsequences, we may assume that $(x_n,y_n,t_n)$ and $(x'_n,y_n,t'_n)$ converge to $(x,y,t)$ and $(x',y,t')$. But since $|t_n-t'_n|\ra 0$, we must have $t=t'$, and by continuity $\psi_{y,t}(x)=\psi_{y,t'}(x')=\psi_{y,t}(x')$, which forces $x=x'$ as $\psi_{y,t}$ is an embedding. We distinguish two cases:
\begin{itemize}
    \item If $x\in P\backslash \interior_P(C_2)$, we saw before that the map $(x,y,t)\mapsto (y,\psi_{y,t}(x))$ is an immersion on $P\backslash \interior_P(C_2)\times D^j\times I$. As immersions are locally injective, we must have that $(x_n,y_n,t_n)$ and $(x'_n, y_n, t'_n)$ are eventually equal, contradicting our assumption that $x_n\neq x'_n$.

    \item If $x\in \interior_P(C_2)$, we must have that $x_n$ and $x'_n$ eventually also lie in this collar region. Since $\Phi_{y,t}=\Phi_{\col}$ on it for all $y,t$, we see that $\Phi_{\col}(x_n, \chi(x_n)c(t_n))=\Phi_{\col}(x'_n, \chi(x'_n)c(t'_n))$, and hence the same contradiction $x_n=x'_n$ as $\Phi_{\col}$ is an embedding.
\end{itemize}
This concludes the proof.
\end{proof}

\subsection{Step \ref{p5:step2}: transversality and chains}\label{p5:section:step2}
Fix some $\phi\in \rmF^j$. Recall that the $\phi$-\emph{trace} of $(x,y)\in P\times D^j$ is $T_\phi(x,y)\coloneq\{\phi_{y,t}(x)\mid t\in I\}\subset N$. Let $\sim_\phi$ be the equivalence relation on $P\times D^j$ generated by declaring $(x,y)$ and $(x',y)$ to be related whenever $T_\phi(x,y)\cap T_\phi(x',y)\neq\varnothing$. Thus, $(x,y)\sim_\phi(x',y)$ if and only if there exist $x_0,\dots,x_\ell\in P$ with $x_0=x$ and $x_\ell=x'$ such that $T_\phi(x_{i-1},y)\cap T_\phi(x_i,y)\neq\varnothing$ for $1\leq i\leq\ell$. We refer to such a sequence $((x_0,y),\dots,(x_\ell,y))$ as a \emph{chain of length $\ell$}. A chain of length $\ell$ is \emph{minimal} if every chain with the same endpoints has length at least $\ell$. A chain $((x_0,y),\dots,(x_\ell,y))$ is called a \emph{$Q$-chain} if it connects $Q_1$ to $Q_2$, i.e. if $T_\phi(x_0,y)\cap Q_1\neq\varnothing$ and $T_\phi(x_\ell,y)\cap Q_2\neq\varnothing$. Such a $Q$-chain is \emph{minimal} if every $Q$-chain over the same parameter $y\in D^j$ has length at least $\ell$. Our goal is to show that, after a small perturbation $\phi$ of $\psi$, no such $Q$-chains exist. For later, we will also need to uniformly bound above the length of any minimal chain for $\phi$.

\begin{prop}\label{p5:prop:step2}
    Suppose $p\leq d-3$ and $q_1,q_2\leq d-2$. If $j\leq \kappa=1-p+\Sigma_{i=1}^2(d-q_i-2)$, then there exists a path in $\rmF^j$ from $\psi$ as in Proposition~\ref{p5:prop:step1} to some $\phi$ satisfying properties~\ref{p5:lem1.i} and~\ref{p5:lem1.ii} and, moreover, the following:
    \begin{enumerate}[label=(2.\roman*), itemsep = 3pt]
        \item\label{p5:lem2.i} If $(x,y)\sim_\phi(x',y)$ and $T_\phi(x,y)\cap Q_i\neq\varnothing$, then $T_\phi(x',y)\cap Q_{\{1,2\}\backslash\{i\}}=\varnothing$.
        \item\label{p5:lem2.ii} Any two $\sim_\phi$-equivalent pairs are connected by a chain of length $\leq \lfloor\tfrac{j+p}{d-p-2}\rfloor$.
    \end{enumerate}
\end{prop}

\begin{proof}
Write $L\coloneq \lfloor\tfrac{j+p}{d-p-2}\rfloor$, and recall Notation~\ref{p5:notation1} and the definition of $\psi=\varphi^1$ in~\eqref{p5:eq:psi-definition}. Our strategy will be to perturb $\psi$ within $\rmF^j$ so as to rule out minimal chains of length $L+1$ and minimal $Q$-chains of lengths $\leq L$, whilst preserving \ref{p5:lem1.i} and \ref{p5:lem1.ii}. For readability, we break the proof into five substeps.

\proofstep{1. The allowed perturbations.} Fix a smooth function $\rho:P\ra[0,1]$ which vanishes on $C_2$, is strictly positive on $P\backslash C_2$ and is $\equiv 1$ on $P\backslash\interior_P(C_3)$. Regard $P\times D^j\times I$ as a subset of $\R^{p+j+1}$ and let $V$ be the vector space of $\R^d$-valued polynomials on $\R^{p+j+1}$ of degree at most $2L+1$, equipped with any norm $\|\cdot\|_V$. For $r\in V$, let
\[
    \bar{r}(x,y,t)\coloneq\rho(x)r(x,y,t)=(\bar{r}_P(x,y,t),\bar{r}_\perp(x,y,t))\in\R^p\times\R^{d-p}.
\]
For $r$ in a sufficiently small open ball $B\subset V$ about the origin, define
\[
    \psi^r_{y,t}(x)\coloneq\Phi_{y,t}\bigl((x,\chi(x)c(t))+\bar{r}(x,y,t)\bigr)=\Phi_{y,t}\bigl(x+\bar{r}_P(x,y,t),\chi(x)c(t)+\bar{r}_\perp(x,y,t)\bigr).
\]
Note that if $\|r\|_V$ is sufficiently small, the point $x+\bar{r}_P(x,y,t)$ lies in $P=D^p$ since $\bar{r}_P$ vanishes on $C_2$ and can be uniformly bounded on $P\backslash \interior_P(C_2)$ by, e.g., $\tfrac{\epsilon_2}{2}$. In fact, we may also arrange that $\sup_{P\times D^j\times I}\|D_x\bar{r}_P\|_{\mathrm{op}}<1/2$, where $\|\cdot\|_{\mathrm{op}}$ denotes the operator norm and $D_x\bar{r}_P(x,y,t): T_xP\ra \R^p$ denotes the partial derivative in $x\in P$ of $\bar{r}_P$ at the point $(x,y,t)$. Writing $g^r_{y,t}(x)\coloneq x+\bar{r}_P(x,y,t)$, an elementary argument using that $P=D^p$ is convex together with the mean value inequality gives $\|g^r_{y,t}(x)-g^r_{y,t}(x')\|\geq\tfrac12\|x-x'\|$, showing that $g^r_{y,t}$ is injective. Likewise, $\|D_xg^r_{y,t}(v)\|\geq\tfrac12\|v\|$, so $g^r_{y,t}$ is actually an embedding. It follows that $\psi^r_{y,t}$ is also an embedding. Moreover, by construction of $\Phi$ and since $\psi^r\equiv\psi$ on $C_2$, the rule $[0,1]\ni s\mapsto\psi^{sr}$ defines a path in $\rmF^j_{\epsilon_1}\subset \rmF^j$ from $\psi=\psi^0$ to $\psi^r$ for any $r\in B\subset V$.

\proofstep{2. Preservation of~\ref{p5:lem1.i} and~\ref{p5:lem1.ii}.}
We claim that, after possibly shrinking $B$, the family $\psi^r$ satisfies~\ref{p5:lem1.i} and~\ref{p5:lem1.ii} for every $r\in B$. Recall from the proof of Proposition~\ref{p5:prop:step1} that the map
\(
    (x,y,t)\longmapsto(y,\psi_{y,t}(x))
\)
is an immersion on $(P\backslash\interior_P(C_2))\times D^j\times I$. Since being immersion is a $C^1$-open condition on a compact manifold, after shrinking $B$ the same holds for the map
\[
    G^r:P\times D^j\times I\longrightarrow D^j\times N,\qquad (x,y,t)\longmapsto(y,\psi^r_{y,t}(x)).
\]
Hence, for any smooth function $\tau:P\times D^j\ra I$ and $y\in D^j$, the map $x\mapsto \psi_{y,\tau(x,y)}^r(x)$ is also an immersion on $P\backslash\interior_P(C_2)$. On $\interior_P(C_2)$, this holds since $\psi^r\equiv\psi$ there, establishing~\ref{p5:lem1.i} for $\psi^r$. The argument that established \ref{p5:lem1.ii} for $\psi=\psi^0$ works verbatim for $\psi^r$, since all it used was that $G^0$ is an immersion on $(P\backslash\interior_P(C_2))\times D^j\times I$ and the behaviour of $\psi=\psi^r$ on $C_2\times D^j\times I$.

\proofstep{3. Traces on the collar.} We claim that for $x\in C_2$, the trace $T_{\psi^r}(x,y)$ misses $Q_{12}$ and intersects no trace $T_{\psi^r}(x',y)$ with $x'\neq x$. To see the former, note that since $\rho(x)=0$, we have $\psi^r_{y,t}(x)=\Phi_{\col}(x,\chi(x)c(t))$, which misses $Q_{12}$ by Notation~\ref{p5:notation1}.

Say now that $\psi^r_{y,t}(x)=\psi^r_{y,t'}(x')$ for $x'\in P$ and $t,t'\in I$. By the last observation,
\[
    \Phi_{\col}(x,\chi(x)c(t))=\Phi_{y,t'}\bigl(g^r_{y,t'}(x'),\chi(x')c(t')+\bar{r}_\perp(x',y,t')\bigr).
\]
But $\Phi_{\col}(x,\chi(x)c(t))=\Phi_{y,t'}(x,\chi(x)c(t))$ and $\Phi_{y,t'}$ is an embedding, so we have $g^r_{y,t'}(x')=x=g^r_{y,t'}(x)$. Hence $x=x'$ by the injectivity of $g^r_{y,t'}$ shown in substep 1.

Thus, the $\sim_{\psi^r}$-equivalence class of every $(x,y)$ with $x\in C_2$ consists of $(x,y)$ itself, whose trace does not intersect $Q_{12}$. In particular, no vertex $x_i$ of a minimal chain of positive length or of a minimal $Q$-chain can lie in $C_2$, which allows us to restrict our attention to chains with vertices in $P\backslash C_2$.

\proofstep{4. The expected dimension of minimal chains.} Given a minimal chain $((x_0,y),\dots,(x_\ell,y))$ for $\psi^r$, choose $a_i,b_i\in I$ witnessing intersections, so that
\[
    \psi^r_{y,a_i}(x_{i-1})=\psi^r_{y,b_i}(x_i)\qquad\text{for $1\leq i\leq\ell$.}
\]
The $x_i$ are pairwise distinct, since otherwise we can shorten the chain. Moreover, $b_i\neq a_{i+1}$ for $1\leq i<\ell$. Otherwise, $\psi^r_{y,a_i}(x_{i-1})=\psi^r_{y,b_i}(x_i)=\psi^r_{y,a_{i+1}}(x_i)=\psi^r_{y,b_{i+1}}(x_{i+1})$, so the traces of $x_{i-1}$ and $x_{i+1}$ would already intersect and we could omit $x_i$. It follows that the $2\ell$ \emph{markings}
\[
    z_{2i-1}\coloneq(x_{i-1},y,a_i),\qquad z_{2i}\coloneq(x_i,y,b_i)\qquad \text{for $1\leq i\leq\ell$.}
\]
are pairwise distinct. If the chain is a minimal $Q$-chain, also choose $\alpha,\beta\in I$ with
\[
    \psi^r_{y,\alpha}(x_0)\in Q_1,\quad \psi^r_{y,\beta}(x_\ell)\in Q_2, \quad \text{and set}\quad z_{2\ell+1}\coloneq(x_0,y,\alpha),\quad z_{2\ell+2}\coloneq(x_\ell,y,\beta).
\]
Note that the $z_i$'s remain pairwise distinct upon this addition: if $\ell>0$, then $\alpha\neq a_1$ (otherwise the trace of $x_1$ would already meet $Q_1$ and we could discard $x_0$) and $\beta\neq b_\ell$. If $\ell=0$, disjointness of $Q_1$ and $Q_2$ yields $\alpha\neq\beta$. 

Our goal now is to compute the expected dimensions of certain ``moduli spaces'', or ``loci'', of \emph{marked} minimal ($Q$-)chains. We will see that, under the assumptions in the statement and for the relevant values of $\ell$, these expected dimensions are negative. In the next substep, we will arrange via transversality that these loci are manifolds, and hence are empty. To this end, let $\rmC_\ell$ be the open subset of $D^j\times(P\backslash C_2)^{\ell+1}\times I^{2\ell}$ consisting of tuples $\xi=(y,x_0,\dots,x_\ell,a_1,b_1,\dots,a_\ell,b_\ell)$ for which the $x_i$ are pairwise distinct and the associated $2\ell$ markings $z_1,\dots,z_{2\ell}$ are pairwise distinct. Similarly, let $\rmC_\ell^Q\subset\rmC_\ell\times I^2$ be the open subset obtained by adjoining $\alpha,\beta\in I$ and requiring all $2\ell+2$ markings $z_1,\dots,z_{2\ell+2}$ to be pairwise distinct. Given a datum $\xi$ in $\rmC_\ell$ or $\rmC_{\ell}^Q$ with associated markings $z_i$, neatness of $\psi^r$ ensures that $\psi^r(z_i)$ lies in $N^\circ\coloneq\interior(N)$ for all $i$. Now consider the maps
\[
\begin{alignedat}{2}
  \ev_\ell^{r}   &\colon \rmC_\ell   &&\ra (N^\circ)^{2\ell},\\
  \ev_\ell^{r,Q} &\colon \rmC_\ell^Q &&\ra (N^\circ)^{2\ell+2},
\end{alignedat}
\qquad
\xi=(y,x_0,\dots,x_\ell,a_1,b_1,\dots)\mapsto(\psi^r(z_1),\psi^r(z_2),\dots).
\]
Then, writing $Q_i^\circ\coloneq\interior(Q_i)$ and $\Delta_{N^\circ}\subset(N^\circ)^2$ for the diagonal, the ``loci'' we want to analyse are
\[
    \rmL_\ell^r\coloneq (\ev_\ell^r)^{-1}(\Delta_{N^\circ}^\ell)\qquad\text{and}\qquad \rmL_\ell^{r,Q}\coloneq(\ev_\ell^{r,Q})^{-1}(\Delta_{N^\circ}^\ell\times Q_1^\circ\times Q_2^\circ).
\]
By the preceding argument, every marked minimal chain of positive length $\ell$ determines a point of $\rmL^r_\ell$, and every marked minimal $Q$-chain of length $\ell$ determines a point of $\rmL_\ell^{r,Q}$. The converse need not hold, but showing these loci are empty is enough to exclude minimal chains of the relevant lengths $\ell$. 

Recall that, by Lemma~\ref{p5:lem:reduction-to-discs}, $P\backslash C_2$ and $Q_i^\circ$ are manifolds of actual geometric dimension $p$ and $q_i$. Thus, the expected dimensions of $\rmL_\ell^r$ and $\rmL_\ell^{r,Q}$ are, respectively,
{\small
\begin{equation}\label{p5:eq:expected-dimensions}
\begin{aligned}
    \dim\rmC_\ell-\operatorname{codim}(\Delta^{\ell}_{N^\circ})&=j+p(\ell+1)+2\ell-d\ell=j+p-\ell(d-p-2),\\
    \dim\rmC_\ell^Q-\operatorname{codim}(\Delta^{\ell}_{N^\circ}\times Q_1^\circ\times Q_2^\circ)
    &=j+p(\ell+1)+2\ell+2-d\ell-\textstyle\sum_{i=1}^2(d-q_i)\\
    &=j-\kappa-1-\ell(d-p-2).
\end{aligned}
\end{equation}
}
Note that, for $\ell>L=\lfloor \tfrac{j+p}{d-p-2}\rfloor$ and since $p\leq d-3$, the first expected dimension is negative. Similarly, the second is negative for $j\leq \kappa$ and $p\leq d-2$.

\proofstep{5. Transversality.}
Let $\rmC$ denote $\rmC_\ell$ for $\ell>L$ or $\rmC_\ell^Q$ (similarly for $\rmL^r$), let $m=2\ell$ or $2\ell+2$, and $W\coloneq \Delta^\ell_{N^\circ}$ or $\Delta^\ell_{N^\circ}\times Q_1^\circ\times Q_2^\circ$. As we will explain later, it is enough to consider the cases $\ell=L+1$ if $\rmC=\rmC_\ell$ and $\ell\leq L$ if $\rmC=\rmC_\ell^{Q}$. Varying $r\in B\subset V$, the previous evaluation maps give rise to
\[
    E:\rmC\times B\longrightarrow(N^\circ)^m,\qquad
    (\xi,r)\longmapsto\bigl(\psi^r(z_1),\dots,\psi^r(z_m)\bigr),
\]
We claim that $E$ is a submersion in the $B$-variable alone. That is, given a fixed $(\xi, r)\in \rmC\times B$, the partial $r$-derivative $D_rE(\xi,r): T_rV\cong V\ra \oplus_{i=1}^m T_{\psi^r(z_i)}N$ is surjective. Notice that, for $z=(x,y,t)$ and $u^r(z)\coloneq(x,\chi(x)c(t))+\rho(x)r(z)$, the $r$-derivative of the map $((x,y,t),r)\mapsto \psi^{r}(x,y,t)=\Phi_{y,t}(u^r(z)$ in the direction $v\in V$ is $(D\Phi_{y,t})_{u^r(z)}(\rho(x)v(z))$. Since $\rho(x)>0$ on $P\backslash C_2$ and $\Phi_{y,t}$ is an embedding (so its total derivative is an isomorphism), it suffices to show that we can prescribe the values of $v\in V$ at $z_1,\dots,z_m$ independently. But this is the case, since the $z_i$'s are pairwise distinct, $m\leq 2L+2$ and $v$ is a polynomial of degree at most $2L+1$.

Now apply Sard's theorem separately to each stratum $F$ of $\rmC$ obtained by specifying whether $y$ lies in the interior or boundary of $D^j$ and whether each time $a_i,b_i,\alpha,\beta$ lies in $(0,1)$, equals $0$ or equals $1$. The restriction of $E$ to $F\times B$ is still a submersion, so $(E|_{F\times B})^{-1}(W)$ is a smooth manifold of dimension $\dim(B)+\dim(F)-\operatorname{codim}(W)
    \leq\dim(B)+\dim(\rmC)-\operatorname{codim}(W)$. By \eqref{p5:eq:expected-dimensions} and our assumptions on $\ell$, the latter is strictly less that $\dim(B)$, and so every point is critical for the projection $(E|_{F\times B})^{-1}(W)\longrightarrow B$, whose image therefore has measure zero by Sard's theorem. There are only finitely many cases for $\rmC$ and strata $F$ that we are considering, so we may choose $r\in B$ outside the union of all these images in $B$, which guarantees $\rmL^r=\varnothing$, as desired.

To summarise, set $\phi\coloneq\psi^r$. By substeps~3--5, there are no minimal chains of length $L+1$ for $\phi$. Since any initial segment of a minimal chain is itself minimal, there are no minimal chains of length greater than $L$, proving~\ref{p5:lem2.ii}. If~\ref{p5:lem2.i} failed, there would exist a $Q$-chain (reversing its order if necessary so that it goes from $Q_1$ to $Q_2$), so pick a minimal one. It is minimal between its endpoints, so its length is at most $L$ by~\ref{p5:lem2.ii}, contradicting substeps~3--5. This proves~\ref{p5:lem2.i}. Finally, the required path in $\rmF^j$ from $\psi$ to $\phi$ is $\{\psi^{sr}\}_{s\in[0,1]}$ by substeps~1 and~2.
\end{proof}

\begin{rem}
    The assumption $p\leq d-3$ is only used in establishing the uniform bound on the lengths of minimal chains in~\ref{p5:lem2.ii}, but \ref{p5:lem2.i} also holds when $p=d-2$. 
\end{rem}

\subsection{Step \ref{p5:step3}: the function \texorpdfstring{$\tau$}{tau} and proof of multiple disjunction}
Let $\phi\in \rmF^j$ be as in Proposition~\ref{p5:prop:step2}, and $\delta>0$ as in \ref{p5:lem1.ii}. We now construct a smooth function $\tau:P\times D^j\ra [0,1]$ satisfying Property \ref{p5:step3}(a) and an approximate version of \ref{p5:step3}(b).
\begin{lem}
    There exists a smooth function $\tau:P\times D^j\ra [0,1]$ satisfying:
    \begin{enumerate}[label=(3.\alph*), itemsep=3pt]
        \item For $(x,y)\in P\times D^j$, if $T_\phi(x,y)\cap Q_{1+t}\neq \varnothing$ for $t\in \{0,1\}$, then $\tau(x,y)=t$.\label{p5:lem3.a}

        \item For $(x,x',y)\in P^2\times D^j$ such that $T_\phi(x,y)\cap T_\phi(x',y)\neq \varnothing$, we have \(|\tau(x,y)-\tau(x',y)|<\delta.\)\label{p5:lem3.b}
    \end{enumerate}
\end{lem}

\begin{proof}
    We first construct a continuous function $\tau_0: P\times D^j\ra [0,1]$ that actually satisfies \ref{p5:lem3.a} and \ref{p5:step3}(b); we later approximate it by a sufficiently close smooth one that replaces the latter with \ref{p5:lem3.b}. To this end, let $X\coloneq P\times D^j$ and consider the quotient map $\pi: X\ra X/\sim_\phi$. We claim that $X/\sim_\phi$ is compact Hausdorff, and hence normal. Indeed, since $X=P\times D^j$ itself is compact Hausdorff, it suffices to show that $\sim_\phi$ is a closed relation. But this follows immediately from \ref{p5:lem2.ii}, as it shows that the relation is the union of the finitely many compact subsets of $X^2$ consisting of tuples $((x,y),(x',y))$ that are connected by a chain of length $\ell$, for $\ell\leq L$. For $i=1,2$, consider the subspace $A_i\subset X$ consisting of pairs $(x,y)$ whose trace $T_\phi(x,y)$ intersects $Q_i$; it is closed, and hence compact. Thus, so are $\pi(A_i)\subset X/\sim_\phi$. Moreover, by \ref{p5:lem2.i}, the subspaces $\pi(A_1)$ and $\pi(A_2)$ are disjoint, and hence by Urysohn's lemma there exists a continuous function $\bar{\tau}:X/\sim_\phi\ra [0,1]$ such that $\bar\tau\mid_{\pi(A_i)}\equiv i-1$, for $i=1,2$. Precomposing it with $\pi$, we obtain our desired continuous map $\tau_0\coloneq \bar\tau\circ \pi: P\times D^j\ra [0,1]$.

    Now we can pick a smooth function $\tau:P\times D^j\ra [0,1]$ such that $\tau\mid_{A_i}\equiv i-1$ for $i=1,2$, and such that $\|\tau-\tau_0\|_{C^0}<\delta/3$. Then, if $x,x'\in P$ and $y\in D^j$ are such that $T_\phi(x,y)\cap T_\phi(x',y)\neq \varnothing$, we have $|\tau(x,y)-\tau(x',y)|\leq |\tau(x,y)-\tau_0(x,y)|+|\tau(x',y)-\tau_0(x',y)|<\delta$, establishing \ref{p5:lem3.b}.
\end{proof}

\begin{proof}[Proof of Theorem \ref{p5:thm:multiple-dijsunction} (for $r=2$)] Consider the path of families of smooth functions $\{\phi^s\}_{s\in [0,1]}$ given by $\phi^s_{y,t}(x)\coloneq \phi_{y,(1-s)t+s\tau(x,y)}(x)$. By Propositions \ref{p5:prop:step1} and \ref{p5:prop:step2}, it remains to show that this defines a path in $\rmF^j$, and that $\varphi'\coloneq \phi^1$, given by $\varphi'_{y,t}(x)\coloneq \phi_{y,\tau(x,y)}(x)$, misses both $Q_1$ and $Q_2$. 

By \ref{p5:lem1.i}, the map $\phi^s_{y,t}:P\hookrightarrow N$ is an immersion for each $(y,t,s)\in D^j\times I^2$. To see that it is injective (and hence an embedding as $P$ is compact), suppose $\phi^s_{y,t}(x)=\phi^s_{y,t}(x')$. In particular, the traces $T_\phi(x,y)$ and $T_\phi(x',y)$ intersect, so 
\[|((1-s)t+s\tau(x,y))-((1-s)t+s\tau(x',y))|=s|\tau(x,y)-\tau(x',y)|<\delta\]
by \ref{p5:lem3.b}, and hence $x=x'$ by \ref{p5:lem1.ii}. Note that $\phi^s_{y,t}$ is furthermore $\epsilon_1$-neat, as $\phi_{y,t}=\phi_{y,t'}$ on $C_1$ for every $t,t'\in I$ and each $\phi_{y,t}$ is itself $\epsilon_1$-neat, proving Property~\ref{p5:property1}. For \ref{p5:property2}, if $y\in \partial D^j$, then $T_\phi(x,y)$ misses $Q_{12}$ for all $x\in P$, and hence $\phi^{s}_{y,t}(P)\cap Q_{12}=\varnothing$ for every $s,t\in I$. To see that $\phi_{y,0}^s(P)\cap Q_1=\varnothing$, if $(x,y)\in A_1$, then $\tau(x,y)=0$ by \ref{p5:lem3.a} and so $\phi^s_{y,0}(x)=\phi_{y,0}(x)\notin Q_1$. If $(x,y)\notin A_1$, then $T_\phi(x,y)\cap Q_1=\varnothing$, and hence the same conclusion holds. A similar argument works for $Q_2$, establishing \ref{p5:property3}, and hence showing that $\{\phi^s\}_{s\in I}$ is indeed a path in $\rmF^j_{\epsilon_1}\subset \rmF^j$. Finally, since $\phi^1_{y,t}(x)=\phi_{y,\tau(x,y)}(x)$ is independent of $t$, we have that $\phi^1_{y,t}(x)=\phi^1_{y,0}(x)=\phi^{1}_{y,1}(x)$ misses both $Q_1$ and $Q_2$. Thus \eqref{p5:eq:2-obstacle-comparison} is $\kappa$-connected.
\end{proof}

\begin{aistatement}This work was carried out during the Jane Street Math+AI Workshop, using the AI tools made available to the participants. The proof of Theorem~\ref{p5:thm:multiple-dijsunction} was discovered almost entirely by the AI, with only occasional guidance from the author. The author believes that anyone with a basic familiarity with embedding calculus and multiple disjunction could have obtained the same result with the tools provided. OpenAI's Astra 6.3 was later used to help understand the proof, refine its exposition and proofread this note. The manuscript was written by the author, who takes full responsibility for its content. 
\end{aistatement}

\contributoraddress{}{Massachusetts Institute of Technology}
\end{piece}

\begin{piece}{p21}
\contributionbookmark{Absolute Ekedahl equivalence}
\contribution{Absolute Ekedahl equivalence}{Yuanning Zhang}{Yuanning Zhang}{Absolute Ekedahl equivalence}
\begin{abstract}
For every prime $p$, we show that prismatic $F$-gauges over $\Spf\mathbf{Z}_p$ are equivalent to complete graded modules over a graded
$E_1$-algebra $R_{\mathrm{abs}}$. This extends Ekedahl's equivalence from $k^{\mathrm{Syn}}$ to $\mathbf{Z}_p^{\mathrm{Syn}}$. We then lift it to a synthetic Ekedahl equivalence, whose special fiber recovers the absolute Ekedahl equivalence and whose generic fiber extends the Antieau--Nikolaus equivalence between cyclotomic $\mathrm{THH}(\mathbf{Z}_p)$-modules and $V$-complete topological Cartier modules over $\mathrm{TR}(\mathbf{Z}_p)$ to unbounded objects.
\end{abstract}

\section{Introduction}
Fix a prime $p$. Let $X$ be a smooth proper $p$-adic formal scheme over $\Spf(\mathbf{Z}_p)$. The \'etale, de Rham and crystalline cohomology of $X$ are realizations of a single object,
the prismatic $F$-gauge $\mathcal{H}_{\mathrm{Syn}}(X)=\pi_{X,*}\mathcal{O}_{X^{\mathrm{Syn}}}$ \cite{p21:Dri,p21:Bha}. Here $X^{\mathrm{Syn}}$ is the syntomification of $X$, with projection $\pi_X$ to $\mathbf{Z}_p^{\mathrm{Syn}}$.
Thus the category $D_{\mathrm{qc}}(\mathbf{Z}_p^{\mathrm{Syn}})$ of prismatic $F$-gauges over $\mathbf{Z}_p$ can be viewed as a category of
motives for $p$-adic cohomology.

In this paper, we present a second description of prismatic $F$-gauges, as left modules over a graded
$E_1$-algebra over $\mathbf{Z}_p$. In characteristic $p$, such a description was given by Ekedahl.
Let $Y$ be smooth and proper over a perfect field $k$ of characteristic $p$. Its crystalline cohomology is computed by
the de Rham--Witt complex $W\Omega_Y^\bullet$, which is in turn controlled by a graded noncommutative ring
\[
 R:=W_\sigma\langle F,V,d\rangle/(FV=VF=p,\ FdV=d,\ d^2=0),
\]
called the \emph{Raynaud ring}. Here $F$ and $V$ have weight $0$, the differential $d$ has weight $1$, and $F$ and $V$ are semilinear over $W=W(k)$. Ekedahl proved a triangulated
equivalence between $F$-gauges over $k$ and complete complexes of graded $R$-modules, both with bounded internal grading
\cite[{II.4.7}]{p21:Eke}. It extends to all $F$-gauges and is upgraded to a symmetric monoidal equivalence of $\infty$-categories by \cite[{Theorem~A}]{p21:Zha},
\[
 T_{\mathrm{dRW}}:D_{\mathrm{qc}}(k^{\mathrm{Syn}}) \xrightarrow{\sim} \widehat D_{\mathrm{gr}}(R),\qquad
 \mathcal{H}_{\mathrm{Syn}}(Y) \longmapsto R\Gamma(Y,W\Omega_Y^\bullet).
\]
Here $N$ is complete if $N \simeq R\!\varprojlim_r (R_r \otimes_R N)$, with $R_r=R/(V^r R+dV^r R)$.

Over $\mathbf{Z}_p$ we construct a graded $E_1$-algebra $R_{\mathrm{abs}}$ that plays the role of $R$, and a
functor $T_{\mathrm{dRW}}$ from prismatic $F$-gauges to graded left $R_{\mathrm{abs}}$-modules. Let $\widehat D_{\mathrm{gr}}(R_{\mathrm{abs}})$ be the category of complete ones (Definitions~\ref{p21:def:Rabs} and~\ref{p21:def:complete}).

\begin{maintheorem}[Absolute Ekedahl equivalence]\label{p21:thm:main}
The functor $T_{\mathrm{dRW}}$ is an equivalence of $\infty$-categories
\[
 T_{\mathrm{dRW}}:D_{\mathrm{qc}}(\mathbf{Z}_p^{\mathrm{Syn}}) \xrightarrow{\sim} \widehat D_{\mathrm{gr}}(R_{\mathrm{abs}}).
\]
\end{maintheorem}

This equivalence is compatible with the crystalline and de Rham realizations of a prismatic $F$-gauge (Remark~\ref{p21:rem:real}).

\subsection*{The idea}
The key idea comes from the characteristic $p$ case. Let $f:k^{\mathrm{Hodge}_\infty} \to k^{\mathrm{Syn}}$ be the $\infty$-Hodge stack \cite{p21:Zha}. Up to shifts and a Frobenius twist, $f_!\mathcal{O}$ corepresents $T_{\mathrm{dRW}}$, and its graded endomorphisms recover the completion $\widehat R=\varprojlim_r R_r$. Over $\mathbf{Z}_p$ we use the same idea to define $R_{\mathrm{abs}}$. We replace $k^{\mathrm{Hodge}_\infty}$ by a stack $f_\infty:\mathbf{Z}_p^{\mathrm{TR}} \to \mathbf{Z}_p^{\mathrm{Syn}}$.\footnote{It is named after topological restriction homology $\mathrm{TR}$, see Remark~\ref{p21:rem:TR}.} It is a union of divisors $D_0,D_1,\dots$ in an infinite chain of copies of the Nygaard stack $\mathbf{Z}_p^{\mathcal{N}}$. Then $R_{\mathrm{abs}}$ comes from the graded endomorphisms of $G=f_{\infty,!}\mathcal{O}$, and $T_{\mathrm{dRW}}(M)$ is the cohomology of $M$ on $\mathbf{Z}_p^{\mathrm{TR}}$.

Theorem~\ref{p21:thm:main} can be viewed as a statement of Morita theory for $G$. The difficulty is that $T_{\mathrm{dRW}}$ involves infinite products and does not preserve colimits, so the usual Morita theory does not apply. We prove a version for such functors in Theorem~\ref{p21:thm:morita}. It reduces Theorem~\ref{p21:thm:main} to recovering the cohomology of $D_0$ from the cohomology of all of $\mathbf{Z}_p^{\mathrm{TR}}$. This is possible because the chain without its first copy of $\mathbf{Z}_p^{\mathcal{N}}$ is isomorphic to the whole chain, by a shift.

\subsection*{The synthetic version}
There is a counterpart of Theorem~\ref{p21:thm:main} in homotopy theory. Antieau and Nikolaus showed that $\mathrm{TR}$ identifies bounded below cyclotomic spectra with bounded below $V$-complete topological Cartier modules \cite[{3.21}]{p21:AN}. We show that Theorem~\ref{p21:thm:main} and the $\mathrm{THH}(\mathbf{Z}_p)$-linear version of their equivalence are the two fibers of a single synthetic equivalence.

Roughly speaking, $\mathbf{Z}_p^{\mathrm{Syn}}$ is glued from the homotopy groups of $\mathrm{TC}^-(A)$ and $\mathrm{TP}(A)$ for perfectoid rings $A$, along the canonical map and the Frobenius \cite{p21:BMS}. Gregoric's \emph{spherical syntomification} $\$\mathrm{Spf}(\mathbf{Z}_p)$ is glued in the same way from the ring spectra themselves \cite{p21:Greg}. Let $\mathbf{Z}_p^{\mathrm{\$yn}}$ be its connective cover.\footnote{The notation is inspired by Gregoric's. It stands for syntomic, synthetic and spherical.} Locally it has a parameter $\tau$ of degree $2$, with \emph{special fiber} $\mathbf{Z}_p^{\mathrm{Syn}}$ at $\tau=0$ and \emph{generic fiber} $\$\mathrm{Spf}(\mathbf{Z}_p)$ at $\tau \ne 0$.

Quasi-coherent sheaves on $\mathbf{Z}_p^{\mathrm{\$yn}}$ are the same as modules over the motivic filtration $\mathrm{Fil}^{\bullet}_{\mathrm{mot}}\mathrm{THH}(\mathbf{Z}_p)$ in cyclotomic synthetic spectra (Proposition~\ref{p21:prop:special}). The role of $T_{\mathrm{dRW}}$ is now played by $\mathrm{TR}$, and the role of $R_{\mathrm{abs}}$ by a filtered $E_1$-ring $R_{\mathrm{abs},\tau}$ (Definition~\ref{p21:def:compsyn}).

\begin{maintheorem}[Synthetic Ekedahl equivalence]\label{p21:thm:syn}
\leavevmode
\begin{enumerate}
\item\label{p21:it:syn} The functor $\mathrm{TR}$ is an equivalence $D_{\mathrm{qc}}(\mathbf{Z}_p^{\mathrm{\$yn}}) \xrightarrow{\sim} \widehat D_{\mathrm{Fil}}(R_{\mathrm{abs},\tau})$.
\item\label{p21:it:special} On the special fiber $\mathbf{Z}_p^{\mathrm{Syn}}$ it is $T_{\mathrm{dRW}}$, after shifting weight $i$ by $-i$.
\item\label{p21:it:generic} On the generic fiber $\$\mathrm{Spf}(\mathbf{Z}_p)$ it identifies cyclotomic modules over $\mathrm{THH}(\mathbf{Z}_p)$ with $V$-complete topological Cartier modules over $\mathrm{TR}(\mathbf{Z}_p)$, with inverse $N \mapsto N/V$.
\end{enumerate}
\end{maintheorem}

Part~(\ref{p21:it:generic}) needs no boundedness assumptions. We obtain a commutative diagram.
\[
 \begin{tikzcd}[column sep=2.2em]
  D_{\mathrm{qc}}(\mathbf{Z}_p^{\mathrm{Syn}}) \arrow[d, "T_{\mathrm{dRW}}"', "\simeq"] & D_{\mathrm{qc}}(\mathbf{Z}_p^{\mathrm{\$yn}}) \arrow[l, "\tau=0"'] \arrow[r, "\tau \ne 0"] \arrow[d, "\mathrm{TR}"', "\simeq"] & \Mod_{\mathrm{THH}(\mathbf{Z}_p)}(\mathrm{CycSp}_p) \arrow[d, "\mathrm{TR}"', "\simeq"] \\
  \widehat D_{\mathrm{gr}}(R_{\mathrm{abs}}) & \widehat D_{\mathrm{Fil}}(R_{\mathrm{abs},\tau}) \arrow[l, "\tau=0"'] \arrow[r, "\tau \ne 0"] & \Mod_{\mathrm{TR}(\mathbf{Z}_p)}(\widehat{\mathrm{TCart}}_p)
 \end{tikzcd}
\]

\subsection*{The structure of \texorpdfstring{$\pi_* R_{\mathrm{abs}}$}{pi\textunderscore * R\textunderscore abs}}
Finally, we describe the homotopy ring of $R_{\mathrm{abs}}$.

\begin{maintheorem}[The homotopy ring of $R_{\mathrm{abs}}$]\label{p21:thm:homotopy}
The ring $\pi_* R_{\mathrm{abs}}$ is a completion of the ring generated by $\mathrm{TR}_*(\mathbf{Z}_p)$ and elements $F$, $V$ and $d$ in degree $0$ and weights $0,0,1$, with relations
\begin{gather*}
 FV=p,\qquad FdV=d+\eta,\qquad dF=pFd,\qquad Vd=pdV,\qquad d^2=\eta d,\\
 Fx=F(x)F,\qquad xV=VF(x),\qquad VxF=V(x),\qquad dx=d(x)+(-1)^{\mathrm{wt}(x)}xd
\end{gather*}
for $x \in \mathrm{TR}_*(\mathbf{Z}_p)$, where $\mathrm{wt}(x)$ is the weight of $x$. Here $\eta \in \mathrm{TR}_1(\mathbf{Z}_p)$ is the Hopf class, which vanishes for $p>2$. In $\pi_* R_{\mathrm{abs}}$, classes in $\mathrm{TR}_0(\mathbf{Z}_p)=W(\mathbf{Z}_p)$ have degree and weight $0$, and those in $\mathrm{TR}_{2j-1}(\mathbf{Z}_p)$ have degree $j-1$ and weight $j$.
\end{maintheorem}

If we replace $\mathbf{Z}_p$ by a perfect field $k$, the same relations define the classical Raynaud ring.

\subsection*{Conventions}
Several proofs in this paper are only sketched, and full proofs will appear elsewhere. We assume familiarity with $\infty$-categories, prismatization, the even filtration, and cyclotomic spectra. All constructions are derived. Cyclotomic spectra, $\mathrm{THH}$, $\mathrm{TR}$, etc.\ are $p$-complete. We write $D_{\mathrm{gr}}$ and $D_{\mathrm{Fil}}$ for graded and filtered left modules, and a hat for complete objects. The \emph{degree} of an element is its homotopy degree, and its \emph{weight} is its index in the internal grading or filtration.

\section{The geometry of \texorpdfstring{$\mathbf{Z}_p^{\mathrm{TR}}$}{Zp\textasciicircum TR}}\label{p21:sec:chain}
The Nygaard stack $\mathbf{Z}_p^{\mathcal{N}}$ contains two disjoint open copies $j_{\mathrm{dR}},j_{\mathrm{HT}}:\mathbf{Z}_p^\Delta \rightrightarrows \mathbf{Z}_p^{\mathcal{N}}$ of the prismatization $\mathbf{Z}_p^\Delta$ \cite{p21:Bha}. Gluing them gives $\mathbf{Z}_p^{\mathrm{Syn}}$. Let $\pi:\mathbf{Z}_p^{\mathcal{N}} \to \mathbf{Z}_p^\Delta$ be the structure map, $\mathcal{I} \subset \mathcal{O}$ the Hodge--Tate ideal sheaf on $\mathbf{Z}_p^\Delta$, and $\varphi$ the Frobenius of $\mathbf{Z}_p^\Delta$. The Rees map to
$\mathbf{A}^1/\mathbf{G}_m$ is given by a generalized Cartier divisor $t$. We have
\begin{equation}\label{p21:eq:opens}
  \pi j_{\mathrm{dR}}=\mathrm{id},\qquad \pi j_{\mathrm{HT}}=\varphi,\qquad j_{\mathrm{dR}}^*t=1,\qquad j_{\mathrm{HT}}^*t=\mathcal{I} .
\end{equation}

Instead of gluing $\mathbf{Z}_p^{\mathcal{N}}$ to itself, we can glue many copies of it in a row. This is modeled on the formula \eqref{p21:eq:TR} for $\mathrm{TR}$ of a cyclotomic spectrum.

\begin{construction}[The stacks $\mathbf{Z}_p^{\mathrm{TR}^r}$]\label{p21:con:chain}
For $1 \le r \le \infty$ take copies of $\mathbf{Z}_p^{\mathcal{N}}$ for $0 \le n<r$, and glue the image of $j_{\mathrm{HT}}$ in the $n$-th copy to that of $j_{\mathrm{dR}}$ in the $(n+1)$-st. The result has a generalized Cartier divisor $t_r$ with
\begin{equation}\label{p21:eq:explicit}
 t_r|_n=t \cdot \pi^*\mathcal{I}_n,\qquad \mathcal{I}_n=\mathcal{I} \cdot \varphi^*\mathcal{I} \cdots (\varphi^{n-1})^*\mathcal{I} .
\end{equation}
By \eqref{p21:eq:opens} these divisors agree on the overlaps, where both are $\mathcal{I}_{n+1}$. Let $\mathbf{Z}_p^{\mathrm{TR}^r}$ be the zero locus of $t_r$. It is the union of the divisors $D_n=\{t_r|_n=0\}$ with $n<r$, and $D_0=\{t=0\}$ is the Hodge--Tate locus of $\mathbf{Z}_p^{\mathcal{N}}$ \cite{p21:Dri}. For $r=\infty$ we write $\mathbf{Z}_p^{\mathrm{TR}}$.
\end{construction}

Let $f_r:\mathbf{Z}_p^{\mathrm{TR}^r} \to \mathbf{Z}_p^{\mathrm{Syn}}$ be the natural map. We write $R\Gamma(\mathbf{Z}_p^{\mathrm{TR}^r},M)$ for the cohomology of $f_r^*M$. Zariski descent for the cover by the $D_n$ gives
\begin{equation}\label{p21:eq:fiber}
 R\Gamma(\mathbf{Z}_p^{\mathrm{TR}^r},M) \simeq \fib\Bigl(\prod_{n<r} R\Gamma(D_n,M) \longrightarrow \prod_{n+1<r} R\Gamma(D_n \cap D_{n+1},M)\Bigr).
\end{equation}

The functor $f_\infty^*$ has a left adjoint $f_{\infty,!}$, and we define $G=f_{\infty,!}\mathcal{O}$. By adjunction $R\Hom_{\mathbf{Z}_p^{\mathrm{Syn}}}(G,M) \simeq R\Gamma(\mathbf{Z}_p^{\mathrm{TR}},M)$.

\begin{definition}[Absolute Raynaud algebra and de Rham--Witt realization]\label{p21:def:Rabs}
Let $R_{\mathrm{abs}}$ be the graded $E_1$-algebra with components $R\Hom_{\mathbf{Z}_p^{\mathrm{Syn}}}(G,G\{i\})[i]$ and the opposite multiplication. For $M \in D_{\mathrm{qc}}(\mathbf{Z}_p^{\mathrm{Syn}})$ let $T_{\mathrm{dRW}}(M)$ be the graded left $R_{\mathrm{abs}}$-module with components
\[
 T_{\mathrm{dRW}}(M)_i=R\Gamma(\mathbf{Z}_p^{\mathrm{TR}},M\{i\})[i].
\]
\end{definition}

In particular $T_{\mathrm{dRW}}(G)=R_{\mathrm{abs}}$. We view $T_{\mathrm{dRW}}(\mathcal{H}_{\mathrm{Syn}}(X))$ as the analogue for $X$ of the de Rham--Witt cohomology $R\Gamma(Y,W\Omega_Y^\bullet)$.

\begin{definition}[Complete modules]\label{p21:def:complete}
For $1 \le r<\infty$ let $T_{\mathrm{dRW},r}(M)$ have components $R\Gamma(\mathbf{Z}_p^{\mathrm{TR}^r},M\{i\})[i]/p^r$, and let $R_{\mathrm{abs},r}=T_{\mathrm{dRW},r}(G)$. A graded left $R_{\mathrm{abs}}$-module $N$ is
\emph{complete} if $N \simeq R\!\varprojlim_r (R_{\mathrm{abs},r} \otimes_{R_{\mathrm{abs}}} N)$.
\end{definition}

\begin{example}[The unit object]\label{p21:exa:unit}
Over $\mathbf{F}_p$ the module $T_{\mathrm{dRW}}(\mathcal{O})$ is $W(\mathbf{F}_p)=\mathbf{Z}_p$ in weight $0$. Over $\mathbf{Z}_p$ it is larger, and $\pi_0 T_{\mathrm{dRW}}(\mathcal{O})$ is
\[
 W(\mathbf{Z}_p) \xrightarrow{\ d\ } \prod_{i \ge 1} \mathbf{Z}/p^i \cdot dV^i(1) \qquad \text{in weights $0$ and $1$.}
\]
Over $\mathbf{F}_p$ these classes vanish, since $V(1)=p$ and $dV^i(1)=d(p^i)=0$.
\end{example}

\begin{remark}[Relation to other work]\label{p21:rem:TR}
Over a perfect field $k$ the same construction gives $k^{\mathrm{Hodge}_\infty}$ and $T_{\mathrm{dRW}}$, up to a Frobenius twist \cite{p21:Zha}. The complexes $R\Gamma(\mathbf{Z}_p^{\mathrm{TR}^r},\mathcal{H}_{\mathrm{Syn}}(X)\{i\})$ are the graded pieces of the motivic filtration on $\mathrm{TR}^r(X)$, up to a shift and Nygaard completion \cite{p21:And}. Lahoti and Manam independently study a chain in the opposite direction \cite{p21:LM}.
\end{remark}

\section{The absolute Ekedahl equivalence}\label{p21:sec:proof}
Sections~\ref{p21:sec:morita} and~\ref{p21:sec:lax} are general and may be of independent interest.

\subsection{Morita theory}\label{p21:sec:morita}
Let $\mathcal{C}$ be a presentable stable $\infty$-category with a colimit-preserving action of a presentably symmetric monoidal stable $\infty$-category $\mathcal{D}$. For $G \in \mathcal{C}$ let $\underline{\Hom}(G,-)$ be the right adjoint of $P \mapsto P \otimes G$, and let
$E=\underline{\Hom}(G,G)^{\mathrm{op}}$. Then $\underline{\Hom}(G,-):\mathcal{C} \to \LMod_E(\mathcal{D})$ has the left adjoint $G \otimes_E (-)$. We will apply this with $\underline{\Hom}(G,-)=T_{\mathrm{dRW}}$.

If $\underline{\Hom}(G,-)$ is linear, preserves colimits and is conservative, it is an equivalence by the usual Morita theory. In general
it is only lax linear, with maps $P \otimes \underline{\Hom}(G,M) \to \underline{\Hom}(G,P \otimes M)$. We then
compare it with a functor $\Phi:\mathcal{C} \to \mathcal{D}$ that has all three properties. We say that $\Phi$ is \emph{built from} $\underline{\Hom}(G,-)$ if we obtain it from $\underline{\Hom}(G,-)$ by iterated colimits and tensoring with objects of $\mathcal{D}$, in the category of lax linear functors.

\begin{theorem}[Morita theory beyond the compact case]\label{p21:thm:morita}
Let $\Phi:\mathcal{C} \to \mathcal{D}$ be a linear functor that preserves colimits and is conservative.
\begin{enumerate}
\item\label{p21:it:ff} $\underline{\Hom}(G,-)$ is fully faithful if and only if $\Phi$ is built from it.
\item\label{p21:it:image} Suppose that this holds, and that $\underline{\Hom}(G,-) \simeq R\!\varprojlim_r \Phi_r$ for linear functors $\Phi_r$ that preserve
colimits. Then the essential image consists of all $N$ with
$N \simeq R\!\varprojlim_r (\Phi_r(G) \otimes_E N)$.
\end{enumerate}
\end{theorem}
\begin{proof}
(\ref{p21:it:ff}) The functor $\underline{\Hom}(G,-)$ is fully faithful if and only if the counit $G \otimes_E \underline{\Hom}(G,M) \to M$ is an equivalence for every $M$. More generally, every lax linear functor $T$ has a natural map $T(G) \otimes_E \underline{\Hom}(G,M) \to T(M)$. The key point is that it is an equivalence for $T=\underline{\Hom}(G,-)$, and hence for every $T$ that is built from $\underline{\Hom}(G,-)$. For $T=\Phi$ this map is $\Phi$ applied to the counit. So if $\Phi$ is built from
$\underline{\Hom}(G,-)$, the counit is an equivalence, since $\Phi$ is conservative. Conversely, if the counit is an
equivalence, then $\Phi \simeq \Phi(G) \otimes_E \underline{\Hom}(G,-)$ is built from $\underline{\Hom}(G,-)$.

(\ref{p21:it:image}) The essential image consists of all $N$ such that $N \simeq \underline{\Hom}(G,G \otimes_E N)$. By the properties of $\Phi_r$, the right side is $R\!\varprojlim_r (\Phi_r(G) \otimes_E N)$.
\end{proof}

\subsection{Equalizers and lax equalizers}\label{p21:sec:lax}
Let $\alpha,\beta:\mathcal{A} \rightrightarrows \mathcal{B}$ be exact functors of presentable stable $\infty$-categories. The \emph{equalizer} $\Eq(\alpha,\beta)$ consists of $M \in \mathcal{A}$ with an equivalence
$\alpha(M) \simeq \beta(M)$. The \emph{lax equalizer} $\LEq(\alpha,\beta)$ consists of $L \in \mathcal{A}$ with an arbitrary map
$\alpha(L) \to \beta(L)$ \cite{p21:NS}. For example, prismatic $F$-gauges form an equalizer, and cyclotomic spectra form a lax equalizer.

Suppose that $\beta$ has a fully faithful right adjoint $\beta^{\mathrm R}$ that preserves colimits. An object is \emph{complete} if it receives no nonzero maps from any $\beta^{\mathrm R}(P)$. Let $\mathcal{A}^\wedge \subset \mathcal{A}$ consist of the complete objects. Every $M$ has a completion $M \to M^\wedge$, whose fiber is some $\beta^{\mathrm R}(P)$.
The next result is surprisingly simple.

\begin{theorem}[Equalizers as lax equalizers]\label{p21:thm:lax}
Suppose that $\alpha\beta^{\mathrm R}=0$. Then completion is an equivalence
\[
 \Eq\bigl(\alpha,\beta:\mathcal{A} \rightrightarrows \mathcal{B}\bigr) \xrightarrow{\sim}
 \LEq\bigl(\alpha,\beta:\mathcal{A}^\wedge \rightrightarrows \mathcal{B}\bigr).
\]
\end{theorem}
\begin{proof}
Every $M \in \mathcal{A}$ is the fiber product of $M^\wedge$ and $\beta^{\mathrm R}\beta(M)$ over $\beta^{\mathrm R}\beta(M^\wedge)$. So $M$ is the same as a
complete object $L$ with an object $P$ of $\mathcal{B}$ and a map $P \to \beta(L)$, where $P=\beta(M)$. Since $\alpha\beta^{\mathrm R}=0$, we have
$\alpha(M) \simeq \alpha(L)$. Hence an equivalence $\alpha(M) \simeq \beta(M)$ identifies $P$ with $\alpha(L)$, and what remains is an arbitrary map
$\alpha(L) \to \beta(L)$.
\end{proof}

A consequence of the above theorem is that we can describe prismatic $F$-gauges in terms of a lax equalizer. We take $\alpha=j_{\mathrm{HT}}^*$ and $\beta=j_{\mathrm{dR}}^*$. Then $\beta^{\mathrm R}=j_{\mathrm{dR},*}$, and $\alpha\beta^{\mathrm R}=0$ since $j_{\mathrm{HT}}$ and $j_{\mathrm{dR}}$ have disjoint images. Here completion coincides with \emph{Nygaard completion}. For quasiregular semiperfectoid rings, Manam observed that Nygaard completion is a fully faithful functor to this lax equalizer \cite[{2.12}]{p21:Man}. By Theorem~\ref{p21:thm:lax} it is an equivalence, also over $\mathbf{Z}_p$.

\begin{corollary}\label{p21:cor:lax}
A prismatic $F$-gauge $M$ over $\mathbf{Z}_p$ is the same as a Nygaard complete complex $L$ on $\mathbf{Z}_p^{\mathcal{N}}$ with an arbitrary map
$j_{\mathrm{HT}}^*L \to j_{\mathrm{dR}}^*L$. Here $L$ is the Nygaard completion of the pullback of $M$. Thus $M=0$ if $L=0$.
\end{corollary}

\subsection{Proof of Theorem~\ref{p21:thm:main}}\label{p21:sec:reduced}
We apply Theorem~\ref{p21:thm:morita} to $\mathcal{C}=D_{\mathrm{qc}}(\mathbf{Z}_p^{\mathrm{Syn}})$ and $\mathcal{D}=D_{\mathrm{gr}}(\mathbf{Z}_p)$, where $\mathbf{Z}_p$
in weight $i$ acts by $M \mapsto M\{-i\}[-i]$. Then $E=R_{\mathrm{abs}}$ and $\underline{\Hom}(G,-)=T_{\mathrm{dRW}}$. We take
$\Phi_r=T_{\mathrm{dRW},r}$ and $\Phi=T_{\mathrm{dRW},1}$. Theorem~\ref{p21:thm:main} then follows from three facts. For the geometry see \cite[{\S 6}]{p21:Bha}.
\begin{enumerate}
\item \emph{We have $T_{\mathrm{dRW}} \simeq R\!\varprojlim_r T_{\mathrm{dRW},r}$, and each $T_{\mathrm{dRW},r}$ is linear and preserves colimits.} For finite $r$ the products in \eqref{p21:eq:fiber} are finite, and the cohomology of $D_n$ modulo $p$ commutes with colimits.
\item \emph{The functor $T_{\mathrm{dRW},1}$ is conservative.} If $T_{\mathrm{dRW},1}(M)=0$, then $M/p$ vanishes on $D_0=\{t=0\}$, so its Nygaard completion is zero. Hence $M/p=0$ by Corollary~\ref{p21:cor:lax}, and so $M=0$.
\item \emph{The functor $T_{\mathrm{dRW},1}$ is built from $T_{\mathrm{dRW}}$.} This is the main step.
\end{enumerate}

For the third fact, we have to recover the cohomology of $M/p$ on $D_0$ from the cohomology of $M$ on the union of all $D_n$. We work on the \emph{reduced locus} of $\mathbf{Z}_p^{\mathrm{Syn}}$, cut out by
$p$ and a section $v_1:\mathcal{O}\{1-p\} \to \mathcal{O}$ modulo $p$. Its preimage in the infinite chain is a chain $\mathcal{N}_{\ge 0}=\mathcal{N}_0 \cup \mathcal{N}_1 \cup \cdots$ of copies of one stack. Modulo $p$ we have $\varphi^*\mathcal{I}=\mathcal{I}^p$ and $\pi^*\mathcal{I}=t^{p-1}v_1$, so \eqref{p21:eq:explicit} gives
\[
 t_\infty|_0=t,\qquad t_\infty|_{n+1}=v_1 \cdot (t_\infty|_n)^p .
\]
As $v_1=0$ here, the union of the $D_n$ consists of $\{t=0\}$ in $\mathcal{N}_0$ and of all of $\mathcal{N}_{\ge 1}=\mathcal{N}_1 \cup \mathcal{N}_2 \cup \cdots$. The first part gives $T_{\mathrm{dRW},1}$. The key point is that the second part is again the whole chain, as $\mathcal{N}_{\ge 1} \simeq \mathcal{N}_{\ge 0}$ by a shift.

To make this precise, let $T_{\mathrm{rel}}(M)$ be the cohomology of $M$ on $\mathcal{N}_{\ge 0}$ with supports in $\{t_\infty=0\}$, with twists and shifts as in $T_{\mathrm{dRW}}(M)$.

\begin{proposition}[Excision]\label{p21:prop:tel}
There is a natural fiber sequence
\[
 T_{\mathrm{rel}}(M) \oplus T_{\mathrm{rel}}(M\{1\})[1] \longrightarrow T_{\mathrm{dRW}}(M)/(p,v_1) \longrightarrow T_{\mathrm{dRW},1}(M)/v_1,
\]
and $T_{\mathrm{rel}}$ is built from $T_{\mathrm{dRW}}$. Consequently $T_{\mathrm{dRW},1}$ is built from $T_{\mathrm{dRW}}$.
\end{proposition}
\begin{proof}[Sketch of proof]
By excision, the fiber of the second map is the cohomology of the derived zero locus of $t_\infty$ on $\mathcal{N}_{\ge 1}$, relative to the overlap with $\mathcal{N}_0$. As $t_\infty=0$ here, its structure sheaf is $\mathcal{O} \oplus \mathcal{O}\{1\}[1]$ \cite[{\S\S 4.9 and 5.9}]{p21:Dri}. Shifting back by one takes the overlap to $\{t_\infty \ne 0\}$, which gives the two summands.

Next, $T_{\mathrm{rel}}(M)$ is the colimit over $j$ of the cohomology of the fibers of
$t_\infty^j$, which are finite extensions of twists and shifts of $T_{\mathrm{dRW}}(M)/(p,v_1)$. Hence $T_{\mathrm{rel}}$ is built from $T_{\mathrm{dRW}}$, in the same way as $\mathbf{Q}_p/\mathbf{Z}_p=\colim_j \mathbf{Z}/p^j$ is built from $\mathbf{Z}/p$.
So $T_{\mathrm{dRW},1}/v_1$ is built from $T_{\mathrm{dRW}}$. Then so is its retract $T_{\mathrm{dRW},1}$, since $v_1$ vanishes on $\{p=t=0\}$. This proves Theorem~\ref{p21:thm:main}.
\end{proof}

\begin{remark}[Realizations]\label{p21:rem:real}
By Theorem~\ref{p21:thm:main} we have $M \simeq G \otimes_{R_{\mathrm{abs}}} T_{\mathrm{dRW}}(M)$. So we can compute every linear functor $\Psi$ that preserves colimits from $T_{\mathrm{dRW}}(M)$, by $\Psi(M) \simeq \Psi(G) \otimes_{R_{\mathrm{abs}}} T_{\mathrm{dRW}}(M)$. For example, there is a map $R_{\mathrm{abs}} \to \widehat R$ for $k=\mathbf{F}_p$, and the pullback $\iota^*M$ of $M$ to $\mathbf{F}_p^{\mathrm{Syn}}$ satisfies
\[
 \textstyle T_{\mathrm{dRW}}(\iota^*M) \simeq R\!\varprojlim_r \bigl(R_r \otimes_{R_{\mathrm{abs}}} T_{\mathrm{dRW}}(M)\bigr).
\]
For $M=\mathcal{H}_{\mathrm{Syn}}(X)$ this is the de Rham--Witt cohomology of $X_{\mathbf{F}_p}$. In the same way we recover $R\Gamma(X,\Omega^i_{X/\mathbf{Z}_p})$ with the de Rham differential, as a graded module over the Koszul dual $\mathbf{Z}_p[d]/d^2$ \cite{p21:Zha}.
\end{remark}

\section{The synthetic Ekedahl equivalence}\label{p21:sec:syn}
We now sketch the proof of Theorem~\ref{p21:thm:syn}. It follows the same pattern as the proof of Theorem~\ref{p21:thm:main}, with $\mathrm{TR}$ in place of $T_{\mathrm{dRW}}$. The main step becomes easier, because $\mathrm{TR}$ has a Verschiebung $V$ with $\mathrm{TR}(Y)/V \simeq Y$.

\subsection{Cyclotomic synthetic spectra and TR}\label{p21:sec:TR}
Here we follow the definitions in \cite{p21:AR}. A \emph{synthetic spectrum} is a filtered module over the even filtered sphere. The \emph{synthetic circle} is the even filtered group ring $\mathbb{S}[S^1]$. A \emph{cyclotomic synthetic spectrum} $X \in \mathrm{CycSyn}_p$ is a synthetic spectrum with an action of this circle and an equivariant map $\varphi:X \to X^{tC_p}$. We put
\begin{equation}\label{p21:eq:TR}
 \mathrm{TR}^r(X)=\fib\Bigl(\prod_{n<r} X^{hC_{p^n}} \xrightarrow{\ \varphi-\mathrm{can}\ } \prod_{n+1<r} (X^{tC_p})^{hC_{p^n}}\Bigr)
\end{equation}
for $1 \le r \le \infty$, and $\mathrm{TR}=\mathrm{TR}^\infty$. In particular $\mathrm{TR}^1(X)=X$. This has the same shape as \eqref{p21:eq:fiber}, with $X^{hC_{p^n}}$ in place of the cohomology of $D_n$.

The functor $\mathrm{TR}$ is again corepresentable. The synthetic circle $\mathbb{S}[S^1/C_{p^n}]$ with the action through the $p^n$-th power map corepresents
$X^{hC_{p^n}}$. We put
\[
 \textstyle G_\tau=\mathrm{Fil}^{\bullet}_{\mathrm{mot}}\mathrm{THH}(\mathbf{Z}_p) \otimes \bigoplus_{n \ge 0} \mathbb{S}[S^1/C_{p^n}],
\]
where the Frobenius takes the $n$-th summand to the $(n+1)$-st. Then $\mathrm{TR}(Y) \simeq \underline{\Hom}(G_\tau,Y)$ for every module $Y$ over $\mathrm{Fil}^{\bullet}_{\mathrm{mot}}\mathrm{THH}(\mathbf{Z}_p)$ in $\mathrm{CycSyn}_p$.

\begin{definition}\label{p21:def:compsyn}
Let $R_{\mathrm{abs},\tau}=\underline{\Hom}(G_\tau,G_\tau)^{\mathrm{op}}$. It is a filtered and completed version of the topological Cartier--Raynaud ring \cite{p21:Bal}. We define $\widehat D_{\mathrm{Fil}}(R_{\mathrm{abs},\tau})$ as in Definition~\ref{p21:def:complete}, with $\mathrm{TR}^r(G_\tau)/p^r$ in place of $R_{\mathrm{abs},r}$.
\end{definition}

A \emph{topological Cartier module} is a spectrum $N$ with a circle action and equivariant maps $V:N_{hC_p} \to N$ and $F:N \to N^{hC_p}$ whose composite is the norm \cite{p21:AN}. We write $N/V^r$ for the cofiber of $V^r:N_{hC_{p^r}} \to N$, and call $N$ \emph{$V$-complete} if
$N \simeq R\!\varprojlim_r N/V^r$.

\begin{proposition}\label{p21:prop:V}
Let $Y$ be a module over $\mathrm{THH}(\mathbf{Z}_p)$ in cyclotomic spectra, or over $\mathrm{Fil}^{\bullet}_{\mathrm{mot}}\mathrm{THH}(\mathbf{Z}_p)$ in $\mathrm{CycSyn}_p$. Then $\mathrm{TR}(Y)/V^r \simeq \mathrm{TR}^r(Y)$ for $1 \le r<\infty$, and $\mathrm{TR}^r$ preserves colimits.
\end{proposition}
\begin{proof}[Sketch of proof]
For bounded below $Y$ this is standard, see \cite[{3.19}]{p21:AN} and \cite[{4.15}]{p21:AR}. By induction, it is enough to find fiber sequences
\[
 \mathrm{TR}^r(Y)_{hC_p} \xrightarrow{\ V\ } \mathrm{TR}^{r+1}(Y) \longrightarrow Y \qquad \text{for } 1 \le r \le \infty.
\]
Separating the factor $Y$ in \eqref{p21:eq:TR}, we see that this means $\mathrm{TR}^r(Y)^{tC_p} \simeq Y^{tC_p}$. In our case this holds without boundedness. Indeed, all terms in \eqref{p21:eq:TR} except $Y$ are modules over $\mathrm{TC}(\mathbf{Z}_p)^{hC_p}$, and their Tate constructions vanish, since ${(\mathrm{TC}(\mathbf{Z}_p)^{hC_p})^{tC_p}=0}$. Here $\mathrm{TC}(\mathbf{Z}_p)/p$ is $K(1)$-local up to a bounded above part \cite{p21:BMS,p21:CMb}. The $K(1)$-local part contributes zero by telescopic Tate vanishing \cite{p21:CMa} and $E(1)$-locality, and the bounded above part by the Tate fixed-point lemma \cite{p21:NS}. Given the filtered version of this vanishing, the same proof works in the filtered case.
\end{proof}

\subsection{Proof of Theorem~\ref{p21:thm:syn}}\label{p21:sec:proofB}
We first describe quasi-coherent sheaves on $\mathbf{Z}_p^{\mathrm{\$yn}}$.

\begin{proposition}\label{p21:prop:special}
There is an equivalence between $D_{\mathrm{qc}}(\mathbf{Z}_p^{\mathrm{\$yn}})$ and modules over $\mathrm{Fil}^{\bullet}_{\mathrm{mot}}\mathrm{THH}(\mathbf{Z}_p)$ in $\mathrm{CycSyn}_p$. It identifies $D_{\mathrm{qc}}(\mathbf{Z}_p^{\mathrm{Syn}})$ with modules over the associated graded $\mathrm{gr}_{\mathrm{mot}}\mathrm{THH}(\mathbf{Z}_p)$ in $\mathrm{CycSyn}_p$, and $D_{\mathrm{qc}}(\$\mathrm{Spf}(\mathbf{Z}_p))$ with modules over $\mathrm{THH}(\mathbf{Z}_p)$ in $\mathrm{CycSp}_p$.
\end{proposition}
\begin{proof}[Sketch of proof]
We work on charts for quasiregular semiperfectoid rings $A$, and omit the descent to $\mathbf{Z}_p$. On a chart a quasi-coherent sheaf is a module $M$ over the even filtered ring $\mathrm{TC}^{-(-1)}(A)$, with an equivalence $\varphi^*M \simeq \mathrm{can}^*M$ \cite[{2.8}]{p21:Greg}. The Nygaard completion of this ring is $\mathrm{TC}^-(A)$. As in Corollary~\ref{p21:cor:lax}, such an $M$ is the same as a Nygaard complete module $L$ with an arbitrary map $\varphi^*L \to \mathrm{can}^*L$. A cyclotomic module $Y$ gives the same data, with $L=Y^{hS^1}$. Since $(Y^{tC_p})^{hS^1} \simeq \varphi_*\mathrm{can}^*L$, its Frobenius is an arbitrary map $\varphi^*L \to \mathrm{can}^*L$. The same argument applies verbatim to $\mathbf{Z}_p^{\mathrm{Syn}}$ and $\$\mathrm{Spf}(\mathbf{Z}_p)$.
\end{proof}

\begin{proof}[Sketch of proof of Theorem~\ref{p21:thm:syn}\textup{(\ref{p21:it:syn})} and \textup{(\ref{p21:it:generic})}]
By Proposition~\ref{p21:prop:V} the functors $\Phi_r=\mathrm{TR}^r/p^r$ are linear and preserve colimits, and their limit is $\mathrm{TR}$. The functor $\Phi=\Phi_1$ is conservative, as $\mathrm{TR}^1(Y)=Y$. It is built from $\mathrm{TR}$, since $Y$ is the cofiber of $V$ and orbits are colimits. So Theorem~\ref{p21:thm:morita} gives (\ref{p21:it:syn}).

For (\ref{p21:it:generic}), the functor $\mathrm{TR}$ has the left adjoint $N \mapsto N/V$. The counit $\mathrm{TR}(Y)/V \to Y$ is an equivalence by Proposition~\ref{p21:prop:V}. For $V$-complete $N$ the unit is an equivalence too, as we can check modulo $V$.
\end{proof}

\begin{proof}[Sketch of proof of Theorem~\ref{p21:thm:syn}\textup{(\ref{p21:it:special})}]
Let $Y$ correspond to a prismatic $F$-gauge $M$. We have to show that $\mathrm{TR}^r(Y)$ is $R\Gamma(\mathbf{Z}_p^{\mathrm{TR}^r},M\{i\})[2i]$ in weight $i$. We explain the case $r=2$ on a chart, without twists and shifts. On $D_0=\{t=0\}$ we have $R\Gamma(D_0,M) \simeq Y$. Let $B=R\Gamma(D_0 \cap D_1,M)$. As in the proof of Theorem~\ref{p21:thm:lax}, $M$ is glued on $D_1$ from its Nygaard completion and its restriction to $\{t \ne 0\}$, which is the overlap $D_0 \cap D_1$. This gives
\[
 R\Gamma(D_1,M) \simeq Y^{hC_p} \times_{Y^{tC_p}} B .
\]
The composite $Y \to B \to Y^{tC_p}$ is the Frobenius of $Y$. When we glue $D_0$ and $D_1$, the term $B$ cancels:
\[
 R\Gamma(\mathbf{Z}_p^{\mathrm{TR}^2},M) \simeq Y \times_B \bigl(Y^{hC_p} \times_{Y^{tC_p}} B\bigr) \simeq Y \times_{Y^{tC_p}} Y^{hC_p} \simeq \mathrm{TR}^2(Y).
\]
So the gluing of Nygaard stacks becomes the equalizer of $\varphi$ and $\mathrm{can}$ in \eqref{p21:eq:TR}. The general case is the same, with one cancellation for each overlap. Together with part~(\ref{p21:it:syn}), this gives a second proof of Theorem~\ref{p21:thm:main} without Proposition~\ref{p21:prop:tel}.
\end{proof}

\section{The homotopy ring of \texorpdfstring{$R_{\mathrm{abs}}$}{R\textunderscore abs}}\label{p21:sec:homotopy}
The idea is to carry out Bals's computation of the topological Cartier--Raynaud ring in the synthetic setting, and then to pass to the special fiber.

\begin{proof}[Idea of the proof of Theorem~\ref{p21:thm:homotopy}]
We begin with the generic fiber. If $Y$ is a module over $\mathrm{THH}(\mathbf{Z}_p)$ in cyclotomic spectra, then $\mathrm{TR}(Y)$ has operators $F$ and $V$, the Connes operator $D$, and multiplication by classes in $\mathrm{TR}_*(\mathbf{Z}_p)$. Bals showed that these operators generate the homotopy ring of the topological Cartier--Raynaud ring \cite{p21:Bal}. The relations are those of Theorem~\ref{p21:thm:homotopy} with $D$ in place of $d$, except that the last sign is given by the degree of $x$ in $\mathrm{TR}_*(\mathbf{Z}_p)$.

In the synthetic setting the motivic filtration gives each operator a weight. It is $0$ for $F$, $V$ and classes in $W(\mathbf{Z}_p)$, $1$ for $D$, and $j$ for classes in $\mathrm{TR}_{2j-1}(\mathbf{Z}_p)=H^1(\mathbf{Z}_p^{\mathrm{TR}},\mathcal{O}\{j\})$. We obtain a filtered ring. One can show that $R_{\mathrm{abs},\tau}$ is its completion with respect to $p$ and $V$. Here $V^r$ is defined on homotopy orbits, as in Section~\ref{p21:sec:TR}, so its image on homotopy groups contains $DV^r$ as well as $V^r$.

The key point is that each homotopy degree has only one weight. Indeed, a class in $\mathrm{TR}_{2j-1}(\mathbf{Z}_p)$ has degree $2j-1$ and weight $j$, and its product with $D$ has degree $2j$ and weight $j+1$. So the homotopy ring does not change when we pass to the associated graded, and the same generators and relations describe the special fiber.

By Theorem~\ref{p21:thm:syn}(\ref{p21:it:special}), an element of degree $s$ and weight $j$ gives an element of $R_{\mathrm{abs}}$ of degree $s-j$ and weight $j$. In particular $D$ becomes the element $d$ of degree $0$. The shift also replaces the degree of $x$ by its weight in the last sign.
\end{proof}

\begin{corollary}\label{p21:cor:weights}
The ring $\pi_0 R_{\mathrm{abs}}$ is topologically generated by $F$, $V$ and $d$, and lies in weights $0$, $1$ and $2$. The ideal $\pi_{>0}R_{\mathrm{abs}}$ is square-zero, and $\pi_n R_{\mathrm{abs}}$ lies in weights $n+1$ and $n+2$ for $n>0$.
\end{corollary}

\begin{proof}[Sketch of proof]
Every element is a convergent sum of terms $xF^i$, $xF^id$, $V^ix$ and $dV^ix$ with $x \in \mathrm{TR}_*(\mathbf{Z}_p)$. In degree $0$ the coefficients $x$ come from $\mathrm{TR}_0(\mathbf{Z}_p)$ and $\mathrm{TR}_1(\mathbf{Z}_p)$. These are topologically generated by $V^i(1)=V^iF^i$ and $dV^i(1)=[d,V^iF^i]$ (Example~\ref{p21:exa:unit}). In degree $n>0$ they come from $\mathrm{TR}_{2n+1}(\mathbf{Z}_p)$. This gives the weights. The ideal is square-zero, as $\mathrm{TR}_*(\mathbf{Z}_p)$ is zero in positive even degrees.
\end{proof}

\subsection*{Acknowledgments}
I thank my advisor Ben Antieau, as well as Faidon Andriopoulos, Elden Elmanto, Deven Manam, Josh Mundinger and Longke Tang, for helpful conversations. I also thank Jane Street for supporting and hosting the Math+AI Workshop, where this project began. This material is based upon work supported by the National Science Foundation under Grant No.~DMS-2424139, while I was in residence at the Simons Laufer Mathematical Sciences Institute in Berkeley, California, during the Fall 2026 semester. I am also supported by the Simons Collaboration on Perfection in Algebra, Geometry, and Topology.

\begin{aistatement}At the workshop, I asked whether Ekedahl's equivalence extends to mixed characteristic, and obtained Theorem~\ref{p21:thm:main} and an earlier version of Theorem~\ref{p21:thm:homotopy} through a series of prompts to GPT-6.2 Astra. I also obtained a characteristic $p$ version of Theorem~\ref{p21:thm:syn}. After the workshop, I obtained Theorems~\ref{p21:thm:syn} and~\ref{p21:thm:homotopy} in full with GPT-6.3 Astra. I then worked with the model to simplify and understand the proofs. I have worked through the main arguments myself and suggested to the model many simplifications and connections with the literature.

Some of my most rewarding interactions with AI came after the original questions had been answered. My favorite example is Theorem~\ref{p21:thm:lax}, which came from GPT-6.3 Astra. The theorem explains why prismatic $F$-gauges are described by an equalizer, but cyclotomic spectra by a lax equalizer. My advisor Ben Antieau had already wondered about this back in 2022. As AI becomes more capable, I hope that we will spend more of our time exploring different ways of understanding mathematics, including mathematics that is already known.

I used GPT-6.3 Astra to check the proofs. The text was drafted and edited with the help of Claude Opus 5.6, and I take full responsibility for its content.
\end{aistatement}

\contributoraddress{}{Northwestern University}
\end{piece}

\typeout{>>> complete}

\begin{references}{K08}\bibitem[K08]{p16:kardos2008cyclic} F. Kardo\v{s} and R. \v{S}krekovski, \emph{Cyclic edge-cuts in fullerene graphs}, Journal of Mathematical Chemistry \textbf{44} (2008), 121–132.
\end{references}

\begin{references}{ACT02}\bibitem[ACT02]{p7:ACT} D. Allcock, J. A. Carlson and D. Toledo, \emph{The complex hyperbolic geometry of the moduli space of cubic surfaces}, J. Algebraic Geom. \textbf{11} (2002), 659–724.
\bibitem[ACT11]{p7:ACT3} D. Allcock, J. A. Carlson and D. Toledo, \emph{The moduli space of cubic threefolds as a ball quotient}, Mem. Amer. Math. Soc. \textbf{209} (985) (2011), xii+70.
\bibitem[All00]{p7:AllcockNew} D. Allcock, \emph{New complex- and quaternion-hyperbolic reflection groups}, Duke Math. J. \textbf{103} (2000), 303–333.
\bibitem[BB66]{p7:bb} W. L. Baily, Jr. and A. Borel, \emph{Compactification of arithmetic quotients of bounded symmetric domains}, Ann. of Math. (2) \textbf{84} (1966), 442–528.
\bibitem[DM86]{p7:DM} P. Deligne and G. D. Mostow, \emph{Monodromy of hypergeometric functions and non-lattice integral monodromy}, Publ. Math. IHES \textbf{63} (1986), 5–89.
\bibitem[ES14]{p7:ES} V. Emery and M. Stover, \emph{Covolumes of nonuniform lattices in {$\operatorname{PU}(n,1)$}}, Amer. J. Math. \textbf{136} (2014), 143–164.
\bibitem[Kon00]{p7:K3} S. Kond{\=o}, \emph{A complex hyperbolic structure for the moduli space of curves of genus three}, J. Reine Angew. Math. \textbf{525} (2000), 219–232.
\bibitem[Kon02]{p7:K4} S. Kond{\=o}, \emph{The moduli space of curves of genus 4 and {Deligne--Mostow}'s complex reflection groups}, Adv. Stud. Pure Math. \textbf{36} (2002), 383–400.
\bibitem[KR12]{p7:KR} S. Kudla and M. Rapoport, \emph{On occult period maps}, Pacific J. Math. \textbf{260} (2012), 565–581.
\bibitem[LS07]{p7:LS} E. Looijenga and R. Swierstra, \emph{The period map for cubic threefolds}, Compos. Math. \textbf{143} (2007), 1037–1049.
\bibitem[Mum77]{p7:Mum} D. Mumford, \emph{{Hirzebruch}'s proportionality theorem in the non-compact case}, Invent. Math. \textbf{42} (1977), 239–272.
\bibitem[RT09]{p7:RT} S. Rollenske and R. P. Thomas, \emph{Smoothing nodal {Calabi--Yau} {$n$}-folds}, J. Topol. \textbf{2} (2009), 405–421.
\bibitem[Thu98]{p7:Thurston} W. P. Thurston, \emph{Shapes of polyhedra and triangulations of the sphere}, in: The {Epstein} Birthday Schrift, Geom. Topol. Monogr., vol.~1, Geom. Topol. Publ., Coventry, 1998, pp.~511–549.
\bibitem[Zoo26]{p7:zoo} \emph{A zoo of exotic geometries}, these proceedings, 2026.
\end{references}

\begin{references}{BCG+26}\bibitem[AR25]{p17:AR} Anna Abasheva and Vasily Rogov, \emph{{Shafarevich}--{Tate} groups of holomorphic {Lagrangian} fibrations}, Math. Z. \textbf{311} (2025), Paper No.~4. \href{https://doi.org/10.1007/s00209-025-03776-w}{doi:10.1007/s00209-025-03776-w}.
\bibitem[AV15]{p17:av} Ekaterina Amerik and Misha Verbitsky, \emph{Rational curves on hyperk{\"a}hler manifolds}, Int. Math. Res. Not. IMRN \textbf{2015} (23) (2015), 13009–13045. \href{https://doi.org/10.1093/imrn/rnv133}{doi:10.1093/imrn/rnv133}.
\bibitem[AV20]{p17:AV20} Ekaterina Amerik and Misha Verbitsky, \emph{Collections of orbits of hyperplane type in homogeneous spaces, homogeneous dynamics, and hyperk{\"a}hler geometry}, Int. Math. Res. Not. IMRN \textbf{2020} (1) (2020), 25–38. \href{https://doi.org/10.1093/imrn/rnx319}{doi:10.1093/imrn/rnx319}.
\bibitem[Baj26]{p17:BajiHK} Buer Baji, \emph{Classification of compact hyper-{K}{\"a}hler manifolds}, \href{https://hexagonmath.org/2612.01826v1}{Hexagon:2612.01826v1}, 2026.
\bibitem[Bak25]{p17:Bakker} Benjamin Bakker, \emph{A short proof of a conjecture of {Matsushita}}, Adv. Math. \textbf{482} (2025), 110554. \href{https://doi.org/10.1016/j.aim.2025.110554}{doi:10.1016/j.aim.2025.110554}.
\bibitem[BBD82]{p17:BBD} Alexander A. Beilinson, Joseph Bernstein and Pierre Deligne, \emph{Faisceaux pervers}, Ast\'erisque \textbf{100} (1982), 5–171.
\bibitem[BCG+26]{p17:BCGPSV} Emma Brakkee, Chiara Camere, Annalisa Grossi, Laura Pertusi, Giulia Sacc{\`a} and Sasha Viktorova, \emph{Irreducible symplectic varieties via relative {Prym} varieties}, Adv. Math. \textbf{490} (2026), 110826. \href{https://doi.org/10.1016/j.aim.2026.110826}{doi:10.1016/j.aim.2026.110826}.
\bibitem[Bea07]{p17:BeauvilleCremona} Arnaud Beauville, \emph{{$p$}-elementary subgroups of the {Cremona} group}, J. Algebra \textbf{314} (2007), 553–564. \href{https://arxiv.org/abs/math/0502123}{arXiv:math/0502123}.
\bibitem[Bea91]{p17:Beauville91} Arnaud Beauville, \emph{Syst{\`e}mes hamiltoniens compl{\`e}tement int{\'e}grables associ{\'e}s aux surfaces {K3}}, in: Problems in the Theory of Surfaces and Their Classification ({Cortona}, 1988), Sympos. Math., vol.~32, Academic Press, 1991, pp.~25–31. \url{https://math.univ-cotedazur.fr/u/beauvill/pubs/ham.pdf}.
\bibitem[Bei12]{p17:Beilinson} Alexander Beilinson, \emph{A remark on primitive cycles and {Fourier--Radon} transform}, in: Regulators, Contemp. Math., vol.~571, Amer. Math. Soc., 2012, pp.~19–23. \href{https://arxiv.org/abs/1011.2446}{arXiv:1011.2446}.
\bibitem[Bry86]{p17:Brylinski} Jean-Luc Brylinski, \emph{Transformations canoniques, dualit{\'e} projective, th{\'e}orie de {Lefschetz}, transformations de {Fourier} et sommes trigonom{\'e}triques}, in: G{\'e}om{\'e}trie et analyse microlocales, Ast\'erisque, vol.~140--141, Soci{\'e}t{\'e} Math{\'e}matique de France, 1986, pp.~3–134. \url{https://www.numdam.org/item/AST_1986__140-141__3_0/}.
\bibitem[Coh76]{p17:Cohen} Arjeh M. Cohen, \emph{Finite complex reflection groups}, Ann. Sci. {\'E}cole Norm. Sup. (4) \textbf{9} (1976), 379–436. \href{https://doi.org/10.24033/asens.1313}{doi:10.24033/asens.1313}.
\bibitem[Deb99]{p17:Debarre99} Olivier Debarre, \emph{On the {Euler} characteristic of generalized {Kummer} varieties}, Amer. J. Math. \textbf{121} (3) (1999), 577–586. \href{https://doi.org/10.1353/ajm.1999.0018}{doi:10.1353/ajm.1999.0018}.
\bibitem[DMS24]{p17:dms} Yajnaseni Dutta, Dominique Mattei and Evgeny Shinder, \emph{Twists of intermediate {Jacobian} fibrations}, 2024. \href{https://arxiv.org/abs/2411.01953}{arXiv:2411.01953}.
\bibitem[EFG+25]{p17:efgms} Philip Engel, Stefano Filipazzi, Fran{\c c}ois Greer, Mirko Mauri and Roberto Svaldi, \emph{Boundedness of some fibered {K}-trivial varieties}, 2025. \href{https://arxiv.org/abs/2507.00973}{arXiv:2507.00973}.
\bibitem[EM26]{p17:em26} Philip Engel and Mirko Mauri, \emph{Hyperk{\"a}hler {SYZ} conjecture}, 2026. \href{https://arxiv.org/abs/2610.12277}{arXiv:2610.12277}.
\bibitem[HM26]{p17:HM} Daniel Huybrechts and Dominique Mattei, \emph{The special {Brauer} group and twisted {Picard} varieties}, Doc. Math. \textbf{31} (4) (2026), 757–785. \href{https://doi.org/10.4171/DM/1058}{doi:10.4171/DM/1058}.
\bibitem[HO11]{p17:ho} Jun-Muk Hwang and Keiji Oguiso, \emph{Multiple fibers of holomorphic {Lagrangian} fibrations}, Commun. Contemp. Math. \textbf{13} (2) (2011), 309–329. \href{https://doi.org/10.1142/S0219199711004269}{doi:10.1142/S0219199711004269}.
\bibitem[HT13]{p17:HT13} Brendan Hassett and Yuri Tschinkel, \emph{Hodge theory and {Lagrangian} planes on generalized {Kummer} fourfolds}, Mosc. Math. J. \textbf{13} (1) (2013), 33–56. \href{https://doi.org/10.17323/1609-4514-2013-13-1-33-56}{doi:10.17323/1609-4514-2013-13-1-33-56}.
\bibitem[Huy12]{p17:huy} Daniel Huybrechts, \emph{A global {Torelli} theorem for hyperk{\"a}hler manifolds [after {M. Verbitsky}]}, in: S{\'e}minaire Bourbaki, 2010/2011, Exp.~1040, Ast\'erisque, vol.~348, Soci{\'e}t{\'e} Math{\'e}matique de France, 2012, pp.~375–403. \url{https://www.numdam.org/item/AST_2012__348__375_0/}.
\bibitem[Huy99]{p17:Huybrechts99} Daniel Huybrechts, \emph{Compact hyperk{\"a}hler manifolds: basic results}, Invent. Math. \textbf{135} (1999), 63–113. Erratum, Invent. Math. 152 (2003), 209--212.
\bibitem[Hwa08]{p17:hwa} Jun-Muk Hwang, \emph{Base manifolds for fibrations of projective irreducible symplectic manifolds}, Invent. Math. \textbf{174} (3) (2008), 625–644. \href{https://doi.org/10.1007/s00222-008-0143-9}{doi:10.1007/s00222-008-0143-9}.
\bibitem[KOS26]{p17:kos} Yoon-Joo Kim, Keiji Oguiso and Evgeny Shinder, \emph{Obstructions for codimension one multiple fibers of {Lagrangian} and {Calabi--Yau} fibrations}, 2026. \href{https://arxiv.org/abs/2608.10102}{arXiv:2608.10102}.
\bibitem[LM16]{p17:LM} Christian Lange and Marina A. Mikha{\^i}lova, \emph{Classification of finite groups generated by reflections and rotations}, Transform. Groups \textbf{21} (4) (2016), 1155–1201. \href{https://arxiv.org/abs/1509.06922}{arXiv:1509.06922}.
\bibitem[LSV17]{p17:LSV} Radu Laza, Giulia Sacc{\`a} and Claire Voisin, \emph{A hyper-{K}{\"a}hler compactification of the intermediate {Jacobian} fibration associated with a cubic {$4$}-fold}, Acta Math. \textbf{218} (2017), 55–135. \href{https://arxiv.org/abs/1602.05534}{arXiv:1602.05534}.
\bibitem[Mar11]{p17:Markman11} Eyal Markman, \emph{A survey of {Torelli} and monodromy results for holomorphic-symplectic varieties}, in: Complex and Differential Geometry, Springer Proc. Math., vol.~8, Springer, 2011, pp.~257–322. \href{https://arxiv.org/abs/1101.4606}{arXiv:1101.4606}.
\bibitem[Mat99]{p17:Matsushita99} Daisuke Matsushita, \emph{On fibre space structures of a projective irreducible symplectic manifold}, Topology \textbf{38} (1999), 79–83. Addendum, Topology 40 (2001), 431--432.
\bibitem[MT04]{p17:MT04} Emilia Mezzetti and Orsola Tommasi, \emph{Some remarks on varieties with degenerate {Gauss} image}, Pacific J. Math. \textbf{213} (1) (2004), 79–88. \href{https://doi.org/10.2140/pjm.2004.213.79}{doi:10.2140/pjm.2004.213.79}.
\bibitem[MT07]{p17:MT07} Dimitri Markushevich and Alexander S. Tikhomirov, \emph{New symplectic {V}-manifolds of dimension four via the relative compactified {Prymian}}, Internat. J. Math. \textbf{18} (10) (2007), 1187–1224. \href{https://doi.org/10.1142/S0129167X07004503}{doi:10.1142/S0129167X07004503}.
\bibitem[Muk84]{p17:Mukai} Shigeru Mukai, \emph{Symplectic structure of the moduli space of sheaves on an abelian or {K3} surface}, Invent. Math. \textbf{77} (1984), 101–116. \href{https://doi.org/10.1007/BF01389137}{doi:10.1007/BF01389137}.
\bibitem[Mum66]{p17:Mumford66} David Mumford, \emph{On the equations defining abelian varieties. {I}}, Invent. Math. \textbf{1} (1966), 287–354.
\bibitem[Nik83]{p17:Nikulin} V. V. Nikulin, \emph{Factor groups of groups of automorphisms of hyperbolic forms with respect to subgroups generated by {$2$}-reflections. {Algebrogeometric} applications}, J. Soviet Math. \textbf{22} (4) (1983), 1401–1475. \href{https://doi.org/10.1007/BF01094757}{doi:10.1007/BF01094757}.
\bibitem[OGr03]{p17:OGrady6} Kieran G. O'Grady, \emph{A new six-dimensional irreducible symplectic variety}, J. Algebraic Geom. \textbf{12} (2003), 435–505. \href{https://doi.org/10.1090/S1056-3911-03-00323-0}{doi:10.1090/S1056-3911-03-00323-0}.
\bibitem[OGr99]{p17:OGrady10} Kieran G. O'Grady, \emph{Desingularized moduli spaces of sheaves on a {K3}}, J. Reine Angew. Math. \textbf{512} (1999), 49–117. \href{https://doi.org/10.1515/crll.1999.056}{doi:10.1515/crll.1999.056}.
\bibitem[Ope26]{p17:oai26} OpenAI, \emph{Projective-space bases of {Lagrangian} fibrations}, \href{https://github.com/openai/math/blob/main/preprints/Projective-Space-Bases-of-Lagrangian-Fibrations-September-23-2026/main.pdf}{Preprint, 23 September}, 2026.
\bibitem[PR23]{p17:PRtype} Arvid Perego and Antonio Rapagnetta, \emph{Irreducible symplectic varieties from moduli spaces of sheaves on {K3} and abelian surfaces}, Algebr. Geom. \textbf{10} (2023), 348–393. \href{https://doi.org/10.14231/AG-2023-012}{doi:10.14231/AG-2023-012}.
\bibitem[Sac23]{p17:SaccaIJ} Giulia Sacc{\`a}, \emph{Birational geometry of the intermediate {Jacobian} fibration of a cubic fourfold}, Geom. Topol. \textbf{27} (4) (2023), 1479–1538. \href{https://doi.org/10.2140/gt.2023.27.1479}{doi:10.2140/gt.2023.27.1479}. With an appendix by Claire Voisin.
\bibitem[Sac24]{p17:Sacca} Giulia Sacc{\`a}, \emph{Compactifying {Lagrangian} fibrations}, 2024. \href{https://arxiv.org/abs/2411.06505}{arXiv:2411.06505}.
\bibitem[Sai88]{p17:Saito88} Morihiko Saito, \emph{Modules de {Hodge} polarisables}, Publ. Res. Inst. Math. Sci. \textbf{24} (6) (1988), 849–995. \href{https://doi.org/10.2977/prims/1195173930}{doi:10.2977/prims/1195173930}.
\bibitem[Var26]{p17:VarvakMono} Edward Varvak, \emph{The monodromy of compact {Lagrangian} fibrations}, Int. Math. Res. Not. IMRN \textbf{2026} (7) (2026), rnag057. \href{https://arxiv.org/abs/2504.21740}{arXiv:2504.21740}.
\bibitem[Ver13]{p17:verb} Misha Verbitsky, \emph{Mapping class group and a global {Torelli} theorem for hyperk{\"a}hler manifolds}, Duke Math. J. \textbf{162} (15) (2013), 2929–2986. \href{https://arxiv.org/abs/0908.4121}{arXiv:0908.4121}. See also the erratum, \href{https://arxiv.org/abs/1908.11772}{arXiv:1908.11772}.
\bibitem[Yos01]{p17:Yoshioka} K{\=o}ta Yoshioka, \emph{Moduli spaces of stable sheaves on abelian surfaces}, Math. Ann. \textbf{321} (2001), 817–884.
\bibitem[Zuc79]{p17:zucker} Steven Zucker, \emph{Hodge theory with degenerating coefficients: {$L_2$} cohomology in the {Poincar{\'e}} metric}, Ann. of Math. (2) \textbf{109} (3) (1979), 415–476.
\end{references}

\begin{references}{BCCO26}\bibitem[ACP13]{p18:ACTP} A. Auel, J.-L. Colliot-Th\'el\`ene and R. Parimala, \emph{Universal unramified cohomology of cubic fourfolds containing a plane}, 2013. \href{https://arxiv.org/abs/1310.6705}{arXiv:1310.6705}.
\bibitem[AE23]{p18:AE} V. Alexeev and P. Engel, \emph{Compact moduli of K3 surfaces}, Ann. of Math. \textbf{198} (2023), 727–789.
\bibitem[AET19]{p18:AET} V. Alexeev, P. Engel and A. Thompson, \emph{Stable pair compactification of moduli of K3 surfaces of degree 2}, 2019. \href{https://arxiv.org/abs/1903.09742}{arXiv:1903.09742}.
\bibitem[Baj26]{p18:Baji} B. Baji, \emph{Nonbirational Fourier--Mukai partners of cubic fourfolds}, \href{https://hexagonmath.org/pdf/2612.02803v1}{Hexagon preprint 2612.02803v1}, 2026.
\bibitem[BCCO26]{p18:BCCO} D. Burek, T. Chmiel, S. Cynk and M. Oczko, \emph{A projective Calabi--Yau threefold in characteristic~5 non-liftable to characteristic~0}, 2026. \href{https://arxiv.org/abs/2611.15943}{arXiv:2611.15943}.
\bibitem[BD85]{p18:BD} A. Beauville and R. Donagi, \emph{La vari\'et\'e des droites d'une hypersurface cubique de dimension 4}, C. R. Acad. Sci. Paris S\'er. I Math. \textbf{301} (1985), 703–706.
\bibitem[Bea11]{p18:Beau} A. Beauville, \emph{Antisymplectic involutions of holomorphic symplectic manifolds}, J. Topol. \textbf{4} (2) (2011), 300–304. \href{https://doi.org/10.1112/jtopol/jtr002}{doi:10.1112/jtopol/jtr002}.
\bibitem[BHPS25]{p18:BHPS} T. Bouchet, J. Hanselman, A. Pieper and S. Schiavone, \emph{Mumford-type Shimura curves contained in the Torelli locus}, 2025. \href{https://arxiv.org/abs/2510.00093}{arXiv:2510.00093}.
\bibitem[BLM+21]{p18:BLMNPS} A. Bayer, M. Lahoz, E. Macr{\`i}, H. Nuer, A. Perry and P. Stellari, \emph{Stability conditions in families}, Publ. Math. Inst. Hautes \'Etudes Sci. \textbf{133} (2021), 157–325. \href{https://doi.org/10.1007/s10240-021-00124-6}{doi:10.1007/s10240-021-00124-6}.
\bibitem[BLZ19]{p18:BLZ} J. Blanc, S. Lamy and S. Zimmermann, \emph{Quotients of higher dimensional Cremona groups}, 2019. \href{https://arxiv.org/abs/1901.04145}{arXiv:1901.04145}.
\bibitem[BM26]{p18:BM} C. Brooke and L. Marquand, \emph{Birational cubic fourfolds via an Enriques Cremona transformation}, 2026. \href{https://arxiv.org/abs/2609.10353}{arXiv:2609.10353}.
\bibitem[Bot24]{p18:Bottini} A. Bottini, \emph{O'Grady's tenfolds from stable bundles on hyper-K\"ahler fourfolds}, 2024. \href{https://arxiv.org/abs/2411.18528}{arXiv:2411.18528}.
\bibitem[Bri00]{p18:Brid} T. Bridgeland, \emph{Flops and derived categories}, 2000. \href{https://arxiv.org/abs/math/0009053}{arXiv:math/0009053}.
\bibitem[Bry21]{p18:Bryan} J. Bryan, \emph{The {Donaldson--Thomas} partition function of the banana manifold}, Algebr. Geom. \textbf{8} (2) (2021), 133–170. \href{https://doi.org/10.14231/AG-2021-002}{doi:10.14231/AG-2021-002}. With an appendix by J. Bryan and S. Pietromonaco.
\bibitem[Car26]{p18:Carini} R. Carini, \emph{Irreducible symplectic varieties via K3-del Pezzo double covers}, 2026. \href{https://arxiv.org/abs/2606.18357}{arXiv:2606.18357}.
\bibitem[CDK94]{p18:CDK} E. Cattani, P. Deligne and A. Kaplan, \emph{On the locus of Hodge classes}, 1994. \href{https://arxiv.org/abs/alg-geom/9402009}{arXiv:alg-geom/9402009}.
\bibitem[CGHL15]{p18:CGHL} S. Casalaina-Martin, S. Grushevsky, K. Hulek and R. Laza, \emph{Complete moduli of cubic threefolds and their intermediate Jacobians}, 2015. \href{https://arxiv.org/abs/1510.08891}{arXiv:1510.08891}.
\bibitem[Ded09]{p18:Dedieu} T. Dedieu, \emph{Severi varieties and self-rational maps of K3 surfaces}, Internat. J. Math. \textbf{20} (2009), 1455–1477.
\bibitem[dGFS25]{p18:dGFS} Olivier de Gaay Fortman and Stefan Schreieder, \emph{Abelian varieties with no power isogenous to a {Jacobian}}, Compos. Math. \textbf{161} (6) (2025), 1404–1457. \href{https://doi.org/10.1112/S0010437X25007171}{doi:10.1112/S0010437X25007171}.
\bibitem[DM05]{p18:DM} C. F. Doran and J. W. Morgan, \emph{Mirror symmetry and integral variations of Hodge structure underlying one parameter families of Calabi--Yau threefolds}, 2005. \href{https://arxiv.org/abs/math/0505272}{arXiv:math/0505272}.
\bibitem[EK19]{p18:EK} H. Esnault and M. Kerz, \emph{\'Etale cohomology of rank one $\ell$-adic local systems in positive characteristic}, 2019. \href{https://arxiv.org/abs/1908.08291}{arXiv:1908.08291}.
\bibitem[ELW12]{p18:ELW} H. Esnault, M. Levine and O. Wittenberg, \emph{Index of varieties over Henselian fields and Euler characteristic of coherent sheaves}, 2012. \href{https://arxiv.org/abs/1207.1883}{arXiv:1207.1883}.
\bibitem[FL20]{p18:FanLaiCremona} Y.-W. Fan and K.-W. Lai, \emph{New rational cubic fourfolds arising from Cremona transformations}, 2020. \href{https://arxiv.org/abs/2003.00366}{arXiv:2003.00366}.
\bibitem[Fuj87]{p18:Fuj} A. Fujiki, \emph{On the de Rham cohomology group of a compact K\"ahler symplectic manifold}, in: Algebraic Geometry (Sendai, 1985), Adv. Stud. Pure Math., vol.~10, North-Holland, Amsterdam, 1987, pp.~105–165. \href{https://doi.org/10.2969/aspm/01010105}{doi:10.2969/aspm/01010105}.
\bibitem[FV20]{p18:FV} L. Fu and C. Vial, \emph{Cubic fourfolds, Kuznetsov components and Chow motives}, 2020. \href{https://arxiv.org/abs/2009.13173}{arXiv:2009.13173}.
\bibitem[GG24]{p18:GG} F. Giovenzana and L. Giovenzana, \emph{Lines, twisted cubics on cubic fourfolds, and the monodromy of the Voisin map}, 2024. \href{https://arxiv.org/abs/2412.07483}{arXiv:2412.07483}.
\bibitem[GLSW24]{p18:GLSW} C. Gachet, H.-Y. Lin, I. Stenger and L. Wang, \emph{The effective cone conjecture for Calabi--Yau pairs}, 2024. \href{https://arxiv.org/abs/2406.07307}{arXiv:2406.07307}.
\bibitem[Goe26]{p18:goel-hodge-loci} Dave Goel, \emph{Deligne's Absolute Hodge Conjecture Holds for All Smooth Projective Complex Varieties}, \href{https://hexagonmath.org/2612.01812v3}{Hexagon preprint 2612.01812v3}, 2026.
\bibitem[GSY25]{p18:GSY} L. Grammatica, A. N. Skorobogatov and Y. Yang, \emph{Brauer groups of abelian varieties over fields of finite characteristic}, 2025. \href{https://arxiv.org/abs/2511.08840}{arXiv:2511.08840}.
\bibitem[Has00]{p18:Has} B. Hassett, \emph{Special cubic fourfolds}, Compositio Math. \textbf{120} (2000), 1–23.
\bibitem[Huy17]{p18:Huy17} D. Huybrechts, \emph{The {K3} category of a cubic fourfold}, Compos. Math. \textbf{153} (3) (2017), 586–620. \href{https://doi.org/10.1112/S0010437X16008137}{doi:10.1112/S0010437X16008137}.
\bibitem[Huy23]{p18:Huy} D. Huybrechts, \emph{The K3 category of a cubic fourfold -- an update}, 2023. \href{https://arxiv.org/abs/2303.03820}{arXiv:2303.03820}.
\bibitem[IKKR17]{p18:IKKR} A. Iliev, G. Kapustka, M. Kapustka and K. Ranestad, \emph{Hyperk{\"a}hler fourfolds and {Kummer} surfaces}, Proc. Lond. Math. Soc. \textbf{115} (6) (2017), 1276–1316. \href{https://doi.org/10.1112/plms.12063}{doi:10.1112/plms.12063}.
\bibitem[Kat09]{p18:Katz} N. M. Katz, \emph{Another look at the {Dwork} family}, in: Algebra, Arithmetic, and Geometry: In Honor of {Yu. I. Manin}, Vol. {II} (Y. Tschinkel and Y. Zarhin, eds.), Progr. Math., vol.~270, Birkh{\"a}user, 2009, pp.~89–126. \href{https://doi.org/10.1007/978-0-8176-4747-6_4}{doi:10.1007/978-0-8176-4747-6\_4}.
\bibitem[Kra23]{p18:Krah} J. Krah, \emph{A phantom on a rational surface}, 2023. \href{https://arxiv.org/abs/2304.01269}{arXiv:2304.01269}.
\bibitem[Kuz15]{p18:Kuz} A. Kuznetsov, \emph{Calabi--Yau and fractional Calabi--Yau categories}, 2015. \href{https://arxiv.org/abs/1509.07657}{arXiv:1509.07657}.
\bibitem[KYY20]{p18:KYY} V. Karemaker, F. Yobuko and C.-F. Yu, \emph{Mass formula and Oort's conjecture for supersingular abelian threefolds}, 2020. \href{https://arxiv.org/abs/2002.10960}{arXiv:2002.10960}.
\bibitem[Li26]{p18:Li} X. Li, \emph{The Morrison--Kawamata cone conjecture in dimension three}, \href{https://hexagonmath.org/2612.03531v1}{Hexagon preprint 2612.03531v1}, 2026.
\bibitem[Lie14]{p18:Liedtke} C. Liedtke, \emph{Lectures on supersingular K3 surfaces and the crystalline Torelli theorem}, 2014. \href{https://arxiv.org/abs/1403.2538}{arXiv:1403.2538}.
\bibitem[LLX24]{p18:LLX} Y. Liu, Z. Liu and C. Xu, \emph{Irreducible symplectic varieties with a large second Betti number}, 2024. \href{https://arxiv.org/abs/2410.01566}{arXiv:2410.01566}.
\bibitem[LO11]{p18:LO} H. Lange and A. Ortega, \emph{Prym varieties of cyclic coverings}, Geom. Dedicata \textbf{150} (2011), 391–403.
\bibitem[LP18]{p18:LP} R. Laface and P. Pokora, \emph{On the local negativity of surfaces with numerically trivial canonical class}, Rend. Lincei Mat. Appl. \textbf{29} (2) (2018), 237–253. \href{https://doi.org/10.4171/RLM/803}{doi:10.4171/RLM/803}.
\bibitem[LS24]{p18:LS} H.-Y. Lin and E. Shinder, \emph{Motivic invariants of birational maps}, Ann. of Math. \textbf{199} (2024), 445–478.
\bibitem[MZ99]{p18:MZ} B. J. J. Moonen and Yu. G. Zarhin, \emph{Hodge classes on abelian varieties of low dimension}, 1999. \href{https://arxiv.org/abs/math/9901113}{arXiv:math/9901113}.
\bibitem[NP17]{p18:NP} J. C. Naranjo and G. P. Pirola, \emph{Hyperelliptic Jacobians and isogenies}, 2017. \href{https://arxiv.org/abs/1705.10154}{arXiv:1705.10154}.
\bibitem[NVdB24]{p18:NVdB} A. Nordskova and M. Van den Bergh, \emph{Groups generated by spherical twists on K3 surfaces and full exceptional collections on Fano threefolds}, 2024. \href{https://arxiv.org/abs/2412.06023}{arXiv:2412.06023}.
\bibitem[OGr12]{p18:OG} K. G. O'Grady, \emph{Higher-dimensional analogues of {K3} surfaces}, in: Current Developments in Algebraic Geometry, Math. Sci. Res. Inst. Publ., vol.~59, Cambridge University Press, 2012, pp.~257–293. \href{https://doi.org/10.1017/9781139032766.012}{doi:10.1017/9781139032766.012}.
\bibitem[Ope26]{p18:OpenAIHuy} OpenAI, \emph{Irrational cubic fourfolds with geometric K3 categories}, \href{https://github.com/openai/math/blob/main/preprints/Irrational-cubic-fourfolds-with-geometric-K3-categories-September-24-2026/Irrational-cubic-fourfolds-with-geometric-K3-categories-September-24-2026.pdf}{OpenAI Math preprint}, September 2026.
\bibitem[Per26a]{p18:Pertusi} L. Pertusi, \emph{Noncommutative varieties and stability conditions: an overview}, 2026. \href{https://arxiv.org/abs/2602.24016}{arXiv:2602.24016}.
\bibitem[Per26b]{p18:Perry} A. Perry, \emph{The period-index conjecture is false for motivic reasons}, 2026. \href{https://arxiv.org/abs/2608.03684}{arXiv:2608.03684}.
\bibitem[Pir20]{p18:Pirozhkov} D. Pirozhkov, \emph{Admissible subcategories of del Pezzo surfaces}, 2020. \href{https://arxiv.org/abs/2006.07643}{arXiv:2006.07643}.
\bibitem[Roi80]{p18:Roit} A. A. Roitman, \emph{The torsion of the group of $0$-cycles modulo rational equivalence}, Ann. of Math. \textbf{111} (1980), 553–569.
\bibitem[VdB02]{p18:VdB} M. Van den Bergh, \emph{Three-dimensional flops and non-commutative rings}, 2002. \href{https://arxiv.org/abs/math/0207170}{arXiv:math/0207170}.
\bibitem[vDdB18]{p18:vDdB} R. van Dobben de Bruyn, \emph{The equivalence of several conjectures on independence of $\ell$}, 2018. \href{https://arxiv.org/abs/1808.00119}{arXiv:1808.00119}.
\bibitem[Ver25]{p18:Verni} M. Verni, \emph{Galois covers of Calabi--Yau manifolds}, 2025. \href{https://arxiv.org/abs/2507.14359}{arXiv:2507.14359}.
\bibitem[vGV16]{p18:vGV} B. van Geemen and C. Voisin, \emph{On a conjecture of {Matsushita}}, Int. Math. Res. Not. IMRN (10) (2016), 3111–3123. \href{https://doi.org/10.1093/imrn/rnv230}{doi:10.1093/imrn/rnv230}.
\bibitem[Voi04]{p18:VVol} C. Voisin, \emph{Intrinsic pseudo-volume forms and $K$-correspondences}, in: The Fano Conference, Univ. Torino, Turin, 2004, pp.~761–792.
\bibitem[Voi07]{p18:VHL} C. Voisin, \emph{{Hodge} loci and absolute {Hodge} classes}, Compos. Math. \textbf{143} (4) (2007), 945–958. \href{https://doi.org/10.1112/S0010437X07002837}{doi:10.1112/S0010437X07002837}.
\bibitem[Zhe26]{p18:Zheng} D. Zheng, \emph{The Hodge conjecture for powers of Mumford's fourfolds}, \href{https://hexagonmath.org/2612.06044v1}{Hexagon preprint 2612.06044v1}, 2026.
\bibitem[ZY26]{p18:ZY-hodge-loci} Yutong Zhang and Yaoran Yang, \emph{A conditional comparison of the Tate and Hodge conjectures}, \href{https://hexagonmath.org/2612.01726v1}{Hexagon preprint 2612.01726v1}, 2026.
\end{references}

\begin{references}{LLSvS17}\bibitem[BBBF26]{p20:BBBFog} I. Barros, P. Beri, E. Brakkee and L. Flapan, \emph{Kodaira dimension of moduli spaces of hyperk\"ahler varieties}, Algebr. Geom. \textbf{13} (1) (2026), 108–153. \href{https://arxiv.org/abs/2212.12586}{arXiv:2212.12586}.
\bibitem[BCG+26]{p20:BCGPSV} E. Brakkee, C. Camere, A. Grossi, L. Pertusi, G. Sacc{\`a} and S. Viktorova, \emph{Irreducible symplectic varieties via relative {Prym} varieties}, Adv. Math. \textbf{490} (2026), 110826. \href{https://arxiv.org/abs/2404.03157}{arXiv:2404.03157}.
\bibitem[BD85]{p20:BD85} A. Beauville and R. Donagi, \emph{La vari\'et\'e des droites d'une hypersurface cubique de dimension 4}, C. R. Acad. Sci. Paris S\'er. I Math. \textbf{301} (1985), 703–706.
\bibitem[BDFG25]{p20:BDFG25} V. Bertini, F. A. Denisi, E. Fatighenti and A. Grossi, \emph{Weighted four-dimensional {Fano} hypersurfaces of {K3} type}, 2025. \href{https://arxiv.org/abs/2506.18014}{arXiv:2506.18014}.
\bibitem[Bea02]{p20:BeauCubic} A. Beauville, \emph{Vector bundles on the cubic threefold}, in: Symposium in Honor of {C. H. Clemens}, Contemp. Math., vol.~312, Amer. Math. Soc., 2002, pp.~71–86. \href{https://arxiv.org/abs/math/0005017}{arXiv:math/0005017}.
\bibitem[Bea22]{p20:BeauvilleFanoK3} A. Beauville, \emph{Vector bundles on {Fano} threefolds and {K3} surfaces}, Boll. Unione Mat. Ital. \textbf{15} (2022), 43–55. \href{https://arxiv.org/abs/1906.03594}{arXiv:1906.03594}.
\bibitem[BFK+24]{p20:EvenNodal} M. Bernardara, E. Fatighenti, G. Kapustka, M. Kapustka, L. Manivel, G. Mongardi and F. Tanturri, \emph{Even nodal surfaces of {K3} type}, 2024. \href{https://arxiv.org/abs/2402.08528}{arXiv:2402.08528}.
\bibitem[BFMT26]{p20:BFMT21} M. Bernardara, E. Fatighenti, L. Manivel and F. Tanturri, \emph{{Fano} fourfolds of {K3} type}, Ann. Inst. Fourier (Grenoble) (2026), 1–121. \href{https://arxiv.org/abs/2111.13030}{arXiv:2111.13030}. Online first.
\bibitem[Bor72]{p20:BorelExt} A. Borel, \emph{Some metric properties of arithmetic quotients of symmetric spaces and an extension theorem}, J. Differential Geom. \textbf{6} (1972), 543–560.
\bibitem[CC21]{p20:z3CC} F. Catanese and L. Cesarano, \emph{Canonical maps of general hypersurfaces in abelian varieties}, Electron. Res. Arch. \textbf{29} (6) (2021), 4315–4325. \href{https://arxiv.org/abs/2004.08303}{arXiv:2004.08303}.
\bibitem[Cle83]{p20:Clemens} C. H. Clemens, \emph{Double solids}, Adv. Math. \textbf{47} (1983), 107–230.
\bibitem[Coh76]{p20:Cohen76} A. M. Cohen, \emph{Finite complex reflection groups}, Ann. Sci. \'Ecole Norm. Sup. (4) \textbf{9} (1976), 379–436.
\bibitem[CPS19]{p20:CPS} I. Cheltsov, V. Przyjalkowski and C. Shramov, \emph{Which quartic double solids are rational?} J. Algebraic Geom. \textbf{28} (2) (2019), 201–243. \href{https://arxiv.org/abs/1508.07277}{arXiv:1508.07277}.
\bibitem[CvGL10]{p20:CGL} E. Colombo, B. van Geemen and E. Looijenga, \emph{{Del} {Pezzo} moduli via root systems}, in: Algebra, Arithmetic, and Geometry: In Honor of {Yu. I. Manin}, Vol.~{I}, Progr. Math., vol.~269, Birkh{\"a}user, 2010, pp.~291–337. \href{https://arxiv.org/abs/math/0702442}{arXiv:math/0702442}.
\bibitem[Dol82]{p20:Dolgachev82} I. Dolgachev, \emph{Weighted projective varieties}, in: Group Actions and Vector Fields, Lecture Notes in Math., vol.~956, Springer, 1982, pp.~34–71. \url{https://sites.lsa.umich.edu/idolga/wp-content/uploads/sites/1334/2024/08/weighted82.pdf}.
\bibitem[EM26]{p20:HKproc} P. Engel and L. Marquand, \emph{Classification of hyperk\"ahler manifolds}, these proceedings, 2026.
\bibitem[Eng26]{p20:Ballproc} P. Engel, \emph{A modular interpretation of {$\operatorname{PU}(I_{12,1}^{\mathcal{E}})\backslash\mathbb{B}^{12}$}}, these proceedings, 2026.
\bibitem[FPR17]{p20:FPR} M. Franciosi, R. Pardini and S. Rollenske, \emph{Gorenstein stable surfaces with {$K_X^2=1$} and {$p_g>0$}}, Math. Nachr. \textbf{290} (5--6) (2017), 794–814. \href{https://arxiv.org/abs/1511.03238}{arXiv:1511.03238}.
\bibitem[GHS11]{p20:GHSog} V. Gritsenko, K. Hulek and G. K. Sankaran, \emph{Moduli spaces of polarised symplectic {O'Grady} varieties and {Borcherds} products}, J. Differential Geom. \textbf{88} (2011), 61–85. \href{https://arxiv.org/abs/1005.4881}{arXiv:1005.4881}.
\bibitem[GKP16]{p20:GKP} D. Greb, S. Kebekus and T. Peternell, \emph{Singular spaces with trivial canonical class}, in: Minimal models and extremal rays (Kyoto, 2011), Adv. Stud. Pure Math., vol.~70, 2016, pp.~67–113. \href{https://arxiv.org/abs/1110.5250}{arXiv:1110.5250}.
\bibitem[Huy24]{p20:HuyNodal} D. Huybrechts, \emph{Nodal quintic surfaces and lines on cubic fourfolds}, Enseign. Math. \textbf{70} (2024), 499–532. \href{https://arxiv.org/abs/2108.10532}{arXiv:2108.10532}. With an appendix by J.~C.~Ottem.
\bibitem[Ian00]{p20:IanoFletcher} A. R. Iano-Fletcher, \emph{Working with weighted complete intersections}, in: Explicit Birational Geometry of 3-folds (A. Corti and M. Reid, eds.), Cambridge University Press, 2000, pp.~101–174. \href{https://doi.org/10.1017/CBO9780511758942.005}{doi:10.1017/CBO9780511758942.005}.
\bibitem[Jia23]{p20:Jiang} Q. Jiang, \emph{On the {Chow} theory of projectivizations}, J. Inst. Math. Jussieu \textbf{22} (2023), 1465–1508.
\bibitem[Kra16]{p20:Kraemer} T. Kr{\"a}mer, \emph{Cubic threefolds, {Fano} surfaces and the monodromy of the {Gauss} map}, Manuscripta Math. \textbf{149} (2016), 303–314. \href{https://arxiv.org/abs/1501.00226}{arXiv:1501.00226}.
\bibitem[LLSvS17]{p20:LLSvS} C. Lehn, M. Lehn, C. Sorger and D. van Straten, \emph{Twisted cubics on cubic fourfolds}, J. Reine Angew. Math. \textbf{731} (2017), 87–128.
\bibitem[LLX25]{p20:LLX} Y. Liu, Z. Liu and C. Xu, \emph{Irreducible symplectic varieties with a large second {Betti} number}, J. Reine Angew. Math. \textbf{825} (2025), 1–31. \href{https://arxiv.org/abs/2410.01566}{arXiv:2410.01566}.
\bibitem[LM16]{p20:LangeM} C. Lange and M. A. Mikhailova, \emph{Classification of finite groups generated by reflections and rotations}, Transform. Groups \textbf{21} (4) (2016), 1155–1201. \href{https://arxiv.org/abs/1509.06922}{arXiv:1509.06922}.
\bibitem[LSV17]{p20:LSV} R. Laza, G. Sacc{\`a} and C. Voisin, \emph{A {hyper-K\"ahler} compactification of the intermediate {Jacobian} fibration associated with a cubic fourfold}, Acta Math. \textbf{218} (2017), 55–135. \href{https://arxiv.org/abs/1602.05534}{arXiv:1602.05534}.
\bibitem[Mum74]{p20:MumfordPrym} D. Mumford, \emph{{Prym} varieties {I}}, in: Contributions to Analysis, Academic Press, 1974, pp.~325–350.
\bibitem[OGr03]{p20:z3OG03} K. G. O'Grady, \emph{A new six-dimensional irreducible symplectic variety}, J. Algebraic Geom. \textbf{12} (2003), 435–505. \href{https://arxiv.org/abs/math/0010187}{arXiv:math/0010187}.
\bibitem[OGr99]{p20:OG99} K. G. O'Grady, \emph{Desingularized moduli spaces of sheaves on a {K3}}, J. Reine Angew. Math. \textbf{512} (1999), 49–117.
\bibitem[Rap08]{p20:RapOG} A. Rapagnetta, \emph{On the {Beauville} form of the known irreducible symplectic varieties}, Math. Ann. \textbf{340} (1) (2008), 77–95. \href{https://arxiv.org/abs/math/0606409}{arXiv:math/0606409}.
\bibitem[Rei87]{p20:Reid87} M. Reid, \emph{Young person's guide to canonical singularities}, in: Algebraic Geometry, Bowdoin, 1985, Proc. Sympos. Pure Math., vol.~46, part 1, 1987, pp.~345–414. \url{https://webhomes.maths.ed.ac.uk/cheltsov/quotient/pdf/reid3.pdf}.
\bibitem[Sac23]{p20:Sacca} G. Sacc{\`a}, \emph{Birational geometry of the intermediate {Jacobian} fibration of a cubic fourfold}, Geom. Topol. \textbf{27} (4) (2023), 1479–1538. \href{https://arxiv.org/abs/2002.01420}{arXiv:2002.01420}. With an appendix by C.~Voisin.
\bibitem[SS10]{p20:SchuettShioda} M. Sch{\"u}tt and T. Shioda, \emph{Elliptic surfaces}, in: Algebraic Geometry in East Asia---Seoul 2008, Adv. Stud. Pure Math., vol.~60, Math. Soc. Japan, 2010, pp.~51–160. \href{https://arxiv.org/abs/0907.0298}{arXiv:0907.0298}.
\bibitem[Ver96]{p20:VerbHyp} M. Verbitsky, \emph{Hyperholomorphic bundles over a {hyper-K\"ahler} manifold}, J. Algebraic Geom. \textbf{5} (4) (1996), 633–669. \href{https://arxiv.org/abs/alg-geom/9307008}{arXiv:alg-geom/9307008}.
\bibitem[Zuc79]{p20:Zucker} S. Zucker, \emph{Hodge theory with degenerating coefficients. {$L_2$} cohomology in the {Poincar\'e} metric}, Ann. of Math. (2) \textbf{109} (1979), 415–476.
\end{references}

\begin{references}{AKMW02}\bibitem[Add16]{p19:addington} Nicolas Addington, \emph{On two rationality conjectures for cubic fourfolds}, Math. Res. Lett. \textbf{23} (1) (2016), 1–13. \href{https://doi.org/10.4310/MRL.2016.v23.n1.a1}{doi:10.4310/MRL.2016.v23.n1.a1}.
\bibitem[AKMW02]{p19:AKMW} Dan Abramovich, Kalle Karu, Kenji Matsuki and Jaros{\l}aw W{\l}odarczyk, \emph{Torification and factorization of birational maps}, J. Amer. Math. Soc. \textbf{15} (3) (2002), 531–572. \href{https://doi.org/10.1090/S0894-0347-02-00396-X}{doi:10.1090/S0894-0347-02-00396-X}.
\bibitem[AT14]{p19:AT14} Nicolas Addington and Richard Thomas, \emph{Hodge theory and derived categories of cubic fourfolds}, Duke Math. J. \textbf{163} (10) (2014), 1885–1927. \href{https://doi.org/10.1215/00127094-2738639}{doi:10.1215/00127094-2738639}.
\bibitem[Baj26]{p19:Baji} Buer Baji, \emph{Nonbirational {Fourier--Mukai} partners of cubic fourfolds}, Preprint, \href{https://hexagonmath.org/pdf/2612.02803v1}{Hexagon:2612.02803}, 2026.
\bibitem[BD85]{p19:BD} Arnaud Beauville and Ron Donagi, \emph{La vari{\'e}t{\'e} des droites d'une hypersurface cubique de dimension {$4$}}, C. R. Acad. Sci. Paris S{\'e}r. I Math. \textbf{301} (14) (1985), 703–706.
\bibitem[BFM24]{p19:BFM} Corey Brooke, Sarah Frei and Lisa Marquand, \emph{Cubic fourfolds with birational {F}ano varieties of lines}, 2024. \href{https://arxiv.org/abs/2410.22259}{arXiv:2410.22259}.
\bibitem[BLM+21]{p19:MR4292740} Arend Bayer, Mart{\'i} Lahoz, Emanuele Macr{\`i}, Howard Nuer, Alexander Perry and Paolo Stellari, \emph{Stability conditions in families}, Publ. Math. Inst. Hautes {\'E}tudes Sci. \textbf{133} (2021), 157–325. \href{https://doi.org/10.1007/s10240-021-00124-6}{doi:10.1007/s10240-021-00124-6}.
\bibitem[BLMS23]{p19:BLMS} Arend Bayer, Mart{\'i} Lahoz, Emanuele Macr{\`i} and Paolo Stellari, \emph{Stability conditions on {Kuznetsov} components}, Ann. Sci. {\'E}c. Norm. Sup{\'e}r. (4) \textbf{56} (2) (2023), 517–570. \href{https://doi.org/10.24033/asens.2539}{doi:10.24033/asens.2539}.
\bibitem[DM19]{p19:DM} Olivier Debarre and Emanuele Macr{\`i}, \emph{On the period map for polarized hyperk{\"a}hler fourfolds}, Int. Math. Res. Not. IMRN \textbf{2019} (22) (2019), 6887–6923. \href{https://doi.org/10.1093/imrn/rnx333}{doi:10.1093/imrn/rnx333}.
\bibitem[FL25]{p19:FL25} Yu-Wei Fan and Kuan-Wen Lai, \emph{{Fourier--Mukai} numbers of {K3} categories of very general special cubic fourfolds}, Israel J. Math. \textbf{268} (2025), 427–437. \href{https://doi.org/10.1007/s11856-025-2789-z}{doi:10.1007/s11856-025-2789-z}.
\bibitem[GM02]{p19:GM02} Benedict H. Gross and Curtis T. McMullen, \emph{Automorphisms of even unimodular lattices and unramified {Salem} numbers}, J. Algebra \textbf{257} (2) (2002), 265–290. \href{https://doi.org/10.1016/S0021-8693(02)00552-5}{doi:10.1016/S0021-8693(02)00552-5}.
\bibitem[Gue26]{p19:Gu} J{\'e}r{\'e}my Gu{\'e}r{\'e}, \emph{Integral {Hodge} structures and atoms of fourfolds}, 2026. \href{https://arxiv.org/abs/2610.40811}{arXiv:2610.40811} [math.AG].
\bibitem[GZ26]{p19:GZ} Hanfei Guo and Ruxuan Zhang, \emph{Derived {Torelli} for {Kuznetsov} components of cubic fourfolds}, 2026. \href{https://arxiv.org/abs/2611.01716}{arXiv:2611.01716} [math.AG].
\bibitem[Has00]{p19:hassett} Brendan Hassett, \emph{Special cubic fourfolds}, Compositio Math. \textbf{120} (1) (2000), 1–23. \href{https://doi.org/10.1023/A:1001706324425}{doi:10.1023/A:1001706324425}.
\bibitem[HR19]{p19:HR} Daniel Huybrechts and J{\o}rgen Vold Rennemo, \emph{{Hochschild} cohomology versus the {Jacobian} ring and the {Torelli} theorem for cubic fourfolds}, Algebr. Geom. \textbf{6} (1) (2019), 76–99. \href{https://doi.org/10.14231/AG-2019-005}{doi:10.14231/AG-2019-005}.
\bibitem[Huy17]{p19:Hu} Daniel Huybrechts, \emph{The {K3} category of a cubic fourfold}, Compos. Math. \textbf{153} (3) (2017), 586–620. \href{https://doi.org/10.1112/S0010437X16008137}{doi:10.1112/S0010437X16008137}.
\bibitem[Huy23]{p19:Huybrechtscubicsbook} Daniel Huybrechts, \emph{The Geometry of Cubic Hypersurfaces}, Cambridge Studies in Advanced Mathematics, vol.~206, Cambridge University Press, Cambridge, 2023. \href{https://doi.org/10.1017/9781009280020}{doi:10.1017/9781009280020}.
\bibitem[Kaw02]{p19:K02} Yujiro Kawamata, \emph{{D}-equivalence and {K}-equivalence}, J. Differential Geom. \textbf{61} (1) (2002), 147–171. \href{https://doi.org/10.4310/jdg/1090351323}{doi:10.4310/jdg/1090351323}.
\bibitem[KS25]{p19:KS25} Kimoi Kemboi and Ed Segal, \emph{The {F}ano of lines, the {K}uznetsov component, and a flop}, 2025. \href{https://arxiv.org/abs/2506.20559}{arXiv:2506.20559}.
\bibitem[KT19]{p19:KT19} Maxim Kontsevich and Yuri Tschinkel, \emph{Specialization of birational types}, Invent. Math. \textbf{217} (2019), 415–432. \href{https://doi.org/10.1007/s00222-019-00870-9}{doi:10.1007/s00222-019-00870-9}.
\bibitem[Kuz10]{p19:Kuznet} Alexander Kuznetsov, \emph{Derived categories of cubic fourfolds}, in: Cohomological and Geometric Approaches to Rationality Problems, Progr. Math., vol.~282, Birkh{\"a}user Boston, 2010, pp.~219–243. \href{https://doi.org/10.1007/978-0-8176-4934-0_9}{doi:10.1007/978-0-8176-4934-0\_9}.
\bibitem[Laz10]{p19:Laz} Radu Laza, \emph{The moduli space of cubic fourfolds via the period map}, Ann. of Math. (2) \textbf{172} (1) (2010), 673–711. \href{https://doi.org/10.4007/annals.2010.172.673}{doi:10.4007/annals.2010.172.673}.
\bibitem[LPZ23]{p19:LPZ} Chunyi Li, Laura Pertusi and Xiaolei Zhao, \emph{Derived categories of hearts on {Kuznetsov} components}, J. Lond. Math. Soc. (2) \textbf{108} (6) (2023), 2146–2174. \href{https://doi.org/10.1112/jlms.12804}{doi:10.1112/jlms.12804}.
\bibitem[Mar11]{p19:Mar} Eyal Markman, \emph{A survey of {Torelli} and monodromy results for holomorphic-symplectic varieties}, in: Complex and Differential Geometry, Springer Proc. Math., vol.~8, Springer, Heidelberg, 2011, pp.~257–322. \href{https://doi.org/10.1007/978-3-642-20300-8_15}{doi:10.1007/978-3-642-20300-8\_15}.
\bibitem[MM09]{p19:MM} Rick Miranda and David R. Morrison, \emph{Embeddings of integral quadratic forms}, \href{https://web.math.ucsb.edu/~drm/manuscripts/eiqf.pdf}{Unpublished manuscript, November 2009}, 2009.
\bibitem[Mor84]{p19:Mo84} David R. Morrison, \emph{On {K3} surfaces with large {Picard} number}, Invent. Math. \textbf{75} (1) (1984), 105–121. \href{https://doi.org/10.1007/BF01403093}{doi:10.1007/BF01403093}.
\bibitem[Mor87]{p19:Mo} David R. Morrison, \emph{Isogenies between algebraic surfaces with geometric genus one}, Tokyo J. Math. \textbf{10} (1) (1987), 179–187. \href{https://doi.org/10.3836/tjm/1270141802}{doi:10.3836/tjm/1270141802}.
\bibitem[Nam03]{p19:N03} Yoshinori Namikawa, \emph{{Mukai} flops and derived categories}, J. Reine Angew. Math. \textbf{560} (2003), 65–76. \href{https://doi.org/10.1515/crll.2003.061}{doi:10.1515/crll.2003.061}.
\bibitem[Nik80]{p19:Nik} V. V. Nikulin, \emph{Integral symmetric bilinear forms and some of their applications}, Math. USSR-Izv. \textbf{14} (1) (1980), 103–167. \href{https://doi.org/10.1070/IM1980v014n01ABEH001060}{doi:10.1070/IM1980v014n01ABEH001060}.
\bibitem[Ope26]{p19:OpenAIHuy} OpenAI, \emph{Irrational cubic fourfolds with geometric {K3} categories}, \href{https://github.com/openai/math/tree/main/preprints/Irrational-cubic-fourfolds-with-geometric-K3-categories-September-24-2026}{Preprint, September 24, 2026}, 2026.
\bibitem[Orl97]{p19:Orl} D. O. Orlov, \emph{Equivalences of derived categories and {K3} surfaces}, J. Math. Sci. (New York) \textbf{84} (5) (1997), 1361–1381. \href{https://doi.org/10.1007/BF02399195}{doi:10.1007/BF02399195}.
\bibitem[Per22]{p19:P22} Alexander Perry, \emph{The integral {Hodge} conjecture for two-dimensional {Calabi--Yau} categories}, Compos. Math. \textbf{158} (2) (2022), 287–333. \href{https://doi.org/10.1112/S0010437X22007266}{doi:10.1112/S0010437X22007266}.
\bibitem[Voi08]{p19:Verr} Claire Voisin, \emph{Erratum to: {Th{\'e}or{\`e}me} de {Torelli} pour les cubiques de {$\mathbb{P}^5$}}, Invent. Math. \textbf{172} (2) (2008), 455–458. \href{https://doi.org/10.1007/s00222-008-0116-z}{doi:10.1007/s00222-008-0116-z}.
\bibitem[Voi86]{p19:V} Claire Voisin, \emph{Th{\'e}or{\`e}me de {Torelli} pour les cubiques de {$\mathbb{P}^5$}}, Invent. Math. \textbf{86} (3) (1986), 577–601. \href{https://doi.org/10.1007/BF01389270}{doi:10.1007/BF01389270}.
\end{references}

\begin{references}{Abh56}\bibitem[Abh56]{p15:abhyankar56} Shreeram Abhyankar, \emph{Local uniformization on algebraic surfaces over ground fields of characteristic {$p\ne 0$}}, Ann. of Math. (2) \textbf{63} (1956), 491–526.
\bibitem[Abh66]{p15:abhyankar66} Shreeram Abhyankar, \emph{Resolution of singularities of embedded algebraic surfaces}, Pure and Applied Mathematics, vol.~24, Academic Press, New York-London, 1966, ix+291~pp.
\bibitem[Ano26]{p15:lean-resolution} Anonymous, \emph{\textit{Resolutions}}, \url{https://www.math.ias.edu/~bhatt/resolutions/}, 2026.
\bibitem[BP96]{p15:bogomolov-pantev} Fedor Bogomolov and Tony Pantev, \emph{Weak {H}ironaka theorem}, Math. Res. Lett. \textbf{3} (3) (1996), 299–307.
\bibitem[CP08]{p15:cp08} Vincent Cossart and Olivier Piltant, \emph{Resolution of singularities of threefolds in positive characteristic. {I}. {R}eduction to local uniformization on {A}rtin-{S}chreier and purely inseparable coverings}, J. Algebra \textbf{320} (3) (2008), 1051–1082.
\bibitem[CP09]{p15:cp09} Vincent Cossart and Olivier Piltant, \emph{Resolution of singularities of threefolds in positive characteristic. {II}}, J. Algebra \textbf{321} (7) (2009), 1836–1976.
\bibitem[dJ96]{p15:alterations} Aise Johan de Jong, \emph{Smoothness, semi-stability and alterations}, Inst. Hautes \'Etudes Sci. Publ. Math. (83) (1996), 51–93.
\bibitem[Hir64]{p15:hironaka} Heisuke Hironaka, \emph{Resolution of singularities of an algebraic variety over a field of characteristic zero. {I}, {II}}, Ann. of Math. (2) \textbf{79} (1964), 109–203; 79 (1964), 205–326.
\bibitem[Jun08]{p15:jung} Heinrich W. E. Jung, \emph{Darstellung der {F}unktionen eines algebraischen {K}\"orpers zweier unabh\"angigen {V}er\"anderlichen {$x,y$} in der {U}mgebung einer {S}telle {$x=a,\ y=b$}}, J. Reine Angew. Math. \textbf{133} (1908), 289–314.
\bibitem[Org14]{p15:orgogozo14} Fabrice Orgogozo, \emph{Expos\'e{} {VII}. {D}\'emonstration du th\'eor\`eme d'uniformisation locale (faible)}, in: Travaux de Gabber sur l'uniformisation locale et la cohomologie \'etale des sch\'emas quasi-excellents, Ast\'erisque, no.~363-364, 2014, pp.~99–101.
\bibitem[Sai04]{p15:saito} Takeshi Saito, \emph{Log smooth extension of a family of curves and semi-stable reduction}, J. Algebraic Geom. \textbf{13} (2) (2004), 287–321.
\bibitem[SGA03]{p15:SGA1} \emph{Rev\^etements \'etales et groupe fondamental ({SGA} 1)}, Documents Math\'ematiques, vol.~3, Soci\'et\'e{} Math\'ematique de France, Paris, 2003, xviii+327~pp.
\bibitem[SPA26]{p15:stacks-project} The {Stacks Project Authors}, \emph{\textit{Stacks Project}}, \url{https://stacks.math.columbia.edu}, 2026.
\bibitem[Zar39]{p15:zariski39} Oscar Zariski, \emph{The reduction of the singularities of an algebraic surface}, Ann. of Math. (2) \textbf{40} (1939), 639–689.
\bibitem[Zar44]{p15:zariski44} Oscar Zariski, \emph{Reduction of the singularities of algebraic three dimensional varieties}, Ann. of Math. (2) \textbf{45} (1944), 472–542.
\end{references}

\begin{references}{AHI25}\bibitem[AHI25]{p24:MR4810064} Toni Annala, Marc Hoyois and Ryomei Iwasa, \emph{Algebraic cobordism and a {C}onner-{F}loyd isomorphism for algebraic {K}-theory}, J. Amer. Math. Soc. \textbf{38} (1) (2025), 243–289. \url{https://doi-org.libproxy.mit.edu/10.1090/jams/1045}.
\bibitem[Ann22]{p24:MR4346005} Toni Annala, \emph{Base independent algebraic cobordism}, J. Pure Appl. Algebra \textbf{226} (6) (2022), Paper No. 106977, 44. \url{https://doi-org.libproxy.mit.edu/10.1016/j.jpaa.2021.106977}.
\bibitem[Ann23]{p24:Annala2023Spivak} Toni Annala, \emph{Algebraic {Spivak}'s theorem and applications}, Geom. Topol. \textbf{27} (2023), 351–396. \href{https://doi.org/10.2140/gt.2023.27.351}{doi:10.2140/gt.2023.27.351}.
\bibitem[BH26]{p24:bachmannHopkins2026Motivic} Tom Bachmann and Michael J. Hopkins, \emph{Motivic {Eilenberg--Mac Lane} spaces at the characteristic}, arXiv:2611.02320 [math.AG], Nov 2026. \href{https://arxiv.org/abs/2611.02320}{arXiv:2611.02320} [math.AG].
\bibitem[BR19]{p24:bergh2019functorialdestackificationweakfactorization} Daniel Bergh and David Rydh, \emph{Functorial destackification and weak factorization of orbifolds}, 2019. \href{https://arxiv.org/abs/1905.00872}{arXiv:1905.00872} [math.AG].
\bibitem[Lev09]{p24:MR2567421} Marc Levine, \emph{Comparison of cobordism theories}, J. Algebra \textbf{322} (9) (2009), 3291–3317. \url{https://doi-org.libproxy.mit.edu/10.1016/j.jalgebra.2009.03.032}.
\bibitem[LM07]{p24:MR2286826} M. Levine and F. Morel, \emph{Algebraic cobordism}, Springer Monographs in Mathematics, Springer, Berlin, 2007, xii+244~pp.
\bibitem[Qui69]{p24:MR253350} Daniel Quillen, \emph{On the formal group laws of unoriented and complex cobordism theory}, Bull. Amer. Math. Soc. \textbf{75} (1969), 1293–1298. \url{https://doi-org.libproxy.mit.edu/10.1090/S0002-9904-1969-12401-8}.
\bibitem[Qui71]{p24:MR290382} Daniel Quillen, \emph{Elementary proofs of some results of cobordism theory using {S}teenrod operations}, Advances in Math. \textbf{7} (1971), 29–56. \url{https://doi-org.libproxy.mit.edu/10.1016/0001-8708(71)90041-7}.
\bibitem[Voe98]{p24:MR1648048} Vladimir Voevodsky, \emph{{$\mathbf{A}^1$}-homotopy theory}, in: Proceedings of the {I}nternational {C}ongress of {M}athematicians, {V}ol. {I} ({B}erlin, 1998), 1998, pp.~579–604.
\end{references}

\begin{references}{BCH+24}\bibitem[BCH+24]{p23:BCHNPS} Tobias Barthel, Nat{\`a}lia Castellana, Drew Heard, Niko Naumann, Luca Pol and Beren Sanders, \emph{Descent in tensor triangular geometry}, in: Triangulated Categories in Representation Theory and Beyond (Petter Andreas Bergh, Steffen Oppermann and {\O}yvind Solberg, eds.), Abel Symposia, vol.~17, Springer, Cham, 2024, pp.~1–56. \href{https://arxiv.org/abs/2305.02308}{arXiv:2305.02308}.
\bibitem[BCSY24]{p23:BCSY} Tobias Barthel, Shachar Carmeli, Tomer M. Schlank and Lior Yanovski, \emph{The chromatic {Fourier} transform}, Forum Math. Pi \textbf{12} (2024), e8, 1–96. \href{https://arxiv.org/abs/2210.12822}{arXiv:2210.12822}.
\bibitem[Ben26]{p23:BenMoshe} Shay Ben-Moshe, \emph{Chromatic higher semiadditivity via redshift}, 2026. \href{https://arxiv.org/abs/2501.08092v2}{arXiv:2501.08092v2} [math.AT].
\bibitem[BHLS23]{p23:BHLS} Robert Burklund, Jeremy Hahn, Ishan Levy and Tomer M. Schlank, \emph{{$K$}-theoretic counterexamples to {Ravenel}'s telescope conjecture}, 2023. \href{https://arxiv.org/abs/2310.17459}{arXiv:2310.17459} [math.AT].
\bibitem[Che26]{p23:Chedalavada} Anish Chedalavada, \emph{A {$K$}-theoretic proof of the telescope conjecture at height one}, 2026. \href{https://arxiv.org/abs/2612.24684}{arXiv:2612.24684} [math.AT].
\bibitem[CSY21]{p23:AmbiHeight} Shachar Carmeli, Tomer M. Schlank and Lior Yanovski, \emph{Ambidexterity and height}, Adv. Math. \textbf{385} (2021), 107763. \href{https://arxiv.org/abs/2007.13089}{arXiv:2007.13089}.
\bibitem[CSY22]{p23:CSYAmbidexterity} Shachar Carmeli, Tomer M. Schlank and Lior Yanovski, \emph{Ambidexterity in chromatic homotopy theory}, Invent. Math. \textbf{228} (3) (2022), 1145–1254. \href{https://arxiv.org/abs/1811.02057}{arXiv:1811.02057}.
\bibitem[CSY24]{p23:CSYCyclotomic} Shachar Carmeli, Tomer M. Schlank and Lior Yanovski, \emph{Chromatic cyclotomic extensions}, Geom. Topol. \textbf{28} (8) (2024), 3511–3564. \href{https://arxiv.org/abs/2103.02471}{arXiv:2103.02471}.
\bibitem[HRW25]{p23:HRWFiltration} Jeremy Hahn, Arpon Raksit and Dylan Wilson, \emph{A motivic filtration on the topological cyclic homology of commutative ring spectra}, To appear in Ann. of Math. (2), 2025. \href{https://arxiv.org/abs/2206.11208v3}{arXiv:2206.11208v3} [math.KT].
\bibitem[Kuh04]{p23:Kuhn} Nicholas J. Kuhn, \emph{{Tate} cohomology and periodic localization of polynomial functors}, Invent. Math. \textbf{157} (2) (2004), 345–370. \href{https://arxiv.org/abs/math/0307173}{arXiv:math/0307173}.
\bibitem[LMMT24]{p23:LMMT} Markus Land, Akhil Mathew, Lennart Meier and Georg Tamme, \emph{Purity in chromatically localized algebraic {$K$}-theory}, J. Amer. Math. Soc. \textbf{37} (4) (2024), 1011–1040. \href{https://arxiv.org/abs/2001.10425}{arXiv:2001.10425}.
\bibitem[Mat18]{p23:MathewExamples} Akhil Mathew, \emph{Examples of descent up to nilpotence}, in: Geometric and Topological Aspects of the Representation Theory of Finite Groups (Jon F. Carlson, Srikanth B. Iyengar and Julia Pevtsova, eds.), Springer Proc. Math. Stat., vol.~242, Springer, Cham, 2018, pp.~269–311. \href{https://arxiv.org/abs/1701.01528}{arXiv:1701.01528}.
\bibitem[MNN15]{p23:MNN} Akhil Mathew, Niko Naumann and Justin Noel, \emph{On a nilpotence conjecture of {J. P. May}}, J. Topol. \textbf{8} (4) (2015), 917–932. \href{https://arxiv.org/abs/1403.2023}{arXiv:1403.2023}.
\bibitem[NS18]{p23:NSCyclic} Thomas Nikolaus and Peter Scholze, \emph{On topological cyclic homology}, Acta Math. \textbf{221} (2) (2018), 203–409. \href{https://arxiv.org/abs/1707.01799}{arXiv:1707.01799}.
\bibitem[Rav84]{p23:Ravenel} Douglas C. Ravenel, \emph{Localization with respect to certain periodic homology theories}, Amer. J. Math. \textbf{106} (2) (1984), 351–414. \href{https://doi.org/10.2307/2374308}{doi:10.2307/2374308}.
\bibitem[Yua26]{p23:Yuan} Allen Yuan, \emph{Examples of chromatic redshift in algebraic {$K$}-theory}, J. Eur. Math. Soc. (JEMS) \textbf{28} (8) (2026), 3453–3473. \href{https://arxiv.org/abs/2111.10837}{arXiv:2111.10837}.
\end{references}

\begin{references}{Hah26}\bibitem[BM94]{p25:bokstedt-madsen} M. B{\"o}kstedt and I. Madsen, \emph{Topological cyclic homology of the integers}, in: {$K$}-theory ({S}trasbourg, 1992), Ast\'erisque, no.~226, Soci\'et\'e Math\'ematique de France, 1994, pp.~57–143.
\bibitem[BM95]{p25:bokstedt-madsen-local} M. B{\"o}kstedt and I. Madsen, \emph{Algebraic {$K$}-theory of local number fields: the unramified case}, in: Prospects in topology ({P}rinceton, {NJ}, 1994), Annals of Mathematics Studies, no.~138, Princeton University Press, Princeton, NJ, 1995, pp.~28–57.
\bibitem[CL25]{p25:carmeli-luecke} Shachar Carmeli and Kiran Luecke, \emph{Tate-valued Characteristic Classes {II}: Applications}, Journal of Topology (2025). \href{https://arxiv.org/abs/2510.01488}{arXiv:2510.01488} [math.AT]. To appear.
\bibitem[DR25]{p25:devalapurkar-raksit} Sanath K. Devalapurkar and Arpon Raksit, \emph{{$\mathrm{THH}(\mathbb{Z})$} and the image of {$J$}}, 2025. \href{https://arxiv.org/abs/2505.02218}{arXiv:2505.02218}.
\bibitem[Hah26]{p25:hahn-icm} Jeremy Hahn, \emph{Algebraic cohomology of ring spectra}, in: Proceedings of the {I}nternational {C}ongress of {M}athematicians 2026, {V}olume 4: {I}nvited lectures ({S}ections 5--8), Society for Industrial and Applied Mathematics, 2026, pp.~333–342. \href{https://doi.org/10.1137/25M1807290}{doi:10.1137/25M1807290}.
\bibitem[HRW22]{p25:hrw} Jeremy Hahn, Arpon Raksit and Dylan Wilson, \emph{A motivic filtration on the topological cyclic homology of commutative ring spectra}, 2022. \href{https://arxiv.org/abs/2206.11208}{arXiv:2206.11208}. To appear in Annals of Mathematics.
\bibitem[Isa14]{p25:isaksen} Daniel C. Isaksen, \emph{Classical and motivic {A}dams charts}, 2014. \href{https://arxiv.org/abs/1401.4983v4}{arXiv:1401.4983v4}.
\bibitem[Rav04]{p25:rav} Douglas C. Ravenel, \emph{Complex cobordism and stable homotopy groups of spheres}, 2nd ed., AMS Chelsea Publishing, vol.~347, American Mathematical Society, Providence, RI, 2004.
\end{references}

\begin{references}{BSS20}\bibitem[BM13]{p6:BM} Maria Basterra and Michael A. Mandell, \emph{The multiplication on {BP}}, J. Topol. \textbf{6} (2) (2013), 285–310. \href{https://doi.org/10.1112/jtopol/jts032}{doi:10.1112/jtopol/jts032}.
\bibitem[BSS20]{p6:ultra} Tobias Barthel, Tomer M. Schlank and Nathaniel Stapleton, \emph{Chromatic homotopy theory is asymptotically algebraic}, Invent. Math. \textbf{220} (3) (2020), 737–845. \href{https://doi.org/10.1007/s00222-019-00943-9}{doi:10.1007/s00222-019-00943-9}.
\bibitem[Bur22]{p6:robert} Robert Burklund, \emph{Multiplicative {S}tructures on {M}oore {S}pectra}, ProQuest LLC, Ann Arbor, MI, 2022, (no paging)~pp. Thesis (Ph.D.)--Massachusetts Institute of Technology.
\bibitem[Law18]{p6:lawson} Tyler Lawson, \emph{Secondary power operations and the {B}rown-{P}eterson spectrum at the prime 2}, Ann. of Math. (2) \textbf{188} (2) (2018), 513–576. \href{https://doi.org/10.4007/annals.2018.188.2.3}{doi:10.4007/annals.2018.188.2.3}.
\bibitem[Lee]{p6:paper} David Jongwon Lee, \emph{Higher commutativity of the {B}rown--{P}eterson spectrum}, in preparation.
\bibitem[Sen24]{p6:senger} Andrew Senger, \emph{The {B}rown-{P}eterson spectrum is not {$\Bbb{E}_{2 ( p^2 + 2 )}$} at odd primes}, Adv. Math. \textbf{458} (2024), Paper No. 109996, 33. \href{https://doi.org/10.1016/j.aim.2024.109996}{doi:10.1016/j.aim.2024.109996}.
\end{references}

\begin{references}{Li26}\bibitem[Gop]{p14:coding-gopher} The Coding Gopher, \emph{Why Top AI Engineers Dropped Everything to Watch xQc Vibe Code}, {YouTube}, \url{https://youtu.be/M7znDYBC70o}.
\bibitem[Li26]{p14:li-power} Catherine Li, \emph{Level structures and cyclic power operations on the homology of {$\mathbb{E}_\infty$} spaces}, \href{https://arxiv.org/abs/2607.18670}{arXiv:2607.18670}, 2026.
\bibitem[RW80]{p14:ravenel-wilson} Douglas C. Ravenel and W. Stephen Wilson, \emph{The {Morava} {$K$}-theories of {Eilenberg--MacLane} spaces and the {Conner--Floyd} conjecture}, Amer. J. Math. \textbf{102} (4) (1980), 691–748. \href{https://doi.org/10.2307/2374093}{doi:10.2307/2374093}.
\end{references}

\begin{references}{GKW01}\bibitem[GK15]{p5:GoodwillieKlein} Thomas G. Goodwillie and John R. Klein, \emph{Multiple disjunction for spaces of smooth embeddings}, Journal of Topology \textbf{8} (3) (2015), 651–674. \href{https://doi.org/10.1112/jtopol/jtv008}{doi:10.1112/jtopol/jtv008}.
\bibitem[GKW01]{p5:GoodwillieKleinWeiss} Thomas G. Goodwillie, John R. Klein and Michael S. Weiss, \emph{Spaces of smooth embeddings, disjunction and surgery}, in: Surveys on Surgery Theory, Vol. 2 (Andrew Ranicki and Jonathan Rosenberg, eds.), Annals of Mathematics Studies, vol.~149, Princeton University Press, Princeton, NJ, 2001, pp.~221–284.
\bibitem[Goo90]{p5:GoodwillieThesis} Thomas G. Goodwillie, \emph{A multiple disjunction lemma for smooth concordance embeddings}, Memoirs of the American Mathematical Society \textbf{86} (431) (1990), viii+317. \href{https://doi.org/10.1090/memo/0431}{doi:10.1090/memo/0431}.
\bibitem[Goo92]{p5:GoodwillieII} Thomas G. Goodwillie, \emph{Calculus {II}: Analytic functors}, K-Theory \textbf{5} (4) (1992), 295–332. \href{https://doi.org/10.1007/BF00535644}{doi:10.1007/BF00535644}.
\bibitem[GW99]{p5:GoodwillieWeissII} Thomas G. Goodwillie and Michael Weiss, \emph{Embeddings from the point of view of immersion theory: {Part II}}, Geometry \& Topology \textbf{3} (1) (1999), 103–118. \href{https://doi.org/10.2140/gt.1999.3.103}{doi:10.2140/gt.1999.3.103}.
\bibitem[Kup26]{p5:KupersICM} Alexander Kupers, \emph{Manifolds and {Disc}-Presheaves}, in: Proceedings of the International Congress of Mathematicians 2026, vol.~4, SIAM, 2026, pp.~363–382. \href{https://doi.org/10.1137/25M1805552}{doi:10.1137/25M1805552}.
\bibitem[Wei99]{p5:WeissI} Michael Weiss, \emph{Embeddings from the point of view of immersion theory: {Part I}}, Geometry \& Topology \textbf{3} (1) (1999), 67–101. \href{https://doi.org/10.2140/gt.1999.3.67}{doi:10.2140/gt.1999.3.67}.
\end{references}

\begin{references}{And24}\bibitem[AN18]{p21:AN} B. Antieau and T. Nikolaus, \emph{Cartier modules and cyclotomic spectra}, \href{https://arxiv.org/abs/1809.01714}{arXiv:1809.01714}, 2018.
\bibitem[And24]{p21:And} F. Andriopoulos, \emph{{TR} and the $r$-{N}ygaard filtered prismatic cohomology}, \href{https://arxiv.org/abs/2412.00914}{arXiv:2412.00914}, 2024.
\bibitem[AR24]{p21:AR} B. Antieau and N. Riggenbach, \emph{Cyclotomic synthetic spectra}, \href{https://arxiv.org/abs/2411.19929}{arXiv:2411.19929}, 2024.
\bibitem[Bal24]{p21:Bal} K. Bals, \emph{The topological {C}artier--{R}aynaud ring}, \href{https://arxiv.org/abs/2404.10724v1}{arXiv:2404.10724v1}, 2024.
\bibitem[Bha22]{p21:Bha} B. Bhatt, \emph{Prismatic ${F}$-gauges}, \href{https://www.math.ias.edu/~bhatt/teaching/mat549f22/lectures.pdf}{Course notes}, 2022.
\bibitem[BMS18]{p21:BMS} B. Bhatt, M. Morrow and P. Scholze, \emph{Topological {H}ochschild homology and integral $p$-adic {H}odge theory}, \href{https://arxiv.org/abs/1802.03261}{arXiv:1802.03261}, 2018.
\bibitem[CM16]{p21:CMa} D. Clausen and A. Mathew, \emph{A short proof of telescopic {T}ate vanishing}, \href{https://arxiv.org/abs/1608.02063}{arXiv:1608.02063}, 2016.
\bibitem[CM19]{p21:CMb} D. Clausen and A. Mathew, \emph{Hyperdescent and {\'e}tale ${K}$-theory}, \href{https://arxiv.org/abs/1905.06611}{arXiv:1905.06611}, 2019.
\bibitem[Dri20]{p21:Dri} V. Drinfeld, \emph{Prismatization}, \href{https://arxiv.org/abs/2005.04746}{arXiv:2005.04746}, 2020.
\bibitem[Eke86]{p21:Eke} T. Ekedahl, \emph{Diagonal complexes and ${F}$-gauge structures}, Travaux en Cours, vol.~18, Hermann, Paris, 1986.
\bibitem[Gre25]{p21:Greg} R. Gregoric, \emph{Prismatization via spherical loop spaces}, \href{https://arxiv.org/abs/2511.00756}{arXiv:2511.00756}, 2025.
\bibitem[LM25]{p21:LM} D. Lahoti and D. Manam, \emph{Cohomology theories in the moduli of ring stacks}, \href{https://arxiv.org/abs/2510.09582}{arXiv:2510.09582}, 2025.
\bibitem[Man24]{p21:Man} D. Manam, \emph{On the {D}rinfeld formal group}, \href{https://arxiv.org/abs/2403.02555}{arXiv:2403.02555}, 2024.
\bibitem[NS17]{p21:NS} T. Nikolaus and P. Scholze, \emph{On topological cyclic homology}, \href{https://arxiv.org/abs/1707.01799}{arXiv:1707.01799}, 2017.
\bibitem[Zha26]{p21:Zha} Y. Zhang, \emph{The stacky approach to de {R}ham--{W}itt cohomology}, \href{https://arxiv.org/abs/2610.28149}{arXiv:2610.28149}, 2026.
\end{references}
\end{document}